\pdfoutput=1
\documentclass[11pt]{article}
\usepackage[T1]{fontenc}
\usepackage[english]{babel} 
\usepackage{verbatim}

\usepackage{scalerel}
\usepackage{stmaryrd}
\usepackage{upgreek}
\usepackage{mathtools}
\usepackage{mathdots}
\usepackage{bm}
\usepackage{csquotes}
\usepackage{tensor}
\usepackage{amsfonts,amssymb,amsmath,amsthm} 
\usepackage{array}
\usepackage{mathrsfs}
\usepackage{dsfont}
\usepackage{frcursive}
\usepackage{latexsym}
\usepackage{graphicx}
\usepackage{tikz-cd}
\usepackage{tikz}
\usepackage{bbm}
\usepackage{cmll}
\usepackage{relsize}
\usepackage[shortlabels]{enumitem}
\usepackage[bbgreekl]{mathbbol}

\usepackage[
backend=bibtex,
style=numeric-comp,
sorting=nyt,
giveninits=true,
maxbibnames=99,
doi=true,
url=true,
eprint=true,
isbn=false
]{biblatex}

\AtEveryBibitem{\clearfield{urlyear}}
\AtEveryBibitem{\clearfield{note}}\AtEveryBibitem{\iffieldundef{doi}{}{\clearfield{url}}}
\AtEveryBibitem{\iffieldundef{journaltitle}{}{\clearfield{eprint}}}
\DeclareFieldFormat{doi}{\url{https://doi.org/#1}}
\DeclareNameAlias{default}{family-given}
\DeclareNameAlias{sortname}{family-given}
\DeclareFieldFormat[article,incollection,inproceedings]{title}{#1\isdot}
\DeclareDelimFormat[bib]{nametitledelim}{\addcolon\space}
\renewbibmacro{in:}{\ifentrytype{article}{}{\printtext{\bibstring{in}\intitlepunct}}}
\AtEveryBibitem{\clearlist{language}\clearfield{isbn}\clearfield{issn}
  \clearfield{month}\clearfield{day}}

\usepackage{indentfirst}

\usepackage{xurl}
\usepackage{hyperref} 
\hypersetup{hidelinks,pdfstartview=XYZ,hypertexnames=false,
  pdftitle={Theta classes on modular curves and Euler systems I: Constructions},
  pdfauthor={Ashay Burungale and Marco Sangiovanni Vincentelli}}

\newcommand{\Z}{\mathbb{Z}}
\newcommand{\Q}{\mathbb{Q}}
\newcommand{\R}{\mathbb{R}}
\newcommand{\C}{\mathbb{C}}
\newcommand{\Cp}{{\mathbb{C}_p}}
\newcommand{\Fbb}{\mathbb{F}}

\newcommand{\N}{\mathbb{N}}

\newcommand{\Qp}{\mathbb{Q}_p}

\newcommand{\Zp}{\Z_p}
\newcommand{\Qpbar}{\overline{\mathbb{Q}_p}}
\newcommand{\Ade}{\mathbb{A}}

\newcommand{\SL}{\mathbf{SL}}

\newcommand{\GSp}{\mathbf{GSp}}

\newcommand{\GL}{\mathbf{GL}}

\newcommand{\Gm}{\mathbf{G}_{\mathrm{m}}}

\newcommand{\BdR}{\mathbf{B}_{\dR}}

\newcommand{\Hom}{\mathrm{Hom}}
\newcommand{\End}{\mathrm{End}}

\newcommand{\Tr}{\mathrm{Tr}}
\renewcommand{\det}{\mathrm{det}}

\newcommand{\im}{\mathrm{im}}
\newcommand{\id}{\mathrm{id}}

\newcommand{\Cl}{\mathrm{Cl}}

\newcommand{\proj}{\mathrm{proj}}

\newcommand{\ord}{\mathrm{ord}}

\newcommand{\Frob}{\mathrm{Frob}}
\newcommand{\Gal}{\mathrm{Gal}}

\newcommand{\Cores}{\mathrm{Cores}}

\newcommand{\ur}{\mathrm{ur}}

\newcommand{\Res}{\mathrm{Res}}

\renewcommand{\mod}{\; \mathrm{mod} \;}

\newcommand{\Filt}{\mathrm{Fil}}

\newcommand{\diag}{\mathrm{diag}}

\newcommand{\nInd}{\mathrm{nInd}}
\newcommand{\vol}{\mathrm{vol}}

\newcommand{\Norm}{\mathrm{Norm}}

\newcommand{\tors}{\mathrm{tors}}
\newcommand{\cyc}{\mathrm{cyc}}

\newcommand{\defeq}{\overset{\mathrm{def}}{=\joinrel=}}
\newcommand{\loccit}{\textit{loc cit.}}

\newcommand{\Hrm}{\mathrm{H}}

\newcommand{\et}{\mathrm{et}}
\newcommand{\dR}{\mathrm{dR}}

\renewcommand{\inf}{\mathrm{inf}}

\newcommand{\Fcal}{\mathcal{F}}
\newcommand{\Gcal}{\mathcal{G}}
\newcommand{\Hcal}{\mathcal{H}}

\newcommand{\Kcal}{\mathcal{K}}

\newcommand{\Ocal}{\mathcal{O}}
\newcommand{\Pcal}{\mathcal{P}}

\newcommand{\Scal}{\mathcal{S}}

\newcommand{\Vcal}{\mathcal{V}}

\newcommand{\Xcal}{\mathcal{X}}

\newcommand{\Zcal}{\mathcal{Z}}

\newcommand{\Cscr}{\mathscr{C}}

\newcommand{\Scr}{\mathscr{S}}

\newcommand{\Zscr}{\mathscr{Z}}

\newcommand{\afrk}{\mathfrak{a}}
\newcommand{\bfrk}{\mathfrak{b}}
\newcommand{\cfrk}{\mathfrak{c}}
\newcommand{\dfrk}{\mathfrak{d}}
\newcommand{\ffrk}{\mathfrak{f}}

\newcommand{\hfrk}{\mathfrak{h}}

\newcommand{\lfrk}{\mathfrak{l}}
\newcommand{\mfrk}{\mathfrak{m}}

\newcommand{\pfrk}{\mathfrak{p}}
\newcommand{\qfrk}{\mathfrak{q}}

\newcommand{\zfrk}{\mathfrak{z}}

\newcommand{\Mfrk}{\mathfrak{M}}
\newcommand{\Nfrk}{\mathfrak{N}}

\newcommand{\cbf}{\mathbf{c}}

\newcommand{\ebf}{\mathbf{e}}

\newcommand{\Bbf}{\mathbf{B}}

\newcommand{\Hbf}{\mathbf{H}}

\newcommand{\Nbf}{\mathbf{N}}

\newcommand{\Pbf}{\mathbf{P}}

\newcommand{\Tbf}{\mathbf{T}}
\newcommand{\Ubf}{\mathbf{U}}

\newcommand{\Zbf}{\mathbf{Z}}

\newcommand{\Qbar}{\overline{\Q}}

\renewcommand{\hbar}{\overline{h}}

\newcommand{\mubf}{\boldsymbol{\mu}}

\newcommand{\Spec}{\mathrm{Spec}}

\newcommand{\proet}{\mathrm{pro\acute{e}t}}

\DeclareSymbolFontAlphabet{\mathbb}{AMSb}
\DeclareSymbolFontAlphabet{\mathbbl}{bbold}

\usepackage{xcolor}
\DeclareMathAlphabet{\mathfrak}{U}{euf}{m}{n}
\SetMathAlphabet{\mathfrak}{bold}{U}{euf}{b}{n}
\usepackage{mathdots}

\appto{\bibsetup}{\emergencystretch=2em}

\usepackage{tocloft}
\usepackage[all]{xy}
\usepackage{geometry}
\usepackage{titlesec}
\usepackage{dsfont}

\usepackage[T1]{fontenc}
\usepackage[english]{babel}
\usepackage{verbatim}
\usepackage{scalerel}
\usepackage{stmaryrd}
\usepackage{upgreek}
\usepackage{mathtools}
\usepackage{mathdots}

\usepackage{bm}
\usepackage{csquotes}
\usepackage{tensor}
\usepackage{array}
\usepackage{longtable}
\usepackage{mathrsfs}
\usepackage{dsfont}
\usepackage{frcursive}
\usepackage{latexsym}
\usepackage{graphicx}
\usepackage{tikz-cd}
\usepackage{tikz}
\usetikzlibrary{matrix,arrows.meta}
\usepackage{bbm}

\usepackage{tikz,tikz-cd}

\usepackage{enumitem}

\usepackage{calc,wasysym} \usepackage[OT2,T1]{fontenc}
\DeclareSymbolFont{cyrletters}{OT2}{wncyr}{m}{n}
\DeclareMathSymbol{\Sha}{\mathalpha}{cyrletters}{"58}

\SetSymbolFont{stmry}{bold}{U}{stmry}{m}{n}
\begingroup
\fontencoding{U}\fontfamily{wasy}\selectfont
\endgroup
\DeclareFontShape{U}{wasy}{b}{n}{<->wasyb10}{}
\renewcommand{\thepart}{Part \Roman{part}} 
\newcommand{\periodafter}[1]{#1.}

\titleformat{\part}[block]
  {\normalfont\Large\bfseries\filcenter}{\thepart:}{.5em}{}

\titleformat{\section}[block]
  {\normalfont\Large\bfseries\filcenter}{\thesection}{.5em}{}
\titleformat{\subsection}[runin]
  {\normalfont\large\bfseries}{\thesubsection}{.5em}{\periodafter}
   \titleformat{\subsubsection}[runin]
  {\normalfont\normalsize\bfseries}{\thesubsubsection}{.5em}{\periodafter}

  \renewcommand{\thesubsubsection}{(\thesection.\arabic{subsection}.\arabic{subsubsection})}
\renewcommand{\thesubsection}{(\thesection.\arabic{subsection})}

\numberwithin{equation}{subsubsection}

\newgeometry{vmargin={1in}, hmargin={1in,1in}}

\newtheoremstyle{introthmstyle}
  {8pt}
  {8pt}
  {\itshape}
  {}
  {\bfseries}
  {.}
  {.5em}
  {\thmname{#1}\thmnumber{ #2}\thmnote{ \textnormal{(#3)}}}

\theoremstyle{introthmstyle}
\newtheorem{introthm}{Theorem}

{\swapnumbers 
\theoremstyle{plain}
\newtheorem{thm}[subsubsection]{Theorem}

\newtheorem{prop}[subsubsection]{Proposition}
\newtheorem{cor}[subsubsection]{Corollary}
\newtheorem{lem}[subsubsection]{Lemma}
\newtheorem{defn}[subsubsection]{Definition}
\newtheorem{example}[subsubsection]{Example}

}

{\swapnumbers 
\theoremstyle{definition}

\newtheorem{rmq}[subsubsection]{Remark}

\newtheorem{convention}[subsection]{Convention}
}

\newcommand{\smallinfty}{\scaleto{(\infty)}{5pt}}
\newcommand{\ab}{\mathrm{ab}}
\newcommand{\abs}{\mathrm{abs}}
\newcommand{\rec}{\mathrm{rec}}

\newcommand{\AJ}{\mathrm{AJ}}
\newcommand{\Tbb}{\mathbb{T}}
\newcommand{\Ibb}{\mathbb{I}}

\newcommand{\Dur}{\mathbf{D}_{\mathrm{ur}}}

\newcommand{\zetau}{\underline{\zeta}}

\newcommand{\pfrkbar}{\overline{\mathfrak{p}}}

\newcommand{\Falt}{\mathrm{Falt}}
\newcommand{\Oh}{\mathrm{Oh}}

\newcommand{\comp}{\mathrm{comp}}
\newcommand{\new}{{\mathrm{new}}}

\newcommand{\St}{\mathrm{St}}

\newcommand{\cF}{{\prescript{}{c_\circ}{F}}}
\newcommand{\cG}{{\prescript{}{c_\circ}{G}}}
\newcommand{\cH}{{\prescript{}{c_\circ}{H}}}

\newcommand{\pr}{\mathrm{pr}}

\newcommand{\cg}{\prescript{}{c_\circ}{g}}

\newcommand{\Hsmile}{{\overset{\smile}{\Hrm}}}

\newcommand{\Ver}{\operatorname{Ver}}
\newcommand{\Neb}{\operatorname{Neb}}
\newcommand{\CM}{\operatorname{CM}}

\newcommand{\aux}{\mathrm{aux}}
\newcommand{\Lbb}{\mathbb{L}}

\title{Theta classes on modular curves and Euler systems\\[3pt] I: Constructions}

\author{Ashay Burungale\thanks{Department of Mathematics, University of Texas at Austin, Austin, TX 78712, USA.
Email: \texttt{ashayburungale@gmail.com}.}
\and Marco Sangiovanni Vincentelli\thanks{Department of Mathematics, Columbia University, New York, NY 10027, USA.
Corresponding author.
Email: \texttt{ms7020@columbia.edu}.}}

\date{November 3, 2026}

\begin{document}
\maketitle
\begin{abstract}
We construct $p$-adic \'etale cohomology classes on modular curves attached to theta series of an imaginary quadratic field $\Kcal$ in which the prime $p$ splits.
These classes realize arithmetically in integral \'etale cohomology the classical automorphic transfer from $\Res_{\Kcal/\Q}\Gm$ to $\GL_2$.
Combining these theta classes with Eisenstein classes, we construct an Euler system for the $p$-adic Galois representations attached to elliptic newforms base changed to $\Kcal$.
The resulting cohomology classes take values in the Borel--Moore completed homology of the open modular curve and vary along a $\Zp$-extension of $\Kcal$ -- an ordinary variant varies over the full $\Zp^2$-extension. 

This is the first of three papers.
Here we give the integral construction of the theta classes, their absolute lifts on products of modular curves, and the norm relations defining the Euler systems.
Part~II proves the one-variable critical explicit reciprocity law and applies it to the rank-zero Bloch--Kato conjecture. Part~III treats the two-variable system, the geometric explicit reciprocity laws, and applications to Iwasawa main conjectures.
\end{abstract}

\tableofcontents
\newpage

\section*{Introduction}
\phantomsection\addcontentsline{toc}{section}{Introduction}

\subsection*{Context}
\phantomsection\addcontentsline{toc}{subsection}{Context}

In this paper we construct a new Euler system for the Galois representations attached to elliptic newforms over an imaginary quadratic field $\Kcal$.
The prime $p$ is any odd prime split in $\Kcal$, and no hypothesis is imposed on the type of the newform at $p$.
Euler systems remain among the most effective tools for bounding Selmer groups, and constructions of them remain scarce.
The one presented here rests on our construction of new cohomology classes attached to classical theta series.

This is the first of three papers on theta classes and Euler systems.
The present paper is devoted to their construction in integral \'etale cohomology and to proving norm relations.
Part~II relates the one-variable classes to central $L$-values by the critical explicit reciprocity law and applies it to Selmer groups. Part~III treats the two-variable system, the geometric explicit reciprocity laws, and the Iwasawa-theoretic applications.

Usually, the construction of (cyclotomic) Euler systems relies on cohomology classes attached to Eisenstein series\footnote{Another important source of Euler systems is, of course, algebraic cycles, as in the case of Heegner points \cite{kolyvaginStructureShafarevichTateGroups1991}, but these are usually anticyclotomic.}.
These classes have a long lineage.
Beilinson's Eisenstein symbol \cite{beilinsonHigherRegulators1985,beilinsonHigherRegulatorsModular1986} realizes Eisenstein series as motivic cohomology classes on modular curves; in weight two its $p$-adic \'etale realization is the Kummer class of a Siegel unit.
The analogous classes attached to elliptic units were used by Coates and Wiles \cite{CoWi}, and later by Rubin \cite{rubinLocalUnitsElliptic1987,rubinMainConjecturesIwasawa1991} to obtain results towards the Iwasawa main conjecture for imaginary quadratic fields, with applications to the BSD conjecture for CM elliptic curves.
Kato \cite{katoLecturesApproachIwasawa1993,katoPadicHodgeThoery2004} took the cup product of two such classes and obtained\footnote{As with the other Euler systems discussed in the introduction, this is a simplified account of Kato's construction for the sake of brevity.} the zeta elements of an Euler system for the motive of an elliptic modular form, with applications to the BSD conjecture for general elliptic curves over $\Q$.
Kato's explicit reciprocity law computes the Bloch--Kato dual exponential of a deformation of these elements into the critical range: the result is a product of two weight-one Eisenstein series.

Over the past fifteen years, work initiated by Bertolini--Darmon--Rotger and substantially advanced by Lei--Loeffler--Zerbes and their collaborators has generalized Kato's idea to the construction of Euler systems.
For example, Beilinson--Flach elements \cite{bertoliniBeilinsonFlachEulerI2015,bertoliniBeilinsonFlachEulerII2015,leiEulerSystemsRankinSelberg2014,leiEulerSystemsModular2015}, their $\Lambda$-adic refinements \cite{kingsRankinEisensteinClassesExplicit2017,klz2020}, the Asai--Flach elements \cite{leiEulerSystemsHilbert2018} and the Euler system for $\GSp_4$ \cite{loefflerEulerSystemsGSp2021,lz26} are all obtained by pushing Eisenstein classes forward along embedded modular curves.

The Eisenstein classes just described arise from Kummer theory and Siegel units.
The de Rham realizations of these motivic classes are weight 2 Eisenstein series.
This relation allows one to detect the non-triviality of the underlying Euler system: integral representations of $L$-functions involving Eisenstein series relate the local Galois cohomology classes to $L$-values.
The idea of the second-named author's work with Skinner \cite{sangiovanniEulerSystemSymmetric} is to reverse the order, i.e., to construct \'etale cohomology classes attached directly to Eisenstein series.
What makes this construction possible is that an Eisenstein class is controlled by its residues, so that on a modular curve it may be produced by lifting a class from the boundary --- a disjoint union of cusps, that is, of Shimura varieties for $\GL_1$.
In this sense the existence of Eisenstein classes is a statement of a kind of arithmetic Langlands functoriality: the transfer from {$\GL_1\times\GL_1$} to $\GL_2$ effected by parabolic induction is visible already in \emph{integral} \'etale cohomology.
This point of view guides the present paper in two ways.
Characterizing the \'etale classes by the underlying modular forms makes their $p$-adic Hodge-theoretic invariants easily accessible.
This relation also suggests seeking analogous cohomology classes for other functorial transfers.
A vast generalization of this construction to Shimura varieties of unitary type is being developed by the second-named author with Christopher Skinner \cite{sangiovanniEulerSystemsUnitary,sangiovanniEulerSystemSymmetric}.
The present paper is a continuation of that program.

Parabolic induction is the simplest source of Langlands functoriality; the next is the theta correspondence.
We treat here simple theta series on $\GL_2$ attached to algebraic Hecke characters of an imaginary quadratic field $\Kcal$, so that the transfer is from the torus $\Res_{\Kcal/\Q}\Gm$ to $\GL_2$.
We attach to these series \emph{theta classes}, analogous to the above-mentioned Eisenstein classes.
That such a transfer exists is classical and, at the level of automorphic forms, elementary.
That it should be visible in \emph{integral \'etale cohomology} is neither.
We require particular integral classes with prescribed image in $p$-adic de Rham cohomology.
These classes should furthermore be compatible along Ohta's tower, and we also construct lifts in absolute \'etale cohomology.
The possibility of constructing such endoscopic classes at all is one of the main insights of the second-named author's thesis, which explored the case in which the prime $p$ is inert in $\Kcal$.

The difficulty is that the mechanism available in the Eisenstein case is absent for theta classes.
{The weight-two theta series considered here are cuspidal:} there is no boundary from which to lift, no residue to exploit, and no evident algebraic cycle whose class one might take.
The associated cohomology class lies in the interior cohomology of the modular curve.

We instead use the CM splitting of the Hodge filtration and, because $p$ splits in $\Kcal$, of the local Galois representation.
This splitting plays the role of residues in the Eisenstein case.
A theta class is characterized as the unique preimage of its theta series under Ohta's map on the inertia invariants of the CM part of ordinary \'etale cohomology.
The analogy between Eisenstein classes and theta classes is summarized below.
\begin{center}
\small \renewcommand{\arraystretch}{1.25}
\begin{tabular}
{@{}>{\raggedright\arraybackslash}p{0.18\linewidth}>{\raggedright\arraybackslash}p{0.38\linewidth}>{\raggedright\arraybackslash}p{0.38\linewidth}@{}} \hline & Eisenstein classes & Theta classes\\ \hline Transfer & Parabolic induction from $\GL_1\times\GL_1$ & Theta correspondence from $\Res_{\Kcal/\Q}\Gm$\\ Structure used & Residues at the cusps & CM splitting at $p$\\ Euler system & Kato: Eisenstein $\cup$ Eisenstein & This paper: theta $\cup$ Eisenstein\\ Critical law & Eisenstein $\times$ Eisenstein, weight one & Eisenstein $\times$ theta, weight one (Part~II)\\ \hline
\end{tabular}
\end{center}

Converting the splitting into an integral statement is a key technical point of this work.
We give both a construction at level $Np$ using integral $p$-adic Hodge theory (Theorem~\ref{thmStructureCMMain}) and a separate lifting theorem for the theta family (Theorem~\ref{thmCMThetaLifting}).
The latter includes the exceptional weight-one component and imposes no $p$-distinction hypothesis.
The two arguments are described in \emph{About the proofs} below.

To pass to absolute \'etale classes, we realize the auxiliary coefficient twist geometrically, using a second theta class on another modular curve.
The resulting classes on a product of modular curves are constructed in Theorem~\ref{thmAbsoluteTheta}.

Cupping the theta classes with Eisenstein classes on a product of modular curves and \emph{pulling back} along degeneracy maps produces two Euler systems over $\Kcal$.
One has strong variation along the $\pfrk$-tower and takes values in the Borel--Moore completed homology of the open modular curve.
The other varies over the full $\Zp^2$-extension of $\Kcal$ after passage to the ordinary part.

We briefly describe the arithmetic applications of these constructions in Parts~II and~III.
The two primes above $p$ play complementary roles.
At $\pfrkbar$, where the theta family is unramified, Part~III calculates the Bloch--Kato logarithm by syntomic methods.
At $\pfrk$, Part~II calculates the Bloch--Kato dual exponential of a deformation in the critical range.
At the central value, the resulting formula is a product of a weight-one Eisenstein series with a weight-one theta series.
The calculation is made at the universal level, before projection to an eigenform; it therefore reaches newforms with arbitrary reduction at $p$.
In this sense it gives a rank-zero, $p$-adic analogue of the Gross--Zagier formula.

For the arithmetic applications, let $f$ be an elliptic newform of weight two, let $V_{f,\lambda}$ be its $\lambda$-adic Galois representation for a prime $\lambda\mid p$ of its Hecke field, and let $\chi$ be a finite-order Hecke character of $\Kcal$.
When $f$ is non-CM or has CM by $\Kcal$, Part~II proves
\[
 L(f_{/\Kcal}\otimes\chi,1)\ne0
 \quad\Longrightarrow\quad
 H^1_{\mathrm f}\bigl(\Kcal,V_{f,\lambda}^{\vee}\otimes\chi^{-1}\bigr)=0.
\]
Thus the construction leads to the rational Bloch--Kato conjecture in analytic rank zero.
Besides the standing assumption that $p$ is odd and split in $\Kcal$, this implication imposes no restriction on the reduction of $f$ at $p$ or on the conductor of $\chi$, and requires no $p$-distinction hypothesis.
For ordinary $f$, Part~III uses the two-variable system to obtain results towards Iwasawa main conjectures, under the hypotheses stated there.

\subsection*{Main results}
\phantomsection\addcontentsline{toc}{subsection}{Main results}

Here and throughout the article, we fix an odd prime $p$ which splits in the imaginary quadratic field $\Kcal$:
\[
  p\Ocal_\Kcal=\pfrk\pfrkbar .
\]

This hypothesis allows us to exploit the existence of an ordinary family of theta series.
The constructions in this paper require no further condition at $p$.

The main innovation of the paper is to attach explicit $p$-adic \'etale cohomology classes to this ordinary theta family.
Once this construction is carried out, the guiding principle is to imitate Kato's construction over $\Q$: his classes are obtained from cup products of two Eisenstein classes, whereas here one Eisenstein factor is replaced by a theta class.

\subsubsection*{Construction of the theta classes}

The construction of the theta classes starts from Ohta's $p$-adic Eichler--Shimura theory for the modular curve.
We first construct weight-two \'etale theta classes associated with classical CM theta series, and then use them to build absolute \'etale theta classes on products of modular curves.
The passage from geometric classes to absolute classes relies on a choice of an auxiliary theta class.
These auxiliary classes play the role of a substitute for twisting the coefficient system by a Hecke character: they eliminate the infinite-order part of the Galois action on the weight-two theta classes.
The resulting absolute theta classes come in several variants.
One variant has strong $p$-adic deformation properties along the $\pfrk$-tower (Definition~\ref{defnTwistedThetaClasses}); another sees the full $\Zp^2$-extension of $\Kcal$, but has weaker deformation properties (Definition~\ref{defnFullVariationTheta}).
Both variants will be used in the construction of Euler systems.

The precise statement for the construction of these theta classes is the following.

\begin{introthm}[Theta classes]
\label{thmIntroTheta} Let $\Nfrk\subset\Ocal_\Kcal$ be an ideal prime to $p$, and let $\Delta_{\Kcal}$ be the absolute discriminant of $\Kcal$.
Put $N=\Delta_{\Kcal}N_{\Kcal/\Q}(\Nfrk)$.
Fix an integer $r\geq1$ and a fractional ideal $\cfrk$ prime to $\Nfrk\pfrk$.
Let $X^1(Np^r)$ be the compact modular curve of level $\Gamma^1(Np^r)$\footnote{Here we take the model that parametrizes embeddings of $\mu_{Np^r}$ into the $Np^r$ torsion points of the universal elliptic curve, so that the infinity cusp is defined over $\Q$.} and $ \Tbb_{Np^r}^\ord$ the ordinary Hecke algebra acting on the \'etale cohomology of $X^1(Np^r)$.
There are \'etale theta classes
\[
  {}_{\cfrk}\vartheta^{\et}_{\Nfrk\pfrk^r} \in \Hrm^1(X^1(Np^r)_{/\Qbar}, \Zp(1))
\]
attached to the theta series ${}_{\cfrk}\vartheta_{\Nfrk\pfrk^r}$ in the sense that
\[ \comp_{\et}^{\dR}( {}_{\cfrk}\vartheta^{\et}_{\Nfrk\pfrk^r}) = \Omega_{\Nfrk\pfrk^r}\cdot {}_{\cfrk} \vartheta_{\Nfrk\pfrk^r} ,\]
where $\comp_{\et}^{\dR}$ is the Faltings--Tsuji comparison isomorphism, $\prescript{}{\cfrk}{\vartheta}_{\Nfrk\pfrk^r}$ is the modular form with $q$-expansion at the infinity cusp
\[ \prescript{}{\cfrk}{\vartheta}_{\Nfrk\pfrk^r} \defeq \sum_{\substack{\beta \in \cfrk \\ \beta \equiv 1 \mod \Nfrk\pfrk^r}} \beta q^{N_{\Kcal/\Q}(\cfrk^{-1} \beta )}, \]
and $\Omega_{\Nfrk\pfrk^r} \in \Tbb_{Np^r}^\ord \hat{\otimes}\breve{\Z}_p$ is a `universal unramified period' as in Subsection~\ref{subsecUnramifiedPeriods}.
Moreover, the $G_{\Kcal}$-action on ${}_{\cfrk}\vartheta^\et_{\Nfrk\pfrk^r} $ is unramified away from $\bar \Nfrk \pfrkbar$ and for any fractional ideal $\afrk$ coprime to $\bar \Nfrk \pfrkbar$, if $\sigma_{\afrk}$ denotes the Artin symbol of $\afrk$, we have:
\[ \sigma_\afrk \cdot {}_{\cfrk}\vartheta^\et_{\Nfrk\pfrk^r} = {}_{\cfrk\bar \afrk}\vartheta^\et_{\Nfrk\pfrk^r}. \]
\end{introthm}

These classes are not quite canonical: the universal unramified period depends on a choice of basis of the $G_{\Qp}$-module $\varprojlim_n W(\Fbb_{p^n})$, the limit being along the trace maps (Subsection~\ref{subsecUnramifiedPeriods}), and they are canonical once that choice is fixed.
{Their $p$-adic de Rham realizations characterize them.}
When the relevant Hecke character is $p$-distinguished, Theorem~\ref{thmIntroTheta} is close to the work of Ohta \cite{ohtaPadicEichlerShimuraIsomorphism1995}; the key input, and the reason it holds with no $p$-distinction hypothesis, is the theta-family lifting theorem, Theorem~\ref{thmCMThetaLifting}.
Ohta's map is injective on the inertia invariants of the CM part, and every theta family has a unique preimage in this space.
Theorem~\ref{thmStructureCMMain} provides an independent construction based on integral $p$-adic Hodge theory of the bottom layer classes.
Both arguments are sketched in \emph{About the proofs} below.

\begin{rmq}[Relation to Kings--Loeffler--Zerbes]
\label{rmqIntroKLZ} Let $\chi$ be a finite-order Hecke character of $\Kcal$ and $\theta_\chi$ the associated weight-one theta series.
When $\chi$ is $p$-distinguished --- that is, when the restrictions of $\chi$ to the decomposition groups at $\pfrk$ and $\pfrkbar$, viewed as characters of $G_{\Qp}$, remain distinct modulo $p$ --- the CM Hida family through $\theta_\chi$ is $p$-distinguished, and the $\Lambda$-adic Beilinson--Flach classes of Kings--Loeffler--Zerbes \cite{kingsRankinEisensteinClassesExplicit2017,klz2020} already provide, upon specializing their second Hida variable to that CM family, a one-variable Euler system class varying along the $\pfrk$-tower.\footnote{We are grateful to David Loeffler for pointing this out to us.}
Here, we take a 'dual' approach.
The Beilinson--Flach construction relies on understanding the CM maximal \emph{quotient} of the \'etale cohomology of modular curves.
In Theorem \ref{thmIntroTheta}, we {produce} elements in the CM \emph{sub-module} of the \'etale cohomology of modular curves, which we describe in terms of classical theta series.
This change of point of view is crucial: it makes the critical reciprocity law of Part~II accessible and thus permits the arithmetic applications there without a good-reduction hypothesis at $p$.
The underlying idea is to treat theta classes and Eisenstein classes on an equal footing.
\end{rmq}

\subsubsection*{The Euler systems}

Having these theta classes in hand, the Euler-system classes are obtained by forming hybrid Eisenstein--Theta classes.
Roughly, these are cup products
\[
  (\text{theta class})\ \cup\ (\text{Eisenstein class})
\]
on suitable products of modular curves, followed by pushforward along degeneracy maps.
Applying the \'etale Abel--Jacobi map to these hybrid classes gives the zeta elements which form the Euler system.

The Euler system built from the first variant of the theta classes admits full variation along the $\pfrk$-tower.
It moreover may be viewed as taking values in the Borel--Moore completed homology\footnote{or rather a quotient thereof, see Equation~\eqref{eqnCompletedBMCohomology}} of the modular curve.
This allows arbitrary level at $p$ and, in Part~II, a critical reciprocity law without hypotheses on the reduction of $f$ at $p$.
The second construction admits variation along the full $\Zp^2$-tower of $\Kcal$, but only after passing to the ordinary part of the cohomology of the modular curve.
We give below the statement of our first construction.

For an integer $L$, write $\mathcal S^\natural(L)$ for the squarefree ideals whose prime factors lie above pairwise distinct rational primes prime to $L$.

\begin{introthm}[Eisenstein--theta Euler systems]
\label{thmIntroEulerSystem} Let $M,s\geq1$ with $p\nmid M$, let $c_\circ$ be prime to $6M\Delta_{\Kcal}p$, and let $\tau$ be a character of $\Gal(\Kcal[\pfrk]/\Kcal)$.
Put
\[
  T_s^\tau
  =
  \Hrm^1_{\et}(Y^1(M)_s/\Qbar,\Ocal(1))(\epsilon_\pfrk\tau),
\]
where $\epsilon_\pfrk$ is a $p$-adic Hecke character of infinity type $(1,0)$ as defined in~\eqref{eqnCycloForK} and $Y^1(M)_s$ is the modular curve of level $ \psmallmatrix 1 + Mp^s \hat{\Z} & p^s \hat{\Z}\\ Mp^s \hat{\Z} & \hat{\Z}\endpsmallmatrix \cap \GL_2(\hat{\Z})$.
Take $\Ocal \subset \bar \Z_p$ to contain $\mu_{N_0}$, where $N_0=\operatorname{lcm}(M,\Delta_{\Kcal})$.
For every $\Nfrk\in\mathcal S^\natural(Mp\Delta_{\Kcal}c_\circ)$, every fractional ideal $\cfrk$ prime to $\Nfrk\pfrk$, and every $r\geq1$, there are classes
\[
  \prescript{\tau}{\cfrk,c_\circ}\Zscr_{\Nfrk\pfrk^r,Mp^s}
  \in
  \Hrm^1\bigl(\Kcal[\Nfrk\pfrk^r],T_s^\tau\bigr)
\]
satisfying the Euler-system norm relations with prescribed `base classes' $\prescript{\tau}{\cfrk,c_\circ}\Zscr_{\pfrk^r,Mp^s}$.
More precisely, if $\qfrk$ is a prime of $\Kcal$ above a rational prime $q\nmid Npc_\circ$, where $N=\operatorname{lcm}(M,\Delta_{\Kcal}N_{\Kcal/\Q}(\Nfrk))$ and $Q=N_{\Kcal/\Q}(\qfrk)$, then
\[
  \Cores^{\Kcal[\Nfrk\qfrk\pfrk^r]}_{\Kcal[\Nfrk\pfrk^r]}
  \,\prescript{\tau}{\cfrk,c_\circ}\Zscr_{\Nfrk\qfrk\pfrk^r,Mp^s}
  =
  P_\qfrk^\tau(Q^{-1}\Frob_\qfrk^{-1})\,
  \prescript{\tau}{\cfrk,c_\circ}\Zscr_{\Nfrk\pfrk^r,Mp^s},
\]
where $P_\qfrk^\tau(X)$ is the Hecke polynomial of Definition~\ref{defnHeckePolynomialsForK}, twisted by $\epsilon_\pfrk\tau$.

Along the $\pfrk$-tower they satisfy
\[
 \Cores^{\Kcal[\Nfrk\pfrk^{r+1}]}_{\Kcal[\Nfrk\pfrk^r]}
 \prescript{\tau}{\cfrk,c_\circ}\Zscr_{\Nfrk\pfrk^{r+1},Mp^s}
 =\prescript{\tau}{\cfrk,c_\circ}\Zscr_{\Nfrk\pfrk^r,Mp^s}.
\]

These classes are also compatible along the trace under the natural map $Y^1(M)_{s+1} \to Y^1(M)_s$.
\end{introthm}

We refer the reader to the statement of Theorem~\ref{thmEulerSystemAtPfrk}~(i) and Definitions~\ref{defnCMProjectionOfZetaElements} and~\ref{defnTraceCompatibleZeta} for the description of the base classes in terms of the Abel--Jacobi images of Eisenstein--Theta hybrid absolute \'etale classes.
We also construct in Theorem~\ref{thmOrdinaryEulerSystem} an Euler system with full variation along the $\Zp^2$-tower of $\Kcal$, with values in the \textit{ordinary} part of the cohomology of towers of modular curves.

Theorem~\ref{thmIntroEulerSystem} is a universal construction, before projection to an eigenform.
The compatibility of the classes along the trace maps produces classes in completed Borel--Moore homology.
Passing to a cuspidal quotient gives Euler systems for the corresponding Galois representations in the sense of \cite{rubinEulerSystems2000}; the normalization is recorded after Theorem~\ref{thmEulerSystemAtPfrk}.

\begin{rmq}[{Reciprocity laws and applications in Parts~II and~III}]
Since an Euler system is only as useful as one's ability to show it is non-zero, we mention that this non-triviality is established for the one-variable system in Part~II and for the two-variable system in Part~III.
In fact, the key inputs in showing that an Euler system is non-trivial are the explicit reciprocity laws: they identify the localization of the base class at a prime above $p$ with a quantity one can recognize, ultimately a special value of a Rankin--Selberg (possibly $p$-adic) $L$-function.
These calculations and their arithmetic consequences are deferred to Parts~II and~III.
\end{rmq}

\subsection*{About the proofs}
\phantomsection\addcontentsline{toc}{subsection}{About the proofs}

We sketch the construction of the theta classes, their absolute lifts, and the hybrid Eisenstein--theta classes whose norm relations give the Euler systems.

\subsubsection*{Construction of the theta classes.}
\label{ss, intro-theta}

Let $\Kcal$ be an imaginary quadratic field of discriminant $\Delta_{\Kcal}$, let $p$ be an odd prime split in $\Kcal$, say $p\Ocal_\Kcal=\pfrk\pfrkbar$, let $\Nfrk\subseteq\Ocal_\Kcal$ be an ideal prime to $p$, and put $N=\Delta_{\Kcal} N_{\Kcal/\Q}(\Nfrk)$.
Write $\Kcal[\Nfrk\pfrk^\infty]$ for the maximal abelian extension of $\Kcal$ of conductor dividing $\Nfrk\pfrk^\infty$, and $\Lambda_{\Nfrk\pfrk^\infty} =\Zp\llbracket\Gal(\Kcal[\Nfrk\pfrk^\infty]/\Kcal)\rrbracket$ for the associated Iwasawa algebra, with $[\sigma]$ the group-like element attached to $\sigma$ and $\Psi_{\Nfrk\pfrk^\infty}$ its tautological character.
The construction begins with the universal ordinary CM Hida family
\[
  \Theta_{\Nfrk\pfrk^\infty}
  =\sum_{(\afrk,\Nfrk\pfrk)=1}[\sigma_{\afrk}]_{\Nfrk\pfrk^\infty}\,q^{N_{\Kcal/\Q}(\afrk)}\ \in\
  \Lambda_{\Nfrk\pfrk^\infty}\llbracket q\rrbracket,
\]
the sum being over ideals of $\Ocal_\Kcal$ prime to $\Nfrk\pfrk$ and $\sigma_{\afrk}$ the Artin symbol of $\afrk$.
Its specialization at an algebraic Hecke character of infinity type $(1,0)$ is the classical weight-two theta series attached to that character.
{The family is annihilated by $T_\ell$ for every prime $\ell\nmid Np$ inert in $\Kcal$; for a Hecke module $M$ we write $M[\CM]$ for the submodule cut out by these vanishing conditions.}

Let $\overleftarrow H(N)_{\ord}$ be the inverse limit, along the trace maps of the tower, of the ordinary parts of $\Hrm^1_{\et}(X_1(Np^r)_{/\Qbar},\Zp(1))$, a module over the Iwasawa algebra $\Lambda_D$ of the diamond operators and over the ordinary Hecke algebra $\Tbb_{Np^r}^\ord$.
There is a short exact sequence of $\Tbb_{Np^r}^\ord [G_{\Qp}]$-modules
\begin{equation}\label{eq:filt}
  0\longrightarrow F^+\overleftarrow H(N)_{\ord}
  \longrightarrow \overleftarrow H(N)_{\ord}
  \longrightarrow F^-\overleftarrow H(N)_{\ord}
  \longrightarrow 0
\end{equation}
whose quotient is unramified, and Ohta's $\Lambda$-adic Eichler--Shimura theory \cite{ohtaPadicEichlerShimuraIsomorphism1995,ohtaOrdinaryPadicEtale1999} identifies $F^-\overleftarrow H(N)_{\ord}$ with the space $\overleftarrow S_{\Lambda_D}(N)_{\ord}$ of $\Lambda_D$-adic ordinary cusp forms, the canonical identification being defined after extending scalars to $\breve{\Z}_p : = W(\bar \Fbb_p)$, the ring of integers of the completion of the maximal unramified extension of $\Qp$.
The theta-family lifting theorem, Theorem~\ref{thmCMThetaLifting}, gives an injection
\begin{equation}\label{eq:Oh}
  \Oh_{\CM}\colon
  \overleftarrow H(N)_{\ord}[\CM]^{\mathcal I_p}
  \,\widehat\otimes_{\Zp}\breve{\Z}_p
  \lhook\joinrel\longrightarrow
  \overleftarrow S_{\Lambda_D}(N)_{\ord}[\CM]
  \,\widehat\otimes_{\Zp}\breve{\Z}_p,
\end{equation}
where $\mathcal I_p\subseteq G_{\Qp}$ is inertia.
It is an isomorphism on the components where the tame diamond operators act via $\omega^i_\cyc$, for $i\ne p-2$, where $\omega_{\cyc}$ is the Teichm\"uller character.
{On every component, the universal theta family has a unique integral preimage after extension of scalars from the weight algebra $\breve\Lambda_D^0$ to $\breve\Lambda_{\Nfrk\pfrk^\infty}$.
We stress that Ohta describes a \emph{quotient} of \'etale cohomology while the inertia invariants form a \emph{sub-module} of this cohomology.}

Let $\delta_D^{-i}$, for $i\in\Z/(p-1)$, be the diamond idempotents of~\eqref{EqnIdempotent}, indexed so that $\langle d\rangle_p$ acts on their images as $d^i$ for $d\in\mu_{p-1}$.
Inertia acts on $\delta_D^{-i}F^+\overleftarrow H(N)_{\ord}$ through a character of tame part $\omega_{\cyc}^{\,i+1}$, and trivially on $\delta_D^{-i}F^-\overleftarrow H(N)_{\ord}$.
For $i\neq p-2$ these tame parts differ.
If $a_i$ denotes the character on $F^+$, choose $\sigma_0\in\mathcal I_p$ for which $a_i(\sigma_0)-1$ is a unit.
The operator $(a_i(\sigma_0)-1)^{-1}(\sigma_0-1)$ then splits \eqref{eq:filt} Hecke-equivariantly on the $\delta_D^{-i}$-component.
Since the $G_\Kcal$-action on the CM part is abelian and $\delta_D^{-i}F^+\overleftarrow H(N)_{\ord}$ has no inertia invariants, this gives
\[
  \delta_D^{-i}\overleftarrow H(N)_{\ord}[\CM]^{\mathcal I_p}
  \ \simeq\ \delta_D^{-i}F^-\overleftarrow H(N)_{\ord}[\CM],
\]
and \eqref{eq:Oh} is an isomorphism on these components.

For $i=p-2$ the two tame characters agree and \eqref{eq:filt} need not split.
Write $\breve\Lambda=\breve\Z_p\llbracket T\rrbracket$, with $T=[u]-1$ for a topological generator $u$ of $1+p\Zp$, and choose $\sigma_0\in\mathcal I_p$ acting on $F^+$ by $a=u(1+T)$.
Then quotienting by the ideal generated by $\pi=a-1$ specializes ordinary modular forms to ordinary weight-one $p$-adic modular forms.
The operator $a-\sigma_0$ kills $F^+$ and acts on $F^-$ by $\pi$, so it produces lifts of $\pi$ times every CM form.
The cokernel $Q$ of \eqref{eq:Oh} on this component is therefore killed by $\pi$ and is finite free over $\breve\Lambda/(\pi)\simeq\breve\Z_p$ (Proposition~\ref{prop:obstruction}).
Hence lifting the theta family can be checked after inverting $p$ and completing at its weight-one points (Corollary~\ref{cor:descent} and Lemma~\ref{lem:localization}).
These are indexed by finite-order Hecke characters $\psi$ of conductor dividing $\Nfrk$, and there are three cases.

If $\psi(\pfrk)\ne\psi(\pfrkbar)$, a Frobenius projector splits the ordinary filtration locally (Lemma~\ref{lem:regular}).
If $\psi\ne\psi^c$ but $\psi(\pfrk)=\psi(\pfrkbar)$, there are two normalized CM families $b_1,b_2$ with the same weight-one specialization.
Thus $(b_1-b_2)/\pi$ belongs to the CM lattice, and the preceding operator gives an integral lift of $b_1-b_2$.
A $G_\Kcal$-projector separating $\psi$ from $\psi^c$ then recovers the lift of each family (Lemma~\ref{lem:two-theta}).

If $\psi=\psi^c$, the weight-one specialization is Eisenstein.
We obtain the family from the canonical CM family of tame level $\Delta_\Kcal$ by partial Atkin--Lehner operators, Atkin--Lehner twisting operators and degeneracy maps.
A twist of conductor $m$ is first realized at a level divisible by $\Delta_\Kcal m^2$; equality of $q$-expansions identifies it as a pullback from the desired smaller level, and the degree-normalized trace descends its lift.
For the canonical family, the required splitting follows from one of the main results of \cite{bstw} (Lemmas~\ref{lem:principal}--\ref{lem:selfconjugate}).\footnote{We note that at a minimal tame-level local factor at an irregular cuspidal weight-one point, the CM lattice contains the divided difference $(b_1-b_2)/\pi$, whereas the image is generated by $b_1,b_2$ and has colength one.
This follows from the local description of \cite{cmBetinaDimitrov2021}; examples occur in \cite{cmDimitrovGhate2012} (Remark~\ref{rem:properimage}).}

We also give the following independent construction of the bottom-level partial theta lifts (Theorem~\ref{thmStructureCMMain}).
It uses integral $p$-adic Hodge theory and is independent of eigencurve geometry.
This is of independent interest for settings in which such geometry is not available.

Let $A$ be the abelian variety over $\Qp$ cut out by the non-trivial nebentypus components of the Jacobian of $X_1(Np)$, put $R=\Zp[\zeta_p]$ and $\varpi=\zeta_p-1$, and let $\mathcal A$ be the N\'eron model of $A$ over $R$, an abelian scheme since $A$ has good reduction over $R$.
The $A_{\mathrm{inf}}$-cohomology of Bhatt--Morrow--Scholze \cite{bhattIntegralAdicHodge2018}, combined with the almost isomorphism of Faltings' primitive comparison theorem, produces a canonical map to the Breuil--Kisin twist $\Ocal_{\Cp}\{1\}=\varpi^{-1}\Ocal_{\Cp}(1)$ of the \'etale cohomology,
\begin{equation}\label{eq:Falt}
  \Falt_{\Ocal_{\Cp}}\colon
  \Hrm^0(\mathcal A,\Omega^1_{\mathcal A/\Zp})/\mathrm{tors}
  \otimes_R\mathfrak m_{\Cp}
  \longrightarrow
  \Hrm^1_{\et}(A_{/\Cp},\Zp(1))
  \otimes_{\Zp}\varpi^{-1}\Ocal_{\Cp},
\end{equation}
which after inverting $p$ is the map furnished by Faltings' extension, and is therefore compatible with Scholze's Hodge--Tate and de Rham comparisons and with $\comp^{\et}_{\dR}$.
Its source consists of differentials over the absolute base $\Zp$, and the twist bounds the denominators of its image by $\varpi^{-1}$.
Let $\theta$ be the weight-two theta series at level $Np$ and $\delta_D^{-i}\theta$ its $\delta_D^{-i}$-component.
By \cite[Proposition 3.4.7]{ohtaPadicEichlerShimuraIsomorphism1995}, $\delta_D^{-i}\theta$ defines for $i\neq0$ a section of $\Hrm^0(\mathcal A,\Omega^1_{\mathcal A/R})$, and the obstruction to its being a section over $\Zp$ is the image under the connecting homomorphism
\begin{equation}\label{eq:Kod}
  \mathrm{Kod}\colon \Hrm^{0}(\mathcal X,\Omega^{1}_{\mathcal X/R})\longrightarrow
  \Hrm^{1}(\mathcal X,\mathcal O_{\mathcal X}\otimes_R\Omega^{1}_{R/\Zp}),
  \qquad \Omega^{1}_{R/\Zp}\simeq R/\varpi^{p-2}R,
\end{equation}
for $\mathcal X$ a semistable model of $X_1(Np)$ over $R$.

Coleman--Voloch \cite{ColemanVoloch1992}, extending work of Gross \cite{Gross1990}, show that this obstruction is divisible by $\varpi$ for the weight-two lift of an ordinary form admitting a companion form.
The theta series have explicit companion forms (Lemma~\ref{lemCompanionFormCM}); their local Galois representations split already in mixed characteristic, a property conjectured by Greenberg to characterize the CM case \cite{GhateVatsal2004}.
Since $\Omega^1_{R/\Zp}$ is killed by $\varpi^{p-2}$, it follows that $\varpi^{p-3}\delta_D^{-i}\theta$ lifts to an absolute differential over $\Zp$.

Applying \eqref{eq:Falt} and dividing by $\varpi^{p-3}$ gives a $G_{\Qp}$-invariant class $c^i_\theta$ whose denominators have valuation strictly less than one.
The ramified summand of the CM representation has Hodge--Tate weight one, so by Ax--Sen--Tate, $c^i_\theta$ lies in the unramified summand.
Its coefficients lie in $\breve\Q_p$, whose valuation group is $\Z$; the denominator bound and saturation of that summand therefore imply integrality.
This constructs the bottom-level lifts for $i\ne0$, including $i=p-2$; the inertia splitting handles $i=0$.

After constructing the canonical lifts over $\breve\Z_p$, we follow Fukaya--Kato \cite{FukayaKatoConjSharifi} and choose a trace-compatible normal basis for unramified extensions of $\Zp$.
The resulting unramified period of Proposition~\ref{propUnramifiedPeriods} allows coefficient descent and defines the big \'etale class $\overleftarrow\Theta{}^{\,\et}_{\Nfrk\pfrk^\infty}$.
This \'etale class has weight-two specializations
\begin{equation}\label{eq:char}
  {}_{\cfrk}\vartheta^{\et}_{\Nfrk\pfrk^r}\in
  \Hrm^1_{\et}(X^1(Np^r)_{/\Qbar},\Zp(1)),
  \qquad
  \comp_{\et}^{\dR}
  \bigl({}_{\cfrk}\vartheta^{\et}_{\Nfrk\pfrk^r}\bigr)
  =\Omega_{\Nfrk\pfrk^r}\cdot
  {}_{\cfrk}\vartheta_{\Nfrk\pfrk^r},
\end{equation}
the second identity characterizing them.
Here $\comp_{\et}^{\dR}$ is the Faltings--Tsuji comparison isomorphism and $X^1(Np^r)$ is the modular curve of Subsection~\ref{secModularCurvesProduct}.
The Galois action is through the conjugate universal character $\Psi^c_{\Nfrk\pfrk^\infty}$: explicitly $\sigma_{\afrk}\cdot{}_{\cfrk}\vartheta^{\et}_{\Nfrk\pfrk^r}={}_{\cfrk\bar{\afrk}}\vartheta^{\et}_{\Nfrk\pfrk^r}$.

\subsubsection*{Auxiliary conjugate classes and absolute lifts}

Since $\Psi^c_{\Nfrk\pfrk^\infty}$ has infinite order, the classes \eqref{eq:char} are not $G_\Kcal$-invariant.
{We compensate for this infinite-order action geometrically}, so that cup products, syntomic lifts and de Rham comparisons are taken with constant coefficients: on $X^1(\Delta_{\Kcal} p)$ we construct auxiliary conjugate theta classes whose Galois character is inverse to $\Psi^c_{\Nfrk\pfrk^\infty}$ up to a finite-order character, and cup the two on the surface $\Sigma^1(Np^r)=X^1(Np^r)\times_{\Q}X^1(\Delta_{\Kcal} p)$: the product is invariant over the ray class field cut out by the two characters.
Auxiliary Hecke idempotents annihilate every K\"unneth component of $\Hrm^2_{\et}(\Sigma^1(Np^r)_{/\Qbar},\Zp(1))$ but $\Hrm^1\otimes \Hrm^1$, and the geometric class so obtained admits a unique absolute lift (Theorem~\ref{thmAbsoluteTheta}).
The norm relations of Section~\ref{secEulerSystem}, and subsequently the explicit reciprocity laws of Parts~II and~III, are established for these absolute classes.

Two variants are constructed, from the Atkin--Lehner involution $w_{Np^m}$, the change of model degeneracy map $V^*_{Np^m}$ and the operators $u_{1/p^s}$ of Definitions~\ref{defnTwistedThetaClasses} and~\ref{defnFullVariationTheta}.
Twisting by $w_{Np^m}U_p^{-m}V^*_{Np^m}$ yields a system with strong deformation properties along the $\pfrk$-tower which sees only the $\Zp$-extension of $\Kcal$ cut out by $\pfrk$.
We then introduce central character variation to obtain a system of classes varying along the full $\Zp^2$-extension of $\Kcal$, albeit with weaker deformation properties.
Both satisfy the norm relations required in Section~\ref{secEulerSystem}, and the two Euler systems constructed there inherit this dichotomy.

\subsubsection*{Eisenstein classes, hybrid classes and norm relations}
\label{ss, intro-hybrid}

The second ingredient is the Eisenstein class.
In Section~\ref{sec, Eis} we start with the analytic Eisenstein series $F(\alpha,\beta)$ of \cite[\S3]{katoPadicHodgeThoery2004}, formulated in terms of Schwartz functions on $\Ade_f^{\oplus2}$.
The rationality of its residues and the Manin--Drinfeld principle give a rational cohomology class (Proposition~\ref{propEisensteinClassRational}).
Its integral \'etale realization is constructed using the ordinary Eisenstein family.
As in the theta case, an inertia projector handles the nonexceptional components, and the Coleman--Voloch argument constructs the exceptional bottom class.
The modular units supply compatible integral classes at all levels; a purely $p$-adic Hodge-theoretic proof is given in \href{https://sites.google.com/princeton.edu/masv/preprints}{the second-named author's work}.
In Part~II, Siegel units also enter the critical reciprocity law through Wang's logarithmic lift of $\log g_{c_\circ}$.
The adelic formulation makes the local Rankin--Selberg integrals of Subsection~\ref{ss, RSl} computable; these integrals give the tame norm relations of Proposition~\ref{propHeckeNormRelations}.

The Euler system classes themselves are the hybrid Eisenstein--Theta classes of Definition~\ref{defnTwistedHybridClasses}: one pulls back an absolute theta class from the surface $\Sigma$ and an Eisenstein class from the first factor, cups them on the product $S^1(N)_m$ of deeper level, and pushes forward along the degeneracy map to $S^1(M)_s=Y^1(M)_s\times_\Q Y^1(\Delta_{\Kcal}p)$, obtaining a class in $\Hrm^3_{\et}(S^1(M)_s/\Kcal[\Nfrk\pfrk^r],\Zp(2))$; the \'etale Abel--Jacobi map then produces the zeta element.
Three properties have to be checked, and each is proved by a projection-formula argument reducing it to the corresponding property of one of the two factors: trace compatibility in the modular variable (Proposition~\ref{propTraceCompatibleHybrid}), the CM condition in the second factor (Lemma~\ref{lemEisensteinThetaAreCM}), which is what allows the K\"unneth components to be separated, and the tame norm relations at primes $\qfrk$ of $\Kcal$.

\subsection*{Vistas}
\phantomsection\addcontentsline{toc}{subsection}{Vistas}

\paragraph{Other theta correspondences.}
The strategy suggests analogous constructions for other theta correspondences, in settings where the transfer provides a suitable splitting and its integral behaviour in families can be controlled.
Theta series of Hecke characters of a CM extension of a totally real field are a natural test case on Hilbert modular varieties, with Euler systems for Hilbert modular forms over CM fields as a possible application.
Theta lifts to unitary groups are part of the programme of the second-named author and Skinner \cite{sangiovanniEulerSystemsUnitary}.
Endoscopic lifts to $\GSp_4$ may also be relevant to the constructions of \cite{loefflerEulerSystemsGSp2021} and to the zeta elements for abelian surfaces over imaginary quadratic fields envisaged in \cite[\S1.4.2]{bstw}.

\paragraph{Inert primes.}
The second-named author's thesis~\cite{sangiovanniThesis2024} explores theta classes when $p$ is inert in $\Kcal$.
The theta series are then nonordinary.
Extending the present family construction to that setting would require replacements for the ordinary comparison and its regulators; signed Coleman maps are natural candidates.

\subsection*{Organization of the paper}
\phantomsection\addcontentsline{toc}{subsection}{Organization of the paper}

Section~\ref{secThetaClasses} builds the \'etale theta classes.
After recalling Ohta's $\Lambda$-adic Eichler--Shimura theory, we prove the bottom-level theta-lifting theorem by integral $p$-adic Hodge theory (Theorem~\ref{thmStructureCMMain}) and the separate theta-family lifting theorem (Theorem~\ref{thmCMThetaLifting}).
The latter gives unique integral lifts over $\breve{\Z}_p$, from which we deduce Theorem~\ref{thmIntroTheta} and then the absolute classes of Theorem~\ref{thmAbsoluteTheta}, in the two variants of Definitions~\ref{defnTwistedThetaClasses} and~\ref{defnFullVariationTheta}.
Section~\ref{sec, Eis} treats the Eisenstein classes, set up adelically so that the Rankin--Selberg local integrals of Subsection~\ref{ss, RSl} are computable.
Section~\ref{secEulerSystem} forms the hybrid Eisenstein--theta classes, proves the norm relations, and assembles the two Euler systems: that of Theorem~\ref{thmIntroEulerSystem} along the $\pfrk$-tower and the ordinary one of Theorem~\ref{thmOrdinaryEulerSystem} along the full $\Zp^2$-tower.
Appendix~\ref{appQExpansions} collects the complementary $q$-expansion and Atkin--Lehner formulae for the theta and Eisenstein series.

Each section closes with a notation guide and a dependency diagram, tabulating the objects introduced there and the order in which they are used; a reader entering the paper in \emph{medias res} may refer to them for orientation.

Part~II \cite{burungaleSangiovanniThetaII} proves the one-variable critical explicit reciprocity law and applies it to the rank-zero Bloch--Kato conjecture. Part~III \cite{burungaleSangiovanniThetaIII} treats the critical law for the two-variable system, the geometric explicit reciprocity laws, and the applications to Iwasawa main conjectures.

\subsection*{{Use of AI tools}}
\phantomsection\addcontentsline{toc}{subsection}{Use of AI tools} Following the recommendations of the \href{https://leidendeclaration.ai/}{Leiden Declaration on Artificial Intelligence and Mathematics}, we disclose our use of large language models (LLMs) in preparing this paper.

The main mathematical ideas and the overall strategy of this work were developed independently of these tools.
As explained above, the paper builds on the second-named author's thesis and his ongoing collaboration with Christopher Skinner.
We subsequently used OpenAI models and Anthropic's Claude models for the following purposes:
\begin{itemize}
\item
\emph{Reader's guides.}
We used LLMs to generate the notation tables and diagrams at the ends of the main sections.
These summarize the notation and logical structure of the corresponding sections and are intended to help readers navigate a long paper.
They are merely reading aids and have no bearing on the actual mathematical content of this paper.
They can be entirely skipped.

\item
\emph{Review of an earlier draft.}
We submitted an earlier version of the manuscript to OpenAI's Astra model for review.
The model identified a missing justification in the critical-reciprocity-law argument, now in Part~II, which follows \cite{colmez2004conjecture} and \cite{Wang2013}.
The point concerns the interchange of the Lie algebra operator $\delta^2$ with a limit, as used in \cite[\S 2.4.5]{colmez2004conjecture}.
The appendix on extraction of a Taylor series coefficient in Part~II supplies the justification needed in our setting.
A later version of the manuscript was reviewed in full by Anthropic's Claude models; the resulting report was used to correct typographical errors, inconsistencies of notation and normalization across sections, and imprecise statements.

\item
\emph{LaTeX coding.}
LLMs were useful for producing LaTeX text from the second-named author's handwritten calculations.
The appendix on bounded primitives in Part~II and parts of the geometric reciprocity laws in Part~III were prepared in this way and subsequently revised by us.

\item
\emph{Consistency of notation.}
We used LLMs to help identify and resolve inconsistencies in notation and conventions across the different sections.
\end{itemize}

We take full responsibility for the content of this paper, including the correctness of its arguments and the accuracy and completeness of its references.
The use of these tools does not replace, of course, the usual processes of peer review and scrutiny by the mathematical community.

\vskip4mm {\bf Acknowledgments}.
We are grateful to Pierre Colmez and Christopher Skinner for their advice and inspiring discussions.
Conversations with Pierre Colmez at the IAS were decisive for the strategy of the critical reciprocity law in Part~II; we are grateful for his generosity with his time.
We are also grateful to David Loeffler and Lue Pan for numerous insightful discussions.
We thank Giada Grossi and Christopher Skinner for the suggestion underlying the proof of the two-variable Iwasawa main conjecture at Eisenstein primes in Part~III.
We also thank K\^az\i m B\"uy\"ukboduk, Francesc Castella, Shinichi Kobayashi, Antonio Lei, Kentaro Nakamura, Ye Tian, Sarah Zerbes and Wei Zhang for helpful discussions.

Ashay Burungale and Marco Sangiovanni Vincentelli were partially supported by the National Science Foundation grant number DMS 2302064, and the National Science Foundation Mathematical Sciences Postdoctoral Research Fellowships Award No.~2502829, respectively.

\subsection*{Statements and Declarations}
\noindent\textbf{Competing interests:} The authors have no competing interests to declare.

\newpage

\section{\'Etale theta classes}
\label{secThetaClasses}

The purpose of this section is to construct $p$-adic \'etale cohomology classes in the cohomology of modular curves that are associated to classical theta series.
In order to carry out this construction, we will assume that the prime $p$ splits in the relevant imaginary quadratic field underlying the theta series.
For a CM form the Hodge filtration of the associated Galois representation splits algebraically.
This is the key geometric feature that makes the construction of this section possible.

The first three subsections fix notation, for class field theory, for the modular curves and Hecke operators we use, and for the relevant Iwasawa algebras.
The next two recall the theta series attached to Hecke characters of the imaginary quadratic field together with the universal ordinary CM Hida family, and Ohta's $p$-adic Eichler--Shimura theory.
Theorem~\ref{thmStructureCMMain} constructs canonical lifts of the partial theta series at level $Np$ by integral $p$-adic Hodge theory.
Theorem~\ref{thmCMThetaLifting} then proves that every universal theta family has a unique integral lift into the inertia-invariant CM cohomology of the tower over $\breve{\Z}_p$.
The remaining subsections construct the classes used later and collect the notation for reference.

We will construct several variants of these cohomology classes --- these variants will be based on the 'weight 2' theta classes of Definition \ref{defnWeight2Specialisations}, whose construction relies on the main result of this section, Theorem~\ref{thmCMThetaLifting}.
From the classes in weight $2$, we build in Theorem \ref{thmAbsoluteTheta} absolute \'etale theta classes on a product of two modular curves.
Definition \ref{defnTwistedThetaClasses} and Definition \ref{defnFullVariationTheta} construct variants of these classes --- these variants are the theta classes that we will employ to construct Euler systems.
The trade-off between the two variants is the following: the classes of Definition \ref{defnTwistedThetaClasses} enjoy very good $p$-adic deformation properties but they only vary along the $\Zp$-extension of the underlying imaginary quadratic field cut out by a prime above $p$, while the classes of Definition \ref{defnFullVariationTheta} vary along the full $\Zp^2$ extension, but have poorer deformation properties.
This difference in behavior will be inherited by the Euler systems constructed from each of these variants.
The constructions of these absolute classes depend on auxiliary theta classes constructed in Subsection \ref{subsecConjugateTheta}.
These auxiliary theta classes play a role analogous to a twist in the coefficient system.\footnote{The \'etale theta classes of Theorem \ref{thmAbsoluteTheta} play the role of classes in the absolute \'etale cohomology group $\Hrm^1_\et(X^1(Np^r)_{/\Kcal[\bar \Nfrk\bar \pfrk^r]}, \Zp(1)(\epsilon^{-1}))$, where $\epsilon$ is a Hecke character of infinity type $(0,1)$.
This twisted group exists, since the pullback of a Galois character of the base field is a lisse sheaf, and Section~\ref{secEulerSystem} uses coefficients twisted by $\epsilon_\pfrk\tau$; the auxiliary classes realize the twist geometrically, so that cup products, syntomic lifts and de Rham comparisons are taken with constant coefficients.}

\subsection{Notation}
We introduce some notation which will be adopted throughout the paper.

Let $p$ be an odd prime.
Fix once and for all embeddings $\iota_p : \Qbar \hookrightarrow \Qpbar$, $\iota_\infty: \Qbar \hookrightarrow \C$ and an isomorphism $ i : \Qpbar \simeq \C$, such that $ i \circ \iota_p = \iota_\infty$.

Let $\Kcal$ be an imaginary quadratic field with ring of integers $\Ocal_\Kcal$.
Denote by $w_\Kcal = \# \Ocal_\Kcal^\times$ the number of roots of unity in $\Kcal$, by $\infty: \Kcal \hookrightarrow \C$ a preferred embedding of $\Kcal$ into $\C$ determined by $\iota_\infty$; and put $\overline{\infty} = \infty \circ c $ where $c \in \Gal(\Kcal/\Q)$ is the unique non-trivial automorphism.

In this section we assume that $p$ splits in $\Ocal_\Kcal$ and write
\[ p\Ocal_\Kcal = \pfrk \overline{\pfrk},\]
where $\pfrk$ is the prime above $p$ determined by $\iota_p$.
We note that for odd $p$ this condition implies that the natural map
\begin{equation}\label{eqnInjectiveUnitsModp}
    \Ocal_\Kcal^\times \to (\Ocal_\Kcal/\pfrk)^\times
\end{equation}
is injective.

\subsubsection{Notation for class field theory}
\label{subsecNotationClassFieldTheory}

Let $\hat{\Z}$ be the profinite completion of $\Z$.
We define the ad\`elic cyclotomic character
\[ \varepsilon_{\Ade}: G_\Q \to G_{\Q}^{\ab} \overset{\sim}{\longrightarrow} \hat{\Z}^\times\]
by the relation $\sigma(\zeta) = \zeta^{\varepsilon_{\Ade}(\sigma)}$ for any root of unity $\zeta$ and $\sigma \in G_{\Q}$.

For $w$ a place of $\Kcal$, we denote by $\Kcal_w$ the completion of $\Kcal$ at $w$.
Let $\Ade_\Kcal$ be the ad\`eles of $\Kcal$ and $\Ade^{\smallinfty}$ be the finite ad\`eles.
For each finite place $w$ of $\Kcal$, fix a choice $\varpi_w \in \Kcal_w$ of a uniformizer.

Let
\[\rec_{\Kcal_w}: \Kcal_w^\times \to G_{\Kcal_w}^{\ab}\]
be the reciprocity map of class field theory normalized so that uniformizers map to lifts of the geometric Frobenius $\Frob_w^{-1}$.
We let
\[ \rec_\Kcal : \Ade_\Kcal^\times/\Kcal^\times \to G_\Kcal^{\ab}\]
be the Artin global reciprocity map normalized so that the restriction of $\rec_\Kcal$ to $\Kcal_w^\times$ is $\rec_{\Kcal_w}$.

If $\ell$ is a rational prime and $x \in \Ade_\Kcal$, we let $x_\ell = (x_v)_{v|\ell} \in \Q_\ell \otimes \Kcal$ to be the $\ell$-component of $x$.
For a non-zero fractional ideal $\afrk$ of $\Kcal$, we let $x_{\afrk} \in (\Ade_\Kcal^{\smallinfty})^\times$ be the id\`ele defined by $x_\afrk = (\varpi_w^{\ord_w(\afrk)})_{w\text{ finite}}$, where $\ord_w(\afrk)$ denotes the unique integer such that the completion of $\afrk$ at $w$ is the ideal generated by $\varpi_w^{\ord_w(\afrk)}$.

If $\mfrk \subset \Ocal_\Kcal$ is an ideal, we denote by $\Kcal[\mfrk]$ the ray class field of modulus $\mfrk$ and $\Kcal[\mfrk^\infty]$ the maximal abelian extension of $\Kcal$ unramified away from $\mfrk$.

If $\afrk$ is a fractional ideal prime to $\mfrk$, write
\[
 \sigma_\afrk=\prod_{\lfrk\mid\afrk}
 \Frob_\lfrk^{v_\lfrk(\afrk)}
 \in\Gal(\Kcal[\mfrk^\infty]/\Kcal),
\]
where $\Frob_\lfrk$ is arithmetic Frobenius.
The modulus is understood from the quotient under consideration.
Our geometric normalization of reciprocity then gives $\rec_\Kcal(x_\afrk)=\sigma_\afrk^{-1}$ in this quotient.
Write $[\afrk]_\mfrk\in\Cl_\Kcal^\mfrk$ for the ray class of $\afrk$, and $[\sigma]_\mfrk$ for the image of $\sigma\in G_\Kcal$ in $\Gal(\Kcal[\mfrk]/\Kcal)$.
We identify the ray class group with the Galois group by the arithmetic Artin map $[\afrk]_\mfrk\mapsto[\sigma_\afrk]_\mfrk$, the inverse of the map induced by $\rec_\Kcal$.
We define
\begin{equation}\label{eqnTransfer} \Ver_{\Kcal}^{\Q}: G_\Q^{\ab} \to G_\Kcal^{\ab}\end{equation}
for the transfer map of class field theory.
Concretely, if $\mfrk$ is a modulus, and $M = N_{\Kcal/\Q}(\mfrk)\Delta_{\Kcal} $, then $\Ver_{\Kcal}^\Q$ induces a map $\Cl_\Q^{M} \to \Cl_\Kcal^{\mfrk}$ via Artin isomorphism and is given by $[n\Z] \mapsto [n \Ocal_\Kcal]$ for $n$ an integer co-prime to $M$.

\subsubsection{Algebraic Hecke characters}
\label{subsectionAlgebraicHeckeChars}

Let $\psi: \Ade_\Kcal^\times/ \Kcal^\times \to \C^\times$ be an algebraic Hecke character.
We recall that this means that there is a pair of integers $(m,n)$ such that the restriction of $\psi$ to $(\Kcal\otimes_\Q \R)^\times \simeq \C^\times$ is the map $ \psi_\infty: \C^\times \to \C^\times$, $z \mapsto z^m \overline{z}^n$.
We call $(m,n)$ the infinity type of $\psi$.

Let $\Q_\psi$ be the field generated by the values of the character
\[ \Ade_\Kcal^\times \to \C^\times, \quad x \mapsto \psi_\infty(x_\infty)^{-1} \psi(x). \]
It is well-known that $\Q_\psi$ is a number field.
We let $\Q_{p,\psi}$ be the subfield of $\Qpbar$ generated by the image of $\Q_\psi$ under $\iota_p$.
In what follows we regard $\Q_\psi \subset \Qbar$ via $\iota_\infty$.
Let
$$\psi^c(x)=\psi(c(x))$$
be the conjugate Hecke character, so that $\psi^c$ has infinity type $(n,m)$ if that of $\psi$ is $(m,n)$.

There is a $p$-adic Galois character attached to $\psi$, that can be constructed as follows.
Let $\rho_{m,n} : (\Kcal \otimes \Qp)^\times \to (\Qbar \otimes \Qp)^\times$ be the algebraic character defined by
\[ \rho_{m,n}(x\otimes y) = (x\otimes y)^m( c(x)\otimes y)^n \]
and let $\rho_{p, (m,n)}$ be the composition of $\rho_{m,n}$ with the morphism $(\Qbar \otimes \Qp)^\times \to \Qpbar^\times$ induced by $\iota_p$.
We then define
\[ \rho_{\psi,p} : G^{\ab}_\Kcal \to \Qpbar^\times\]
by
\[ \rho_\psi(\sigma) = \rho_{p, (m,n)}(x_p) \psi_\infty(x_\infty)^{-1} \psi(x), \quad \text{where } \sigma = \rec_\Kcal(x).\]
Here we view the character $x \mapsto \psi_\infty(x_\infty)^{-1} \psi(x)$ as being $\Q_{p,\psi}$--valued.
Its conjugate is $\rho_\psi^c(\sigma)=\rho_\psi(c\sigma c^{-1})=\rho_{\psi^c}(\sigma)$.
The Galois character $\rho_\psi$ is Hodge--Tate at $\pfrk$ and $\pfrkbar$ of Hodge--Tate weights respectively $m$ and $n$.

The construction
$$\psi \mapsto \rho_{\psi,p}$$
induces a bijection between the algebraic Hecke characters of $\Ade_\Kcal^\times$ and the $p$-adic Galois characters of $G_\Kcal$ that are unramified outside a finite number of places and are Hodge--Tate at all the places above $p$.
We also note that if $\psi$ has infinity type $(m,n)$, then the restriction of $\psi$ to $\Ade^\times_\Q$ is the character $| \cdot|^{m+n} \epsilon_\psi$ for some Dirichlet character $\epsilon_\psi$.

\begin{defn}
\label{defnNebentypusOfHecheCharacter} Let $\psi: G_\Kcal \to \Qpbar^\times$ be a $p$-adic Hecke character of infinity type $(m,0)$.
We define
\[ \psi_\Q \defeq \psi \circ \Ver_{\Kcal}^\Q: G_\Q^{\ab}\to \Qpbar^\times\]
Since $\psi$ is of infinity type $(m,0)$, there is a Dirichlet character $\epsilon_\psi: G_\Q^{\ab}\to \Qpbar^\times$ such that :
\[ \psi_\Q = \varepsilon_{\cyc}^m \epsilon_\psi. \]
We say that $\epsilon_\psi \varepsilon_{\Kcal/\Q}$ is the Nebentypus of $\psi$.
\end{defn}

\subsection{Modular curves}
\label{secModularCurvesProduct} In this subsection we set up notation for products of modular curves.

\subsubsection{Moduli schemes}
For the fine-moduli descriptions below assume $N\geq4$; full level $N\geq3$ also suffices for $Y(N)$.
At smaller levels, $Y$ denotes the coarse modular curve obtained by the corresponding finite quotient.
Constructions using a universal elliptic curve are made at fine level.
Let $Y(N)$ be the smooth affine curve over $\Q$ that represents the functor which maps any $\Q$-algebra $S$ to the set of isomorphism classes of couples $(E,\alpha)$ where $E$ is an elliptic curve over $S$ and $\alpha$ an isomorphism
$$(\Z/N\Z)_S^2 \overset{\alpha}{\simeq} E[N].$$
If $(E,\alpha) \in Y(N)(S)$, we will often denote $e_1 = \alpha(1,0)$ and $e_2 = \alpha(0,1)$ for the sections of $E/S$ generating $E[N]$ determined by $\alpha$, and we will allow ourselves to write an element of $Y(N)$ also as $(E, e_1, e_2)$, since the data of $e_1, e_2$ completely determines $\alpha$.
Note that $\GL_2(\Z/N\Z)$ naturally acts on $Y(N)$; an element $g \in \GL_2(\Z/N\Z)$ acts by pre-composition on the level structure $\alpha$: i.e.
$$g\cdot (E, e_1,e_2) = (E, ae_1 + be_2, ce_1 + d e_2)$$
if $g = \begin{psmallmatrix} a&b\\c&d \end{psmallmatrix} \in \GL_2(\Z/N\Z)$.
Since the `multiplication by -1' involution on $E$ sends the $(E,\alpha)$ to $(E,\alpha \circ (-\id))$ this action factors through $\GL_2(\Z/N\Z)/\{\pm \id\}.$

We have a surjection
\[ Y(N) \twoheadrightarrow \mubf_{N}^\circ\]
mapping $(E,\alpha)$ to $\langle e_1, e_2 \rangle_{E[N]}$ where $\langle -,-\rangle_{E[N]}$ denotes the Weil pairing on $E[N]$ and $\mubf_N^\circ = \Spec(\Q[X]/\Phi_{N}(X))$, with $\Phi_N(X)$ is the $N$-th cyclotomic polynomial whose roots are the primitive $N$-th roots of unity.

In what follows it will be useful to consider also the following quotients of $Y(N).$ Define $Y_1(N)$ to be the quotient of $Y(N)$ whose $S$-points parametrize elliptic curves $E$ over $S$ endowed with an injection
$$(\Z/N\Z)_S \hookrightarrow E[N].$$
This is the quotient of $Y(N)$ by $\Bbf_1(\Z/N\Z)$, where $\Bbf_1$ is the subgroup of upper triangular matrices with $1$ on the lower right entry.
The map $Y(N)\to Y_1(N)$ is then realized as $(E,e_1,e_2)\mapsto (E,e_2)$.
We similarly define $Y^1(N)$ to be the curve whose $S$-points parametrize elliptic curves $E$ over $S$ endowed with an injection
$$(\mubf_N)_S \hookrightarrow E[N].$$
The map $Y(N)\to Y^1(N)$ is realized as $(E,e_1,e_2) \mapsto (E,\beta)$; here $\beta: (\mubf_N)_S \hookrightarrow E[N]$, $\zeta_N \mapsto e_2^*$ where $e_2^*$ is the unique multiple of $e_2$ such that $\langle e_1, e_2^* \rangle = \zeta_N$.
Then the map $Y(N)\to Y^1(N)$ identifies $Y^1(N)$ as the quotient of $Y(N)$ by $\Bbf^1(\Z/N\Z)$ where $\Bbf^1$ is the subgroup of upper triangular matrices with $1$ on the upper left entry.

On $Y_1(N)$ and $Y^1(N)$ there is an action of $(\Z/N\Z)^\times$: if $a \in (\Z/N\Z)^\times$, we define the usual diamond operators $\langle a\rangle $ as
$$ \langle a \rangle (E, \gamma) = (E, a \gamma)$$
for $(E,\gamma)$ an $S$-point of $Y_1(N)$ or $Y^1(N)$.
When $N = N_1 N_2$ with $N_1, N_2$ co-prime, and $d$ an integer co-prime to $N$, we write $\langle d\rangle_{N_i}$ for the diamond operator $ \langle d' \rangle$ where $d'$ is an integer such that $d' \equiv d \mod N_i$ and $d' \equiv 1 \mod N_{3-i}$ where $i\in\{1,2\}$.
More generally, for any $ \delta \in \hat{\Z}^\times$, we will allow ourselves to consider the diamond operator $\langle \delta \rangle$ acting on $Y_1(N)$ or $Y^1(N)$ via $\langle d\rangle$ via the projection $\hat{\Z}^\times\to(\Z/N\Z)^\times$.

Fix once and for all a choice of compatible roots of unity
\[ \zetau \defeq \varprojlim_N \zeta_N.\]
We assume that $\iota_\infty(\zeta_{N}) = e^{2i\pi/N}$.
We let $\zetau_p \defeq \varprojlim_r \zeta_{p^r}$.
We sometimes view $\zetau$ as a trivialization of $\varprojlim_N \mubf_N \simeq \hat{\Z}(1)$.

Having made this choice, denote by $w_N:Y^1(N)\simeq Y_1(N)$ the Atkin--Lehner isomorphism.
It maps $(E,\beta)$ to $(E',\alpha)$, where $\phi:E\to E'=E/\beta(\mu_N)$ is the quotient isogeny and $\alpha(1)=\phi(P)$ for any $P\in E[N]$ satisfying $\langle P,\beta(\zeta_N)\rangle_{E[N]}=\zeta_N$.
The image $\phi(P)$ is independent of $P$ and generates the kernel of the dual isogeny.
This is the normalization corresponding to $z\mapsto-1/(Nz)$.

We also introduce the quotient $Y^1_1(N)$ of $Y(N)$ obtained by the map $(E,e_1,e_2)\mapsto (E,e_2,\overline{-e_1})$, whose $S$-points parametrize triples $(E, \alpha, \beta)$ where $(E,\alpha) \in Y_1(N)(S)$ and $\beta$ is an isomorphism
$$(\Z/N\Z)_S\simeq E[N]/\im(\alpha).$$
For such a triple $ (E, \alpha, \beta)$,
    the element $ \langle \alpha(1),\beta(1)\rangle_{E[N]} \in \mubf^\circ_N$ is well-defined since the Weil pairing is alternating, this affords a map 
\begin{equation}\label{eqnIdentificationConnectedComp}
        Y_1^1(N) \longrightarrow Y_1(N) \times_\Q \mubf^\circ_N \simeq Y_1(N)\times_{\Q}\pi_0(Y_1^1(N)).
    \end{equation}
This map is an isomorphism, as can be seen by base change to $\C$.
The composition
\[ Y(N)\to Y^1_1(N) \to Y_1(N)\times \mubf^\circ_N,\]
is the projection $(E,e_1,e_2) \mapsto (E, e_2) \times \langle e_1, e_2 \rangle_{E[N]}.$

Note that $ \big((\Z/N\Z)^\times\big)^2$ naturally acts on $Y_1^1 (N)$: $(a,d) \in \big((\Z/N\Z)^\times\big)^2$ defines an isomorphism of $Y_1^1(N)$ mapping an $S$-point $(E, \alpha, \beta)$ to $(E, a\cdot \alpha, d \cdot \beta)$.
Denote this automorphism by $\langle a, d \rangle$, as is customary.
Under the isomorphism $Y_1^1(N) = Y_1(N)\times_\Q \mubf_{N}^\circ$, note that the action of $\langle a, d\rangle$ is intertwined with the action of $ \langle a \rangle \times ad $, where $ad$ denotes the automorphism $ \zeta \mapsto \zeta^{ad}$ of $\mubf^\circ_N$.
For $a, d \in (\Z/N\Z)^\times$ define {
\begin{equation}\label{eqnDiamondOperators}
        (a, d) \defeq \langle a, a^{-1}d \rangle.  
    \end{equation}
} For $N_1, N_2 \geq 1$ two co-prime integers, if $N = N_1N_2$, we define $Y^1_1(N_1,N_2)$ as the quotient of $Y(N)$ obtained by the map $(E,e_1, e_2) \mapsto (E, N_2e_2 \times N_1 e_2^*)$.
This curve parametrizes Elliptic curves $E$ over $S$ with an injective homomorphism
\[ (\Z/N_1\Z)_S \times (\mubf_{N_2})_S \hookrightarrow E[N]_S. \]
Then we have
\[Y^1_1(N_1;N_2)_{\Q(\mubf_N)} \simeq Y_1(N)_{\Q(\mubf_N)} \simeq Y^1(N)_{\Q(\mubf_N)},\]
since over any scheme $\Q(\mubf_N)$-scheme $S$ we have
\[ (\Z/N_1\Z)_S \times (\mubf_{N_2})_S \simeq (\Z/N\Z)_S \simeq (\mubf_N)_S,\]
given by $(1,\zeta_{N_2})\mapsto1\mapsto\zeta_N$.

The following Lemma is immediate from the above description.

\begin{lem}
\label{lemChangingModelsModularCurves} There are canonical isomorphisms
\[ v_{N_1}:  Y_1^1(N_1;N_2)_{\Q(\mubf_{N_1})} \simeq Y^1(N)_{\Q(\mubf_{N_1})} , \quad v'_{N_2}: Y^1_1(N_1;N_2) \simeq Y_1(N)_{\Q(\mubf_{N_2})}  \]
such that for all $\sigma \in G_\Q$:
\[ v_{N_1} \circ \sigma =  \langle \varepsilon_{\Ade}(\sigma)^{-1} \rangle_{N_1}\circ \sigma \circ v_{N_1}, \quad \quad v'_{N_2}\circ \sigma = \sigma \circ \langle \varepsilon_{\Ade}(\sigma)\rangle_{N_2}\circ v'_{N_2}.\]
Moreover, $V_N := v_{N_1}(v'_{N_2})^{-1} : Y_1(N)_{\Q(\mubf_N)}\simeq Y^1(N)_{\Q(\mubf_N)}$ has inverse $V_N^{-1}=v'_{N_2}v_{N_1}^{-1}$ and satisfies
\[ V_N \circ \sigma = \sigma \circ \langle \varepsilon_{\Ade}(\sigma)^{-1} \rangle \circ V_N. \]
\end{lem}

\subsubsection{Ad\`elic notation}
\label{subsecAdelicNotation}
\paragraph{Ad\`elic modular curves.}
For $K \subset \GL_2(\Ade_f)$ a sufficiently small compact open subgroup, we define the modular curve $Y(K)$ of level $K$: this is an affine curve defined over $\Q$, whose complex points are given by
\[ Y(K)(\C) = \GL_2(\Q) \backslash (\C \setminus \R  \times \GL_2(\Ade_f)) / K.\]
We denote by $X(K)$ its compactification obtained by adding a finite number of cusps.

If $S$ is a finite set of places, we denote by $K^{S}$ the intersection of $K$ and $\GL_2(\Ade_f^{(S)})$, where $\Ade_f^{(S)}$ are the ad\`eles of $\Q$ away from $S$ and by $K_S$ the intersection of $K$ with $\GL_2(\Ade_{f,S})$, where $\Ade_{f,S} = \prod_{\ell \in S}\Q_\ell$.
For the factorizable levels used below, we have $K=K^SK_S$.
Let $g \in \GL_2(\Ade_f)$.
Then the right translation action of $g$ on $\GL_2(\Ade_f)$ induces a map defined over $\Q$:
\[ Y(K) \overset{[g]}{\longrightarrow} Y(g^{-1}Kg).\]
We denote by the same symbol the map induced on the compactifications $X(K)$, $X(g^{-1}Kg)$.

\paragraph{Certain level subgroups.}
For an integer $N$, let $K(N)\subseteq \GL_2(\hat{\Z})$ be the kernel of the reduction modulo $N$ and $K_0(N)$ the preimage of the upper triangular matrices modulo $N$, $K_1(N)$ the preimage of the upper triangular matrices with $1$ on the bottom right entry modulo $N$, and $K_1^1(N)$ the preimage of the upper unipotent matrices modulo $N$, so that we have
$$K(N)\subset K_1^1(N)\subset K_1(N)\subset K_0(N).$$
We also set $\tilde{K}^1_1(N) = K_1^1(N)\cap K_0(N^2)$ and $K = K(1) = \GL_2(\hat{\Z})$.

We will have to consider many different level subgroups throughout this work; and the following notational shortcut will be often used: if $A,B,C,D$ are subsets of $\hat{\Z}$, then we denote by:
\begin{equation}\label{eqnNotationalShortCutLevel}
   Y\begin{pmatrix} A&B\\C&D\end{pmatrix} \defeq Y(K), 
   \end{equation}
where
\[K  \text{ is the subgroup of $\GL_2(\hat{\Z})$ generated by} \left\{ \begin{pmatrix}a&b\\c&d \end{pmatrix}: (a,b,c,d)\in A\times B \times C \times D\right\}.\]
We use completely analogous notation for the compact curve $X$.

\subsubsection{Twisting operators}
\label{subsectionTwistingOperators}

For integers $r \geq s \geq 1$, let
\begin{equation}\label{eqnLevelSubgroupUr} U^1_{r,s}(N) = \begin{pmatrix}
       1 + p^r N\hat{\Z} & \hat{\Z}\\ p^{r+s}N \hat{\Z} & 1 + p^s \hat{\Z}
   \end{pmatrix} \cap \GL_2(\hat{\Z}). \end{equation}
If $r = s$, then we simply write $U^1_s(N)$ for $U^1_{r,s}(N)$.

For any $x \in \Zp^\times$, consider $u_{x/p^s}\defeq \begin{psmallmatrix} 1&x/p^s\\0&1 \end{psmallmatrix} \in \GL_2(\Ade_f)$.
Then $u_{x/p^s}^{-1}U^1_{r,s}(N)u_{x/p^s} = U^1_{r,s}(N)$, so that $u_{x/p^s}$ induces a homomorphism:
\[ u_{x/p^s} : Y(U^1_{r,s}(N)) \longrightarrow Y(U^1_{r,s}(N)), \]
which depends only on the image of $x$ in $(\Z/p^s\Z)^\times$.
For $a,d\in\Zp^\times$, denote right translation by $\diag(a,d)$ and its pullback by $\langle a,d\rangle_{\mathrm{ad}}$.
The subscript distinguishes these diagonal operators from the moduli diamonds $\langle a,d\rangle$ above.
The matrix identity $\diag(a,d)u_t=u_{ad^{-1}t}\diag(a,d)$ gives
\begin{equation}\label{eqnDiamondAndTwistingRelation}
       \langle a, d\rangle_{\mathrm{ad}} u_{x/p^s} = u_{axd^{-1}/p^s} \langle a,d \rangle_{\mathrm{ad}}.
   \end{equation}
For a Dirichlet character $\varepsilon: (\Z/p^s\Z)^\times \to \C^\times$, put
\[ u_{\varepsilon} = \sum_{x \in (\Z/p^s\Z)^\times} \varepsilon(x) u_{x/p^s} \in R[\End_\Q(Y(U^1_{r,s}(N)))],\]
where $R$ is any ring containing the values of $\varepsilon$.

Let $f \in \Hrm^0(Y^1(Np^r), \Omega^1_{Y^1(Np^r)})$ be a modular form of weight $2$ with $q$-expansion at the infinity cusp given by
\[ f = \sum_{n \geq 0} a_n q^n \frac{dq}{q}.\]
By viewing $u_{x/p^s}$ as a homomorphism $Y(U^1_{r,s}(N))\to Y^1(Np^r)$, obtained by translation followed by the forgetful map, we have
\begin{equation}\label{eqnActionOfUnipotentQExpansion} u_{x/p^s}^* f = \sum_{n \geq 0} a_n \zeta_{p^s}^{-xn} q^n \frac{dq}{q}\end{equation}
and, if $\varepsilon$ is primitive of conductor $p^c$ with $1\leq c\leq s\leq r$, we have
\begin{equation}\label{eqnTwistByCharacter}
       u_{\varepsilon}^* f =G(\varepsilon) \sum_{n \geq 0} \varepsilon^{-1}(n)a_{p^{s-c}n} q^{p^{s-c}n} p^{s-c}\frac{dq}{q},
   \end{equation}
where $G(\varepsilon)= \sum_{x \in (\Z/p^c)^\times}\varepsilon(x)\zeta_{p^c}^{-x}$ is the Gauss sum for $\varepsilon$.

We now define
\begin{equation}\label{eqnLevelSubgroupUrs} U_{r,s}(N) = \begin{pmatrix} 1 + p^rN \hat{\Z} & p^s \hat{\Z}\\Np^r \hat{\Z} & 1 + p^s \hat{\Z}\end{pmatrix} \cap K. \end{equation}
When $r = s$, we simply write $U_r(N) = U_{r,r}(N)$.
Note that $ U_{r,s}(N) = \begin{psmallmatrix} p^{s}&0\\ 0 &1 \end{psmallmatrix}U^1_{r,s}(N) \begin{psmallmatrix} p^{-s}&0\\ 0 &1 \end{psmallmatrix}$.
Define
\begin{equation*} U_{x/p^s} \defeq \begin{bmatrix}
     p^s & x\\0&1 
 \end{bmatrix}: Y(U_{r,s}(N))\longrightarrow Y(U^1_{r,s}(N)) \end{equation*}
Noting that $U_{x/p^s} =\begin{bmatrix} p^s & 0 \\0&1 \end{bmatrix} u_{x/p^s}$, we have
 \begin{equation}\label{eqnTwistingOperator} U_{x/p^s}^* f = \sum_{n \geq 0}a_n \zeta_{p^s}^{-nx} q_s^n \frac{dq_s}{q_s}\end{equation} where $q_s = q^{1/p^s}$ is a uniformizing parameter at the infinity cusp of $Y(U_{r,s}(N))$. 

We also define $U_{\varepsilon} = \displaystyle \sum_{x \in (\Z/p^s\Z)^\times} \varepsilon(x)U_{x/p^s}$, so that
\begin{equation}\label{eqnTwistCharacterWithSemiUp}
    U_\varepsilon^* f = G(\varepsilon)\sum_{n\geq 0} \varepsilon^{-1}(n) a_{p^{s-c}n} q_c^n \frac{dq_c}{q_c}.
\end{equation}

Since for $s\geq2$, any $y\in\Z$ and $x\in\Zp^\times$
\[ \begin{bmatrix} p^s & x(1 + p^{s-1}y)\\ 0& 1  \end{bmatrix} = \begin{bmatrix}
     p^{s-1} & x\\ 0 &1
 \end{bmatrix} \begin{bmatrix}
     p & xy\\ 0 &1
 \end{bmatrix},\]
we have the relation
\begin{equation}\label{eqnEqualityOfOperatorsTwistAndUp}
     \sum_{y = 0}^{p-1} U_{x(1 + p^{s-1}y)/p^s} = \pi_s^* \circ U_{x/p^{s-1}} \circ U_p
 \end{equation}
where $U_{x/p^s}$ is seen as an operator $H^*(Y(U^1_{r,s}(N))) \to H^*(Y(U_{r,s}(N))$, $U_p$ is seen as an operator $H^*(Y(U^1_{r,s}(N))) \to H^*(Y(U^1_{r,s}(N)))$ and $\pi_s^*$ is the natural pull-back map $ H^*(Y(U_{r,s-1}(N)))\to H^*(Y(U_{r,s}(N)))$.
Here $H^*$ is singular cohomology with coefficients in $\Z$.

These diagonal matrices normalize $U_r^1(N)$, $U_r(N)$ and $K_1^1(Np^r)$; their actions depend only on the residue classes of $a,d$ modulo $Np^r$.

We conclude this section by discussing the connected components of $Y(U^1_{r,s}(N))$ for $r \geq s$.
Note that since $\det(U^1_{r,s}(N)) = (1 + p^s\hat{\Z}) \cap \hat{\Z}^\times$ for $r \geq s$, we have
\[ \pi_0(Y(U^1_{r,s}(N))) = \mubf_{p^s}^\circ.\]
It follows that the natural map:
\begin{equation}\label{eqnConnComponentsTwistingOperators} 
Y(U^1_{r,s}(N)) \longrightarrow Y \begin{pmatrix}
    1 + Np^r \hat{\Z} & \hat{\Z}\\ Np^{r+s}\hat{\Z} & \hat{\Z}
\end{pmatrix} \times \mubf_{p^s}^\circ
\end{equation}
is an isomorphism.
The action of $\sigma \in G_{\Q}$ on $\mubf_{p^s}^\circ$ on the right-hand side is intertwined with the action of $\langle 1, \varepsilon_{\Ade}(\sigma)\rangle_{\mathrm{ad}}$ on the left-hand side.

\subsection{\texorpdfstring{$\Zp$}{}-extensions and Iwasawa algebras}
\label{subsubIwasawaAlgebras}

Let $\Q_\infty \subset \Q(\mu_{p^\infty})$ be the unique $\Zp$-extension of $\Q$.
We let
$$\Gcal\defeq \Gal(\Q(\mu_{p^\infty})/ \Q), \quad \Gamma = \Gal(\Q_\infty/\Q)\simeq \Zp, \quad \text{ and } \Delta = \Gal(\Q(\mu_{p})/\Q) \simeq (\Z/p\Z)^\times.$$
Then the canonical projections from $\Gcal$ to $\Gamma$ and $\Delta$ induce an isomorphism
\[\varepsilon_{\cyc}: \Gcal \simeq \Gamma \times \Delta \simeq \Zp^\times, \quad  \omega_{\cyc}: \Gcal \simeq \Gamma \times \Delta \to \Delta \hookrightarrow \Zp^\times.\]
We often view $\varepsilon_\cyc$ and $\omega_{\cyc}$ as characters of $G_\Q$: they are the cyclotomic character and the Teichm\"uller character.
Denote by $\epsilon_{\cyc} = \varepsilon_\cyc \omega_{\cyc}^{-1}: \Gcal \to 1 + p\Zp$ the cyclotomic character trivial modulo $p$.
Define
$$\Lambda_{p^\infty} \defeq \Zp\llbracket \Gcal \rrbracket, \quad \Lambda = \Zp\llbracket \Gamma \rrbracket.$$
More generally, we let $\Lambda_{Np^r} = \Zp[\Gal(\Q(\zeta_{Np^r})/\Q)]$ and $\Lambda_{Np^\infty} = \Zp\llbracket \Gal(\Q(\zeta_{Np^\infty})/\Q)\rrbracket$.
By the Chinese remainder theorem, there is a canonical decomposition:
\begin{equation}\label{eqnDecompChineseLambda}
    \Lambda_{Np^\infty} = \Lambda_N \otimes_{\Zp}\Lambda_{p^\infty}.
\end{equation}

More generally, if $R$ is a $p$-adically complete $\Zp$-algebra, we denote $\Lambda_{\Gcal,R}$ and $\Lambda_R$ respectively the algebras $R\llbracket \Gcal \rrbracket$ and $R \llbracket \Gamma \rrbracket.$

Let $\gamma$ be a non-canonical choice of topological generator of $\Gamma$ and define $u = \epsilon_{\cyc}(\gamma)$ a topological generator of $1 + p\Zp$.
Then we have an isomorphism of $R$-algebras
\[ \Lambda_R \simeq R\llbracket T \rrbracket,\]
obtained by sending $\gamma$ to $1+T$, where $T$ is a formal variable.
For any $\Zp$-algebra $R$, there is a decomposition
\[ \Lambda_{\Gcal,R}=\bigoplus_{i=0}^{p-2} \Lambda_{\Gcal,R}[\omega_\cyc^i],\]
where $\Lambda_{\Gcal,R}[\omega_\cyc^i]$ is a $\Lambda_R$-algebra isomorphic to $\Lambda_R$ on which $\Delta$ acts via $\omega_\cyc^i$.

We define the canonical characters
\[\Psi_{p^\infty}: G_\Q \twoheadrightarrow \Gcal \hookrightarrow \Lambda_{p^\infty}^\times \text{  and  } \Psi : G_\Q \twoheadrightarrow \Gamma \hookrightarrow \Lambda^\times.\]
More generally $\Psi_{Np^\infty}: G_\Q \to \Lambda_{Np^\infty}^\times$ and $\Psi_{Np^r}$ are the tautological characters.
Note that the composition of $\Psi_{p^\infty}$ with the projection onto $\Lambda_{\Gcal}[\omega_\cyc^i]$ is the character $\Psi \omega_\cyc^i$, where we see $\omega_\cyc$ as a character of $G_\Q$ by inflation.
An explicit basis of $\Lambda_{\Gcal,R}[\omega_\cyc^i]$ is given by the idempotent
\[ \delta_{\mathrm{cyc}}^{i}\defeq (p-1)^{-1}\sum_{\sigma \in \Delta}\omega_\cyc^{-i}(\sigma)[\sigma] \in \Zp[\Delta]. \]

Let $\Kcal[p^\infty]$ be the maximal abelian extension of $\Kcal$ unramified away from $p$.
We define
\[\Gcal_{\Kcal} \defeq \Gal(\Kcal[p^\infty]/\Kcal).\]
Let $\Kcal_\infty \subset \Kcal[p^\infty]$ be the unique $\Zp^2$-extension of $\Kcal$.
Let $\Kcal_\infty^{cyc}$ and $\Kcal_\infty^{ac}$ be respectively the cyclotomic and anticyclotomic $\Zp$-extensions of $\Kcal$.
For $v = \pfrk, \overline{\pfrk}$, let $\Kcal[v^\infty]$ be the maximal abelian extension of $\Kcal$ unramified away from $v$ and $\Kcal_\infty^{v} \subset \Kcal[v^\infty]$ as the sub-$\Zp$-extension unramified away from $v$.
Let $\Gcal_{\Kcal}^v = \Gal(\Kcal[v^\infty]/\Kcal)$ and write $\Gamma^\star_\Kcal = \Gal(\Kcal^\star_\infty/\Kcal)$, where $\star \in \{ \emptyset, \pfrk, \overline{\pfrk}, cyc, ac\}.$

As before, $c$ or $\overline{\cdot}$ denotes the unique non-trivial element of $\Gal(\Kcal/\Q)$.
The group $\Gal(\Kcal/\Q)$ acts via conjugation on $\Gamma_\Kcal^\star$ by any lift of $c$ to $\Gal(\Kcal_\infty/\Q)$.
Let $\Gamma_\Kcal^{\pm}$ be the $\Zp$-direct summand of $\Gamma_\Kcal\simeq \Zp^2$ on which $c$ acts\footnote{Here we recall $p>2$.} by $\pm$.
Then $\Gamma^{+}_\Kcal$ is mapped isomorphically to $\Gamma_\Kcal^{cyc}$ by the canonical projection $\Gal(\Kcal_\infty/\Kcal)\to \Gal(\Kcal_\infty^{cyc}/\Kcal)$, and similarly $\Gamma^-_\Kcal$ is mapped isomorphically to $\Gamma^{ac}_\Kcal$.
We also have $\Gamma_\Kcal = \Gamma_\Kcal^+ \times \Gamma_\Kcal^-$.

Fix a non-canonical choice $\gamma_\star$ of a topological generator of $\Gamma_\Kcal^\star$, for $\star \in \{\pfrk, \overline{\pfrk}, +, - \}.$ We define $\gamma_{ac}$ and $\gamma_{cyc}$ to be respectively the image of $\gamma_{-}$ and $\gamma_+$ under the canonical projections.
Then $\gamma_\star$ is a topological generator of $\Gamma_\Kcal^{\star}$ for $\star \in \{ ac, cyc, \pfrk, \overline{\pfrk}, +, - \}$.
We also assume that $\gamma_+$ has been chosen so that it is identified with the previously chosen topological generator $\gamma \in \Gamma = \Gal(\Q_\infty/\Q)$ under the chain of isomorphisms
$$\Gamma_\Kcal^+ \simeq \Gamma_\Kcal^{cyc} \simeq \Gamma .$$

Note that if $D_{\pfrk}\subset G_\Kcal$ is the decomposition group at $\pfrk$, the image of $D_\pfrk$ in $\Gamma_\Kcal^{\pfrk}$ is an open subgroup of index $p^{h_p}$, where we have $h_p=0$, if $p$ does not divide the order of the class group of $\Kcal$.
A completely analogous statement holds for $D_{\pfrkbar}$, the decomposition group at $\pfrkbar$.
Thus the image of $D_v$ in $\Gamma_{\Kcal}^v$ is generated by $\gamma_v^{p^{h_p}/2}$.
Finally, we assume that the composition $\Gamma_\Kcal^+ \hookrightarrow \Gamma_\Kcal \to \Gamma_\Kcal^v$ for $v = \pfrk, \pfrkbar$ maps $\gamma_+$ to $\gamma_v^{p^{h_p}/2}$ and that the composition
$$\Gamma_\Kcal^- \to \Gamma_\Kcal \to \Gamma_\Kcal^v$$
maps $\gamma_-$ to $\gamma_v^{1/2}$ if $v = \pfrk$ and to $\gamma_v^{-1/2}$ if $v = \bar\pfrk$.

For an integer $r$ let $\Kcal_r \subset \Kcal_\infty$ be the sub-extension such that
$$\Gamma_{\Kcal,r} = \Gal(\Kcal_\infty/ \Kcal_r) = \Gamma_{\Kcal}^{p^r} \text{ and }\Gamma_{\Kcal}/\Gamma_{\Kcal, r} \simeq (\Z/p^r\Z)^{2} .$$
Similarly let $\Kcal^\star_r$ be the $r$-th layer of the extension $\Kcal_\infty^\star$ so that $\Gal(\Kcal^\star_r/\Kcal)\simeq \Z/p^r\Z$ for $\star \in \{\pfrk, \pfrkbar, cyc, ac\}$.

We now introduce notation for Iwasawa algebra associated to the Galois groups of the above $\Zp$-extensions.
For $\star \in \{\emptyset, \pm, \pfrk, \pfrkbar, cyc, ac\}$, and any $p$-complete $\Zp$-algebra $R$, define
\[ \Lambda^\star_{\Kcal,R} \defeq R \llbracket \Gamma_\Kcal^\star\rrbracket.\]
When $R = \Zp$, we let $\Lambda^\star_\Kcal \defeq \Lambda^\star_{\Kcal, \Zp}. $

Similarly to $\Psi_{p^\infty}$ and $\Psi$, we define the canonical character $\Psi_\Kcal^\star$ by
\begin{equation*}
\Psi_\Kcal^\star: \; G_\Kcal \to \Gamma_\Kcal^\star \hookrightarrow (\Lambda_\Kcal^\star)^\times.
\end{equation*}
The canonical isomorphism $\Gamma_\Kcal^{cyc} \simeq \Gamma$ identifies $\Lambda_\Kcal^{cyc}$ and $\Lambda$ and sends $\Psi_\Kcal^{cyc}$ to $\Psi$.

For $v \in \{\pfrk, \pfrkbar\}$, we also define the characters
\begin{equation} \label{eqnCycloForK} \epsilon_{v}: G_\Kcal \twoheadrightarrow \Gamma_\Kcal^v \to \bar\Z_p^\times \end{equation}
by mapping $\gamma_v$ to $w$, a fixed $p^{h_p}$-root of $\epsilon_\cyc(\gamma)$.
We let $\Ocal$ be the ring of integers of $\Qp(\zeta_{h_\pfrk},w)$, where $h_\pfrk \coloneq \# \Cl_\Kcal^\pfrk$, so that all characters of $\Cl_\Kcal^\pfrk$, as well as $\epsilon_\pfrk$ and $\epsilon_{\pfrkbar}$, are $\Ocal$-valued.
Note that $\epsilon_{\pfrk} = \epsilon_{\pfrkbar}^c$ and that the Hodge--Tate {weight} of $\epsilon_\pfrk$ at $\pfrk$ is $1$ and at $\pfrkbar$ is $0$.
Moreover, we have
\[ \epsilon_\pfrk \epsilon_{\overline{\pfrk}} = \epsilon_{cyc}. \]
Indeed, $\epsilon_\pfrk \epsilon_{\pfrkbar}$ is trivial on $\Gamma_\Kcal^-$ and so factors through $\Gamma_\Kcal^+ \simeq \Gamma_\Kcal^{\cyc} \simeq \Gamma$.
The generator $\gamma_+$ of $\Gamma_\Kcal^+$ is mapped to $\gamma_v^{p^{h_p}/2}$, so
$$\epsilon_\pfrk \epsilon_{\bar \pfrk}(\gamma_+) = w^{p^{h_p}} = u = \epsilon_{\cyc}(\gamma).$$
Similarly, since the image of $D_v$ in $\Gamma_{\Kcal}^v$ is $(\Gamma_{\Kcal}^v)^{p^{h_p}}$, we have $\epsilon_v|_{I_v} \simeq \epsilon_{\cyc}|_{I_p}$ under the identification $D_v \simeq G_{\Qp}$ induced by $\Kcal_v \simeq \Qp$, where $I_v\subset D_v$ and $I_p\subset G_{\Qp}$ are the inertia subgroups; this identity fails on Frobenius elements, since $\epsilon_\pfrk(\rec_{\Kcal_\pfrk}(p))$ has infinite order.
We also define $\omega_{\pfrk} : (\Ocal_\Kcal/\pfrk)^\times \to \mu_{p-1}$ the unique character such that for all $\alpha \in \Kcal$ prime to $\pfrk$, we have:
\begin{equation} \label{eqnTeichm\"ullerAtpfrk}
\epsilon_\pfrk(\sigma_{(\alpha)}) = \alpha \omega_{\pfrk}(\alpha)\end{equation}
We also write $\omega_{\pfrkbar}$ for the analogously defined character replacing $\epsilon_{\pfrk}$ with $\epsilon_{\pfrkbar}$.

For $\star \in \{ \pfrk, \pfrkbar, cyc, ac, +, - \}$, we have an identification
\[ \Lambda_{\Kcal,R}^\star \simeq R \llbracket T_\star\rrbracket \]
obtained by sending $\gamma_\star$ to $1+T_\star$, where $T_\star$ is a formal variable.
Under the chain of isomorphisms
\[R \llbracket T_\cyc \rrbracket \simeq \Lambda_{\Kcal,R}^{cyc} \simeq \Lambda_R \simeq R\llbracket T \rrbracket, \]
note that $T_{cyc}$ maps to $ T$.

The chain of isomorphisms
\[ \Gamma_\Kcal^+ \times \Gamma_\Kcal^- \simeq \Gamma_\Kcal \simeq \Gamma_\Kcal^{cyc}\times \Gamma_\Kcal^{\pfrk}\]
induces a chain of isomorphisms of rings
\[ R\llbracket T_+, T_-\rrbracket \simeq \Lambda_{\Kcal,R} \simeq R\llbracket T_{cyc}, T_\pfrk \rrbracket\]
whose composite is given by $T_+ \mapsto (1+ T_{cyc})(1+T_\pfrk)^{p^{h_p}/2} -1 $, $T_- \mapsto (1+T_\pfrk)^{1/2} -1 $.

Recall the notation $\Kcal[\mfrk]$ for the ray class field of modulus $\mfrk$.
Given an integral ideal $\Nfrk\subseteq \Ocal_\Kcal$, coprime to $p$, we define
\begin{equation}\label{eqnIwasawaAlgebraWithTame}
    \Lambda_{\Nfrk \pfrk^{\infty}} := \Zp \llbracket \Gal(\Kcal[\Nfrk \pfrk^\infty]/\Kcal)\rrbracket.
\end{equation}
We also let $\Lambda_{\Nfrk\pfrk^r} = \Zp[\Gal(\Kcal[\Nfrk\pfrk^r]/\Kcal)]$ be the canonical quotient of $\Lambda_{\Nfrk\pfrk^\infty}.$

Then there is a tautological universal character:
\begin{equation}\label{eqnUniversalCharWithTame}
    \Psi_{\Nfrk \pfrk^\infty}: G_\Kcal \to \Lambda_{\Nfrk\pfrk^\infty}^\times.
\end{equation}
We denote by $\Psi_{\Nfrk\pfrk^\infty}^c$ the conjugate of $\Psi_{\Nfrk\pfrk^\infty}$.

There is a canonical homomorphism of $\Zp$-algebras:
\[ V : \Lambda_{Np^\infty} \longrightarrow \Lambda_{\Nfrk\pfrk^\infty} \]
induced by the Verschiebung map of class field theory $\Gal(\Q(\zeta_{Np^\infty})/\Q) \to \Gal(\Kcal[\Nfrk\pfrk^\infty]/\Kcal)$, characterized by mapping an integer $d$ co-prime to $Np$ to the element $[\sigma_{d\Ocal_\Kcal}]_{\Nfrk\pfrk^\infty}$.
We denote by the same symbol the similarly defined map $V: \Lambda_{Np^r}\to \Lambda_{\Nfrk\pfrk^r}$.

\begin{lem}
\label{lemRelationBetweenUniversalCharacters} Let $N = N_{\Kcal/\Q}(\dfrk_{\Kcal/\Q}\Nfrk)$.
View $\Psi_{Np^\infty}|_{G_\Kcal}$ as a $\Lambda_{\Nfrk\pfrk^\infty}$-valued character via $V$.
Then, as characters of $G_\Kcal$,
\[ 
        \Psi_{\Nfrk\pfrk^\infty} \cdot \Psi_{\Nfrk\pfrk^\infty}^c
        = \Psi_{Np^\infty}|_{G_\Kcal}.
    \]
Hence, writing $\Psi_{Np^\infty}=\Psi_N\cdot \Psi_{p^\infty}$ and viewing both factors as $\Lambda_{\Nfrk\pfrk^\infty}$ valued again via $V$, one has
\[
        \Psi_{\Nfrk\pfrk^\infty}^c\Psi_{p^\infty}^{-1}
        = \Psi_N\cdot \Psi_{\Nfrk\pfrk^\infty}^{-1}.
    \]
\end{lem}

\begin{proof}
Let
\[
        \pi_\Kcal:G_\Kcal\twoheadrightarrow \Gal(\Kcal[\Nfrk\pfrk^\infty]/\Kcal),
        \qquad
        \pi_\Q:G_\Q\twoheadrightarrow \Gal(\Q(\zeta_{Np^\infty})/\Q)
    \]
be the natural projections.
The universal characters are obtained from these projections by viewing group elements as group-like units in the corresponding Iwasawa algebras.
Thus it is enough to check the identity in $\Gal(\Kcal[\Nfrk\pfrk^\infty]/\Kcal)$.

For each finite level $r$, the choice $N=N_{\Kcal/\Q}(\dfrk_{\Kcal/\Q}\Nfrk)$ ensures that the transfer map for the extension $\Kcal/\Q$ induces
\[
        \Gal(\Q(\zeta_{Np^r})/\Q)
        \longrightarrow
        \Gal(\Kcal[\Nfrk\pfrk^r]/\Kcal),
    \]
and these maps are compatible in $r$.
By the group-theoretic formula for transfer from the index-two subgroup $G_\Kcal\subset G_\Q$, using coset representatives $1$ and $\tilde c$, for every $\sigma\in G_\Kcal$ we have
\[
        \Ver_\Kcal^\Q(\sigma|_{\Q^{\ab}})
        = \sigma\,\tilde c\sigma\tilde c^{-1}
        \qquad \text{in } G_\Kcal^{\ab}.
    \]
Applying the projection to $\Gal(\Kcal[\Nfrk\pfrk^\infty]/\Kcal)$ gives
\[
        V\bigl(\Psi_{Np^\infty}(\sigma)\bigr)
        = \pi_\Kcal(\sigma\,\tilde c\sigma\tilde c^{-1})
        = \pi_\Kcal(\sigma)\,\pi_\Kcal(\tilde c\sigma\tilde c^{-1}).
    \]
The last expression is exactly $\Psi_{\Nfrk\pfrk^\infty}(\sigma)\Psi_{\Nfrk\pfrk^\infty}^c(\sigma)$.
This proves the first displayed identity.
The final identity follows by substituting $\Psi_{Np^\infty}=\Psi_N\Psi_{p^\infty}$ and dividing by $\Psi_{\Nfrk\pfrk^\infty}\Psi_{p^\infty}$.
\end{proof}

\subsection{Hida families of CM modular forms}
\label{subsectionFamilyTheta} In this subsection we construct certain families of ordinary CM modular forms following ~\cite[Section 2]{hidaGaloisRepresentationsGL21986}.

Let $\psi$ be a $p$-adic algebraic Hecke character of $\Kcal$ of infinity type $(k-1,0)$, for $k\geq2$, and conductor $\ffrk_\psi$.
Put $N_\psi=\Delta_{\Kcal}N_{\Kcal/\Q}(\ffrk_\psi)$.
We use the Galois convention of Subsection~\ref{subsectionAlgebraicHeckeChars} and define
\[
\vartheta(\psi,q)=\sum_{\substack{0\ne\afrk\subset\Ocal_\Kcal\\(\afrk,\ffrk_\psi)=1}}
\psi(\sigma_\afrk)q^{N_{\Kcal/\Q}(\afrk)}.
\]
This is a cusp form of weight $k$ and level $\Gamma_1(N_\psi)$, with Nebentypus $\varepsilon_\psi\varepsilon_{\Kcal/\Q}$, where $\varepsilon_\psi$ is as in Definition~\ref{defnNebentypusOfHecheCharacter}.

Henceforth, we will always place ourselves in the following context.

\begin{convention}
\label{notRunningNotation} The odd prime $p$ splits in the imaginary quadratic field $\Kcal$ and we write $ p = \pfrk \bar \pfrk$.
The completion of $\Kcal$ at $\pfrk$ is identified \textit{via} $\iota_p$ with $\Qp$.
We often view formal series $\theta \in \Kcal \llbracket q \rrbracket$ as a series of $\Qp\llbracket q \rrbracket$ (resp. $\C \llbracket q \rrbracket$) \textit{via} $\iota_p$ (resp. $\iota_\infty$) without comment.
The german letter $\Nfrk$ will always denote an integral ideal $\Nfrk \subseteq \Ocal_\Kcal$ prime to $p$.
\end{convention}

\begin{defn}
\label{defn, theta} Let $\Theta_{\Nfrk\pfrk^\infty}$ be the CM Hida family defined by the $q$-expansion
\begin{equation}\label{eqnThetaQexp} \Theta_{\Nfrk\pfrk^\infty} = \sum_{n\geq 1} a_{\Nfrk \pfrk^\infty}(n)q^n \quad \text{ with } \quad a_{\Nfrk \pfrk^\infty}(n) \defeq \sum_{\substack{ \afrk \subset \Ocal_\Kcal, (\afrk, \Nfrk \pfrk) =1 \\ N_{\Kcal/\Q}(\afrk)=n}} [\sigma_{\afrk}]_{\Nfrk \pfrk^\infty} \in \Lambda_{\Nfrk \pfrk^\infty}\end{equation}
We refer the reader to Section \ref{subsecNotationClassFieldTheory} for the notation $\sigma_\afrk$ and $[\sigma_\afrk]_{\Nfrk \pfrk^\infty}$.
\end{defn}

\begin{rmq}[Specialization at a character.]
\label{rmqSpecialisationCharTheta} Let $\psi: \Gal(\Kcal[\Nfrk \pfrk^\infty]/\Kcal)\to \bar \Zp^\times$ be a Hecke character of infinity type $(m,0)$.
Then $\psi$ defines a $\Zp$-algebra homomorphism $\Lambda_{\Nfrk\pfrk^\infty}\to\bar\Zp$ which we denote by the same symbol.
The specialization of $\Theta_{\Nfrk \pfrk^\infty}$ under $\psi$ is
\begin{equation}\label{eqnSpecialisationThetaWithTame}
        \vartheta_{\Nfrk \pfrk^\infty}(\psi) \defeq \psi (\Theta_{\Nfrk\pfrk^\infty}) = \sum_{\substack{\afrk \subset \Ocal_\Kcal\\ (\afrk, \Nfrk\pfrk) = 1}} \psi(\sigma_{\afrk}) q^{N_{\Kcal/\Q}(\afrk)}.
    \end{equation}
If $\psi$ has exact conductor $\Nfrk\pfrk^a$ for some $a\geq1$ then this is a modular form of weight $k = m+1$, and level $\Gamma_1(Np^a)$ with $N = N_{\Kcal/\Q}(\Nfrk)\Delta_{\Kcal}$: it coincides with the modular form $\vartheta(\psi, q)$ defined above.
If $\psi$ has conductor dividing $\Nfrk \pfrk^\infty$, $\psi(\Theta_{\Nfrk \pfrk^\infty})$ is the corresponding tame-depleted and $p$-stabilized form associated with $\vartheta(\psi,q)$.
\end{rmq}

We now rearrange the sum appearing in Equation \ref{eqnSpecialisationThetaWithTame}, under the assumption that the conductor of $\psi$ divides $\Nfrk \pfrk^r$.
In the following, we view elements of $\Kcal$ in $\Qp$ via $\iota_p$.
Fix $\cfrk$ a fractional ideal of $\Kcal$ co-prime to $\Nfrk \pfrk$.
For any fractional ideal $\afrk$, if the image of $\afrk$ in the class group of modulus $\Nfrk \pfrk^r$ coincides with the image of $\cfrk^{-1}$, then there exists $\beta \in \Kcal$ co-prime to $\Nfrk \pfrk$ such that $\afrk \cfrk = (\beta)$ and $\beta \equiv 1 \mod \Nfrk \pfrk^r$.
Such $\beta$ is unique up to a unit $u \in \Ocal_\Kcal^\times$ such that $u \equiv 1 \mod \Nfrk \pfrk^r$; and it is thus unique by \eqref{eqnInjectiveUnitsModp}.
Note that the condition $\afrk \subset \Ocal_\Kcal$, is equivalent to $\beta \in \cfrk$.
Since $\psi$ has infinity type $(m,0)$, we have $\psi(\sigma_{\cfrk} \sigma_{\afrk}) = \beta^m$.
If we let $\cfrk$ range over a set of representatives of $\Cl_{\Kcal}^{\Nfrk \pfrk^r}$ co-prime to $\Nfrk \pfrk$, we can therefore rewrite:
\begin{equation}\label{eqnRearrangedQExp} \vartheta_{\Nfrk \pfrk^\infty}(\psi) = \sum_{\cfrk \in \Cl_\Kcal^{\Nfrk \pfrk^r}} \psi(\sigma_{\cfrk})^{-1} \prescript{}{\cfrk}{\vartheta}^{(m)}_{\Nfrk \pfrk^r}, \end{equation}
where we have put:
\begin{equation} \label{eqnDefOfcThetaModularForm} 
   \prescript{}{\cfrk}{\vartheta}^{(m)}_{\Nfrk \pfrk^r} = \sum_{\substack{\beta \in \cfrk \\\beta \equiv 1 \mod \Nfrk\pfrk^r }} \beta^m q^{N(\cfrk^{-1}\beta)}.
   \end{equation}

When $m = 1$, $\vartheta_{\Nfrk \pfrk^\infty}(\psi)$ is weight $2$, and we will simply write $ \prescript{}{\cfrk}{\vartheta}_{\Nfrk \pfrk^r} = \prescript{}{\cfrk}{\vartheta}_{\Nfrk \pfrk^r}^{(1)}$.

\begin{rmq}
While the notation $\prescript{}{\cfrk}{\vartheta}_{\Nfrk \pfrk^r}$ may seem heavy, keeping track of the full ideal $\cfrk$ is very convenient.
Indeed, we shall see that the Galois action on certain \'etale classes associated to $ \prescript{}{\cfrk}{\vartheta}_{\Nfrk\pfrk^r}$ is easily described in terms of this parameter.
We note that the $\Zp$-span of $\prescript{}{\cfrk}{\vartheta}_{\Nfrk\pfrk^r}$ for $\cfrk$ ranging over all ideals co-prime to $\Nfrk\pfrk$ is equal to the $\Zp$-span of $\prescript{}{\cfrk'}{\vartheta}_{\Nfrk\pfrk^r} $ for $\cfrk'$ ranging over representatives of the class group of modulus $\Nfrk\pfrk^r$.
\end{rmq}
More generally, for any integral ideal $\mfrk$, an element $\alpha \in (\Ocal_\Kcal/\mfrk)^\times$ and a fractional ideal $\cfrk$ co-prime to $\mfrk$, we put
\begin{equation}\label{eqnBasicThetaQExp}
       \prescript{}{\cfrk}{\vartheta}_{\alpha/\mfrk} \defeq \sum_{\substack{\beta \in \cfrk\\ \beta \equiv \alpha \mod \mfrk} } \beta q^{N(\cfrk^{-1}\beta)}.
   \end{equation}
When $\alpha =1$ we will simply write $\prescript{}{\cfrk}{\vartheta}_{\mfrk}$ for $ \prescript{}{\cfrk}{\vartheta}_{1/\mfrk}$.
We will be mainly interested in these theta series when $\mfrk = \Nfrk \pfrk^r$ for some $r \geq 1$.

The following Lemma records the relationship between $\Theta_{\Nfrk \pfrk^\infty}$ and the modular forms $\prescript{}{\cfrk}{\vartheta}_{\Nfrk\pfrk^r}$.

\begin{lem}
\label{lemAverageSpecialization} Let $\cfrk$ be a fractional ideal co-prime to $\Nfrk \pfrk$ and let, for $r \geq 1$,
\[\prescript{}{\cfrk}{\phi}_{\Nfrk \pfrk^r} : \Lambda_{\Nfrk\pfrk^\infty} \to \Zp\]
be the continuous $\Zp$-linear homomorphism defined by the following rule.
For all fractional ideals $\afrk$ co-prime to $\Nfrk \pfrk$, $ \prescript{}{\cfrk}{\phi}_{\Nfrk \pfrk^r} ([\sigma_{\afrk}]_{\Nfrk \pfrk^\infty}) = 0$ if $[\cfrk^{-1}]_{\Nfrk\pfrk^r} \neq [\afrk]_{\Nfrk \pfrk^r}$, and $\prescript{}{\cfrk}{\phi}_{\Nfrk \pfrk^r} ([\sigma_{\afrk}]_{\Nfrk \pfrk^\infty}) = \beta$, for the unique $\beta\equiv 1 \mod \Nfrk \pfrk^r$ such that $\cfrk \afrk = \beta \Ocal_\Kcal$.
We then have
\[ \prescript{}{\cfrk}{\phi}_{\Nfrk \pfrk^r} (\Theta_{\Nfrk \pfrk^\infty}) = \prescript{}{\cfrk}{\vartheta}_{\Nfrk \pfrk^r}.\]

\end{lem}

We now record the following computational identities for later application that can be obtained via the same reasoning as above.
\begin{lem}
\label{lemBasicCalculationSpecialisationCharacters} Let $\chi$ be a Hecke character of infinity type $(1,0)$ of conductor dividing $\mfrk\subseteq \Ocal_\Kcal$.
Let $\afrk_1, \dots, \afrk_{h_{\mfrk}}$ be \textit{any} representatives of $\Cl_{\Kcal}^{\mfrk}$.
Then we have
\[ \vartheta_{\mfrk}(\chi) \defeq  \sum_{\afrk \subseteq \Ocal_\Kcal, (\mfrk, \afrk) = 1 } \chi(\afrk) q^{N(\afrk)} = \sum_{i = 1}^{h_{\mfrk}}\chi(\afrk_i)^{-1} \prescript{}{\afrk_i}{}\vartheta_{\mfrk}.\]
\end{lem}

The following Lemma analyzes how the theta series behaves if one changes the representative $\cfrk$ of an element in $\Cl_{\Kcal}^\mfrk$.

\begin{lem}
\label{lemChangeOfIndexIdeal} Let $\mfrk$ be an integral ideal of $\Kcal$, let $\cfrk$ and $\cfrk'$ be fractional ideals of $\Kcal$ co-prime to $\mfrk$, and let $\alpha \in (\Ocal_\Kcal/\mfrk)^\times$.
Assume that $\cfrk$ and $\cfrk'$ are equal in the class group of $\Kcal$.
Let $\alpha_0 \in \Kcal$ co-prime to $\mfrk$ be such that $\cfrk = \alpha_0 \cfrk'$ ($\alpha_0$ is unique up to an element of $\Ocal_\Kcal^\times$).
Then we have:
\[ \prescript{}{\cfrk}{\vartheta}_{\alpha/\mfrk} = \alpha_0 \cdot \prescript{}{\cfrk'}{\vartheta}_{\alpha_0^{-1}\alpha/\mfrk}. \]
Note that the term on the right-hand side does not depend on the choice of $\alpha_0$.
In particular if $ \pfrk|\mfrk$ and $\cfrk$ and $\cfrk'$ are equal in $ \Cl_\Kcal^\mfrk$, then we have:
\[ \prescript{}{\cfrk}{\vartheta}_{\alpha/\mfrk} = \alpha_0 \cdot \prescript{}{\cfrk'}{\vartheta}_{\alpha/\mfrk}\]
for the unique $\alpha_0 \in\Kcal$, $\alpha_0 \equiv 1 \mod \mfrk$ such that $ \cfrk = \alpha_0 \cfrk'$.
\end{lem}
\begin{proof}
The Lemma follows from the simple change of variables $\beta' = \alpha_0^{-1}\beta$ in the sum defining $\prescript{}{\cfrk}{\vartheta}_{\alpha/\mfrk}$.
\end{proof}

The following Lemma studies the action of diamond operators on the modular forms $ \prescript{}{\cfrk}{\vartheta}_{\mfrk}.$

\begin{lem}
\label{lemDiamondActionOnBasicModularForms} Let $d$ be an integer co-prime to $\Delta_{\Kcal}N_{\Kcal/\Q}(\mfrk)$.
We have:
\[ \langle d \rangle \cdot \prescript{}{\cfrk}{\vartheta}_{\mfrk} = d^{-1}\varepsilon_{\Kcal/\Q}(d) \prescript{}{\cfrk d}{\vartheta}_{\mfrk} = \varepsilon_{\Kcal/\Q}(d) \prescript{}{\cfrk}{\vartheta}_{d^{-1}/\mfrk}.\]
\end{lem}
\begin{proof}
The claim is a consequence of the relation $\langle d \rangle \cdot \vartheta_\mfrk(\psi) =\varepsilon_\psi\varepsilon_{\Kcal/\Q}(d)\vartheta_\mfrk(\psi)$, and Lemma \ref{lemBasicCalculationSpecialisationCharacters}.
\end{proof}

\begin{cor}
\label{corDiamondCompatibility} Let $\Nfrk$ be an integral ideal co-prime to $\pfrk$.
For all integers $r \geq 2$, we have
\[ \sum_{d} \langle d \rangle_p \cdot \prescript{}{\cfrk}{\vartheta}_{\Nfrk\pfrk^r} = \prescript{}{\cfrk}{\vartheta}_{\Nfrk\pfrk^{r-1}}, \]
where the sum over $d$ ranges over a set of representatives of $(1 + p^{r-1}\Zp)/(1 + p^r\Zp)$.
\end{cor}
\begin{proof}
We simply invoke Lemma \ref{lemDiamondActionOnBasicModularForms}, and the fact that the inclusion $1 + p^r\Zp \hookrightarrow 1 + p^r\Ocal_{\Kcal}$ induces an isomorphism after completion at $\pfrk$ for all $r \geq 1$.
\end{proof}

We conclude this section by reviewing the action of the $U_p$ operator on these ordinary Theta series.
The proof is immediate and is left to the reader.

\begin{lem}
\label{lemActionOfUp} Let $U_p$ be the operator acting on $q$-expansions by $U_p \sum_{n \geq 0} a_n q^n = \sum_{n\geq 0}a_{np}q^n$.
Then we have
\[ U_p \cdot \Theta_{\Nfrk \pfrk^\infty} = [\sigma_{\pfrkbar}]_{\Nfrk \pfrk^\infty} \cdot \Theta_{\Nfrk \pfrk^\infty}.\]
In particular, we have:
\[ U_p \cdot \vartheta_{\Nfrk \pfrk^\infty}(\psi) = \psi(\sigma_{\pfrkbar}) \vartheta_{\Nfrk \pfrk^\infty}(\psi), \quad \text{and} \quad U_p \cdot \prescript{}{\cfrk}{\vartheta}_{\Nfrk \pfrk^r} = \prescript{}{\cfrk \pfrkbar}{\vartheta}_{\Nfrk \pfrk^r}.\]
\end{lem}

\subsection{Ohta's theorem}

In this section we review Ohta's theorems \cite{ohtaPadicEichlerShimuraIsomorphism1995,ohtaOrdinaryPadicEtale1999,ohtaOrdinaryAdicEtale2000} that describe the ordinary part of the \'etale cohomology of towers of modular curves in terms of Hida families.
We follow the treatment of Fukaya--Kato \cite{FukayaKatoConjSharifi}.

\subsubsection{$U_p$-operators on modular curves}
Let $N\geq 4$ be an integer.
Let $Y_1(N)$ be the modular curve defined over $\Q$ representing the functor
$$S \mapsto (E_{/S},P_{/S}),$$
where $E_{/S}$ is an elliptic curve over the $\Q$-algebra $S$ and $P: S \to E$ is a section such that $P$ is of exact order $N$ (see section \ref{secModularCurvesProduct}).
Let $X_1(N)$ be the compactification of $Y_1(N)$ obtained by adjoining a finite number of cusps: $X_1(N)$ is the normalization of the projective $j$-line in $Y_1(N)$.

Let $r \geq 1$ be an integer.
We recall the definition of the $U_p$ operator acting as a cohomological correspondence on the \'etale cohomology of $X_1(Np^r)$.
Let $Z_r=X(\Gamma_1(Np^r)\cap\Gamma_0(Np^{r+1}))$ and let $\pi_1,\pi_2:Z_r\to X_1(Np^r)$ be the two degeneracy maps compatible with respectively $z \mapsto z$ and $z \mapsto pz$, under the complex uniformization
\[ Y_1(Np^r)_{\C} \simeq \Gamma_1(Np^r)\backslash \Hcal,\]
where $\Hcal$ denotes Poincar\'e's upper half plane and $\Gamma_1(Np^r)$ is the congruence subgroup of $\SL_2(\Z)$ defined by
\[ \Gamma_1(Np^r) = \left\{ \begin{psmallmatrix}a&b\\c&d \end{psmallmatrix} \in \SL_2(\Z): \; (c,d) \equiv (0,1) \mod Np^r\right\}.\]

Then we define
\[ U_{p,r} : \Hrm^1_{\et}(X_1(Np^r)/\Qbar, \Zp) \longrightarrow \Hrm^1_{\et}(X_1(Np^r)/\Qbar, \Zp),\]
as
\[ U_{p,r} = (\pi_2)_{*}\circ (\pi_1)^*\]
and its dual $U'_{p,r} = (\pi_1)_* \circ (\pi_2)^*$.
Let $\alpha_r:X_1(Np^{r+1})\to X_1(Np^r)$ be the natural forgetful map.
Since $\Gamma_1(Np^r)$ is torsion free, we can interpret Betti (or \'etale cohomology) as cohomology of $\Gamma_1(Np^r)$ and an easy computation with coset representatives shows that
\begin{equation}\label{eqnCompatibilityUp} \alpha_r^* \circ U_{p,r} = U_{p,r+1} \circ \alpha_r^*\quad \text{and} \quad U'_{p,r} \circ (\alpha_r)_* = (\alpha_r)_* \circ U_{p,r+1}'. \end{equation}

\subsubsection{Notation for Hecke algebras}

In this subsection we introduce notation for the relevant Hecke algebras.

Let $\Tbb_{Np^r}$ be the $\Zp$-algebra generated by the Hecke operators $T_\ell$, $U_p$ and $\langle d \rangle$, for $\ell \nmid Np$ and $d \in (\Z/Np^r\Z)^\times$.
We define $\Tbb^\ord_{Np^r}$ the $p$-ordinary direct summand of $\Tbb_{Np^r}$.
When $\ell \nmid Np$, we set $T_\ell' = \langle \ell^{-1} \rangle T_\ell$.
Let $\Tbb_{Np^r}'$ be the algebra generated by $T_\ell'$, $U_p'$ and $\langle d^{-1}\rangle$, and let $(\Tbb_{Np^r}^\ord)'$ be its $U'_p$-ordinary summand.

\subsubsection{\'Etale cohomology of towers of modular curves}
\label{secEtaleCohoTowers}

In this section we review theorems of Ohta regarding the \'etale cohomology of towers of modular curves.
We start by giving the following definition.

\begin{defn}
\label{defnCompletedCoho} We define
\[ \Hrm(Np^r) \defeq  \Hrm^1_\et\big(X_1(Np^r)/\Qbar, \Zp(1)\big). \]
Let
\[ \overset{\rightarrow}{\Hrm}(N) \defeq \big( \varinjlim_{r \geq 1} \Hrm(Np^r) \big)^{\widehat{\, \, }} \quad \text{and} \quad \overset{\leftarrow}{\Hrm}(N) \defeq \varprojlim_{r\geq 1} \Hrm(Np^r), \]
where
\begin{itemize}
\item
the injective limit is taken with respect to the pull-back maps $(\pi_1)^*$,
\item
the symbol $(-)^{\hat{\,}}$ means $p$-adic completion, and
\item
the projective limit is taken with respect to the push-forward maps $(\pi_1)_*$.
\end{itemize}
\end{defn}

By \eqref{eqnCompatibilityUp}, there is a well defined action of $U_p \defeq \varinjlim U_{p,r}$ on $\overset{\rightarrow}{\Hrm}(N)$ and a well-defined $U_p' = \varprojlim U_{p,r}'$ on $\overset{\leftarrow}{\Hrm}(N).$ Let $e = \lim_{n \to \infty} U_p^{n!}$ and $e' = \lim_{n \to \infty} (U_p')^{n!}$ be Hida's ordinary projectors.

\begin{defn}
We define
\[ \Hrm(Np^r)^{\ord} \defeq e \Hrm(Np^r) \quad \text{and} \quad \Hrm(Np^r)^{\ord'} \defeq e' \Hrm(Np^r).\]
We also define:
\[ \overset{\rightarrow}{\Hrm}(N)^{\ord} = e\overset{\rightarrow}{\Hrm}(N) \quad \text{and} \quad \overset{\leftarrow}{\Hrm}(N)^{\ord} = e'\overset{\leftarrow}{\Hrm}(N)  \]
\end{defn}

For $d \in (\Z/N\Z)^\times \times \Zp^\times$, we define the diamond operator $\langle d\rangle$ acting on $\overset{\leftarrow}{\Hrm}(N)$ by the formula
\[ \langle d \rangle \defeq \varprojlim_r \; \langle d^{-1}_r \rangle, \]
where $d_r$ denotes the image of $d$ in $(\Z/Np^r\Z)^\times$, and $\langle d_r\rangle$ is the usual diamond operator acting on the cohomology group $\Hrm(Np^r)$.
The operators $\langle d \rangle$ endow $\overset{\leftarrow}{\Hrm}(N)$ with a structure of a $\Lambda_{D,N} \defeq \Zp\llbracket (\Z/N\Z)^\times \times \Zp^\times \rrbracket$--module.
We put $\Lambda_D \coloneq \Lambda_{D,1}$, so that \textit{via} the Chinese remainder theorem, we have
\begin{equation}\label{eqnDiamondTame}
    \Lambda_{D,N} = \Zp[(\Z/N\Z)^\times]\otimes_{\Zp} \Lambda_D. 
\end{equation}
Define also
\[\Lambda_D^0 \defeq \Zp\llbracket 1+p\Zp \rrbracket\subset \Lambda_D .\]
There is a natural inclusion
\begin{equation}\label{eqnLambda0Inclusion}
    i^0_{D,N} : \Lambda_D^0 \hookrightarrow \Lambda_{D,N}
\end{equation}
induced by the inclusion in the second factor $ 1 + p\Zp \hookrightarrow (\Z/N\Z)^\times \times \Zp^\times$, which endows $\Lambda_{D,N}$ with the structure of a finite $\Lambda_D^0$-algebra.

There is a decomposition
\[ \Lambda_D \simeq \Zp[\mu_{p-1}] \otimes_{\Zp} \Lambda_D^0.\]
For $i \in \{0,1, \dots, p-2\}$, we denote $\Lambda_D^{(i)} = \Lambda_D \delta_D^{i}$ where $\delta_D^i$ is the idempotent:
\begin{equation}\label{EqnIdempotent}\delta_D^i = (p-1)^{-1}\sum_{\zeta \in \mu_{p-1}} \zeta^i[\zeta].\end{equation}
Here we have denoted by $[\zeta] \in \Zp[\mu_{p-1}]$ a group-like element.
This decomposition induces the splitting:
\[ \Lambda_{D,N} = \bigoplus_{i = 0}^{p-2} \Zp [(\Z/N\Z)^\times]\otimes_{\Zp} \Lambda_D^{(i)}\]
This decomposition exhibits $\Lambda_{D,N}$ as a free $\Lambda_D^0$ module of finite rank via the module structure coming from $i^0_{D,N}$ of Equation \ref{eqnLambda0Inclusion}.

Note that the cyclotomic character $\varepsilon_\cyc$ induces an identification
\[ \Lambda_\Gcal \simeq \Lambda_D, \]
which identifies $\Lambda$ with $\Lambda_D^0$.
The two families of idempotents have opposite exponents: the cyclotomic idempotent $\delta_{\mathrm{cyc}}^i=(p-1)^{-1}\sum_{\sigma\in\Delta}\omega_\cyc^{-i}(\sigma)[\sigma]$ of Subsection~\ref{subsubIwasawaAlgebras} corresponds to the diamond idempotent $\delta_D^{-i}=\delta_D^{p-1-i}$ of~\eqref{EqnIdempotent}.
In the arithmetic applications of Part~II, an unadorned $\delta^i$ denotes $\delta_{\mathrm{cyc}}^i$.
The diamond projector $\delta_D^i$ has eigencharacter $d\mapsto d^{-i}$ on $\mu_{p-1}$.
Under this identification $[\gamma]$ is mapped to $[u]$ where as before $u = \epsilon_{\cyc}(\gamma)$.

We denote by $\Psi_D: G_\Q \to \Lambda_D^\times$ the composition of $\Psi_{p^\infty}$ and the isomorphism above.
We write $\Psi_D^0$ for the composition of $\Psi_{D}$ with the natural projection $\Lambda_D \twoheadrightarrow \Lambda_D^0$.
We then have the relation
\begin{equation}\label{eqnDiamondCharactersRelation}
    \Psi_D = \Psi_{D}^0 \cdot [\omega_{\cyc}].
\end{equation}
Here we recall that $\omega_{\cyc}: G_\Q \to \mu_{p-1}\hookrightarrow \Zp^\times$ is the Teichm\"uller character which we can view as being valued in $\Lambda_D$ \textit{via} $\mu_{p-1}\to \Zp[\mu_{p-1}]^\times \hookrightarrow \Lambda_D^\times$.

For any integer $i \in \Z$, we have an automorphism
\begin{equation}\label{eqnTwistingHomOfLambda}
    \operatorname{tw}_i: \Lambda_D \xrightarrow{\, \sim \,} \Lambda_D, \quad  \forall x \in \Zp^\times, \, [x] \mapsto x^{i}[x]
\end{equation}
We denote by the same symbol the automorphism induced by $\operatorname{tw}_i$ on $\Lambda_{D,N}$ via Equation \ref{eqnDiamondTame}.
More generally, if $\alpha$ is a $p$-adic Hecke character $\Gal(\Q(\zeta_{Np^\infty})/\Q)\to \Zp^\times$, we have the twisting homomorphism:
\[ \operatorname{tw}_\alpha : \Lambda_{D,N} \xrightarrow{\,\sim\,} \Lambda_{D,N}, \quad [\sigma] \mapsto \alpha(\sigma)[\sigma],\]
so that $\operatorname{tw}_i = \operatorname{tw}_{\varepsilon_\cyc^i}$.

\begin{rmq}
\label{rmqTwistingAndSpecializations} If $\chi, \chi': \Gal(\Q(\zeta_{Np^\infty})/\Q)\to \Qpbar^\times$ are $p$-adic Hecke characters of $\Q$, then the induced homomorphism
\[ \Lambda_{D,N} \xrightarrow[\sim]{\, \operatorname{tw}_{\chi'} \,}\Lambda_{D,N} \xrightarrow{\, \chi\, } \Qpbar,\]
is induced by the $p$-adic Hecke character $\chi'\chi$.
\end{rmq}

\subsubsection{Spaces of modular forms}

\begin{defn}
Let $\overset{\leftarrow}{S}_{\Lambda_D}(N)$ and $\overset{\leftarrow}{M}_{\Lambda_D}(N)$ be the spaces of $U_p'$-ordinary $\Lambda_D$-adic cusp forms and modular forms.
These are the spaces denoted by $S_\Lambda$ and $M_\Lambda$ in \cite[\S 1.5.11]{FukayaKatoConjSharifi}.
We write $S_{2}^{\ord}(Np^r)$ (resp. $M_{2}^{\ord}(Np^r)$) for the space of weight $2$, $\Gamma_1(Np^r)$-fixed, $U_p$-ordinary modular forms and $S_{2}^{\ord'}(Np^r)$ (resp. $M_{2}^{\ord'}(Np^r)$) the similar spaces of $U'_p$ ordinary modular forms so that
\[ \overset{\leftarrow}{S}_{\Lambda_D}(N) = \varprojlim_r S_{2}^{\ord'}(Np^r), \quad \text{and} \quad \overset{\rightarrow}{S}_{\Lambda_D}(N) = (\varinjlim_r S_{2}^{\ord}(Np^r))^{\widehat{ \, \, }},\]
where the $(-)^{\hat{\,}}$ means $p$-adic completion.
The spaces $\overset{\leftarrow}{S}_{\Lambda_D}(N)$ and $\overset{\leftarrow}{M}_{\Lambda_D}(N)$ and their analogous versions $\overset{\rightarrow}{M}_{\Lambda_D}(N)$ etc... are free of finite rank over $\Lambda_{D}^0$.
The space $ M_{2}^{\ord}(Np^r)$ admits an action of the $U_p$-ordinary Hecke-algebra $\Tbb_{Np^r}^\ord = e \Tbb_{Np^r}$, while $ M_{2}^{\ord'}(Np^r)$ admits an action of the $U'_p$-ordinary Hecke algebra $\Tbb_{Np^r}^{\ord'} = e' \Tbb_{Np^r}$.
We define $\Tbb_{Np^\infty}^{\ord} \coloneq \varprojlim_r \Tbb_{Np^r}^{\ord}$ for the $U_p$-ordinary $\Lambda_D$-adic Hecke algebra acting on $\overset{\rightarrow}{M}_{\Lambda_D}(N)$ and $\Tbb_{Np^\infty}^{\ord'}$ for the analogous Hecke algebra acting on $ \overset{\leftarrow}{M}_{\Lambda_D}(N)$
\end{defn}

\begin{rmq}
\label{rmqRecipeInverseIntoDirect} We caution the reader that the natural action of the Hecke algebra $\Tbb_{Np^\infty}^{\ord'}$ on $M^\ord_{\Lambda}(N)$ is \textit{via} the 'dual' Hecke operators $T^*_\ell$ in the notations of \cite{FukayaKatoConjSharifi}.
We stress that the integral structure of $ M_{2}^{\ord'}(Np^r)$ is determined by the $q$- expansion at the $0$-cusp, which is the image under the Atkin--Lehner involution of the infinity cusp, which controls the integral structure of $M_{2}^{\ord}(Np^r)$.
In fact, there is a canonical isomorphism of $\Lambda_D$-modules:
\begin{equation}\label{eqnIsomorphismOfLambdaMod}
        W : \overset{\rightarrow}{M}_{\Lambda_D}(N) \longrightarrow \overset{\leftarrow}{M}_{\Lambda_D}(N),
    \end{equation}
which intertwines the action of $T_\ell$ on the left-hand side with the action of $T_\ell^*$ on the right-hand side.
The recipe for the bijection $W$ (and its inverse) is provided by \cite[Theorem 2.3.6]{ohtaPadicEichlerShimuraIsomorphism1995}.
\end{rmq}

\begin{defn}[$\Ibb$-adic modular forms]
Let $\Ibb$ be a finite flat and reduced $\Lambda_{D}^0$-algebra.
We define
\[ \overset{\leftarrow}{S}_{\Ibb}(N) \defeq \overset{\leftarrow}{S}_{\Lambda_D}(N) \otimes_{\Lambda_{D}^0} \Ibb \]
and completely analogously $\overset{\leftarrow}{M}_{\Ibb}(N)$ and $\overset{\rightarrow}{S}_{\Ibb}(N)$, etc...
\end{defn}

\subsubsection{Relation between $\Lambda$-algebras}
In this subsection, we briefly review the relations between the different $\Lambda$-algebras that we have defined.

\begin{defn}[$\Lambda_{\Nfrk p^\infty}$ as a $\Lambda_D$ algebra]
\label{defnOfNebentypusHomomorphism} For any integral ideal $\Nfrk$ with $N = N_{\Kcal/\Q}(\Nfrk)\Delta_{\Kcal}$, we define the homomorphism
\[ \operatorname{Neb}_{\Nfrk}: \Lambda_{D,N} \xrightarrow[\sim]{\operatorname{tw}_{\varepsilon_{\cyc}^{-1}\varepsilon_{\Kcal/\Q}}} \Lambda_{D,N} \xrightarrow{\Ver_{\Kcal}^\Q} \Lambda_{\Nfrk \pfrk^\infty}.\]
Here we have identified $\Lambda_{D,N}\simeq \Zp\llbracket\Gal(\Q(\zeta_{Np^\infty})/\Q)\rrbracket$ via $\langle d\rangle \mapsto [\sigma_{d\Z}]$.
This homomorphism verifies the property that for any Hecke character $\psi$ of infinity type $(1,0)$ of $\Gal(\Kcal[\Nfrk \pfrk^\infty]/\Kcal)$ the diagram:
\[ \begin{tikzcd} \Lambda_{D,N} \arrow[r, " \operatorname{Neb}_\Nfrk"]\arrow[d, "\varepsilon_\psi\varepsilon_{\Kcal/\Q}"] & \Lambda_{\Nfrk \pfrk^\infty}\arrow[d, "\psi"] \\ 
\overline{\Zp}\arrow[r,equals]&\overline{\Zp}\end{tikzcd}\]
commutes, where $\varepsilon_\psi\varepsilon_{\Kcal/\Q}$ is the Nebentypus of the Hecke character $\psi$ as defined in Definition \ref{defnNebentypusOfHecheCharacter}.
The homomorphism $\operatorname{Neb}_{\Nfrk}$ exhibits $\Lambda_{\Nfrk \pfrk^\infty}$ as a finite $\Lambda_{D,N}$-algebra and thus as a finite $\Lambda_D^0$-algebra.
\end{defn}

\begin{lem}
The element $\Theta_{\Nfrk\pfrk^\infty}$ of Definition \ref{defn, theta} defines an element of $\overset{\rightarrow}{S}_{\Ibb}(N)$ for $\Ibb = \Lambda_{\Nfrk \pfrk^\infty}$.
\end{lem}
\begin{proof}
It suffices to check that for any Hecke characters of infinity type $(1,0)$ $\psi$ (these form a Zariski dense set of points of $\Spec(\Lambda_{\Nfrk \pfrk^\infty})$), the element $\psi(\Theta_{\Nfrk \pfrk^\infty})$ is a modular form with Nebentypus $\varepsilon_{\cyc}^{-1}\varepsilon_{\Kcal/\Q} \psi_\Q$.
This is then a consequence of Remark \ref{rmqSpecialisationCharTheta} and construction of the map $ \Neb_{\Nfrk} : \Lambda_{D,N} \to \Lambda_{\Nfrk \pfrk^\infty}$.
\end{proof}

We will mostly consider the case where $\Ibb=\Lambda_{\Nfrk\pfrk^\infty}$.
In this case, we view $\overset{\leftarrow}{S}_{\Ibb}(N)$ as the space of modular forms described by:
\[
 \left\{f\in\overset{\leftarrow}{S}_{\Lambda_D}(N)
        \widehat\otimes_{\Lambda_D^0}\Ibb:
  (\langle d\rangle\otimes1)f
  =(1\otimes\operatorname{Neb}_{\Nfrk}(\langle d\rangle))f
  \text{ for all }d\right\}.
\]

\begin{defn}
\label{defnTraceCompatibleThetaModularForms} We define
\[\overset{\leftarrow}{\Theta}_{\Nfrk \pfrk^\infty} \defeq W \Theta_{\Nfrk \pfrk^\infty} \in \overset{\leftarrow}{S}_{\Lambda_{\Nfrk\pfrk^\infty}}(N), \]
where $W$ is as in Equation \ref{eqnIsomorphismOfLambdaMod}.
\end{defn}

\subsubsection{The statement of Ohta's theorem}

We now record the following theorem of Ohta \cite{ohtaOrdinaryPadicEtale1999}.

\begin{thm}[Ohta, Fukaya--Kato]
\label{thmOhta} The $\Tbb_{Np^\infty}^{\ord'}$-module $\overset{\leftarrow}{\Hrm}(N)^{\ord}$ is finite and free over $\Lambda_D^0$ and there is a $\Tbb^{\ord'}_{Np^\infty}[G_{\Qp}]$-equivariant filtration
\[ 0 \to F^+\overset{\leftarrow}{\Hrm}(N)^{\ord} \to \overset{\leftarrow}{\Hrm}(N)^{\ord} \to F^-\overset{\leftarrow}{\Hrm}(N)^{\ord}\to 0\]
where $F^+\overset{\leftarrow}{\Hrm}(N)^{\ord} $ is a free $\Tbb^{\ord'}_{Np^\infty}$-module of rank $1$, on which the $I_p$-action factors through $\Gcal$ and $\sigma\in I_p$ acts by $\varepsilon_{\cyc}(\sigma)\Psi_D(\sigma)$ and $F^-\overset{\leftarrow}{\Hrm}(N)^{\ord}$ is an unramified module isomorphic to $S_{\Lambda_D}^\ord$ on which the action of the Frobenius element on $F^-\overset{\leftarrow}{\Hrm}(N)^{\ord}$ is by the $U'_p$-operator.
\end{thm}

In fact, in \cite{ohtaPadicEichlerShimuraIsomorphism1995} and \cite{ohtaOrdinaryPadicEtale1999}, Ohta constructs an explicit homomorphism
\begin{equation}\label{eqnOhtaFiniteLevelGeneral}
    \Oh_r : \Hrm(Np^r) \otimes_{\Zp} \Ocal_{\Cp} \to S_{2}(Np^r)\otimes_{\Zp} \Ocal_{\Cp}
\end{equation}
which induces a canonical Hecke and $G_{\Qp}$ equivariant isomorphism denoted by the same symbol:
\begin{equation}\label{eqnOhtasMapFiniteLevel}
    \Oh_r: F^-\Hrm(Np^r)^{\ord'} \otimes_{\Zp} \Ocal_{\Cp} \xrightarrow{\, \sim \, } S_{2}^{\ord'}(Np^r)\otimes_{\Zp}{\Ocal}_{\Cp}. 
\end{equation}
Here, we have $ F^-\Hrm(Np^r)^{\ord'} = F^- \overset{\leftarrow}{\Hrm}(N)^{\ord} \otimes_{\Lambda_D^0} \Zp[(1+p\Zp)/(1+p^r\Zp)]$, a quotient of $\overset{\leftarrow}{\Hrm}(N)^{\ord} \otimes_{\Lambda_D^0} \Zp[(1+p\Zp)/(1+p^r\Zp)] \simeq \Hrm(Np^r)^{\ord'}$.
Taking inverse limits along $r$, $\Oh_r$ defines a canonical $G_{\Qp}$-equivariant surjection, inducing an isomorphism on the unramified quotient,
\begin{equation}\label{eqnOhtasMapInfiniteLevel}
    \Oh_{\infty} : \overset{\leftarrow}{\Hrm}(N)^{\ord} \hat{\otimes} {\Ocal}_{\Cp} \twoheadrightarrow F^-\overset{\leftarrow}{\Hrm}(N)^{\ord} \hat{\otimes}_{\Zp} {\Ocal}_{\Cp} \xrightarrow{\,  \sim \, } S_{\Lambda_D}(N)^{\ord}\hat{\otimes}_{\Zp} {\Ocal}_{\Cp}.
\end{equation}

\subsection{The CM part of the cohomology of the tower of modular curves}

In this subsection, we study CM subspaces of the \'etale cohomology of tower of modular curves.

\subsubsection{The CM part of a Hecke module}

Recall that $\varepsilon_{\Kcal/\Q}$ denotes the quadratic Dirichlet character associated with the imaginary quadratic extension $\Kcal/\Q$.
Following Ribet \cite[\S~3, especially p.~34 and Corollary~3.5]{Ribet1977}, a normalized newform fixed by $\Gamma_1(M)$
\[
    f=\sum_{n\geq 1} a_n(f)q^n
\]
has complex multiplication by $\Kcal$ precisely when it admits the quadratic self-twist $f\otimes\varepsilon_{\Kcal/\Q}=f$.
Equivalently, at every prime $\ell\nmid M \Delta_{\Kcal}$, one has
\[
    a_\ell(f)=\varepsilon_{\Kcal/\Q}(\ell)a_\ell(f),
\]
For an inert prime $\ell$, $\varepsilon_{\Kcal/\Q}(\ell)=-1$, and hence the displayed relation gives $a_\ell(f)=0$.
Conversely, vanishing at every good prime inert in $\Kcal$ yields Ribet's density-one CM condition, since the displayed relation is automatic at primes that split in $\Kcal$.
Thus, the following definition captures the concept of having 'complex multiplication'.

\begin{defn}
\label{defnCMpiece} Let $T \in\{ \Tbb_{Np^\infty}^{\ord}, \Tbb_{Np^r}^{\ord} \dots\}$ be a Hecke algebra and $M$ be a finitely generated $T$-module.
Then $T$ contains the usual Hecke operators $T_\ell$ for a rational prime $\ell$ co-prime to $Np$.
We define
\[ M[\CM] \defeq \{ m \in M : T_\ell m = 0, \text{ for all rational primes $\ell \nmid Np$ inert in $\Kcal$}\}.\]
\end{defn}

In what follows we will often take $M$ to be $\overset{\leftarrow}{\Hrm}(N)^{\ord}$ or $\overset{\leftarrow}{M}_{\Lambda_D}(N)^{\ord'}$.

\subsubsection{Generalities on $\Lambda_D^0$-modules}

In this subsection, we review certain generalities on modules over the Iwasawa algebra that will be very convenient for our purposes.

\begin{prop}
\label{lemFreenessCriterion} Put for simplicity $\Lambda \coloneq \Lambda_D^0 = \Zp \llbracket \Zp \rrbracket$ and $H$ be a free module of finite rank over $\Lambda$.
Let $M \subseteq H$ be a saturated sub-module of $H$\footnote{that is the quotient $H/M$ is $\Lambda$-torsion free.}.
Then, $M$ is also free of finite rank.
\end{prop}
\begin{proof}
Let $N = M^{**} = \Hom_{\Lambda} (\Hom_{\Lambda}(M, \Lambda), \Lambda)$ be the reflexive closure of $M$.
Since $M$ is a sub-module of $H$, $M$ is torsion-free.
Therefore the natural evaluation map $M \to N$ is an embedding, and one can describe $N$ as the intersection of the localizations of $M$ at primes of height $1$ as is explained in \cite[pp. 90-91]{SerreClassesDesCorpsCyclo60}.
By Lemma 6 of \loccit, $N$ is free of finite rank.
We want to show that the canonical map $M \to N$ is an isomorphism.
By functoriality of double duals, we have a commutative diagram

\[\begin{tikzcd} 
    M \arrow[r, hook] \arrow[d, hook]& H \arrow[d, hook]\\
     M^{**} \arrow[r]& H^{**}.
     \end{tikzcd}\]

Since $H$ is free $H^{**} = H$ and this diagram simply says that the inclusion $M \hookrightarrow H$ factors as $M \hookrightarrow N \to H$.
The map $N \to H$ is injective as $N/M$ is $\Lambda$-torsion (even pseudo-null see \loccit) and $N$ is torsion-free.
Therefore, $N/M$ injects into $H/M$.
Since $M$ is saturated the quotient $H/M$ is torsion free.
Hence, $N/M$ is torsion-free, but it is also pseudo-null.
So we must have $N = M$, and $M$ is its own reflexive closure and is thus free of finite rank.
\end{proof}

\begin{cor}
\label{corKernelIsFree} Let $H$ be a torsion-free $\Lambda$-module of finite rank.
Let $T_i : H \to H$, $i \in I$, be a collection of $\Lambda$-linear endomorphisms of $H$.
Then, the module $M \coloneq \cap_{i}\ker(T_i)$ is saturated in $H$.
If $H$ is free of finite rank, so is $M$.
\end{cor}
\begin{proof}
If $T_i (\lambda h) = 0$ for some $ h \in H$ and $0\neq\lambda\in\Lambda$, then $\lambda\cdot T_i h=0$, which implies that $T_i h = 0$ since $H$ is $\Lambda$-torsion free.
The second claim follows by applying the first claim and Proposition \ref{lemFreenessCriterion}.
\end{proof}

\subsubsection{Integral lifts of the weight-two partial theta series}

The main result of this subsection, Theorem~\ref{thmStructureCMMain}, constructs canonical integral lifts of the partial theta series $\prescript{}{\cfrk}{\vartheta}_{\Nfrk\pfrk}$ at level $Np$.
We retain a proof using integral $p$-adic Hodge theory, independently of the family argument in Theorem~\ref{thmCMThetaLifting} below.

Ohta's map goes from cohomology to modular forms; we construct a map in the opposite direction on these theta series.
Over $\Cp$ this map comes from Faltings' extension.
The difficulty is integrality: a theta differential is naturally relative to $R=\Zp[\zeta_p]$, whereas the integral comparison takes absolute differentials over $\Zp$ as input.
A Kodaira--Spencer connecting homomorphism measures the discrepancy.
Coleman--Voloch's companion-form argument makes this obstruction divisible by $\varpi$; the resulting denominator bound, together with unramified descent, gives the integral lift.
We give this construction as it will help the reader understand Ohta's map in the more general context of integral $p$-adic Hodge theory.
The relation between Ohta's map and the more general $p$-adic Hodge-theoretic construction will be used in the critical reciprocity law of Part~II.

The main preliminary result is the following proposition, which we extract from the work of Coleman--Voloch \cite{ColemanVoloch1992}, itself building on ideas of Gross \cite{Gross1990}.

\begin{prop}[Coleman--Voloch]
\label{propVanishingKodairaSpencer} Put
\[
   R\coloneq \Z_p[\zeta_p],
   \qquad
   \kappa \coloneq R/\varpi R\simeq\Fbb_p,
   \qquad
   \varpi \coloneq \zeta_p - 1,
\]
and let \(\mathcal X\) be the Katz--Mazur semistable model of \(X_1(Np)\) over \(R\), as described for example in \cite[\S 3.4]{ohtaPadicEichlerShimuraIsomorphism1995}.

Let \(f\) be an ordinary cuspidal modular form on $X_1(Np)$ defined over $R$, of weight \(2<k\leq p\), and put \(k'\coloneq p+1-k\).
Let \(F\) be a weight-two cusp form on \(X_1(Np)\) defined over $R$, with non-trivial Nebentypus at $p$, which lifts $f$ in the sense that
\[
  F(q) \equiv f(q) \mod \varpi,
 \qquad
 \langle d\rangle_p F = t(d)^{-k'}F,
 \qquad
 e F= F,
\]
where \(t:(\Z/p\Z)^\times\to\Z_p^\times\) is the Teichmüller character and $e$ is Hida's ordinary projector.
Write \( \omega_F=F(q)\frac{dq}{q} \in H^0(\mathcal X, \Omega^1_{\mathcal{X}/R}), \) and let
\[
 \operatorname{Kod}:
 H^0(\mathcal X,\Omega^1_{\mathcal X/R})
 \longrightarrow
 H^1\!\left(
   \mathcal X,
   \mathcal O_{\mathcal X}\otimes_R
   \Omega^1_{R/\Z_p}
 \right)
\]
be the connecting homomorphism associated with the short exact sequence of sheaves on $\Xcal$
\[
 0\longrightarrow
 \mathcal O_{\mathcal X}\otimes_R\Omega^1_{R/\Z_p}
 \longrightarrow
 \Omega^1_{\mathcal X/\Z_p}
 \longrightarrow
 \Omega^1_{\mathcal X/R}
 \longrightarrow0.
\]
Assume that \(f\) admits a companion form \(g\) of weight \(k'\) over $R$, that is, a form whose $q$-expansion coefficients satisfy \( n\, a_n(f)\equiv n^k a_n(g) \mod \varpi \) for all $n \geq 1$.
Then
\[
 \operatorname{Kod}(\omega_F)
 \in
 \varpi\,
 H^1\!\left(
   \mathcal X,
   \mathcal O_{\mathcal X}\otimes_R
   \Omega^1_{R/\Z_p}
 \right) \simeq \varpi H^1(\mathcal X, \mathcal O_{\mathcal X}/\varpi^{p-2}\mathcal O_{\mathcal X}).
\]
\end{prop}

\begin{proof}
Throughout the proof we follow the notation of \cite{ColemanVoloch1992} as closely as possible.
The hypotheses on $f$ and $g$ involve only their reductions modulo $\varpi$, and, abusing notation, we write $f$ and $g$ for these reductions as well.
We first record that the results of \cite[\S\S 3--4]{ColemanVoloch1992} quoted below are stated over $\breve R \coloneq \Ocal_{\breve{\Q}_p(\zeta_p)}$, the ring of integers of the completion of the maximal unramified extension of $\Q_p(\zeta_p)$, whose residue field is algebraically closed.
Since $R \to \breve R$ is faithfully flat, and since the formation of $\operatorname{Kod}$, of the Serre duality pairings and of the Hecke action commutes with this base change, we may freely base change to $\breve R$ below, and we do so without further comment.

Put \(b=k'=p+1-k\), recall the choice $\varpi=\zeta_p-1$,\footnote{Any uniformizer of $R$ would do, but this normalization is the one compatible with the uniformizer $\pi$ of \cite{ColemanVoloch1992}, which satisfies $\pi^{p-1}=-p$ and $(1-\zeta_p)/\pi\equiv 1$, so that $\varpi\equiv-\pi$; only the ideal $(\varpi)=(\pi)$ matters, and we use this compatibility silently when quoting their results.} and note that the hypotheses on $F$ place $b$ in the range
\[
  b \ \in\ \{1,\dots,p-2\}:
\]
we have $b<p-1$ because $k>2$, and $b>0$ because $k\leq p$.
Both inequalities are needed below, and both are inherited from \cite[\S 4]{ColemanVoloch1992}, whose method fails at $k=2$.

Write
\begin{equation*}
  \mathcal X_\kappa=I\cup I',
  \qquad
  U_1=\mathcal X-I',
  \qquad
  U_2=\mathcal X-I,
\end{equation*}
where \(I\) is the Igusa component containing the cusp at infinity, \(I'=w(I)\) is the component containing the cusp $0$, and $w$ is the Atkin--Lehner involution; in the notation of \cite[Corollary 4.2]{ColemanVoloch1992} one has $C_1 = I$ and $C_2 = I'$.
Set \( \omega\coloneq U_p \omega_F\).
Since $\operatorname{Kod}$ is equivariant for the Hecke action, since $e\omega_F=\omega_F$, and since $U_p$ is invertible on the ordinary part of the target, the assertion of the proposition for $\omega_F$ is equivalent to the containment $\operatorname{Kod}(\omega) \in \varpi\, H^1(\mathcal X, \mathcal O_{\mathcal X}\otimes_R \Omega^1_{R/\Z_p})$, which is what we shall prove.

Recall that \( \Omega^1_{R/\Z_p} \simeq (R/\varpi^{p-2}R)\,d\varpi. \) By flat base change, the reduction modulo \(\varpi\) of \(\operatorname{Kod}(\omega)\) can be written uniquely as
\begin{equation}
 \operatorname{Kod}(\omega)\bmod\varpi
       =K_\omega \cdot d\varpi,
 \qquad
 K_\omega\in
 H^1(\mathcal X_\kappa,\mathcal O_{\mathcal X_\kappa}),
 \label{eq:definition-Komega}
\end{equation}
and it suffices to prove that \(K_\omega=0\).

Since the connecting homomorphism is equivariant for the action of diamond operators, we have
\begin{equation}
\label{eq:Komega-summand}
 K_\omega\in
 eH^1(\mathcal X_\kappa,
      \mathcal O_{\mathcal X_\kappa})^{(b)},
\end{equation}
where we recall that \(\bullet^{(j)}\) denotes the summand on which \(\langle d\rangle_p\) acts as \(t(d)^{-j}\).

By \cite[Corollary 4.2]{ColemanVoloch1992}, there is a relative differential \(\eta\) on \(U_2\) such that \( \omega\vert_{U_2}=\varpi^b\eta \).
Setting \(\bar\eta=\eta\vert_{I'}\), Proposition~4.1 of \textit{loc.\ cit.}\ gives
\begin{equation*}
        w^*[\bar\eta]
          =-\langle p \rangle_N (b-1)!\,[f'],
        \qquad
        f'=\theta^bf.
\end{equation*}
Here \([f']\) denotes the cohomology class attached to $f'$ in \cite[\S 2]{ColemanVoloch1992},
\begin{equation*}
 [f']=[\omega_{f'}]
 \in
 H^1(D_{I,SS})
 \simeq
 \mathbb H^1\!\left(
   I,\Omega^\bullet_{I/\kappa}(\log SS)
 \right),
\end{equation*}
where \(D_{I,SS}\) is the complex defined in Equation (2.1) of \textit{loc.\ cit.}

The existence of the companion form $g$ forces the vanishing of the class $[f']$, and hence of $[\bar \eta]$ (cf.\ \cite[Theorem 13.14]{Gross1990}).
Indeed, the companion relation $na_n(f)=n^ka_n(g)$ is precisely the identity $\theta f=\theta^kg$ on $q$-expansions; hence
\begin{equation}
 f'=\theta^bf
    =\theta^{k+b-1}g
    =\theta^pg
    =\theta g,
 \label{eq:companion-theta}
\end{equation}
where we used \(k+b-1=p\) and \(\theta^p=\theta\) on \(q\)-expansions in characteristic \(p\).
Let \(a\) be the canonical weight-one form on the Igusa curve and put \(h=g/a^b\).
Then \(h\in\mathcal O_I(I-SS)\), and Katz's theta formula together with \eqref{eq:companion-theta} gives
\begin{equation*}
                         dh=\omega_{\theta g}=\omega_{f'},
\end{equation*}
where for a form $h'$ of weight $\operatorname{wt}(h')$ we write $\omega_{h'} = (h'/a^{\operatorname{wt}(h')-2})\,dq/q$, following the normalization of \cite[\S 4]{ColemanVoloch1992}.
In the complex \(D_{I,SS}\), the pair \((dh,h)\) is the boundary of \(h\), so that $[f'] = 0$, and hence $[\bar\eta]=0$.

We now pair \(K_\omega\) with the test differentials of \cite[Theorem 3.1]{ColemanVoloch1992}.
These are integral differentials
\begin{equation}
 \nu\in
 \bigl(
 e' H^0(\mathcal X,\omega_{\mathcal X/R})
 \bigr)^{(-b)}
 \label{eq:test-space}
\end{equation}
satisfying
\begin{equation}
 \nu\in
 \operatorname{Im}\!\left(
 H^0(\mathcal X,\Omega^1_{\mathcal X/R})
 \longrightarrow
 H^0(\mathcal X,\Omega^1_{\mathcal X^\times/R^\times})
 \right),
 \qquad
 \nu\vert_{U_1}\in
 \varpi^b
 \Omega^1_{\mathcal X^\times/R^\times}(U_1).
 \label{eq:test-conditions}
\end{equation}
Since \(b>0\), the Nebentypus of $F$ at $p$ being non-trivial, the observation following Theorem 3.1 of \textit{loc.\ cit.}\ shows that the conditions \eqref{eq:test-conditions} already follow from \eqref{eq:test-space}.

Applying Theorem~3.1 of \textit{loc.\ cit.}\ to \(\omega\) and \(\nu\) gives
\begin{equation*}
 \left\langle
   \nu,\operatorname{Kod}_{\log}(\omega)
 \right\rangle
 \equiv
 b\varpi^b
 \bigl(
   [\nu\vert_{I'}],[\bar\eta]
 \bigr)_{I'}\,d\log T
 \equiv 0 \mod \varpi^{b+1},
\end{equation*}
the last congruence because $[\bar \eta] = 0$.\footnote{The congruence carries information precisely because $b+1\le p-1$, that is $b<p-1$, that is $k>2$; for $k=2$ the method degenerates, as noted at the end of \cite[\S 6]{ColemanVoloch1992}.}
Here $\operatorname{Kod}_{\log}$ is the logarithmic version of the map $\operatorname{Kod}$, defined via the exact sequence of \cite[Equation (3.1)]{ColemanVoloch1992}, and $\langle \cdot, \cdot \rangle$ is the pairing described in Theorem 3.1 of \textit{loc.\ cit.}
The symbol $d\log T$ denotes the canonical generator of the cyclic module $\Omega^{1,\log}_{R^\times/\Zp}$ of logarithmic base differentials, $T$ being the tautological monoid coordinate of the log-structure $\mathbf N\to R$, $1\mapsto\varpi$, on the ring $R$ associated to its closed point; informally, $d\log T = d\varpi/\varpi$.
Under the natural map from ordinary to logarithmic base differentials one has \( d\varpi\mapsto \varpi\,d\log T \), and we obtain
\begin{equation}
 \left\langle
   \nu,\operatorname{Kod}(\omega)
 \right\rangle
 \in\varpi R\,d\varpi.
 \label{eq:raw-pairing-divisibility}
\end{equation}

Put
\begin{equation*}
 L=H^0(\mathcal X,\omega_{\mathcal X/R}),
 \qquad
 M=H^1(\mathcal X,\mathcal O_{\mathcal X}),
 \qquad
 D_R=\Omega^1_{R/\Z_p}.
\end{equation*}
Since \(\mathcal X/R\) is proper and semistable, it is Gorenstein (its fibres are smooth or nodal curves, hence local complete intersections), and relative Serre duality gives a perfect pairing
\begin{equation}
 L\otimes_R M\longrightarrow R.
 \label{eq:relative-Serre-pairing}
\end{equation}
The modules \(L\) and \(M\) are finite free over \(R\): indeed $\mathcal X$ is proper and flat over $R$ with geometrically reduced and connected fibres, so that $H^0(\mathcal X,\mathcal O_{\mathcal X})=R$; cohomology and base change then shows that $M$ is free, and the freeness of $L$ follows from \eqref{eq:relative-Serre-pairing}.
Consequently, after tensoring the second factor with \(D_R\), one has a commutative diagram
\begin{equation}
\begin{array}{ccc}
 L\otimes_R(M\otimes_R D_R)
 &\longrightarrow&D_R\\[3pt]
 \big\downarrow&&\big\downarrow\\[3pt]
 H^0(\mathcal X_\kappa,\omega_{\mathcal X_\kappa/\kappa})
 \otimes_\kappa
 \left(
 H^1(\mathcal X_\kappa,\mathcal O_{\mathcal X_\kappa})
 \otimes_\kappa D_R/\varpi D_R
 \right)
 &\longrightarrow&D_R/\varpi D_R,
\end{array}
\label{eq:Serre-base-change}
\end{equation}
in which the horizontal arrows are the relative and special-fibre Serre duality pairings, and a relative Kähler differential is regarded as a section of the dualizing sheaf through the natural map \( \Omega^1_{\mathcal X/R} \longrightarrow \omega_{\mathcal X/R} \simeq \Omega^1_{\mathcal X^\times/R^\times}. \)

We now reduce modulo $\varpi$.
The ordinary part of $H^1(\mathcal O)$ of the special fibre is concentrated, in the components of non-trivial Nebentypus, on the single Igusa component $I'$, so that $eH^1(\Xcal_\kappa, \Ocal_{\Xcal_\kappa})^{(b)} = eH^1(I', \Ocal_{I'})^{(b)}$ (see \cite[\S 3.4]{ohtaPadicEichlerShimuraIsomorphism1995}).
It then follows from \eqref{eq:Serre-base-change} that
\begin{equation}
 \left\langle\nu,\operatorname{Kod}(\omega)\right\rangle
 \bmod\varpi
 =
 \bigl(\bar\nu,K_\omega\bigr)_{\mathrm{SD}}\,
 \overline{d\varpi},
 \label{eq:reduction-of-Serre-pairing}
\end{equation}
where $(\cdot, \cdot)_{\rm SD}$ is the Serre duality pairing on $\Xcal_\kappa$.
Since \( D_R/\varpi D_R = \kappa\,\overline{d\varpi}, \) equation \eqref{eq:raw-pairing-divisibility} together with \eqref{eq:reduction-of-Serre-pairing} gives
\begin{equation}
 \bigl(\bar\nu,K_\omega\bigr)_{\mathrm{SD}}=0.
 \label{eq:Serre-pairing-vanishing}
\end{equation}

It remains to verify that the reductions $\bar\nu$ of the Coleman--Voloch test differentials span the Serre dual of the summand containing \(K_\omega\).
Relative Serre duality and the adjointness of $U_p$ and $U'_p$ give
\begin{equation}
 \left(
 eH^1(\mathcal X_\kappa,
      \mathcal O_{\mathcal X_\kappa})^{(b)}
 \right)^\vee
 \simeq
 \left(
 e'
 H^0(\mathcal X_\kappa,
     \omega_{\mathcal X_\kappa/\kappa})
 \right)^{(-b)},
 \label{eq:ordinary-Serre-dual}
\end{equation}
and by flat base change the classes \(\bar\nu\) occurring in \eqref{eq:Serre-pairing-vanishing} span the whole of the right-hand side of \eqref{eq:ordinary-Serre-dual}.
Since \(K_\omega\) belongs to the space dual to it, the non-degeneracy of Serre duality gives \(K_\omega=0\), which proves the proposition.
\end{proof}

To apply Proposition \ref{propVanishingKodairaSpencer}, we need to know that CM modular forms admit companion forms.

\begin{lem}
\label{lemCompanionFormCM} Let $\cfrk$ be a fractional ideal of $\Kcal$ prime to $p$ and let $\Nfrk$ be an integral ideal prime to $p$.
For any $i \neq 0$, the form
\[ F \coloneq \delta_D^{-i} \prescript{}{\cfrk}{\vartheta}_{\Nfrk\pfrk}\]
is a lifting, in the sense of Proposition \ref{propVanishingKodairaSpencer}, of a modular form over $R$ admitting a companion form.
\end{lem}
\begin{proof}
Set
\[ f \coloneq \sum_{\substack{\alpha \in \cfrk\\ \alpha \equiv 1 \mod \Nfrk} } \alpha^{i+1} q^{N(\cfrk^{-1}\alpha)}. \]
This is a CM modular form of weight $k_i = i+2$ whose reduction modulo $p$ coincides with the reduction modulo $p$ of $F$.
Writing $C = N_{\Kcal/\Q}(\cfrk)$, put
\[ g \coloneq C^{i+1} \sum_{\substack{\alpha \in \cfrk\\ \alpha \equiv 1 \mod \Nfrk }} \bar \alpha^{p -2 - i} q^{N(\cfrk^{-1}\alpha)}, \]
a CM modular form of weight $k_i' \coloneq p + 1 - k_i = p-1-i$.
It is immediate to check that
\[\bigl(q\tfrac{d}{dq}\bigr) f \equiv \bigl(q \tfrac{d}{dq}\bigr)^{k_i}g \mod p,\]
that is, the reduction of $g$ is a companion form of the reduction of $f$.
It remains to verify that $F$ satisfies the two conditions of Proposition \ref{propVanishingKodairaSpencer}.
For the Nebentypus condition: by definition of the idempotent $\delta_D^{-i}$ (Equation \eqref{EqnIdempotent}), the operator $\langle d\rangle_p$ acts on $F=\delta_D^{-i} \prescript{}{\cfrk}{\vartheta}_{\Nfrk\pfrk}$ as $t(d)^{i} = t(d)^{-(p-1-i)} = t(d)^{-k_i'}$, which is the required condition with $k'=k_i'$.
For the ordinarity condition: $U_p$ permutes the partial theta series $\prescript{}{\cfrk}{\vartheta}_{\Nfrk\pfrk}$ among themselves (cf.~Lemma~\ref{lemActionOfUp}), hence acts invertibly on their finite-rank span, so that Hida's projector $e$ acts on that span as the identity; in particular $eF=F$.
\end{proof}

\begin{rmq}
\label{rmqRangeOfI} For $i\in\{1,\dots,p-2\}$, the form $f$ of Lemma \ref{lemCompanionFormCM} has weight $k_i=i+2\in\{3,\dots,p\}$ and $b=k_i'=p-1-i\in\{1,\dots,p-2\}$, so the hypotheses of Proposition \ref{propVanishingKodairaSpencer} hold precisely for $i\neq0$; the exclusion of $i=0$ is imposed by \cite{ColemanVoloch1992}, whose method fails for $k=2$.
In the proof of Theorem \ref{thmStructureCMMain} below, the case $i=0$ is covered by an inertia-splitting argument, which fails precisely for $i=p-2$: the two arguments are complementary.
\end{rmq}

\begin{rmq}
As the work of Coleman--Voloch \cite{ColemanVoloch1992} and Gross \cite{Gross1990} shows, the existence of companion forms is intimately related to the splitting of the residual local Galois representation attached to the given eigenform.
For ordinary CM modular forms the splitting holds already in mixed characteristic, and the proof of Lemma \ref{lemCompanionFormCM} produces the companion form explicitly.
The splitting of the local Galois representation --- equivalently, the algebraic splitting of the Hodge filtration --- is essential to the proof of Theorem \ref{thmStructureCMMain} below.
A conjecture of Greenberg stipulates that this splitting \textit{characterizes} CM modular forms (cf.~\cite{GhateVatsal2004}); it should therefore be regarded as the geometric feature distinguishing the CM situation, and it is not surprising that it plays a fundamental role in the construction of the theta classes.
\end{rmq}

We now turn to the main theorem of this section.

\begin{thm}[Canonical lifts of the weight-two partial theta series]
\label{thmStructureCMMain} Let $\Nfrk$ be prime to $p$, put $N=\Delta_\Kcal N_{\Kcal/\Q}(\Nfrk)$, and let $\cfrk$ be a fractional ideal prime to $\Nfrk\pfrk$.
Write
\[
 f_\cfrk=\prescript{}{\cfrk}{\vartheta}_{\Nfrk\pfrk},\qquad
 \overleftarrow f_\cfrk=W_{N,1}f_\cfrk,\qquad
 W_{N,1}=w_{Np}U_p^{-1}.
\]
There is a unique class
\[
 c_\cfrk\in
 \bigl(\Hrm(Np)^{\ord'}[\CM]\bigr)^{I_p}
 \otimes_{\Zp}\breve{\Z}_p
 \quad\text{such that}\quad
 \Oh_1(c_\cfrk)=\overleftarrow f_\cfrk.
\]
Thus $f_\cfrk$ admits a canonical integral lift under $W_{N,1}^{-1}\circ\Oh_1$.
\end{thm}

\begin{proof}

We use the usual and dual ordinary realizations identified by $W_{N,1}$, with diamond projectors identified by
\[
W_{N,1}\delta_{D,\mathrm{usual}}^{-i}
=\delta_{D,\mathrm{dual}}^{-i}W_{N,1}.
\]
We suppress these subscripts below.
In particular, $\overleftarrow f_\cfrk$ is viewed as a differential in the dual ordinary de Rham $\Qp$-realization; see \cite[Remark~2.6.1 and \S7.4]{kingsRankinEisensteinClassesExplicit2017}.

First, $\Oh_1$ is injective on inertia-invariant CM cohomology.
After inverting $p$, CM cohomology splits into characters of infinity type $(1,0)$, ramified at $\pfrk$, and their unramified conjugates.
Compatibility with the de Rham comparison identifies the latter summand with CM forms.
Injectivity follows integrally by torsion-freeness.

For the component $i=0$, put $H_0=\delta_D^0\Hrm(Np)^{\ord'}$ and choose $\sigma_0\in I_p$ such that $\varepsilon_{\cyc}(\sigma_0)-1\in\Zp^\times$.
The projector
\[
 e_+=\frac{\sigma_0-1}{\varepsilon_{\cyc}(\sigma_0)-1}
\]
has image $F^+H_0$.
Its complement is a Hecke-equivariant section of the unramified quotient.
On the CM part the Galois action is abelian, so any vector in this complement is fixed by all of $I_p$: for $\sigma\in I_p$, its difference under $\sigma$ lies in $F^+H_0$ and is fixed by $\sigma_0$, hence is zero.
The finite-level Ohta comparison therefore lifts the $i=0$ component.

For $i\ne0$, fix $f_\cfrk$ and put $\theta=\overleftarrow f_\cfrk$.

Let $J$ be the Jacobian of $X_1(Np)_{/\Qp}$ and let $A$ be its nontrivial tame-diamond factor, defined by $1-\delta_D^0$ up to prime-to-$p$ isogeny.
Thus $J\sim J^0\times A$ by a prime-to-$p$ isogeny, and the projectors $\delta_D^{-i}$ act on the $p$-adic cohomology and differentials of $A$.

By choosing the $\Qp$-rational point given by the zero cusp of $X_1(Np)$, we fix an embedding $X_1(Np)\hookrightarrow J$, and with it an isomorphism $\Hrm^1_\et(X_1(Np), \Zp(1)) = \Hrm^1_\et(J, \Zp(1))$.

The image in $J$ of the Jacobian of $X(\Gamma_1(N) \cap \Gamma_0(p))$ is contained in $J^0$; it then follows from \cite[Th\'eor\`eme 3.2]{deligneSchemasModulesCourbes1973} that $A$ has good reduction over $R = \Zp[\zeta_p]$.
Let $\mathcal{A}$ be the N\'eron model of $A$ over $R$, an abelian scheme, and let $\mathcal{A}_{/\Ocal_{\Cp}}$ be its base change to $\Ocal_{\Cp}$ via $\iota_p$, a smooth proper scheme over $\Ocal_{\Cp}$.
Let $\mathfrak{A}$ be the formal completion of $\mathcal{A}$ along its special fibre.
There is a nearby-cycles projection of sites $\nu : (A_{/\Cp})_{\proet} \to (\mathfrak{A}_{/\Ocal_{\Cp}})_{\et}$, and the pro\'etale site $(A_{/\Cp})_{\proet}$ carries Scholze's completed integral structure sheaf $\widehat{\Ocal}_{A}^+$.
The natural map $\Zp \to \widehat{\Ocal}_{A}^+$ induces an almost isomorphism

\[
 \Hrm^n_{\et}(A_{/\Cp},\Zp)\otimes_{\Zp}\Ocal_{\Cp}
 =\Hrm^n_{\proet}(A_{/\Cp},\hat{\Z}_p)\otimes_{\Zp}\Ocal_{\Cp}
 \simeq^a\Hrm^n_{\proet}(A_{/\Cp},\widehat{\Ocal}_A^+).
\]

by Faltings' primitive comparison theorem \cite[Theorem~6.2.1]{diao-lan-liu-zhu:log-adic:2023}, with trivial logarithmic structure.

In what follows we freely use standard properties of the completed cotangent complex.
Its functoriality affords a canonical map
\[ \widehat{\Lbb}_{\Ocal_{\mathfrak{A}}/\Zp} \to R\nu_* \widehat{\Lbb}_{\widehat{\Ocal}_{A}^+/\Zp}.\]
On the one hand, $\widehat{\Lbb}_{\widehat{\Ocal}_{A}^+/\Zp} = \widehat{\Ocal}_{A}^+ \{1\}[1]$, where $\{1\}$ denotes a Breuil--Kisin twist (see for example \cite[\S 8.2]{bhattIntegralAdicHodge2018}).
On the other hand, there is an exact triangle
\[ \widehat{\Lbb}_{R/ \Zp} \otimes^L_{R} \mathcal{\Ocal_{\mathfrak{A}}} \to \widehat{\Lbb}_{\Ocal_{\mathfrak{A}}/\Zp} \to \widehat{\Lbb}_{\Ocal_{\mathfrak{A}}/R},\]
and since $\mathfrak{A}$ is smooth over $R$ we have $\widehat{\Lbb}_{\Ocal_{\mathfrak{A}}/R} = \Omega^1_{\mathcal A/R}[0]$ and $\widehat{\Lbb}_{R/ \Zp} = \Omega^1_{R/\Zp}[0] \simeq R/\varpi^{p-2}R[0]$, whence $\widehat{\Lbb}_{\Ocal_{\mathfrak{A}}/\Zp}$ is concentrated in degree zero and thus $\widehat{\Lbb}_{\Ocal_{\mathfrak{A}}/\Zp} \simeq \Omega^1_{\mathcal{A}/\Zp}[0]$.
We therefore obtain a canonical map
\[ \Omega^1_{\mathcal A /\Zp}[0] \to R\nu_* \widehat{\Ocal}_A^+\{1\}[1].\]
Taking derived global sections, and writing $\Ocal_{\Cp}\{1\} = \varpi^{-1}\Ocal_{\Cp}(1)$ via $d\log$ (see for example \cite[Theorem 3.3]{zavyalov2024modppoincaredualitypadic}), we obtain a canonical map
\[ \Hrm^0( \mathcal{A}, \Omega^1_{\mathcal{A}/\Zp})_{/\tors}\otimes_R \Ocal_{\Cp} \to \varpi^{-1}\Hrm^1_{\proet}(A_{/\Cp}, \widehat{\Ocal}_{A}^+(1)),\]
where $(-)_{/\tors}$ denotes the quotient by the maximal torsion submodule.
Inverting the almost isomorphism of Faltings' primitive comparison theorem, we obtain a canonical map
\[\Falt_{\Ocal_{\Cp}}: \Hrm^0( \mathcal{A}, \Omega^1_{\mathcal{A}/\Zp})_{/\tors}\otimes_{R} \mfrk_{\Cp} \to  \Hrm^1_{\et}(A_{/\Cp}, \Zp(1)) \otimes_{\Zp} \varpi^{-1} \Ocal_{\Cp}. \]
By compatibility with the BMS map $\Phi^1_{\mathfrak{A}}$ described in \cite[\S 3.2]{zavyalov2024modppoincaredualitypadic}, and hence with Scholze's Hodge--Tate comparison \cite[Proposition 3.23, Lemma 3.24]{scholzePerfectoidSpacesSurvey2013}, there is a commutative diagram
\begin{equation} \label{eqnFaltIntegralPropertiesDiagram}\begin{tikzcd}
    \Hrm^0( \mathcal A, \Omega^1_{\mathcal{A}/\Zp})_{/\tors}\otimes_{R} \mfrk_{\Cp} \arrow[r, " \Falt_{\Ocal_{\Cp}}"] \arrow[d, hook ] & \Hrm^1_{\et}(A_{/\Cp}, \Zp(1)) \otimes_{\Zp} \varpi^{-1} \Ocal_{\Cp} \arrow[d, hook] \\
    \Hrm^0(A, \Omega^1_{A/\Qp})\otimes_{\Qp} \Cp \arrow[r, "\Falt"]& \Hrm^1_{\et}(A_{/\Cp}, \Qp(1))\otimes_{\Qp} \Cp,
    \end{tikzcd} \end{equation}
in which the vertical arrows are the natural inclusions and $\Falt$ is the map induced by Faltings' extension (see \cite[Corollary~2.4.5]{Diao2023}, with trivial logarithmic structure).

By \cite[Proposition 3.4.7]{ohtaPadicEichlerShimuraIsomorphism1995}, the element $\delta_D^{-i}f_\cfrk$ in the usual ordinary realization defines a section of
\[\Hrm^0( \mathcal{A}, \Omega^1_{\mathcal{A}/R})\]
for $i \neq 0$: indeed, for $i \neq0$ there are canonical isomorphisms $eH^0(\mathcal A, \Omega^1_{\mathcal A/R})^{(i)} \simeq eH^0(\Xcal , \Omega^1_{\Xcal/R})^{(i)}$ and $eH^1(\mathcal A, \Ocal_{\mathcal A/R})^{(i)} \simeq eH^1(\Xcal , \Ocal_{\Xcal})^{(i)}$.
These isomorphisms are induced by the embedding $\Xcal\hookrightarrow\mathcal J$ fixed above, and they intertwine the connecting homomorphisms attached, on either side, to the short exact sequence $0\to\Ocal\otimes_R\Omega^1_{R/\Zp}\to\Omega^1_{-/\Zp}\to\Omega^1_{-/R}\to0$, by functoriality of that sequence; in particular, Proposition \ref{propVanishingKodairaSpencer} applies verbatim to sections of $\Omega^1_{\mathcal A/R}$.

Apply Lemma~\ref{lemCompanionFormCM} and Proposition~\ref{propVanishingKodairaSpencer} to $\delta_D^{-i}f_\cfrk$.
Over $\breve R=\breve{\Z}_p[\zeta_p]$, the Atkin--Lehner map and $U_p^{-1}$ on the ordinary lattice are integral.
We then have
\[
 \operatorname{Kod}(\delta_D^{-i}\theta)\in\varpi
 \Hrm^1(\mathcal A,\Ocal_{\mathcal A}\otimes_R
 \Omega^1_{R/\Zp})\qquad(i\ne0).
\]
Faithful flatness of $R\to\breve R$ permits us to use the same notation over $R$.

Since $\Omega^1_{R/\Zp}$ is killed by $\varpi^{p-2}$, this yields $\operatorname{Kod}(\varpi^{p-3}\delta_D^{-i}\theta)=0$, and the vanishing of the connecting homomorphism means precisely that $\varpi^{p-3}\delta_D^{-i}\theta$ lifts to a section over the absolute base:
\[ \varpi^{p-3} \delta_D^{-i} \theta \in \Hrm^0( \mathcal{A}, \Omega^1_{\mathcal{A}/\Zp})_{/\tors} \subseteq \Hrm^0( \mathcal{A}, \Omega^1_{\mathcal{A}/R})\]
for the partial theta series $\theta=\overleftarrow f_\cfrk$.

Define
\[c_\theta^i \defeq  \Falt(\delta_D^{-i}\theta) \in \Hrm(Np) \otimes_{\Zp} \Cp.\]
By the commutative diagram \eqref{eqnFaltIntegralPropertiesDiagram}, we have
\[ c_\theta^i \in \Hrm(Np) \otimes_{\Zp} a \Ocal_{\Cp},\]
where $a \in \Cp$ is any element with valuation $ -1 < v_p(a) < -1 + 1/(p-1)$: indeed, writing $\delta_D^{-i}\theta = \varpi^{-(p-3)}\cdot(\varpi^{p-3}\delta_D^{-i}\theta)$ and applying $\Falt_{\Ocal_{\Cp}}$ to $m\cdot(\varpi^{p-3}\delta_D^{-i}\theta)$ for $m\in\mfrk_{\Cp}$, the diagram gives $v_p(c_\theta^i)\geq -\tfrac{p-2}{p-1}-\varepsilon = -1+\tfrac1{p-1} -\varepsilon$ for every $\varepsilon>0$.

We claim that $(\Oh_1 \otimes \Cp)(c_\theta^i) = \delta_D^{-i}\theta$.
Indeed, after inverting $p$ we have seen that $\Falt_{\Ocal_\Cp} = \Falt$ is the map obtained from Faltings' extension; it is therefore compatible with Scholze's de Rham comparison \cite[Theorem 3.5]{scholzePerfectoidSpacesSurvey2013}, which is in turn compatible with the Faltings--Tsuji de Rham comparison theorem.
Since the same holds for Ohta's map by \cite[Theorem 9.5.2]{kingsRankinEisensteinClassesExplicit2017}, we deduce that the composition $(\Oh_{1}\otimes \Cp)\circ\Falt$ is the identity on $S_2^{\ord'}(Np)[\CM]\otimes\Cp$.
To prove the claim, it therefore remains to clear the possible denominator $a$ in $c_\theta^i \in \Hrm(Np)\otimes_{\Zp} a\Ocal_{\Cp}$ and to show that $c_\theta^i$ lies in the inertia-invariant part of the cohomology, integrally.

Put for simplicity $H \coloneq \Hrm(Np)^{\ord'}[\CM]$, and write $c_\theta = c_\theta^i$, dropping the superscript.
By functoriality of cotangent complexes and of N\'eron models, the map $\Falt_{\Ocal_{\Cp}}$ is Hecke-equivariant, so that $c_\theta \in H \otimes_{\Zp} a \Ocal_{\Cp}$.
After inverting $p$, we may decompose $G_{\Qp}$-equivariantly
$$H \otimes \Qp = (H^- \otimes \Qp) \oplus (H^+ \otimes \Qp),$$
where $H^- \coloneq H^{I_p}$ --- which is saturated in $H$, as $H$ is free over $\Zp$ --- and $H^+\otimes \Qp$ is any $G_{\Qp}$-stable complement of $H^- \otimes \Qp$.
Write $c_\theta = c^- + c^+$ with $c^{\pm} \in H^{\pm} \otimes_{\Zp}\Cp$; we show that $c^+ = 0$.
By the $G_{\Qp}$-equivariance of $\Falt$ we have $\sigma(c_\theta) = c_{\theta}$ for all $\sigma \in G_{\Qp}$; since $H^{\pm}\otimes \Qp$ is $G_{\Qp}$-stable and in direct sum with $H^{\mp}\otimes \Qp$, it follows that $\sigma(c^{\pm}) = c^{\pm}$.
Therefore $c^+ \in (H^+ \otimes_{\Zp}\Cp)^{G_{\Qp}} = 0$, because $H^{+}$ has Hodge--Tate weight 1 and $H^0(G_{\Qp},\Cp(j))=0$ for $j\neq0$ by a theorem of Tate \cite[\S3.3]{Tate67}.
It follows that $c_\theta = c^- \in (H^- \otimes \Cp)^{G_{\Qp}}$, and since $H^-$ is $I_p$-fixed by definition, that $c_\theta \in H^- \otimes_{\Zp}\breve{\Q}_p$.
Combining this with $c_\theta \in H\otimes_{\Zp} a \Ocal_{\Cp}$, we obtain $c_{\theta}\in (H^- \otimes \breve{\Q}_p) \cap (H^{-}\otimes a \Ocal_{\Cp})$; since $H^-$ is saturated in $H$ and $-1<v_p(a)<0$, the intersection equals $H^-\otimes\breve{\Z}_p$, so each $c_\theta^i$ is integral.
Summing these lifts with the $i=0$ lift gives $c_\cfrk$.

\end{proof}

\begin{rmq}[Independent interest of the finite-level construction]
The proof of Theorem~\ref{thmStructureCMMain} uses integral $p$-adic Hodge theory and companion forms, without using the geometry of the eigencurve.
It is therefore of independent interest for settings in which the required eigencurve geometry is not available.
The family argument below uses the canonical-family theorem of Burungale--Skinner--Tian--Wan; their proof relies crucially on the local geometry of the eigencurve at weight one, as in \cite[\S4.2.7 and Theorem~5.19]{bstw}.
We keep the two arguments separate.
The canonical lifts obtained by the two constructions agree at level $Np$ by uniqueness.
\end{rmq}

\subsubsection{Integral lifts of the CM theta families}
\label{subsubCMThetaLifting} Let $p$ be an odd prime split in the imaginary quadratic field $\Kcal$, and write $p=\pfrk\pfrkbar$.
For an integral ideal $\Nfrk$ prime to $p$, put $N=\Delta_{\Kcal}N_{\Kcal/\mathbf Q}(\Nfrk)$ and
\[
\breve{\Lambda}_D^0=\Lambda_D^0\widehat\otimes_{\Zp}\breve{\Z}_p,
\qquad
\breve{\Lambda}_{\Nfrk\pfrk^\infty}=\Lambda_{\Nfrk\pfrk^\infty}\widehat\otimes_{\Zp}\breve{\Z}_p.
\]
Throughout, $\Tbb_N$ denotes the commutative ordinary cuspidal Hecke algebra over $\breve{\Z}_p$ generated by $T_\ell$ for $\ell\nmid Np$, by $U_p$, and by the diamond operators.
On inverse limits under trace maps of Hecke modules, we use the corresponding operators identified through $W_N$; in particular the operator corresponding to $U_p$ is $U_p'$.
Here $W_N$ is the isomorphism of Equation~\eqref{eqnIsomorphismOfLambdaMod}.

\paragraph{The theorem and the nonexceptional components}

\begin{thm}
\label{thmCMThetaLifting} Ohta's map restricts to an injection
\[
\Oh_{\CM}:{}
\bigl(\overset{\leftarrow}{\Hrm}(N)^{\ord}[\CM]\bigr)^{I_p}
\widehat\otimes_{\Zp}\breve{\Z}_p \lhook\joinrel\longrightarrow
\overset{\leftarrow}{S}_{\Lambda_D}(N)^{\ord'}[\CM]
\widehat\otimes_{\Zp}\breve{\Z}_p.
\]
Its restriction to the component $\delta_D^{-i}$ is an isomorphism for $i\ne p-2$.
For every $\Nfrk$ prime to $p$, there is a unique element
\[
\breve b_{\Nfrk\pfrk^\infty}\in
\bigl(\overset{\leftarrow}{\Hrm}(N)^{\ord}[\CM]\bigr)^{I_p}
\widehat\otimes_{\Lambda_D^0}\breve{\Lambda}_{\Nfrk\pfrk^\infty}
\]
whose image is $\overleftarrow\Theta_{\Nfrk\pfrk^\infty}$ under the $\breve{\Lambda}_{\Nfrk\pfrk^\infty}$-linearization of $\Oh_{\CM}$.
\end{thm}

For $i\in\{0,\ldots,p-2\}$, denote the weight component by a superscript $(i)$:
\[
\begin{aligned}
\breve{\Lambda}^{(i)}&=\delta_D^{-i}
   \bigl(\Lambda_D\widehat\otimes_{\Zp}\breve{\Z}_p\bigr)
   \simeq\breve{\Lambda}_D^0,\\
H_N^{(i)}&=\delta_D^{-i}
   \bigl(\overset{\leftarrow}{\Hrm}(N)^{\ord}\widehat\otimes_{\Zp}\breve{\Z}_p\bigr),\\
S_N^{(i)}&=\delta_D^{-i}
   \bigl(\overset{\leftarrow}{S}_{\Lambda_D}(N)^{\ord'}
   \widehat\otimes_{\Zp}\breve{\Z}_p\bigr).
\end{aligned}
\]
Write $P_N^{(i)}=F^+H_N^{(i)}$.
Ohta's comparison in Theorem~\ref{thmOhta} gives an exact sequence of finite free $\breve{\Lambda}^{(i)}$-modules
\begin{equation}\label{eq:filtration}
0\longrightarrow P_N^{(i)}\longrightarrow H_N^{(i)}
\xrightarrow{q_N^{(i)}}S_N^{(i)}\longrightarrow0.
\end{equation}
On $P_N^{(i)}$, inertia acts through the scalar character $\chi_{\mathrm{sub}}^{(i)}=(\varepsilon_{\cyc}\Psi_D)^{(i)}$; on $S_N^{(i)}$ it acts trivially.

\begin{proof}[Injectivity and proof on the nonexceptional components]
The action of $G_\Kcal$ on $H_N^{(i)}[\CM]$ is abelian.
Indeed, at classical arithmetic points of weight at least two its image in specialized cohomology is a sum of CM characters, including oldform multiplicities.
Commutators vanish at this Zariski-dense set of points, and hence vanish on $H_N^{(i)}[\CM]$.

The character $\chi_{\mathrm{sub}}^{(i)}$ is nontrivial on every component.
Since $P_N^{(i)}$ is torsion-free, $(P_N^{(i)})^{I_p}=0$; this proves injectivity of $\Oh_{\CM}$.
Now suppose $i\ne p-2$.
Choose $\sigma_i\in I_p$ such that $\chi_{\mathrm{sub}}^{(i)}(\sigma_i)-1$ is a unit.
The Hecke-equivariant idempotent
\[
\mathcal P_+^{(i)}=
\frac{\sigma_i-1}{\chi_{\mathrm{sub}}^{(i)}(\sigma_i)-1}
\]
has image $P_N^{(i)}$.
Then it is immediate to show that $q_N$ induces an isomorphism on $(1-\Pcal_+^{(i)}) H_N^{(i)}[\CM]$.
Since the Galois action on the CM component is abelian, one also obtains that
\[
\bigl(H_N^{(i)}[\CM]\bigr)^{I_p}
\xrightarrow{\sim}S_N^{(i)}[\CM]\qquad(i\ne p-2).
\]
\end{proof}

\paragraph{Notation for the exceptional component}

Until the proof of Theorem~\ref{thmCMThetaLifting} is completed, we work only on the component $(p-2)$.
Set
\[
\begin{gathered}
\breve{\Lambda}=\breve{\Lambda}^{(p-2)}\simeq\breve{\Z}_p\llbracket T\rrbracket,
\qquad H_N=H_N^{(p-2)},\quad
P_N=P_N^{(p-2)},\quad S_N=S_N^{(p-2)},\\
q_N=q_N^{(p-2)},\qquad
A_N=H_N[\CM]^{I_p},\qquad B_N=S_N[\CM].
\end{gathered}
\]
We likewise use $\Tbb_N$ for its $(p-2)$-component and put $\chi_{\mathrm{sub}}=\chi_{\mathrm{sub}}^{(p-2)}$.
We need to understand the map
\[q_N:A_N\to B_N.\]

By Proposition~\ref{lemFreenessCriterion} and Corollary~\ref{corKernelIsFree}, whose proofs also apply over the two-dimensional regular local ring $\breve\Lambda$, the modules $H_N[\CM]$, $A_N$ and $B_N$ are saturated and finite free.

The abelianness proved above makes $A_N$ a $G_\Kcal$-stable module.
At generic arithmetic points, the unramified character at $\pfrk$ attached to a theta character $\Psi$ is $\Psi^c$, including on its oldform multiplicity spaces.
These identities are preserved by base change.
The linear conditions defining the CM part and inertia invariants are generated by finitely many endomorphisms, since the endomorphism module of $H_N$ is noetherian.
They therefore commute with flat base change.

The corresponding component of $\breve{\Lambda}_{\Nfrk\pfrk^\infty}$ is finite free over $\breve{\Lambda}$.
The $q$-expansion construction of the theta family gives an element of $B_N$ after this base extension, normalized by $a_1(W_N^{-1}\overleftarrow\Theta_{\Nfrk\pfrk^\infty})=1$.

The idea of the proof is to reduce to the case treated in \cite{bstw}.
The first key remark is to observe that the obstruction for surjectivity lies in characteristic $0$ (see Proposition \ref{prop:obstruction}).

\paragraph{The obstruction at the weight-one prime}

Fix the tame level $N$ and suppress its subscript in this subsubsection.
Let $u$ be a topological generator of $1+p\Zp$ and choose the coordinate $T=[u]-1$ on $\breve{\Lambda}$.
Inertia acts on $P$ through the character
\[
\chi_{\mathrm{sub}}=\varepsilon_{\cyc}\Psi_D.
\]
Choose $\sigma_0\in I_p$ with $\varepsilon_{\cyc}(\sigma_0)=u$, and put
\begin{equation}\label{eq:weight-one-prime}
\pi=\chi_{\mathrm{sub}}(\sigma_0)-1=u(1+T)-1.
\end{equation}
The finite-order part of $\chi_{\mathrm{sub}}$ is trivial on this component.
The ideal $(\pi)$ is the prime of $\Lambda$ controlling weight-one specializations, and $\breve{\Lambda}/(\pi)\simeq\breve{\Z}_p$.

\begin{prop}
\label{prop:obstruction} The map $q:A\to B$ is injective and satisfies
\[
\pi B\subseteq q(A)\subseteq B.
\]
Its cokernel is finite free over $\breve{\Lambda}/(\pi)$.
\end{prop}
\begin{proof}
If $z\in A\cap P$, then $\pi z=(\sigma_0-1)z=0$, so $z=0$.
For $b\in B$, choose $h\in H$ with $q(h)=b$ and set
\[
E=\chi_{\mathrm{sub}}(\sigma_0)-\sigma_0.
\]
This operator kills $P$, commutes with Hecke operators and satisfies $qE=\pi q$.
For every prime $\ell\nmid Np$ inert in $\Kcal$,
\[
q(T_\ell h)=T_\ell b=0,
\qquad T_\ell h\in P,
\qquad T_\ell(Eh)=E(T_\ell h)=0.
\]
Consequently $Eh\in H[\CM]$.

Since inertia acts trivially on $S$, $(\sigma_0-1)H\subseteq P$.
It follows that $(\sigma_0-1)Eh=0$.
For $\tau\in I_p$, the vector $(\tau-1)Eh$ lies in $P$ and is fixed by $\sigma_0$, because the $G_\Kcal$-action on $H[\CM]$ is abelian.
As multiplication by $\pi$ is injective on $P$, this vector is zero.
Thus $Eh\in A$ and $q(Eh)=\pi b$.

By Proposition~\ref{lemFreenessCriterion}, $A$ and $B$ are free, and the inclusions just proved show that they have the same rank.
If the cokernel is nonzero, the depth lemma applied to $0\to A\to B\to\operatorname{coker}q\to0$ implies that the cokernel has depth at least one over $\breve{\Lambda}$.
It is killed by $\pi$, so is torsion-free, hence free, over the discrete valuation ring $\breve{\Lambda}/(\pi)=\breve{\Z}_p$.
\end{proof}

\begin{cor}
\label{cor:descent} Put $Q:=B/q(A)$.
If $\breve{\Lambda}'$ is a finite free $\breve{\Lambda}$-algebra, an element $b\in B\otimes_{\breve{\Lambda}}\breve{\Lambda}'$ has a lift in $A\otimes_{\breve{\Lambda}}\breve{\Lambda}'$ if and only if its image in
\[
(Q\otimes_{\breve{\Lambda}}\breve{\Lambda}')[1/p]
\]
is zero.
The lift, when it exists, is unique.
\end{cor}
\begin{proof}
Flat base change preserves the exact sequence defining $Q$.
Since $Q$ is free over $\breve{\Lambda}/(\pi)$, its base change is free over $\breve{\Lambda}'/(\pi)$, which is finite free over $\breve{\Z}_p$.
Thus the base-changed cokernel has no $p$-torsion.
\end{proof}

\begin{lem}[Localization at weight one]
\label{lem:localization} Let $\mathcal R$ be the exceptional component of the theta algebra $\breve{\Lambda}_{\Nfrk\pfrk^\infty}$.
Set
\[
D=\breve{\Lambda}_{(\pi)},\qquad \widehat D=\breve{\Q}_p\llbracket\pi\rrbracket.
\]
Then $D$ is a discrete valuation ring with residue field $\breve{\Q}_p$, and $\mathcal R\otimes_{\breve{\Lambda}}D$ is finite \'etale over $D$.
In particular,
\begin{equation}\label{eq:completed-factors}
\mathcal R\otimes_{\breve{\Lambda}}\widehat D
\simeq\prod_j R_j,\qquad R_j\simeq k_j\llbracket\pi\rrbracket,
\end{equation}
where each $k_j/\breve{\Q}_p$ is finite.
An element of $B\otimes_{\breve{\Lambda}}\mathcal R$ lifts integrally if and only if it lifts after base change to every $R_j$.
The residual character $\psi_j:G_\Kcal\to k_j^\times$ associated with $R_j/(\pi)$ has finite order and conductor dividing $\Nfrk$.
\end{lem}
\begin{proof}
Let $G_{\Nfrk}=\Gal(\Kcal[\Nfrk\pfrk^\infty]/\Kcal)$, and let $g_u\in G_{\Nfrk}$ be the image of $u$ under the transfer defining $\operatorname{Neb}_{\Nfrk}$.
This map sends
\[
[u]\longmapsto u^{-1}[g_u],\qquad
\pi\longmapsto[g_u]-1.
\]
The subgroup generated by $g_u$ is open and isomorphic to $\Zp$.
Choosing coset representatives exhibits the completed group algebra as finite free over weight space; applying the exceptional idempotent preserves this property.
After quotienting by $\pi$ and inverting $p$, we obtain a direct factor of the group algebra of the finite abelian group $G_{\Nfrk}/\overline{\langle g_u\rangle}$ over $\breve{\Q}_p$.
It is therefore finite \'etale.

This also implies \'etaleness before completion at $(\pi)$.
The module of relative differentials of $\mathcal R\otimes D$ has zero reduction modulo $\pi$ and hence is zero by Nakayama's lemma.
A finite \'etale algebra over $\widehat D$ is a product of the unramified extensions $k_j\llbracket\pi\rrbracket$, proving \eqref{eq:completed-factors}.

The rational obstruction in Corollary~\ref{cor:descent} is killed by $\pi$.
We can then localize at $(\pi)$.
Completion is faithfully flat over $D$, so we can also complete.
Its vanishing is therefore detected by the factors in \eqref{eq:completed-factors}.
Finally, the residual characters factor through a finite ray class quotient.
The relation $\pi=0$ kills their pro-$p$ inertia at $\pfrk$; the exceptional diamond component kills the remaining tame inertia.
They are already unramified at $\pfrkbar$, so their conductors divide $\Nfrk$.
\end{proof}

\paragraph{The theta families at a weight-one point}

Fix a factor $R=k\llbracket\pi\rrbracket$ as in Lemma~\ref{lem:localization}, allowing a finite extension of $k$ when needed.
Write $H_{N,R}=H_N\otimes_{\breve{\Lambda}}R$, and similarly for $P_N,S_N,A_N,B_N$.
We always use $\pi$ as the uniformizer of $R$.

Let $\boldsymbol\chi:G_\Kcal\to R^\times$ be the universal character of the $\Zp$-extension of $\Kcal$ unramified outside $\pfrk$ base changed to $R$.
Thus
\begin{equation}\label{eq:canonical-character}
\boldsymbol\chi\bmod\pi=1,\qquad
\boldsymbol\chi|_{I_p}=\chi_{\mathrm{sub}},
\qquad \boldsymbol\chi^c|_{I_p}=1.
\end{equation}
If $\psi$ is the residual finite-order character of a branch, the character of the family passing through it is
\[
\boldsymbol\chi_\psi=\psi\boldsymbol\chi.
\]
For a tame ideal $\mathfrak M$ divisible by the conductor of $\psi$, define
\begin{equation}\label{eq:local-theta}
f_{\psi,\mathfrak M}(q)=
\sum_{\substack{0\ne\afrk\subseteq\Ocal_\Kcal\\
                 (\afrk,\mathfrak M\pfrk)=1}}
\boldsymbol\chi_\psi(\sigma_\afrk)q^{N_{\Kcal/\mathbf Q}(\afrk)},
\qquad b_{\psi,\mathfrak M}=W_{N_{\mathfrak M}}f_{\psi,\mathfrak M},
\end{equation}
where $N_{\mathfrak M}=\Delta_\Kcal N_{\Kcal/\mathbf Q}(\mathfrak M)$.
We have $a_1(f_{\psi,\mathfrak M})=1$.

The Hecke eigensystems of these forms are described by the equations, for $\ell\nmid N_{\mathfrak M}p$,
\begin{equation}\label{eq:theta-eigenvalues}
\begin{aligned}
T_\ell f_{\psi,\mathfrak M}
&=\begin{cases}
\bigl(\boldsymbol\chi_\psi(\mathfrak l)+\boldsymbol\chi_\psi(\bar{\mathfrak l})\bigr)
 f_{\psi,\mathfrak M},&\ell=\mathfrak l\bar{\mathfrak l},\\
0,&\ell\text{ inert},
\end{cases}\\
U_p f_{\psi,\mathfrak M}&=\boldsymbol\chi_\psi(\pfrkbar)f_{\psi,\mathfrak M},\\
\langle d\rangle f_{\psi,\mathfrak M}
&=d^{-1}\varepsilon_{\Kcal/\mathbf Q}(d)
  \boldsymbol\chi_\psi((d))f_{\psi,\mathfrak M}\quad((d,N_{\mathfrak M}p)=1).
\end{aligned}
\end{equation}
Here $\boldsymbol\chi_\psi(\mathfrak a)$ abbreviates $\boldsymbol\chi_\psi(\sigma_\mathfrak a)$.
These formulas also specify the eigensystem on $b_{\psi,\mathfrak M}$ after twist by $W_{N_{\mathfrak M}}$.

Reduction modulo $\pi$ replaces $\boldsymbol\chi_\psi$ by $\psi$ in these formulas.
Denote the resulting weight-one eigensystem by
\[
\phi_{\psi,\mathfrak M}^{(1)}:
\Tbb_{N_{\mathfrak M}}\otimes_{\breve{\Lambda}}R\longrightarrow k,
\qquad \mathfrak m_{\psi,\mathfrak M}=\ker\phi_{\psi,\mathfrak M}^{(1)}.
\]
For $\mathfrak M=\Nfrk$ write simply $\mathfrak m_\psi$.

\begin{lem}[Distinct ordinary roots]
\label{lem:regular} If $\psi(\pfrk)\ne\psi(\pfrkbar)$, the map
\[
q_N:(A_{N,R})_{\mathfrak m_\psi}
\longrightarrow(B_{N,R})_{\mathfrak m_\psi}
\]
is surjective.
In particular $b_{\psi,\Nfrk}$ has a lift in $A_{N,R}$.
\end{lem}
\begin{proof}
Base change to $R$ and localize at $\mathfrak m_\psi$.
Choose an arithmetic Frobenius lift $\varphi\in G_{\Kcal_\pfrk}$ with $\varepsilon_{\cyc}(\varphi)=1$.
The ordinary local-character description in Ohta's theorem gives the following actions on $S$ and $P$, respectively; see \cite[Theorem~7.2.3(iii)--(iv)]{kingsRankinEisensteinClassesExplicit2017} and, for $p=3$, the discussion following \cite[Theorem~4.1]{bstw}:
\[
\alpha=U_p',\qquad
\beta=\langle p\rangle_N\alpha^{-1}.
\]
Here $\langle p\rangle_N$ is the tame diamond operator, with trivial $p$-primary component.
Both operators belong to $\Tbb_N$; no freeness of $P$ over this Hecke algebra is needed.
Their actions modulo $\mathfrak m_\psi$ are given respectively by $\psi(\pfrkbar)$ and $\psi(\pfrk)$, so $\alpha-\beta$ is a unit.
The operator
\[
\mathcal P_-=(\varphi-\beta)/(\alpha-\beta)
\]
is therefore well-defined, annihilates $P$, and induces the identity on $S$.
It is a Hecke-equivariant idempotent, so $q$ identifies its image with $S$ and identifies the CM part of its image with $B$.

If $z\in\im\mathcal P_-\cap H[\CM]$, then $(\varphi-\alpha)z=0$.
For $\tau\in I_p$, the vector $(\tau-1)z$ lies in $P$ and is killed by $\varphi-\alpha$, since the Galois action is abelian on $H[\CM]$.
This operator is invertible on $P$, so $\tau z=z$.

Since $\Tbb_N\otimes_{\breve{\Lambda}}R$ is finite over the complete local ring $R$, its $\mathfrak m_\psi$-localization is a direct factor.
Write $e_\psi$ for the corresponding idempotent.
The eigenvalue map of $b_{\psi,\Nfrk}$ reduces to $\phi_{\psi,\Nfrk}^{(1)}$, so it sends $e_\psi$ to $1$.
Hence
\[
e_\psi b_{\psi,\Nfrk}=b_{\psi,\Nfrk},\qquad
b_{\psi,\Nfrk}\in e_\psi B_{N,R}=(B_{N,R})_{\mathfrak m_\psi}.
\]
The lift just constructed lies in $e_\psi A_{N,R}\subseteq A_{N,R}$, proving the last assertion.
\end{proof}

\begin{lem}[Two distinct CM characters]
\label{lem:two-theta} Suppose $\psi\ne\psi^c$ and $\psi(\pfrk)=\psi(\pfrkbar)$.
Then $b_{\psi,\Nfrk}$ has a lift in $A_{N,R}$.
\end{lem}
\begin{proof}
Set
\[
b_1=b_{\psi,\Nfrk},\qquad
b_2=b_{\psi^c,\overline\Nfrk}.
\]
Both have tame level $N$; their family characters are $\boldsymbol\chi_\psi=\psi\boldsymbol\chi$ and $\boldsymbol\chi_{\psi^c}=\psi^c\boldsymbol\chi$, and their eigensystems are given by \eqref{eq:theta-eigenvalues}.

Let
\[
g_{\psi,\Nfrk}(q)=
\sum_{\substack{0\ne\afrk\subseteq\Ocal_\Kcal\\(\afrk,\Nfrk)=1}}
\psi(\afrk)q^{N_{\Kcal/\mathbf Q}(\afrk)},
\qquad V_pf(q)=f(q^p).
\]
Since conjugating ideals is a bijection, we have $g_{\psi,\Nfrk}=g_{\psi^c,\overline\Nfrk}$.
The reductions of the two ordinary families are respectively
\[
(1-\psi(\pfrk)V_p)g_{\psi,\Nfrk},\qquad
(1-\psi(\pfrkbar)V_p)g_{\psi,\Nfrk}.
\]
They coincide by hypothesis.
Consequently $b_1-b_2\in\pi S_{N,R}$.
Since $B_{N,R}$ is saturated in $S_{N,R}$, we obtain
\[
(b_1-b_2)/\pi\in B_{N,R}.
\]
Proposition~\ref{prop:obstruction} supplies $v\in A_{N,R}$ with $q_N(v)=b_1-b_2$.

Moreover, Proposition~\ref{prop:obstruction} gives an isomorphism
\[
q_N:A_{N,R}\otimes_R\operatorname{Frac}(R)\xrightarrow{\sim}
B_{N,R}\otimes_R\operatorname{Frac}(R)
\]
The inverse images of $b_1,b_2$ have $G_\Kcal$-characters
\[
\eta_1=\boldsymbol\chi_\psi^c=\psi^c\boldsymbol\chi^c,
\qquad \eta_2=\boldsymbol\chi_{\psi^c}^c=\psi\boldsymbol\chi^c.
\]
Choose $g\in G_\Kcal$ with $\psi^c(g)\ne\psi(g)$.
Then $\eta_1(g)-\eta_2(g)\in R^\times$ and
\[
v_1=\frac{g-\eta_2(g)}{\eta_1(g)-\eta_2(g)}v\in A_{N,R}.
\]
Over $\operatorname{Frac}(R)$ this operator provides the inverse image of $b_1$ from $v$.
Thus we have $q_N(v_1)=b_1$ (the equality is true over $\operatorname{Frac}(R)$, and then over $R$ by torsion-freeness).\footnote{Note we are not claiming that these are the only CM families in $B_{N,R}\otimes_R\operatorname{Frac}(R)$.}
\end{proof}

\paragraph{The canonical family}

The canonical family is the case $\psi=1$, $\mathfrak M=(1)$ of \eqref{eq:local-theta}:
\begin{equation}\label{eq:canonical-family}
f_{\mathrm{can}}(q)=
\sum_{\substack{0\ne\afrk\subseteq\Ocal_\Kcal\\(\afrk,\pfrk)=1}}
\boldsymbol\chi(\afrk)q^{N_{\Kcal/\mathbf Q}(\afrk)}.
\end{equation}
Its tame level is $\Delta_\Kcal$.
It is the completion at the trivial character of the family $h_v$ of \cite[\S4.1.6]{bstw}, with $v=\pfrk$.

\begin{lem}
\label{lem:principal} There is a unique $v_{\mathrm{can}}\in A_{\Delta_\Kcal,R}$ such that
\[
q_{\Delta_\Kcal}(v_{\mathrm{can}})
=W_{\Delta_\Kcal}f_{\mathrm{can}}.
\]
\end{lem}
\begin{proof}
Let $\mathfrak m_{\mathrm{can}}=\mathfrak m_{1,(1)}$ be the maximal ideal defined by the weight-one eigensystem of $f_{\mathrm{can}}$, and put
\[
H_0=(H_{\Delta_\Kcal,R})_{\mathfrak m_{\mathrm{can}}},\qquad
P_0=(P_{\Delta_\Kcal,R})_{\mathfrak m_{\mathrm{can}}},\qquad
S_0=(S_{\Delta_\Kcal,R})_{\mathfrak m_{\mathrm{can}}}.
\]
At this point the completed cuspidal Hecke algebra is $R$, and
\[
S_0=R\,W_{\Delta_\Kcal}f_{\mathrm{can}}.
\]
Indeed, these are the identifications in \cite[\S4.2.7, the case $r=0$, and Proposition~4.9(i)]{bstw}; the same paragraph identifies the Hecke algebra generated away from the tame level, together with $U_p$, with the full Hecke algebra at this particular point.
Consequently, taking the quotient of $H_0$ by the canonical eigensystem does not change $H_0$.
In the notation of \cite[\S4.2.4]{bstw}, $H_0$ and $P_0$ are therefore the completed base changes of $T$ and $T^+$.
Since $H_0$ is $R$-free, it is also the base change of $T_1$.
Theorem~5.19 and condition (Ind) in \S4.2.9 of that paper give
\[
H_0=P_0\oplus cP_0.
\]
Here $c$ is a complex conjugation of order two.
The two summands have $G_\Kcal$-characters $\boldsymbol\chi$ and $\boldsymbol\chi^c$, respectively, and $\boldsymbol\chi^c|_{I_p}=1$.
The restriction of Ohta's quotient map is thus an isomorphism
\[
q_{\Delta_\Kcal}|_{cP_0}:cP_0\xrightarrow{\sim}
R\,W_{\Delta_\Kcal}f_{\mathrm{can}}.
\]
Its inverse image of $W_{\Delta_\Kcal}f_{\mathrm{can}}$ is an inertia-invariant CM vector.
It is the required $v_{\mathrm{can}}$.
The uniqueness of the lift follows from Proposition~\ref{prop:obstruction}.
\end{proof}

\paragraph{Tame operators and self-conjugate characters}

\begin{lem}
\label{lem:functorial}

Let $R=k\llbracket\pi\rrbracket$, enlarging $k$ to contain the character values and roots of unity below.
All tame levels are prime to $p$.
Consider an operator $\mathcal C$ from tame level $M$ to tame level $M'$ of one of the following types:
\begin{itemize}
\item
\emph{Tame degeneracies and traces.}
Pullbacks and trace pushforwards along the maps
\[
 \rho_1,\rho_d:X_1(Ldp^r)\longrightarrow X_1(Lp^r),
 \qquad z\longmapsto z,\ dz,
\]
respectively, for $p\nmid Ld$, and their composites.
On forms the non-forgetful pullback is normalized as $V_df(q)=f(q^d)$; trace means geometric pushforward.
In particular, for the forgetful map $\rho=\rho_1$ we have $\rho_*\rho^*=(\deg\rho)\,\mathrm{id}$.
\item
\emph{Coefficient twists.}
For a primitive Dirichlet character $\eta$ of conductor $m$ prime to $p$, put
\[
 R_\eta f(q)=\sum_{n\ge1}\eta(n)a_n(f)q^n,
 \qquad \eta(n)=0\quad\text{if }(n,m)>1.
\]
This operator is considered at a common tame level $M'$ divisible by $Mm^2$; for $\eta=1$ it is the identity.
\item
\emph{Partial Atkin--Lehner maps.}
The maps $\mathcal W_Q$ and their inverses at level $Mp^r$, where $Q\mid M$ and $(Q,M/Q)=1$, as defined in \cite[Definitions~2.5.2 and~2.5.4]{kingsRankinEisensteinClassesExplicit2017}.
Here $M'=M$.
\end{itemize}
For every such $\mathcal C$ there is an $R$-linear map

\begin{equation}\label{eq:tame-comparison}
\mathcal C_H^\dagger:H_{M,R}^{I_p}\longrightarrow H_{M',R}^{I_p},
\qquad
q_{M'}\mathcal C_H^\dagger
=W_{M'}\mathcal C W_M^{-1}q_M.
\end{equation}
Consequently, the existence of an inertia-invariant lift is preserved by $R$-linear combinations and compositions of these operators.
Moreover,
\begin{equation}\label{eq:fixed-cm-preimage}
q_M^{-1}(B_{M,R})\cap H_{M,R}^{I_p}=A_{M,R}.
\end{equation}
\end{lem}
\begin{proof}
Ohta's comparison is functorial for the twisted realizations of these tame correspondences.
For coefficient twists this realization at level $p^r$ is $\eta(p)^{-r}w_{M',r}R_{\eta,H,r}w_{M,r}^{-1}$, where $R_{\eta,H,r}$ is the usual cohomological twisting correspondence and $w_{M,r}=w_{Mp^r}$.
The $p$-primary diamond factors in the two full Atkin--Lehner maps cancel, leaving a correspondence defined over an extension unramified at $p$.
The factor $\eta(p)^{-r}$ cancels the change of ordinary root and makes the maps compatible with transition traces; see \cite[Lemma~7.4.2]{kingsRankinEisensteinClassesExplicit2017}.
The analogous compatibility for partial Atkin--Lehner maps is recorded in \cite[Proposition~7.2.1(3), Remark~7.2.2]{kingsRankinEisensteinClassesExplicit2017}.
For a tame forgetful map $\rho$ from level $L$ to level $M$ of degree $d$, the identity $\rho_*\rho^*=d$ gives the descent formula
\begin{equation}\label{eq:trace-descent}
q_L(z)=W_L\rho^*f
\quad\Longrightarrow\quad
q_M\bigl(d^{-1}\rho_{H,*}^\dagger z\bigr)=W_Mf,
\end{equation}
since $d\in k^\times$.
Finally, if $z$ is inertia-invariant and $q_M(z)$ is CM, then $T_\ell z\in P_{M,R}^{I_p}=0$ for every good inert $\ell$, proving \eqref{eq:fixed-cm-preimage}.
\end{proof}

\begin{lem}[Self-conjugate characters]
\label{lem:selfconjugate} If $\psi=\psi^c$, the family $b_{\psi,\Nfrk}=W_Nf_{\psi,\Nfrk}$ has a lift in $A_{N,R}$.
\end{lem}
\begin{proof}
Extend $\psi$ to a Dirichlet character $\xi$ of conductor prime to $p$; this is possible since $\psi=\psi^c$ and $p$ splits in $\Kcal$.
We obtain the primitive family for $\boldsymbol\chi_\psi=\boldsymbol\chi\xi|_{G_\Kcal}$ from $f_{\mathrm{can}}$ by tame twisting.

Here \emph{coefficient twisting} means applying $R_\xi$ from Lemma~\ref{lem:functorial}; it sets to zero every coefficient whose index is not prime to $\operatorname{cond}(\xi)$.
The \emph{primitive twist} of $f_{\mathrm{can}}$ by $\xi$ is $f_{\psi,\operatorname{cond}(\psi)}$: the normalized theta family at its minimal tame level, retaining the chosen ordinary $p$-stabilization.
Its good-prime eigenvalues are $\xi(\ell)a_\ell(f_{\mathrm{can}})$ and its ordinary root is $\xi(p)a_p(f_{\mathrm{can}})$.
The two twists can differ at primes where restriction to $G_\Kcal$ cancels ramification: the primitive theta series may have nonzero coefficients that the coefficient twist removes.
To treat these primes, write

\[
\xi_{\mathrm{AL}}=
\prod_{\substack{\ell\mid\Delta_\Kcal\\
\xi_\ell=\varepsilon_{\Kcal,\ell}^{-1}\ne1}}\xi_\ell,
\qquad \eta=\xi\xi_{\mathrm{AL}}^{-1},
\]
where subscripts $\ell$ denote prime-power conductor components and $\varepsilon_\Kcal=\varepsilon_{\Kcal/ \Q}$.
The restriction of $\xi_{\mathrm{AL}}$ to $G_\Kcal$ is unramified at every tame prime.
The normalized primitive twist $f_{\mathrm{AL}}=f_{\xi_{\mathrm{AL}}|_{G_\Kcal},(1)}$ is obtained from $f_{\mathrm{can}}$ by partial Atkin--Lehner operators; see \cite{cmAtkinLi1978} and \cite[\S7.2, paragraph preceding Lemma~7.4]{hsiehHidaFamiliesTriple2021}.
Their normalizing scalars are units of $R$: these isomorphisms identify the saturated lattices in the generic primitive eigenspaces, whose normalized generators have first coefficient $1$.
Thus Lemmas~\ref{lem:principal} and~\ref{lem:functorial} give an inertia-invariant lift $z_{\mathrm{AL}}$ of $W_{\Delta_\Kcal}f_{\mathrm{AL}}$.

Put $\mathfrak f_\psi=\operatorname{cond}(\psi)$ and $N_\psi=\Delta_\Kcal N_{\Kcal/\mathbf Q}(\mathfrak f_\psi)$.
At every prime dividing $\operatorname{cond}(\eta)$, both local characters of the twist are ramified, so its local Euler factor is $1$.
Hence its primitive family is exactly
\[
f_\psi^{\mathrm{prim}}:=f_{\psi,\mathfrak f_\psi}
=R_\eta f_{\mathrm{AL}}.
\]
To descend the cohomological twist, put $m=\operatorname{cond}(\eta)$ and choose a common tame level $L$ divisible by $\Delta_\Kcal m^2$ and $N_\psi$.
Let $\rho$ be the forgetful map from level $L$ to $N_\psi$.
The equality of $q$-expansions above gives
\[
z_L=R_{\eta,H}^\dagger z_{\mathrm{AL}},\qquad
q_L(z_L)=W_L\rho^*f_\psi^{\mathrm{prim}}.
\]
Thus \eqref{eq:trace-descent} gives the required lift at the smaller level:
\[
z_\psi^{\mathrm{prim}}=(\deg\rho)^{-1}\rho_{H,*}^\dagger z_L,
\qquad
q_{N_\psi}(z_\psi^{\mathrm{prim}})
=W_{N_\psi}f_\psi^{\mathrm{prim}}.
\]
Finally, the defining theta expansions give
\begin{equation}\label{eq:tame-stabilization}
f_{\psi,\Nfrk}=
\prod_{\substack{\mathfrak q\mid\Nfrk\\
                 \mathfrak q\nmid\mathfrak f_\psi}}
\left(1-\boldsymbol\chi_\psi(\mathfrak q)
V_{N_{\Kcal/\mathbf Q}(\mathfrak q)}\right)
f_\psi^{\mathrm{prim}},
\end{equation}
with one factor for each prime ideal indicated.
Applying these degeneracies, and descending to level $N$ if necessary, gives an inertia-invariant lift of $b_{\psi,\Nfrk}$.
It belongs to $A_{N,R}$ by \eqref{eq:fixed-cm-preimage}.
\end{proof}

\begin{proof}[Completion of the proof of Theorem~\ref{thmCMThetaLifting}]
Injectivity and the nonexceptional components were treated at the start.
For the exceptional component, Lemma~\ref{lem:localization} reduces lifting the universal theta family to lifting its images in the rings $R_j=k_j\llbracket\pi\rrbracket$.
Each such image is the explicitly defined family $b_{\psi_j,\Nfrk}$.
If its two ordinary roots differ, apply Lemma~\ref{lem:regular}; if they agree and $\psi_j\ne\psi_j^c$, apply Lemma~\ref{lem:two-theta}; if $\psi_j=\psi_j^c$, apply Lemma~\ref{lem:selfconjugate}.
These cases exhaust the weight-one points.
Thus the rational obstruction vanishes, and Corollary~\ref{cor:descent} gives the integral lift.
Flat base change preserves injectivity, so the lift is unique.
\end{proof}

\begin{rmq}[The exceptional comparison need not be surjective]
\label{rem:properimage} The theta lifting assertion does not imply that $A_N\to B_N$ is surjective.
Consider the minimal tame-level local factor at an irregular cuspidal weight-one point as in \cite[\S3.2]{cmBetinaDimitrov2021}.
At this point the Hecke algebras with and without the tame bad-prime operators agree.
The completed CM Hecke algebra has two branches and is
\[
R\times_k R=\{(r_1,r_2)\in R^2:r_1\equiv r_2\pmod\pi\},
\]
as in \cite[Proposition~3.2]{cmBetinaDimitrov2021}.
If $b_1,b_2$ denote the two normalized theta families, Hida duality gives
\[
B_R=Rb_1+R\frac{b_1-b_2}{\pi}.
\]
The character projectors of Lemma~\ref{lem:two-theta} split $A_R$ into the two distinct residual character spaces.
Since $B_R\cap\operatorname{Frac}(R)b_j=Rb_j$ and both $b_j$ lift, one obtains
\[
q(A_R)=Rb_1\oplus Rb_2,\qquad B_R/q(A_R)\simeq k.
\]
The full local Hecke algebra may also have branches which do not have CM by this fixed field.
An irregular weight-one example occurs at level $111$ and $p=7$, with $\Kcal=\mathbf Q(\sqrt{-111})$; see \cite[\S7.4]{cmDimitrovGhate2012}.
This explains why the theorem asserts theta lifting, rather than full surjectivity, on the exceptional component.
\end{rmq}

\subsubsection{A sub-module of the CM part of cohomology}

We now return to the full tower, including all diamond components.

\begin{defn}
\label{defnSubModuleCMCan} Let $\breve{\mathrm H}_{\Nfrk\pfrk^\infty}$ be the inverse image of $\breve{\Lambda}_{\Nfrk\pfrk^\infty}\,\overleftarrow\Theta_{\Nfrk\pfrk^\infty}$ under the $\breve{\Lambda}_{\Nfrk\pfrk^\infty}$-linear extension of $\Oh_{\CM}$ over $\breve{\Lambda}_D^0$.
Thus
\[
\breve{\mathrm H}_{\Nfrk\pfrk^\infty}
\subseteq
\bigl(\overset{\leftarrow}{\Hrm}(N)^{\ord}[\CM]\bigr)^{I_p}
\widehat\otimes_{\Lambda_D^0}\breve{\Lambda}_{\Nfrk\pfrk^\infty},
\]
\[
\breve{\mathrm H}_{\Nfrk\pfrk^\infty}
=\breve{\Lambda}_{\Nfrk\pfrk^\infty}\,\breve b_{\Nfrk\pfrk^\infty},
\]
where
\[
\Oh_{\CM}(\breve b_{\Nfrk\pfrk^\infty})
=\overleftarrow\Theta_{\Nfrk\pfrk^\infty}.
\]
This is a free rank-one $\breve{\Lambda}_{\Nfrk\pfrk^\infty}$-module: applying $a_1W_N^{-1}$ to the comparison image of its generator gives $1$.
\end{defn}

The diamond relations hold on this line.
Indeed, the theta family has diamond character $\operatorname{Neb}_{\Nfrk}$, so applying the weight-ring extension of $\Oh_{\CM}$ to
\[
\bigl(\langle d\rangle\otimes1-
1\otimes\operatorname{Neb}_{\Nfrk}(\langle d\rangle)\bigr)
\breve b_{\Nfrk\pfrk^\infty}
\]
gives zero.
Injectivity then gives the asserted relation in cohomology.

\begin{lem}[Global Galois action]
\label{lemGlobalGaloisAction}\label{rmqGlobalGaloisAction} The line spanned by $\breve b_{\Nfrk\pfrk^\infty}$ is $G_\Kcal$-stable, and
\[
\sigma*\breve b_{\Nfrk\pfrk^\infty}
=\Psi_{\Nfrk\pfrk^\infty}^c(\sigma)
\breve b_{\Nfrk\pfrk^\infty}
\qquad(\sigma\in G_\Kcal).
\]
Here $\sigma*$ denotes the cohomological action, with trivial action on the coefficient ring, and $\Psi_{\Nfrk\pfrk^\infty}^c(\sigma) =\Psi_{\Nfrk\pfrk^\infty}(c\sigma c^{-1})$.
\end{lem}
\begin{proof}
The ambient module is $G_\Kcal$-stable because the action on the CM part is abelian.
At classical arithmetic points of weight at least two, the theta lift lies in the unramified line at $\pfrk$ of the induced CM representation, on which $G_\Kcal$ acts by the conjugate Hecke character.
The displayed equality therefore holds at a Zariski-dense set of arithmetic points.
Since the theta coefficient ring is reduced and the ambient module is finite free over it, the equality holds integrally.
\end{proof}

\subsection{A line in the CM part of the cohomology of modular curves}
The task ahead is to normalize the generator $\breve{b}_{\Nfrk\pfrk^\infty}$ by an unramified period and descend its coefficients to define rational classes in the cohomology of modular curves.
Descending coefficients will involve a non-canonical choice of periods.
The next section explains this choice.

\subsubsection{Unramified periods}
\label{subsecUnramifiedPeriods}

The key point of constructing rational \'etale Theta classes is to trivialize the (semi-linear) unramified module $S_2^{\ord'}(Np^r)\otimes_{\Zp}\breve{\Z}_p$, on which $\Frob_p$ acts via $U_p'$.
Doing so involves a non-canonical choice of 'unramified' periods.
We now discuss the construction of these unramified periods following Fukaya--Kato \cite{FukayaKatoConjSharifi}.

Let $\Qp^{\rm ur}$ be the maximal unramified extension of $\Qp$.
We recall that $\breve{\Q}_{p}$ denotes the $p$-adic completion of $\Q_{p}^{\rm ur}$, and $\breve{\Z}_p$ is its ring of integers.
Let $\Q_{p,n}^{\rm ur} = W(\Fbb_{p^n})[1/p]$ denote the degree $n$ unramified extension of $\Q_p$.

Let $\Gamma_\ur$ be the Galois group of $\Qp^{\ur}/\Qp$.
Then the arithmetic Frobenius $\Frob_p \in \Gamma_\ur$ is a topological generator of $\Gamma_\ur$, which defines an isomorphism $ \Gamma_\ur \simeq \hat{\Z}$.
We use three distinct objects attached to the unramified tower.
\begin{enumerate}[(i)]
\item
The Iwasawa algebra $\Lambda(\Gamma_\ur)\coloneq\Zp\llbracket\Gamma_\ur\rrbracket=\varprojlim_n\Zp[\Gal(\Q^\ur_{p,n}/\Qp)]$, which acts on Iwasawa cohomology along the tower.
\item
The completed group algebra
$$\Lambda_{\rm ur}\coloneq\breve\Z_p\llbracket\Gamma_\ur\rrbracket=\varprojlim_n \breve\Z_p[\Gal(\Q_{p,n}^{\rm ur}/\mathbb{Q}_p)],$$
the transition maps being induced by the projections of the Galois groups, with the coefficients unchanged.
It is a commutative $\breve\Z_p$-algebra containing $\Lambda(\Gamma_\ur)$, and $\Gamma_\ur$ acts on it by ring automorphisms through its action on the coefficients, written $\lambda\mapsto\lambda^\sigma$.
\item
The Yager module $S_{\Q_p^\ur/\Qp}\coloneq\varprojlim_n\Ocal_{\Q^\ur_{p,n}}$, the limit being taken along the trace maps of the fields; it is a $\Lambda(\Gamma_\ur)$-module through the Galois action.
\end{enumerate}
A continuous character $\eta$ of $\Gamma_\ur$ extends $\breve\Z_p$-linearly to a ring homomorphism from $\Lambda_\ur$, $[\sigma]\mapsto\eta(\sigma)$.
Coefficient traces are not multiplicative, as $\Tr_{\Q^\ur_{p,m}/\Q^\ur_{p,n}}(1)=m/n$, so they do not enter the definition of $\Lambda_\ur$; Lemma~\ref{lem, yag} shows that on the image of $S_{\Q^\ur_p/\Qp}$ the group projections already induce them.
This is the setup of \cite[\S3.2]{loefflerIwasawaTheoryPadic2014}.

Let $H$ be a pro-$p$-abelian group endowed with a continuous unramified action of $G_{\Qp}$.
Define
\[\Dur(H)\defeq \big(H\hat\otimes_{\Zp}\breve\Z_p\big)^{\Frob_p \otimes \Frob_p =1}. \]
Here completed tensor products use the inverse-limit topology.
In particular, $H\hat\otimes_{\Zp}\breve\Z_p=\varprojlim_{U,n}(H/U)\otimes_{\Zp}(\breve\Z_p/p^n)$, where $U$ ranges over open $\Zp$-submodules of $H$ and $n\geq1$.
This convention also applies to the complete coefficient modules below; $\breve\Z_p$ has its $p$-adic topology.

Note that $\Dur(H)$ is also a pro-p-abelian group and denote by $\varphi : \Dur(H) \to \Dur(H)$ the morphism induced by $1 \otimes \Frob_p$ (equivalently $\Frob_p^{-1} \otimes 1$).
It is a bijection.
We can then recover $H$ from the data of $\Dur(H)$ and $\varphi$ by noticing that
\[ H = \{ x \in \Dur(H)\hat{\otimes}\breve{\Z}_p | (\varphi\otimes\Frob_p)(x)=x\}.\]

We start with the following well--known result on the arithmetic of the unramified tower.
\begin{lem}
\label{lem, yag} The resolvent map
\[ S_{\Q_p^\ur/\Qp}=\varprojlim_n W(\Fbb_{p^n}) \longrightarrow \Lambda_{\rm ur}, \quad {\bf c}\mapsto \lambda_{\bf c}, \]
defined by
\[ {\bf c} \coloneq (c_n)_{n \geq 1} \mapsto \lambda_{\bf c} \coloneq \left( \sum_{i=0}^{n-1} \Frob_p^{i}(c_n)[\Frob_p^{i}] \right)_{n\geq 1},\]
is well defined and injective, and its image is the set of $\lambda \in \Lambda_{\rm ur}$ such that $\lambda^\sigma = [\sigma]^{-1}\lambda$ for every $\sigma \in \Gamma_{\ur}$; we identify $S_{\Q^\ur_p/\Qp}$ with this image.
For $\tau\in\Gamma_\ur$ one has $\lambda_{\tau({\bf c})}=[\tau]^{-1}\lambda_{\bf c}$, so the identification is $\Lambda(\Gamma_\ur)$-linear for the action of $\Lambda(\Gamma_\ur)$ on $\Lambda_\ur$ by multiplication through the involution $\iota\colon[\sigma]\mapsto[\sigma]^{-1}$: $\lambda_{z{\bf c}}=\iota(z)\lambda_{\bf c}$.
Accordingly, for a continuous character $\eta$ of $\Gamma_\ur$, the specialization of ${\bf c}$ is defined by $(\eta\circ\iota)(\lambda_{\bf c})$, whose level-$n$ component is $\sum_{i}\eta^{-1}(\Frob_p^i)\Frob_p^i(c_n)$.
For $n\mid m$, the projection of the level-$m$ component to level $n$ is $\sum_{j=0}^{n-1}\Frob_p^{j}\bigl(\Tr_{\Q^\ur_{p,m}/\Q^\ur_{p,n}}c_m\bigr)[\Frob_p^{j}]$, so the group projections induce the traces on $S_{\Q^\ur_p/\Qp}$ and no coefficient trace is applied.
Moreover, $S_{\Q^\ur_p/\Qp}$ is a rank $1$-module over $\Lambda(\Gamma_\ur)= \Zp \llbracket \Gamma_{\ur} \rrbracket$, and a choice of basis element ${\bf c}$ of $\varprojlim_n \Ocal_{\Q_{p,n}^{\ur}}$ corresponds to a Fukaya--Kato choice of elements $(c_n)_{n}$ (\cite[proof of Proposition 1.7.6]{FukayaKatoConjSharifi}) that verify the following two conditions:
\begin{enumerate}
\item
For each $n \geq 1$, we have an isomorphism $\Zp[\Gal(\Q_{p,n}^\ur/\Qp)]\simeq W(\Fbb_{p^n})$ given by $\sigma \mapsto \sigma(c_n)$.
\item
The trace map $W(\Fbb_{p^m}) \to W(\Fbb_{p^n})$ sends $c_m$ to $c_n$ for all integers $m,n \geq 1$ with $n|m$.
\end{enumerate}
\end{lem}
\begin{proof}
This is the content of \cite[Propositions~3.2 and 3.6]{loefflerIwasawaTheoryPadic2014}.
\end{proof}

We have the following proposition of Fukaya--Kato \cite[Proposition 1.7.6]{FukayaKatoConjSharifi}, which we slightly reformulate.

\begin{prop}[Fukaya--Kato]
\label{propUnramifiedPeriods} The forgetful functor $H \mapsto H$ valued in pro-$p$ abelian groups forgetting the unramified Galois action on $H$ is naturally isomorphic to $H\mapsto\Dur(H)$ after fixing the basis $\mathbf c$ below.

More precisely, fixing a choice ${\bf c}$ of basis element of $\varprojlim_n W(\Fbb_{p^n})$ fixes a canonical element
\[\Omega_{H} \in \End_{\breve{\Z}_p}(H\hat{\otimes}\breve{\Z}_p)^\times\]
such that $\Omega_H\bigl(\Dur(H)\bigr)=H\otimes1\subset H\hat{\otimes}_{\Zp}\breve{\Z}_p$.
The endomorphism $\Omega_H$ is the inverse of the image of $\lambda_{\bf c} \in \Lambda_{\ur}$ under the canonical map $\Lambda_{\ur}\to \End_{\Zp}(H)\hat{\otimes}\breve{\Z}_p$.
Thus, if $\rho_H$ denotes the unramified action on $H$, coefficient conjugation satisfies $\Omega_H^\sigma=\rho_H(\sigma)\Omega_H$.
We refer to $\Omega_H$ as a universal unramified period.
\end{prop}
\begin{proof}
Put for simplicity \(W=\breve{\Z}_p\) and \(F=\Frob_p\).
All tensor products below are completed.
We first treat the case where \(H\) is finite.
Choose \(n\) such that \(F^n\) acts trivially on \(H\), and put \(W_n=W(\Fbb_{p^n})\).
Then
\[
\Dur(H)=(H\otimes_{\Zp}W_n)^{F\otimes F=1}.
\]
Indeed, an invariant element is fixed by \(F^n\otimes F^n\), and \(F^n\) is trivial on \(H\), so its coefficients lie in \(W_n\).

Define
\[
\eta_{H,n}:H\longrightarrow \Dur(H),\qquad
x\longmapsto \sum_{i\in \Z/n\Z} F^i x\otimes F^i(c_n).
\]
The image is fixed by \(F\otimes F\).
Since \(c_n\) is a normal basis generator, the elements $c_n,\allowbreak F(c_n),\allowbreak\ldots,\allowbreak F^{n-1}(c_n)$ form a \(\Zp\)-basis of \(W_n\).
Thus every element of \(H\otimes_{\Zp}W_n\) is written uniquely as
\[
y=\sum_{i\in\Z/n\Z} t_i\otimes F^i(c_n),\qquad t_i\in H.
\]
The condition \((F\otimes F)y=y\) is equivalent to $ t_i=F(t_{i-1})$ for all $i$, so that \(t_i=F^i(t_0)\).
Since \(F^n=1\) on \(H\), there is no further condition.
Therefore \(y=\eta_{H,n}(t_0)\), and \(\eta_{H,n}\) is an isomorphism.

If \(n\mid m\), then the trace-compatibility \(\operatorname{Tr}_{W(\Fbb_{p^m})/W(\Fbb_{p^n})}(c_m)=c_n\) gives
\[
\sum_{j\in\Z/m\Z}F^j x\otimes F^j(c_m)
=
\sum_{i\in\Z/n\Z}F^i x\otimes
F^i\!\left(\sum_{k=0}^{m/n-1}F^{kn}(c_m)\right)
=
\sum_{i\in\Z/n\Z}F^i x\otimes F^i(c_n).
\]
Hence the above isomorphism is independent of the sufficiently divisible \(n\).

Now let \(H\) be arbitrary.
Let \(U\) run through the cofinal system of open \(F\)-stable subgroups of \(H\), and write \(H_U=H/U\).
By the finite case we have compatible isomorphisms
\[
\eta_{H_U}:H_U\xrightarrow{\sim}\Dur(H_U).
\]
Passing to the inverse limit gives
\[
\eta_H:H\xrightarrow{\sim}\varprojlim_U\Dur(H_U)=\Dur(H).
\]
This proves the functorial isomorphism \(H\simeq \Dur(H)\).

It remains to identify this map with the asserted period operator.
At finite level \(n\), the image of
\[
\lambda_{\mathbf c,n}
=
\sum_{i\in\Z/n\Z}F^i(c_n)[F^{i}]
\]
in \(\End_{\breve{\Z}_p}(H\otimes W)\) is a \(W\)-linear automorphism, which we denote by \(\Omega_{H,n}^{-1}\); its restriction to \(H\otimes 1\) is
\[
x\longmapsto \sum_{i\in\Z/n\Z}F^i x\otimes F^i(c_n).
\]

Since \(\eta_{H,n}:H\to\Dur(H)\) is an isomorphism and since
\[
\Dur(H)\hat\otimes_{\Zp} W \xrightarrow{\sim} H\hat\otimes_{\Zp} W
\]
is the canonical scalar-extension isomorphism, \(\Omega_{H,n}\) is an automorphism of \(H\hat{\otimes} W\).
The trace-compatibility of the \(c_n\)'s shows that these finite-level operators are compatible in \(n\) and with passage to finite quotients of \(H\).
Therefore their inverse limit is an automorphism
\[
\Omega_H\in
\End_{\breve{\Z}_p}(H\hat\otimes_{\Zp}\breve{\Z}_p)^\times .
\]
By construction, \(\Omega_H^{-1}\) is the image of \(\lambda_{\mathbf c}\in\Lambda_{\ur}\), and
\[
\Omega_H^{-1}(H\otimes 1)=\eta_H(H)=\Dur(H).
\]
The identity $\lambda_{\mathbf c}^\sigma=[\sigma]^{-1}\lambda_{\mathbf c}$ then gives $\Omega_H^\sigma=\rho_H(\sigma)\Omega_H$, as asserted.
This proves the proposition.
\end{proof}

We will now, once and for all:
\begin{center}
\fbox{choose a basis element $\cbf = (c_n)_{n \geq1}$ of $\varprojlim_n W(\Fbb_{p^n})$}
\end{center}
Of course we can and do assume that $c_1 =1$, so that the trivial $G_{\Qp}$-module has universal unramified period equal to $1$.
The constructions that will follow depend on such a choice of ${\bf c}$.

\begin{rmq}
The universal unramified period $\Omega_H$ does not depend on the choice ${\bf c}$, up to an element of $\End_{\Zp}(H)^\times$.
In fact, if we have two universal unramified periods $\Omega_H$ and $\Omega'_H$, the element $\Omega_H ^{-1}\Omega_H' \in \End_{\Zp}(H)\hat{\otimes}_{\Z_p} \breve{\Z}_p$ is fixed by the $G_{\Qp}$-action and therefore descends to an element of $\End_{\Zp}(H).$
\end{rmq}

\begin{defn}
\label{defnBigEtaleThetaClass} We endow $\Lambda_{\Nfrk \pfrk^\infty}$ with a structure of an unramified $G_{\Qp}$-module by mapping $\Frob_p$ to $[\sigma_{\pfrkbar}]_{\Nfrk \pfrk^\infty} \in \Lambda_{\Nfrk \pfrk^\infty}^\times$.
Denote by $\Omega_{\Nfrk \pfrk^\infty}$ the universal unramified period $\Omega_{\Nfrk\pfrk^\infty} \in \breve{\Lambda}_{\Nfrk\pfrk^\infty}^\times$ associated with this unramified module and the choice of ${\bf c}$.

Using the unnormalized generator of Definition~\ref{defnSubModuleCMCan}, define
\[
      \breve{c}_{\Nfrk\pfrk^\infty}
      \coloneq \Omega_{\Nfrk\pfrk^\infty}\breve{b}_{\Nfrk\pfrk^\infty},
      \qquad
      \overset{\leftarrow}{\Theta}_{\Nfrk\pfrk^\infty}^{\et}
      \coloneq \breve{c}_{\Nfrk\pfrk^\infty}
      \in\breve{\Hrm}_{\Nfrk\pfrk^\infty}.
    \]
The period is a unit, so $\breve c_{\Nfrk\pfrk^\infty}$ is again a generator of this line.
Its cohomological $G_\Kcal$-action is $\sigma*\breve c=\Psi_{\Nfrk\pfrk^\infty}^c(\sigma)\breve c$ by Lemma~\ref{lemGlobalGaloisAction}.

Equivalently $\overset{\leftarrow}{\Theta}_{\Nfrk\pfrk^\infty}^\et$ is the unique element of

\[
 \bigl(\overset{\leftarrow}{\Hrm}(N)^{\ord}[\CM]\bigr)^{I_p}
 \widehat\otimes_{\Lambda_D^0}\breve{\Lambda}_{\Nfrk\pfrk^\infty}
\]

such that

\[
 \Oh_{\CM}(\overset{\leftarrow}{\Theta}_{\Nfrk\pfrk^\infty}^{\et})
 =\Omega_{\Nfrk\pfrk^\infty}
  \overset{\leftarrow}{\Theta}_{\Nfrk\pfrk^\infty}.
\]

\end{defn}

\begin{lem}
We have

\[
 \overset{\leftarrow}{\Theta}_{\Nfrk\pfrk^\infty}^{\et}
 \in\bigl(\overset{\leftarrow}{\Hrm}(N)^{\ord}[\CM]\bigr)^{I_p}
 \widehat\otimes_{\Lambda_D^0}\Lambda_{\Nfrk\pfrk^\infty}.
\]

\end{lem}
\begin{proof}
Denote by $x \mapsto x^\sigma$ the action of $G_{\Qp}$ on the \textit{coefficients} of \'etale cohomology.

By definition, the class belongs to
\[
 \left(\bigl(\overset{\leftarrow}{\Hrm}(N)^{\ord}[\CM]\bigr)^{I_p}
 \widehat\otimes_{\Lambda_D^0}\Lambda_{\Nfrk\pfrk^\infty}\right)
 \widehat\otimes_{\Zp}\breve{\Z}_p.
\]

We then simply have to show that $ \overset{\leftarrow}{\Theta}_{\Nfrk\pfrk^\infty}^\et$ is invariant under this action.
By construction, $G_{\Qp}$-equivariance of $\Oh_{\CM}$, we know that for any $\sigma \in G_{\Qp}$, with image $n \in \hat{\Z} \simeq \Gamma_\ur$,
\[ \Oh_{\CM}\left( \big( \sigma* \overset{\leftarrow}{\Theta}_{\Nfrk\pfrk^\infty}^\et\big)^\sigma \right) = \sigma(\Omega_{\Nfrk\pfrk^\infty}) \overset{\leftarrow}{\Theta}_{\Nfrk\pfrk^\infty} = [\sigma_{\pfrkbar}]^n \Omega_{\Nfrk\pfrk^\infty} \overset{\leftarrow}{\Theta}_{\Nfrk\pfrk^\infty}. \tag{$\star$}\]
On the other hand, we know that we have by Lemma \ref{lemGlobalGaloisAction} and the fact that the Galois action $x \mapsto \sigma* x$ commutes with the action of $\breve{\Lambda}_{\Nfrk\pfrk^\infty}$ :
\[ \sigma *\overset{\leftarrow}{\Theta}_{\Nfrk\pfrk^\infty}^\et = [\sigma_{\pfrkbar}]^n \overset{\leftarrow}{\Theta}_{\Nfrk\pfrk^\infty}^\et.\]
Dividing the equation $(\star)$ by $[\sigma_{\pfrkbar}]^n$, we therefore obtain that
\[ \Oh_{\CM}( (\overset{\leftarrow}{\Theta}_{\Nfrk\pfrk^\infty}^\et)^\sigma) = \Oh_{\CM}(\overset{\leftarrow}{\Theta}_{\Nfrk\pfrk^\infty}^\et).\]
By injectivity of $\Oh_{\CM}$, the result follows.
\end{proof}

We conclude this subsection by analyzing the compatibility of these classes as the tame level varies.
In order to discuss this compatibility, we introduce certain stabilization maps.
If $\ell$ is a prime and $M$ is prime to $\ell$, let $\pi_i:X_1(M\ell^2)\to X_1(M)$, $i=0,1,2$, be the degeneracy maps induced on the upper half plane by $z\mapsto\ell^i z$.
We define the stabilization correspondence $\St_\ell$ by its pullback action
\[
 \St_\ell^*\coloneq
 \pi_0^*-\ell^{-1}\pi_1^*\circ T_\ell^*
       +\ell^{-1}\pi_2^*\circ\langle\ell\rangle:
 \Hrm^i(X_1(M))\longrightarrow\Hrm^i(X_1(M\ell^2)).
\]
Here $\Hrm^i(-)$ denotes the cohomology theory in use.
For an ideal $\Mfrk$ prime to $p$, put $M_0=\Delta_\Kcal N_{\Kcal/\Q}(\Mfrk)$ and $M_r=M_0p^r$.
For an unramified degree-one prime $\lfrk\mid\ell$ with $\lfrk\nmid\Mfrk$, let $\pi_0,\pi_1:X_1(M_r\ell)\to X_1(M_r)$ be the analogous degeneracy maps and put
\[
 \St_\lfrk^*=\pi_0^*-\ell^{-1}[\sigma_\lfrk]_{\Mfrk\pfrk^\infty}\pi_1^*.
\]
This formula is read in the ordinary tower, after extending the diamond coefficient algebra to $\Lambda_{\Mfrk\pfrk^\infty}$.
The degeneracy maps exist also when $\ell\mid M_0$; thus the definition includes the case $\bar\lfrk\mid\Mfrk$.
For an inert prime $\lfrk=(\ell)$ with $\lfrk\nmid\Mfrk$, put
\[
 \St_\lfrk^*=\pi_0^*-\ell^{-2}[\sigma_{(\ell)}]_{\Mfrk\pfrk^\infty}\pi_2^*,
 \qquad \pi_i:X_1(M_r\ell^2)\to X_1(M_r).
\]
Its second term removes the ideals divisible by $(\ell)$ in the theta expansion.

\begin{prop}
\label{propTameRelationsClasses} Let $\lfrk$ be a prime of $\Kcal$ that does not divide $p\Delta_{\Kcal}$.
Let $\pr_{\lfrk} : \Lambda_{\Nfrk \lfrk \pfrk^{\infty}} \to \Lambda_{\Nfrk \pfrk^\infty}$ be the natural projection map.
We then have
\[ \pr_{\lfrk}(\overset{\leftarrow}{\Theta}^\et_{\Nfrk\lfrk\pfrk^\infty}) = \begin{cases}
        \St_{\lfrk}^* \overset{\leftarrow}{\Theta}^\et_{\Nfrk \pfrk^\infty} & \text{if } \lfrk \nmid \Nfrk\\
        \pi_0^* \overset{\leftarrow}{\Theta}^\et_{\Nfrk \pfrk^\infty} & \text{otherwise.}
    \end{cases}\]
\end{prop}
\begin{proof}
We invoke the formula for the $q$-expansion of $\Theta_{\Nfrk\pfrk^\infty}$ as defined in Definition \ref{defn, theta}:
\[ \Theta_{\Nfrk\lfrk\pfrk^\infty} = \sum_{\substack{\afrk \subset \Ocal_\Kcal\\ (\afrk, \Nfrk\lfrk\pfrk) = 1}} [\sigma_{\afrk}]_{\Nfrk\lfrk \pfrk^\infty} q^{N(\afrk)} \]
On the other hand, a simple calculation shows that we have
\[ \St_\lfrk^* \Theta_{\Nfrk\pfrk^\infty} =  \sum_{ \substack{\afrk \subset \Ocal_\Kcal\\ (\afrk, \Nfrk\lfrk\pfrk) = 1} } [\sigma_\afrk]_{\Nfrk\pfrk^\infty} q^{N(\afrk)}.\]
To obtain the claim of the Proposition, we combine the two above equations, and the relation $ \Oh_{\CM}(\overset{\leftarrow}{\Theta}^\et_{\Nfrk \pfrk^\infty} ) = \Omega_{\Nfrk\pfrk^\infty} W \Theta_{\Nfrk\pfrk^\infty}$.
\end{proof}

\subsubsection{The weight 2 specializations}

In this subsection, we study the weight $2$ specializations of the $\Lambda_{\Nfrk\pfrk^\infty}$-adic class $\overset{\leftarrow}{\Theta}_{\Nfrk\pfrk^\infty}^\et$.
In the next sections, we will construct associated absolute \'etale classes.

\begin{defn}
\label{defnWeight2Specialisations} Let $\psi$ be a $p$-adic Hecke character of infinity type $(1,0)$ of conductor $\Nfrk \pfrk^r$.
Let $\Q_{p,\psi}$ be the field generated by the values of $\psi$ and $\Z_{p, \psi}$ its valuation ring.
We define
\[\vartheta^\et_{\Nfrk\pfrk^{r}}(\psi) \in  \Hrm^1_{\et}(X^1(Np^r)_{/\Qbar}, \Z_{p,\psi}(1)),\]
to be the unique cohomology class such that:
\[ \psi(\sigma_{\pfrkbar})^{-r} w_{Np^r} \vartheta^\et_{\Nfrk\pfrk^{r}}(\psi) \defeq \psi (\overset{\leftarrow}{\Theta}_{\Nfrk\pfrk^\infty}^\et).\]
Similarly for a fractional ideal $\cfrk$ co-prime to $\Nfrk\pfrk$, we define
\[ \prescript{}{\cfrk}{\vartheta}^\et_{\Nfrk\pfrk^r} \in \Hrm^1_{\et}(X^1(Np^r)_{/\Qbar}, \Z_{p}(1)),\]
to be the unique cohomology class such that
\[ w_{Np^r} \prescript{}{\cfrk \pfrkbar^{-r}}{\vartheta}^\et_{\Nfrk\pfrk^r} = \prescript{}{\cfrk}{\phi}_{\Nfrk\pfrk^r} \big(\overset{\leftarrow}{\Theta}_{\Nfrk\pfrk^\infty}^\et \big), \]
where $\prescript{}{\cfrk}{\phi}_{\Nfrk\pfrk^r} $ is as in Lemma \ref{lemAverageSpecialization}.
We will also write $\prescript{}{\cfrk}{\vartheta}_{x/\Nfrk\pfrk^r}^\et = x \cdot \, \prescript{}{\cfrk x^{-1}}{\vartheta}^\et_{\Nfrk\pfrk^r}$ for any $x \in \Kcal$ co-prime to $\Nfrk\pfrk$.
We employ completely analogous notations for the classes $\prescript{}{\cfrk}{\Theta}^\et_{\Nfrk\pfrk^r}$.
\end{defn}

\begin{rmq}
In the definition of $ \prescript{}{\cfrk}{\vartheta}_{\Nfrk\pfrk^r}^\et$, we have tacitly used the fact that $U_p\prescript{}{\cfrk}{\vartheta}_{\Nfrk\pfrk^r} = \prescript{}{\cfrk \pfrkbar}{\vartheta}_{\Nfrk\pfrk^r} $ (see Lemma \ref{lemActionOfUp}).
\end{rmq}

\begin{rmq}
We note that the classes $\vartheta^\et_{\Nfrk\pfrk^{r}}(\psi)$ are linear combinations with coefficients in the values of $\psi$ of the classes $\prescript{}{\cfrk}{\vartheta}^\et_{\Nfrk\pfrk^{r}}$ by Lemma \ref{lemBasicCalculationSpecialisationCharacters}.
\end{rmq}

The next Lemma characterizes the image of these weight 2 classes in terms of the map $\Oh_{r}$ of Equation \ref{eqnOhtaFiniteLevelGeneral}, and universal unramified periods.

\begin{lem}
\label{lemOhtaAndEtaleClassesPbComp} Let $\psi$ be as in Definition \ref{defnWeight2Specialisations}, and $\Omega_{\psi^c} \in (\Z_{p,\psi}\otimes \breve{\Z}_p)^\times$ be the universal unramified period for the unramified module $\Z_{p,\psi}(\psi^c)$.
Then we have:
\[ \Oh_r( \vartheta_{\Nfrk\pfrk^r}^\et(\psi)) = \Omega_{\psi^c} \vartheta_{\Nfrk\pfrk^r}(\psi).\]
Moreover, if $M_{\Nfrk\pfrk^r}$ is the $\Zp$-span of the modular forms $\prescript{}{\cfrk}{\vartheta}_{\Nfrk\pfrk^r}$ where $\cfrk$ ranges over a set of representatives of $\Cl_\Kcal^{\Nfrk\pfrk^r}$ co-prime to $\Nfrk\pfrk$, and we endow it with the unramified action of $G_{\Qp}$ determined by $\Frob_p \cdot\prescript{}{\cfrk}{\vartheta}_{\Nfrk\pfrk^r} = \prescript{}{\cfrk\pfrkbar}{\vartheta}_{\Nfrk\pfrk^r}$, and $\Omega_{\Nfrk\pfrk^r}$ is the universal unramified period for $M_{\Nfrk\pfrk^r}$, then we have:
\[ \Oh_r( \prescript{}{\cfrk}{\vartheta}_{\Nfrk\pfrk^r}^\et) = \Omega_{\Nfrk\pfrk^r}\prescript{}{\cfrk}{\vartheta}_{\Nfrk\pfrk^r}.\]

\end{lem}
\begin{proof}
The first relation follows immediately from the definitions and the properties of $W$ (see \ref{rmqRecipeInverseIntoDirect}).
The second follows in exactly the same manner; one can also invoke the first and Lemma \ref{lemBasicCalculationSpecialisationCharacters}.
\end{proof}

We now record the natural $G_\Kcal$ Galois action on these \'etale classes.
The proof is a direct consequence of the Definitions.

\begin{lem}
\label{lemGaloisActionInWt2Theta} For all $\sigma \in G_\Kcal$, we have:
\[ \sigma \cdot \vartheta_{\Nfrk\pfrk^r}^\et(\psi) = \psi^c(\sigma)\vartheta_{\Nfrk\pfrk^r}^\et(\psi).\]
In particular, the $G_\Kcal$ action on $\prescript{}{\cfrk}{\vartheta}_{\Nfrk\pfrk^r}^\et$ is unramified away from $\bar \Nfrk \bar \pfrk$, and for all fractional ideals $\afrk$ co-prime to $\bar \Nfrk \bar \pfrk$, we have:
\[ \sigma_{\afrk} \cdot \prescript{}{\cfrk }{\vartheta}_{\Nfrk\pfrk^r}^\et = \prescript{}{\cfrk \bar \afrk}{\vartheta}_{\Nfrk\pfrk^r}^\et\]
\end{lem}

We conclude this subsection by analyzing the action of the diamond operators on $\prescript{}{\cfrk}{\vartheta}_{\Nfrk \pfrk^r}^\et$.

\begin{lem}
\label{lemActionOfDiamondOperatorsOnBasicTheta} Let $d$ be an integer co-prime to $Np$ and $\langle d \rangle \in \Lambda_{D,N}$ be a group-like element.
Then, we have:
\[ \langle d \rangle \cdot \prescript{}{\cfrk}{\vartheta}_{\Nfrk\pfrk^r}^\et = d^{-1}\varepsilon_{\Kcal/\Q}(d) \prescript{}{d\cfrk}{\vartheta}_{\Nfrk\pfrk^r}^\et = \varepsilon_{\Kcal/\Q}(d) \prescript{}{\cfrk}{\vartheta}^\et_{d^{-1}/\Nfrk\pfrk^r}. \]
\end{lem}
\begin{proof}
Identify $\Lambda_{D,N}$ with $\Zp\llbracket \Gal(\Q(\zeta_{Np^\infty})/\Q)\rrbracket$ via $d \mapsto \sigma_{d\Z}$.
Then the action of $\langle d \rangle$ on $ \overset{\leftarrow}{\Theta}^\et_{\Nfrk\pfrk^\infty}$, is given by the action of $\Neb_{\Nfrk}(\langle d\rangle)= \varepsilon_{\cyc}^{-1}\varepsilon_{\Kcal/\Q}(d)\cdot \sigma_{d\Ocal_\Kcal}$ by the diamond relation following Definition~\ref{defnSubModuleCMCan}.
The result then follows at once by Definition of $\prescript{}{\cfrk}{\vartheta}_{\Nfrk\pfrk^r}^\et$.
\end{proof}

\subsubsection{Conjugate theta classes}
\label{subsecConjugateTheta}

In this subsection, we define certain twisted variants of the theta classes in weight 2 of Definition \ref{defnWeight2Specialisations}.

\begin{defn}
\label{defnConjugateThetaClasses} Let $\tilde{c} \in G_{\Q}$ be the 'complex conjugation' element, whose choice is fixed by $\iota_\infty$.
Let $\psi$ be as in Definition \ref{defnWeight2Specialisations}.
We define for any $x\in \Kcal$ co-prime to $\Nfrk \pfrk$:
\[ \prescript{}{\cfrk}{\vartheta}_{x/\Nfrk\pfrk^r}^{\et,c} \defeq \tilde{c} \cdot \prescript{}{\cfrk}{\vartheta}_{x/\Nfrk\pfrk^r}^\et, \quad \text{and} \quad \vartheta_{\Nfrk\pfrk^r}^{\et,c}(\psi) = \tilde{c} \cdot \vartheta_{\Nfrk\pfrk^r}^\et(\psi). \]
\end{defn}

We note that by Lemma \ref{lemGaloisActionInWt2Theta}, $G_\Kcal$ acts via $\psi$ on $ \vartheta_{\Nfrk\pfrk^r}^{\et,c}(\psi)$.

Let \(X\) be a variety over \(\mathbb Q\), and write \(\bar X=X_{\bar{\mathbb Q}}\) and \(\Lambda_n=\mathbb Z/p^n\mathbb Z\).
For each \(n\), the sheaf \(\mu_{p^n}\) on \(\bar X_{\et}\) is the constant \(\Lambda_n\)-module sheaf associated with the free rank-one \(\Lambda_n\)-module \(\mu_{p^n}(\bar{\mathbb Q})\).
Hence, by the standard finite-level tensor formula for constant rank-one coefficients \cite[Remark 14.4]{MilneLEC}, there is a canonical isomorphism
\[
    \Hrm^i_{  \et}(\bar X,\mu_{p^n})
    \simeq
    \Hrm^i_{  \et}(\bar X,\Lambda_n)
       \otimes_{\Lambda_n} \mu_{p^n}(\bar{\mathbb Q}).
    \]
This isomorphism is functorial in \(X\) and compatible with the transition maps in \(n\).
Moreover it is \(G_{\mathbb Q}\)-equivariant, where \(G_{\mathbb Q}\) acts on the first factor on the right-hand side via its natural action on \(\bar X\), and on the second factor through the cyclotomic character.
Passing to the inverse limit over \(n\) gives the canonical identification
\[
    \Hrm^i_{  \et}(\bar X,\mathbb Z_p(1))
    =
    \varprojlim_n \Hrm^i_{  \et}(\bar X,\mu_{p^n})
    \simeq
   \varprojlim_n \Hrm^i_{  \et}(\bar X,\mathbb Z/p^n\mathbb Z)
       \otimes_{\mathbb Z_p} \mathbb Z_p(1),
    \]
i.e.
\begin{equation}\label{eqnPassingTheTwistOutside}
        can : \, \Hrm^i_{  \et}(\bar X,\mathbb Z_p(1))
    \simeq
    \Hrm^i_{  \et}(\bar X,\mathbb Z_p)(1).
    \end{equation}

\begin{defn}
\label{defnInverseWeight2Specialisations} Let $\psi$ and $x$ be as in Definition \ref{defnWeight2Specialisations}.
We define:
\[ \prescript{}{\cfrk}{\vartheta}^{\et,-1}_{x/\Nfrk\pfrk^r} \defeq can( \prescript{}{\cfrk}{\vartheta}^{\et,c}_{x/\Nfrk\pfrk^r}) \in \Hrm^1(X^1(Np^r)_{/\Qbar}, \Zp).\]
Here $\Hrm^1(X^1(Np^r)_{/\Qbar}, \Zp)(1)$ is identified with $\Hrm^1(X^1(Np^r)_{/\Qbar}, \Zp)$ by the trivialization $\zetau_p$ of $\Zp(1)$; this identification is not $G_\Q$-equivariant, and is the source of the factor $\varepsilon_{\cyc}^{-1}$ in Lemma \ref{lemGaloisActionTwistedConjugateTheta}.
\end{defn}

\begin{lem}
\label{lemGaloisActionTwistedConjugateTheta} The $G_\Kcal$ action on $\prescript{}{\cfrk}{\vartheta}^{\et,-1}_{\Nfrk\pfrk^r}$ is unramified away from $\Nfrk p$.
For all fractional ideals $\afrk$ co-prime to $ \Nfrk p$, we have,
\[ \sigma_{\afrk}^{-1}\cdot \prescript{}{\cfrk}{\vartheta}^{\et,-1}_{\Nfrk\pfrk^r} =N(\afrk) \prescript{}{\cfrk \afrk^{-1}}{\vartheta}^{\et,-1}_{\Nfrk\pfrk^r}=  \prescript{}{\cfrk \bar \afrk}{\vartheta}^{\et,-1}_{N(\afrk)/\Nfrk\pfrk^r}.\]
\end{lem}
\begin{proof}
Since the $G_\Kcal$ action is unramified away from $\Nfrk \pfrk$ on $ \prescript{}{\cfrk}{\vartheta}^{\et,c}_{\Nfrk\pfrk^r}$, and by definition of $can$, we have, for all $\afrk$ co-prime to $\Nfrk p$:
\begin{align*} 
        can^{-1}(\sigma_{\afrk}\cdot \prescript{}{\cfrk}{\vartheta}^{\et,-1}_{\Nfrk\pfrk^r}) 
                            & =  \varepsilon_{\cyc}^{-1}(\sigma_{\afrk}) \sigma_{\afrk} \prescript{}{\cfrk}{\vartheta}^{\et,c}_{\Nfrk\pfrk^r}\\
                            & = N(\afrk)^{-1} \prescript{}{\cfrk \afrk}{\vartheta}^{\et,c}_{\Nfrk\pfrk^r}\\
                            & = \prescript{}{\cfrk \bar \afrk^{-1}}{\vartheta}^{\et,c}_{N(\afrk)^{-1}/\Nfrk\pfrk^r}.
        \end{align*}
\end{proof}

It will be convenient for us to fix a 'branch' of the family of theta series $ \prescript{}{\cfrk}{\vartheta}^{\et,-1}_{\Nfrk\pfrk^r}$.

\begin{defn}
\label{defnInverseBranchWithCharacter} Recall that the characters $\epsilon_{\pfrk},\epsilon_{\pfrkbar}: G_\Kcal \to \Ocal^\times$ are the characters defined in Equation \ref{eqnCycloForK}.
Let $\tau$ be a character of $\Cl_\Kcal^\pfrk$, we define:
\[ \vartheta^{\et,-1}_{\pfrk}(\tau) \defeq can (\vartheta_{\pfrk}^{\et,c}(\epsilon_{\pfrk}\tau)) \in \Hrm^1_{\et}(X^1(\Delta_{\Kcal} p)_{/\Qbar}, \Ocal),\]
where $\Delta_{\Kcal}$ is the absolute discriminant of $\Kcal$.
Then, for all $\sigma \in G_\Kcal$, we have:
\begin{equation}\label{eqnDefnInverseBranchGalois}
           \sigma\cdot\vartheta^{\et,-1}_{\pfrk}(\tau) = \varepsilon_{\cyc}^{-1} \epsilon_{\pfrk} \tau(\sigma) \vartheta^{\et,-1}_{\pfrk}(\tau) = \omega_{\cyc}^{-1}\epsilon_{\pfrkbar}^{-1}\tau(\sigma) \vartheta^{\et,-1}_{\pfrk}(\tau). 
       \end{equation}
\end{defn}

\begin{rmq}
\label{rmqLinearCombinationsOfEtaleClasses} We note that by Lemma \ref{lemBasicCalculationSpecialisationCharacters}, the classes $ \vartheta^{\et,-1}_{\pfrk}(\tau)$ are linear combinations with coefficients in the values of $\epsilon_{\pfrk}\tau$ of the classes $ \prescript{}{\cfrk}{\vartheta}^{\et,-1}_{\pfrk}$
\end{rmq}

\subsubsection{Absolute Theta class}
\label{sectionAbsoluteTheta}

The aim of this section is to construct absolute \'etale classes out of the geometric \'etale classes of Definition \ref{defnWeight2Specialisations} and Definitions \ref{defnInverseWeight2Specialisations}, \ref{defnInverseBranchWithCharacter}.
The classes of Definitions \ref{defnInverseWeight2Specialisations}, \ref{defnInverseBranchWithCharacter} will play a purely auxiliary role, that will 'kill' the infinite order part of the $G_\Kcal$ action on the Theta classes \ref{defnWeight2Specialisations}.

\begin{lem}
\label{lemAuxiliaryPrimesIfNeeded} There exist infinitely many rational primes $\ell$ inert in $\Kcal$ such that $\ell \not \equiv -1 \mod p$.
\end{lem}
\begin{proof}
Indeed, if $p >3$, the assertion follows from consideration of Dirichlet densities.
If $p = 3$, it is a consequence of quadratic reciprocity and the assumption $p \nmid 2\Delta_{\Kcal}$.
\end{proof}

\begin{defn}
\label{defnBasicPullBackCompatibleTheta} Let $\cfrk$ and $\cfrk'$ be fractional ideals of $\Kcal$ co-prime to $\Nfrk\pfrk$.
Let $\Sigma^1(Np^r) = X^1(Np^r)\times_{\Q} X^1(\Delta_{\Kcal} p)$.
Let $\pr_1$ and $\pr_2$ be the projections onto the first and second factor respectively.
We define
\[ \prescript{\cfrk'}{\cfrk}{\bm{\vartheta}}^\et_{\Nfrk \pfrk^r} \defeq \pr_1^* \prescript{}{\cfrk}{\vartheta}_{\Nfrk\pfrk^r}^\et \cup \pr_2^* \prescript{}{\cfrk'}{\vartheta}^{\et,-1}_{\pfrk} \in \Hrm^2_\et(\Sigma^1(Np^r)_{/\Qbar}, \Zp(1)).\]
We also define, for $\tau$ a character of $\Cl_\Kcal^\pfrk$ and for $x \in(\Ocal_\Kcal/\Nfrk\pfrk^r)^\times$ as in Definition \ref{defnInverseBranchWithCharacter},
\[ \prescript{\tau}{\cfrk}{\bm{\vartheta}}^\et_{x/\Nfrk \pfrk^r} \defeq \pr_1^* \prescript{}{\cfrk}{\vartheta}_{x/\Nfrk\pfrk^r}^\et \cup \pr_2^* {\vartheta}^{\et,-1}_{\pfrk}(\tau) \in\Hrm^2_\et(\Sigma^1(Np^r)_{/\Qbar}, \Ocal(1)).\]
When $\tau =1$ and/or $x = 1$, we simply omit it from the notation, as usual.
\end{defn}

For a prime $\ell$ co-prime to $Np$ as in the previous Lemma, the cohomological correspondences $T_\ell^{(1)} \defeq T_\ell \boxtimes 1$ and $T_\ell^{(2)} \defeq 1 \boxtimes T_\ell$ act\footnote{via action on the first and the second factors of $\Sigma^1(Np^r)$} on $\Hrm_\et^\bullet(\Sigma^1(Np^r)_{/\Q}, \Zp(1))$ compatibly with the K\"unneth decomposition after base change to $\Qbar$.
For $X$ a connected modular curve, we notice that $T_\ell, T'_\ell$ act as multiplication by $\ell + 1$ on $\Hrm^i_\et(X , \Zp)$ for $i = 0,2$.
So we define
\[e^{(i)}_{T_\ell} \defeq \lim_{n\to \infty} \left(1 - T^{(i)}_\ell/(\ell+1)\right)^{n!} \in \Zp\Big[\End(\Hrm_\et^\bullet(\Sigma^1(Np^r)_{/\Q}, \Zp(1))\Big]\]
{for} $\ell \not \equiv - 1 \mod p$, and $i = 1, 2$.

\begin{thm}[Absolute Theta Classes]
\label{thmAbsoluteTheta} For any fractional ideals $\cfrk, \cfrk'$ co-prime to $\Nfrk \pfrk$, the class
\[ \prescript{\cfrk'}{\cfrk}{\bm{\vartheta}}^\et_{\Nfrk \pfrk^r}\in \Hrm^2_\et\big(\Sigma^1(Np^r)_{/\Qbar}, \Zp(1)\big) \]
is invariant under $\Gal\big(\Qbar/\Kcal[\bar\Nfrk \pfrkbar^r\pfrk]\big)$ and admits a unique lift in absolute \'etale cohomology
\[  \prescript{\cfrk'}{\cfrk}{\bm{\vartheta}}^{\abs}_{\Nfrk \pfrk^r} \in \Hrm^2_\et(\Sigma^1(Np^r)_{/\Kcal[\bar\Nfrk \pfrkbar^r \pfrk]}, \Zp(1))\]
that is invariant under the idempotent $e^{(3)}_{T_\ell} \defeq e^{(1)}_{T_\ell}e^{(2)}_{T_\ell}$ for any prime $\ell\nmid N$ as in Lemma \ref{lemAuxiliaryPrimesIfNeeded}.
Moreover, analogous statements hold for the class $ \prescript{\tau}{\cfrk}{\bm{\vartheta}}^\et_{\Nfrk \pfrk^r}$, with absolute lifts $\prescript{\tau}{\cfrk}{\bm{\vartheta}}^{\abs}_{\Nfrk \pfrk^r}$.
The lifts are independent of the chosen auxiliary prime $\ell$.
\end{thm}
\begin{proof}
The invariance of the class under $\Gal\big(\Qbar/\Kcal[\bar\Nfrk\bar\pfrk^r\pfrk]\big)$ follows by combining Lemma \ref{lemGaloisActionTwistedConjugateTheta} and Lemma \ref{lemGaloisActionInWt2Theta}.

We now prove the claim about the uniqueness of the lift.
Consider the Leray Serre spectral sequence
\[ E_2^{i,j} = \Hrm^i( {\Kcal[\bar\Nfrk \bar\pfrk^r\pfrk]}, \Hrm^j_{\et}\big(\Sigma^1(Np^r)_{/\Qbar}, \Zp(1) \big) \Rightarrow \Hrm^{i+j}\big( \Sigma^1(Np^r)_{/\Kcal[\bar\Nfrk \bar \pfrk^r\pfrk]}, \Zp(1)\big).\]
Note that $e^{(3)}_{T_\ell}$ kills $\Hrm^j_{\et}\big(\Sigma^1(Np^r)_{/\Qbar}, \Zp(1) \big)$, except when $j =2$ in which case
\[ e^{(3)}_{T_\ell}\Hrm^2_{\et}\big(\Sigma^1(Np^r)_{/\Qbar}, \Zp(1) \big) =  e_{T_\ell} \Hrm^1_{\et}\big(X^1(Np^r)_{/\Qbar}, \Zp(1) \big) \otimes e_{T_\ell}\Hrm^1_{\et}(X^1(\Delta_{\Kcal} p)_{/\Qbar}, \Zp).\]
We deduce that
\[e^{(3)}_{T_\ell}\Hrm^{2}\big( \Sigma^1(Np^r)_{/\Kcal[\bar\Nfrk \bar \pfrk^r\pfrk]}, \Zp(1)\big) = e^{(3)}_{T_\ell}E_2^{0,2}.\]
Since $\prescript{\cfrk'}{\cfrk}{\bm{\vartheta}}^\et_{\Nfrk \pfrk^r} \in E_2^{0,2}$ is fixed by $e_{T_\ell}^{(3)}$, it consequently admits a unique lift in $e^{(3)}_{T_\ell}\Hrm^{2}\big( (X^1(Np^r) \times X^1(\Delta_{\Kcal}p))/\Kcal[\bar\Nfrk \bar \pfrk^r\pfrk], \Zp(1)\big)$; concluding the proof.
The statement about $\prescript{\tau}{\cfrk}{\bm{\vartheta}}^\et_{\Nfrk \pfrk^r}$ follows from Remark \ref{rmqLinearCombinationsOfEtaleClasses}.
The independence from the chosen auxiliary prime follows from the fact that the geometric \'etale class is fixed by $e_{T_{\ell_1}}^{(3)}e_{T_{\ell_2}}^{(3)}$.
\end{proof}

We conclude this subsection by studying the compatibilities of these classes as level varies.

\begin{prop}[Norm relations]
\label{propLevelCompatibility} Let $\Nfrk$ be an integral ideal co-prime to $\pfrk$, $\qfrk\nmid p\Delta_{\Kcal}$ a prime of $\Kcal$ and $r \geq 1$ be an integer.
Write $Q = N_{\Kcal/\Q}(\qfrk)$.
Let $\proj_{\qfrk}: \Sigma^1(NQp^r)_{/\Kcal[\bar \Nfrk \bar \qfrk\bar \pfrk^r\pfrk]} \to \Sigma^1(NQp^r)_{/\Kcal[\bar \Nfrk \bar \pfrk^r\pfrk]}$ be the natural projection.
We have the following relation:
\[ (\proj_{\qfrk})_* \prescript{\cfrk'}{\cfrk}{\bm{\vartheta}}^{\abs}_{\Nfrk \qfrk \pfrk^r} = \begin{cases}
        \pi_Q^*  \prescript{\cfrk'}{\cfrk}{\bm{\vartheta}}^{\abs}_{\Nfrk \pfrk^r} & \text{if } \qfrk |\Nfrk \pfrk^r \\
        \St_\qfrk^*  \prescript{\cfrk'}{\cfrk}{\bm{\vartheta}}^{\abs}_{\Nfrk \pfrk^r} & \text{otherwise},
    \end{cases}  \]
where $\pi_Q : \Sigma^1(NQp^r)\to \Sigma^1(Np^r)$ is the natural forgetful map and $\St_{\qfrk}^*$ is as in Proposition \ref{propTameRelationsClasses}.
\end{prop}
\begin{proof}
Both sides are fixed by $e_{T_\ell}^{(3)}$ for an auxiliary inert prime $\ell\nmid NQp$, so uniqueness of absolute lifts reduces the assertion to geometric classes.
For an Artin symbol $\sigma_{(\alpha)}$ in the relative ray class group, choose $\alpha\equiv1$ at $\pfrk$.
Its action on the auxiliary factor is multiplication by $\alpha^{-1}$, by Lemma~\ref{lemGaloisActionTwistedConjugateTheta}.
The trace of the tensor is therefore the trace of the first theta factor with this scalar weight.
Proposition~\ref{propTameRelationsClasses} gives $\St_\qfrk^*$ when $\qfrk\nmid\Nfrk$, and the forgetful pullback when $\qfrk\mid\Nfrk$.
Cupping with the auxiliary factor gives the required relation.
\end{proof}

\subsection{Variants of theta classes}

In this section, we introduce variants of the \'etale classes $ \prescript{\cfrk'}{\cfrk}{\vartheta}^{\et}_{\Nfrk\pfrk^r}$ that will be well-suited for our purposes.

\subsubsection{The $\pfrk$-system of Theta classes}
In this subsection we will consider twisted variants of the Theta classes of Definition \ref{defnBasicPullBackCompatibleTheta}.
Both the Galois action and the level structure will be slightly modified.

By Lemma \ref{lemChangingModelsModularCurves}, there is a canonical isomorphism
\[ V_{Np^r}: Y_1(Np^r)_{\Qbar} \overset{\sim}{\longrightarrow} Y^1(Np^r)_{\Qbar}. \]

This map induces an isomorphism
\[ V^*_{Np^r} : \Hrm^1_{\et}(Y^1(Np^r)/\Qbar, \Zp(1)) \overset{\sim}{\longrightarrow}  \Hrm^1_{\et}(Y_1(Np^r)/\Qbar, \Zp(1)).\]
By definition this isomorphism commutes with Hecke operators, and by Lemma \ref{lemChangingModelsModularCurves}, for any $x \in \Hrm^1_{\et}(Y^1(Np^r)/\Qbar, \Zp(1))$ and $\sigma \in G_{\Q}$ we have
\begin{equation}\label{eqnChangeInGaloisAction}
       \sigma^* V_{Np^r}^* (x) = V_{Np^r}^*(\langle \varepsilon_{\Ade}(\sigma)^{-1}\rangle\; \sigma^* x ) ,
   \end{equation}
where we recall that $\varepsilon_{\Ade}: G_\Q \to \hat{\Z}^\times$ is the cyclotomic character defined by the relation $\sigma(\zeta) = \zeta^{\varepsilon_{\Ade}(\sigma)}$, for any $\sigma \in G_\Q$ and root of unity $\zeta$.

The following definition introduces twisted versions of these theta classes, which will be trace compatible at $p$.
If $K$ is a compact open subgroup of $\GL_2(\Ade_f)$, we write
\begin{equation}\label{eqnDefCompactSurface}
        \Sigma(K) \defeq X(K)\times_{\Q} X^1(\Delta_{\Kcal} p).
    \end{equation}
We also write $\Sigma \begin{pmatrix} A & B \\ C& D \end{pmatrix} = X\begin{pmatrix} A & B \\ C& D \end{pmatrix} \times_{\Q}X^1(\Delta_{\Kcal} p)$; we write $\Sigma^1(N)$ and $\Sigma_1(N)$ for the similarly defined surfaces.

\begin{defn}[Twisted Theta classes]
\label{defnTwistedThetaClasses} Let $\cfrk$, $\cfrk'$ be fractional ideals coprime to $Np$.
For any integers $r \geq 1$ and $m \geq r$, define \footnote{Here all the operators act on the first factor $X(K)$ of the surface $\Sigma(K)$.}
\[\prescript{\cfrk'}{\cfrk}{\bm{\theta}}_{\Nfrk \pfrk^r,m}^\et  \defeq   w_{Np^m} \circ U_p^{-m} \circ V_{Np^m}^*\; \big( \prescript{\cfrk'}{\cfrk}{\bm{\vartheta}}_{\Nfrk \pfrk^r}^\et\big) \in \Hrm^2_{\et}\left( \Sigma \begin{pmatrix}
            1+Np^r\hat{\Z} & \hat{\Z}\\ N p^m\hat{\Z} & \hat{\Z}
        \end{pmatrix}_{/\Qbar}, \Zp(1) \right), \]
and similarly
\[\prescript{\tau}{\cfrk}{\bm{\theta}}_{\Nfrk \pfrk^r,m}^\et \defeq   w_{Np^m} \circ U_p^{-m} \circ V_{Np^m}^*\; \big(\prescript{\tau}{\cfrk}{\bm{\vartheta}}_{\Nfrk \pfrk^r}^\et\big) \in \Hrm^2_{\et}\left( \Sigma \begin{pmatrix}
            1+Np^r\hat{\Z} & \hat{\Z}\\ N p^m\hat{\Z} & \hat{\Z}
        \end{pmatrix}_{/\Qbar}, \Ocal(1) \right), \]
by replacing $\prescript{\cfrk'}{\cfrk}{\bm{\vartheta}}_{\Nfrk \pfrk^r}^\et $ with $\prescript{\tau}{\cfrk}{\bm{\vartheta}}_{\Nfrk \pfrk^r}^\et$.
Here, $w_{Np^m} \coloneq \psmallmatrix 0 & - N^{-1}p^{-m}\\ 1 & 0 \endpsmallmatrix \in \GL_2(\Ade_f),$ and all Hecke operators act on the first factor of the surface $\Sigma$.

\end{defn}

The following Lemma analyzes the Galois action on these twisted theta classes.

\begin{lem}
\label{lemGaloisActionOnTwistedTheta} The $G_\Kcal$-action on $\prescript{\cfrk'}{\cfrk}{\bm{\theta}}_{\Nfrk \pfrk^r,m}^\et$ is unramified away from $ N p$, and for all ideals $\afrk$ with norm co-prime to $N p$, we have:
\[\sigma_{\afrk}^{-1}\cdot \prescript{\cfrk'}{\cfrk}{\bm{\theta}}_{\Nfrk \pfrk^r,m}^\et =  \prescript{\afrk^{-1} \cfrk' }{\afrk \cfrk}{\bm{\theta}}_{\Nfrk \pfrk^r,m}^\et .\]
\end{lem}
\begin{proof}
Notice that the Galois action on $\prescript{}{\cfrk'}{\vartheta}^{\et,-1}_\pfrk$ is unramified away from $p$, and the Galois action on $ \prescript{}{\cfrk}{\vartheta}_{\Nfrk\pfrk^r}^\et$ is unramified away from $\bar \Nfrk \bar \pfrk$ by Lemma \ref{lemGaloisActionInWt2Theta}.
Since $V_{Np^m}$ twists the Galois action by $\langle \varepsilon_{\Ade}(\sigma)\rangle^{-1}$ (see Equation \eqref{eqnChangeInGaloisAction}), which is clearly only ramified at places above $Np$, it follows that the Galois action on $\prescript{\cfrk'}{\cfrk}{\bm{\theta}}_{\Nfrk \pfrk^r,m}^\et$ is unramified away from $N p$.

In what follows we write $v \coloneq V_{Np^m}$ for simplicity.
For all fractional ideals $\afrk$ as in the statement of the Lemma, we have by Lemma \ref{lemGaloisActionInWt2Theta} and the intertwining properties of $v$ recalled above,
\begin{equation}\label{eqnActionGaloisOnvNTheta}
        \sigma_\afrk^{-1} v^*\prescript{}{\cfrk}{\vartheta}_{\Nfrk\pfrk^r}^\et = v^* (\langle N(\afrk )\rangle \cdot \prescript{}{\cfrk \bar \afrk ^{-1}}{\vartheta}_{\Nfrk\pfrk^r}^\et) = N(\afrk)^{-1} v^*(\prescript{}{\cfrk \afrk}{\vartheta}^\et_{\Nfrk\pfrk^r}).
    \end{equation}
In the last equality, we have invoked Lemma \ref{lemActionOfDiamondOperatorsOnBasicTheta}.
We conclude by combining the above equation with Lemma \ref{lemGaloisActionTwistedConjugateTheta} to obtain the first claim.
\end{proof}

\begin{lem}[Galois invariance]
\label{lemGaloisInvariance} For any character $\tau$ of $\Cl_\Kcal^\pfrk$, and any fractional ideal $\afrk$ co-prime to $ N p$, we have:
\[ \sigma_\afrk \cdot \prescript{\tau}{\cfrk}{\bm{\theta}}_{\Nfrk \pfrk^r,m}^\et = \epsilon_{\pfrk}\tau(\sigma_\afrk) \prescript{\tau}{\cfrk \afrk^{-1}}{\bm{\theta}}_{\Nfrk \pfrk^r,m}^\et.\]
Moreover, the $G_\Kcal$-action on $\prescript{\tau}{\cfrk}{\bm{\theta}}_{\Nfrk \pfrk^r,m}^\et$ and $\prescript{\cfrk'}{\cfrk}{\bm{\theta}}_{\Nfrk \pfrk^r,m}^\et$ is unramified away from $\Nfrk \pfrk$, and $\Gal(\Qbar/\Kcal[\Nfrk \pfrk^r])$ fixes these classes.
\end{lem}

\begin{proof}
Combine Equation \eqref{eqnActionGaloisOnvNTheta} with the Equation at the bottom of Definition \ref{defnInverseBranchWithCharacter} to obtain:
\[ \sigma_\afrk^{-1} \cdot \prescript{\tau}{\cfrk}{\bm{\theta}}_{\Nfrk \pfrk^r,m}^\et =  N(\afrk)^{-1} \omega_{\cyc}\epsilon_{\pfrkbar} \tau^{-1} (\sigma_\afrk) \cdot \prescript{\tau}{\cfrk \afrk}{\bm{\theta}}_{\Nfrk \pfrk^r,m}^\et.\]
Now we invoke that $N(\afrk)^{-1}\omega_{\cyc}(\sigma_\afrk) \epsilon_{\pfrkbar}(\sigma_\afrk) = \epsilon_{\pfrk}^{-1}(\sigma_\afrk)$.
Substituting this relation, we obtain the formula of the Lemma.
The factor $\epsilon_{\pfrk}\tau(\sigma_\afrk)^{-1} \prescript{\tau}{\cfrk \afrk}{\bm{\theta}}_{\Nfrk \pfrk^r,m}^\et$ depends only on the class of ${\afrk}$ in $\Cl_\Kcal^{ \Nfrk \pfrk^r}$, if $r \geq 1$.
In fact, if $\afrk$ is replaced with $\afrk' \coloneq (\alpha)\afrk$ for some $\alpha \equiv 1 \mod \Nfrk \pfrk^r$, we have $\epsilon_{\pfrk}\tau(\sigma_{\afrk'}) = \alpha \cdot \epsilon_{\pfrk}\tau(\sigma_{\afrk})$, as $\epsilon_\pfrk$ is of infinity type $(1,0)$ and conductor $\pfrk$ while $\tau$ factors via $\Gal(\Kcal[\pfrk]/\Kcal)$.
On the other hand, we have $\prescript{\tau}{\cfrk \afrk'}{\bm{\theta}}_{\Nfrk \pfrk^r,m}^\et = \alpha \prescript{\tau}{\cfrk \afrk}{\bm{\theta}}_{\Nfrk \pfrk^r,m}^\et$ by Lemma \ref{lemChangeOfIndexIdeal} and the de Rham comparison.
Consequently, the action is visibly unramified away from $\Nfrk \pfrk$.
Combining this remark with Lemma \ref{lemGaloisActionOnTwistedTheta} and the fact that the classes $\prescript{\tau}{\cfrk}{\bm{\theta}}_{\Nfrk \pfrk^r,m}^\et$ are linear combinations of the classes $\prescript{\cfrk'}{\cfrk }{\bm{\theta}}_{\Nfrk \pfrk^r,m}^\et$ (and conversely after tensoring with $\Qp$), the claimed result follows.
Indeed, unramifiedness and invariance can be checked after inverting $p$, since the integral geometric cohomology is $p$-torsion-free.

\end{proof}

\begin{rmq}
\label{rmqLambdaModulePerspective} The results of the two above Lemmas can be deduced from an analysis at 'infinite' level.
Indeed, the classes $w_{Np^{r}} \circ U_p^{-r} \circ V_{Np^r}^*(\prescript{}{\cfrk}{\vartheta}_{\Nfrk\pfrk^r})^\et$ are the specialization of the 'big' \'etale class $V_{Np^\infty}^* \overset{\leftarrow}{\Theta}_{\Nfrk\pfrk^\infty}^\et$, where $V_{Np^\infty}^*=\varprojlim_r V_{Np^r}^*$.
We saw that the Galois action on $\overset{\leftarrow}{\Theta}_{\Nfrk\pfrk^\infty}^\et$ was via the universal character $\Psi_{\Nfrk\pfrk^\infty}^c$.
It follows that the Galois action on the class $V_{Np^\infty}^*\overset{\leftarrow}{\Theta}_{\Nfrk\pfrk^\infty}^\et$ is via the universal character $\Psi_{Np^\infty}^{-1}\Psi_{\Nfrk\pfrk^\infty}^c$, which is closely related to $\Psi_{\Nfrk\pfrk^\infty}$, up to weight normalization of the underlying $\Lambda_{\Nfrk\pfrk^\infty}$ module structures.
\end{rmq}

The following Proposition is proved in exactly the same manner as Theorem \ref{thmAbsoluteTheta}, and the proof is left to the reader.

\begin{prop}
\label{propAbsoluteTwistedClasses} For any fractional ideals $\cfrk, \cfrk'$ co-prime to $\Nfrk \pfrk$, the class
\[ \prescript{\cfrk'}{\cfrk}{\bm{\theta}}^\et_{\Nfrk \pfrk^r,m}\in \Hrm^2_{\et}\left( \Sigma \begin{pmatrix}
            1+Np^r\hat{\Z} & \hat{\Z}\\ N p^m\hat{\Z} & \hat{\Z}
        \end{pmatrix}_{/\Qbar}, \Zp(1) \right) \]
is invariant under $G_{\Kcal[\Nfrk\pfrk^r]}=\Gal(\Qbar/\Kcal[\Nfrk\pfrk^r])$ and admits a unique lift in absolute \'etale cohomology
\[  \prescript{\cfrk'}{\cfrk}{\bm{\theta}}^{\abs}_{\Nfrk \pfrk^r,m} \in \Hrm^2_{\et}\left( \Sigma \begin{pmatrix}
            1+Np^r\hat{\Z} & \hat{\Z}\\ N p^m\hat{\Z} & \hat{\Z}
        \end{pmatrix}_{/\Kcal[\Nfrk \pfrk^r  ]}, \Zp(1) \right)\]
that is invariant under the idempotent $e^{(3)}_{T_\ell} \defeq e^{(1)}_{T_\ell}e^{(2)}_{T_\ell}$ for any prime $\ell\nmid N$ as in Lemma \ref{lemAuxiliaryPrimesIfNeeded}.
Moreover, analogous statements hold for the class $ \prescript{\tau}{\cfrk}{\bm{\theta}}^\et_{\Nfrk \pfrk^r,m}$, with absolute lifts $\prescript{\tau}{\cfrk}{\bm{\theta}}^{\abs}_{\Nfrk \pfrk^r,m}$.
\end{prop}

\subsubsection{Trace relations of the $\pfrk$-system}

In this subsection, we analyze the compatibilities of the classes $ \prescript{\cfrk'}{\cfrk}{\bm{\theta}}^\et_{\Nfrk \pfrk^r,m}$ as the level varies.

\begin{lem}
\label{lemTwistedThetaTraceCompatible} Let the notation be as in Definition \ref{defnTwistedThetaClasses}, and consider the natural forgetful map
\[\pi_r^m: Y\begin{pmatrix} 1+Np^r\hat{\Z} & \hat{\Z}\\ Np^m\hat{\Z} &\hat{\Z}

        \end{pmatrix} \longrightarrow Y\begin{pmatrix} 1+Np^{r'}\hat{\Z} & \hat{\Z}\\ Np^{m'}\hat{\Z} &\hat{\Z}
        \end{pmatrix}\]
for integers $m \geq r $, and $ m' \geq r'\geq 1$, with $m ' \leq m$ and $r' \leq r$.
Then we have
\[ (\pi_r^m)_*\prescript{\cfrk'}{\cfrk}{\bm{\theta}}^\et_{\Nfrk \pfrk^r,m}=  \prescript{\cfrk'}{\cfrk}{\bm{\theta}}^\et_{\Nfrk \pfrk^{r'},m'}\]
\end{lem}
\begin{proof}
The assertion follows from the formulas in \cite[p.~69]{ohtaPadicEichlerShimuraIsomorphism1995} for the lower unipotent trace and Corollary \ref{corDiamondCompatibility} for the toric trace.
\end{proof}

The next Lemma studies the behavior of the theta classes under Galois trace.

\begin{lem}
\label{lemGaloisTraceTwistedTheta} For any integer $r> 1$, we have
\[ \sum_{\sigma \in \Gal(\Kcal[ \Nfrk \pfrk^r ]/\Kcal[ \Nfrk \pfrk^{r-1}])} \sigma^* \prescript{\cfrk'}{\cfrk}{\bm{\theta}}^\et_{\Nfrk \pfrk^r,m} = \pi_r^* \prescript{\cfrk'}{\cfrk}{\bm{\theta}}^\et_{\Nfrk \pfrk^{r-1},m},\]
where
\[ \pi_r : Y \begin{pmatrix} 1+ Np^{r} \hat{\Z} & \hat{\Z} \\ N p^m \hat{\Z} & \hat{\Z} \end{pmatrix} \longrightarrow Y \begin{pmatrix} 1+ Np^{r-1} \hat{\Z} &  \hat{\Z} \\ Np^m \hat{\Z} & \hat{\Z} \end{pmatrix}\]
is the natural forgetful map.
\end{lem}
\begin{proof}
This follows from the calculation in Lemma \ref{lemGaloisActionOnTwistedTheta}.
\end{proof}

The following Proposition is proved in exactly the same manner as Proposition \ref{propLevelCompatibility}, we therefore leave the proof to the reader.
\begin{prop}
\label{propLevelCompatibilityTwistedClasses} Let the notations be as in Proposition \ref{propLevelCompatibility}.
Assume $\qfrk\nmid p\Delta_{\Kcal}$ and put $Q'=Q$.
Let
\[\proj_{\qfrk}: \Sigma\begin{pmatrix} 1 + N Q p^r \hat{\Z} & \hat{\Z}\\ NQ'p^m\hat{\Z}& \hat{\Z} \end{pmatrix}_{/\Kcal[ \Nfrk\qfrk\pfrk^r]} \to \Sigma\begin{pmatrix} 1 + NQp^r \hat{\Z} & \hat{\Z}\\ NQ'p^m\hat{\Z}& \hat{\Z} \end{pmatrix}_{/\Kcal[ \Nfrk\pfrk^r]}\]
be the natural projection.
We have the relation:
\[ (\proj_{\qfrk})_* \prescript{\cfrk'}{\cfrk}{\bm{\theta}}^{\abs}_{\Nfrk \qfrk \pfrk^r,m} = \begin{cases}
        \pi_{Q'}^*  \prescript{\cfrk'}{\cfrk}{\bm{\theta}}^{\abs}_{\Nfrk \pfrk^r, m} & \text{if } \qfrk | \Nfrk\pfrk \\
        {\St}_\qfrk^*  \prescript{\cfrk'}{\cfrk}{\bm{\theta}}^{\abs}_{\Nfrk \pfrk^r,m} & \text{if } \qfrk \nmid  \Nfrk \pfrk,\\ 
    \end{cases}  \]
where $\pi_{Q'} : \Sigma\begin{pmatrix} 1 + NQp^r \hat{\Z} & \hat{\Z}\\ NQ'p^m\hat{\Z}& \hat{\Z} \end{pmatrix}\to \Sigma\begin{pmatrix} 1 + Np^r \hat{\Z} & \hat{\Z}\\ Np^m\hat{\Z}& \hat{\Z} \end{pmatrix}$ is the natural forgetful map, $\St_{\qfrk}^*$ is as in Proposition \ref{propTameRelationsClasses}.
\end{prop}

\subsubsection{Adding the cyclotomic variable: the full system}

The careful reader will have noticed that in both the classes $ \prescript{\cfrk'}{\cfrk}{\bm{\theta}}^\et_{\Nfrk \pfrk^r,m} $ and $\prescript{\cfrk'}{\cfrk}{\bm{\vartheta}}^\et_{\Nfrk \pfrk^r}$ the variation along the full $\Zp^2$ extension of $\Kcal$ is absent.
The aim of this subsection is to construct classes with this additional variation.
It will be mainly a central character construction.
We will use freely notation from Subsection \ref{subsectionTwistingOperators}.

\begin{defn}
\label{defnFullVariationTheta} Let $r\geq s\geq1$ be two integers, $\Nfrk$ an ideal prime to $p$, and $\cfrk,\cfrk'$ fractional ideals prime to $\Nfrk\pfrk$.
We define:
\[ \prescript{\cfrk'}{\cfrk}{\bm{\vartheta}}_{\Nfrk\pfrk^r\pfrkbar^s}^{\abs} \defeq u_{1/p^s}\circ U_p^{-s} ( \prescript{\cfrk'}{\cfrk}{\bm{\vartheta}}_{\Nfrk \pfrk^r}^{\abs}) = u_{1/p^s}(\prescript{\cfrk'}{\cfrk \pfrkbar^{-s}}{\bm{\vartheta}}_{\Nfrk\pfrk^r}^{\abs}).\]
We view $\prescript{\cfrk'}{\cfrk}{\bm{\vartheta}}_{\Nfrk\pfrk^r\pfrkbar^s}^{\abs} $ as an element:
\[ \prescript{\cfrk'}{\cfrk}{\bm{\vartheta}}_{\Nfrk\pfrk^r\pfrkbar^s}^{\abs} \in \Hrm^2_{\et}\left(\Sigma(U^1_{r,s}(N))_{/\Kcal[\bar \Nfrk \pfrkbar^r \pfrk]}, \Zp(1) \right) = \Hrm^2_{\et}\left(\Sigma\begin{pmatrix} 1 + Np^r\hat{\Z} & \hat{\Z}\\ Np^{r+s}\hat{\Z} & \hat{\Z}\end{pmatrix}_{/\Kcal[\bar \Nfrk  \pfrkbar^r \pfrk^s]}, \Zp(1) \right),\]
where the second equality follows by Equation \eqref{eqnConnComponentsTwistingOperators}.
When $r = s$, we write $ \prescript{\cfrk'}{\cfrk}{\bm{\vartheta}}_{\Nfrk p^r}^{\abs} $ for $ \prescript{\cfrk'}{\cfrk}{\bm{\vartheta}}_{\Nfrk\pfrk^r\pfrkbar^r}^{\abs}$.
\end{defn}

\begin{rmq}
In Definition \ref{defnFullVariationTheta}, the variable $s$ is a parameter for the cyclotomic variable.
We will however work very often with the classes for $r = s$, so the variable $r$ absorbs the variation along the full $\Zp^2$-extension of $\Kcal$.
\end{rmq}

We conclude this subsection by analyzing the compatibilities of the classes $\prescript{\cfrk'}{\cfrk}{\bm\vartheta}_{\Nfrk\pfrk^r\pfrkbar^s}^{\abs}$ as the level at $\pfrk$ varies.

\begin{prop}
\label{propNormRelationForFullThetaSystem} Let $\qfrk\nmid p\Delta_{\Kcal}$ be a prime of $\Kcal$, or $\qfrk = (p)$.
Otherwise let the notations be as in Proposition \ref{propLevelCompatibility}.
Let
\[\proj_{\qfrk}: \Sigma\begin{pmatrix} 1 + NQ p^r\hat{\Z} & \hat{\Z} \\ NQp^{2r}\hat{\Z} & \hat{\Z} \end{pmatrix}_{/\Kcal[\bar \Nfrk\bar \qfrk p^r]} \to \Sigma\begin{pmatrix} 1 + NQp^r\hat{\Z} & \hat{\Z} \\ NQp^{2r}\hat{\Z} & \hat{\Z} \end{pmatrix}_{/\Kcal[\bar \Nfrk p^r]}\]
be the natural projection if $\qfrk\nmid p$, and if $\qfrk = p$,
\[\proj_p: \Sigma\begin{pmatrix} 1 + N p^{r+1}\hat{\Z} & \hat{\Z} \\ Np^{2r+2}\hat{\Z} & \hat{\Z} \end{pmatrix}_{/\Kcal[\bar \Nfrk p^{r+1}]} \to \Sigma\begin{pmatrix} 1 + Np^{r+1}\hat{\Z} & \hat{\Z} \\ Np^{2r+2}\hat{\Z} & \hat{\Z} \end{pmatrix}_{/\Kcal[\bar \Nfrk p^{r}]}\]
is the natural projection.

We have the following relation:
\[ (\proj_{\qfrk})_* \prescript{\cfrk'}{\cfrk}{\bm{\vartheta}}^{\abs}_{\Nfrk \qfrk p^r} = \begin{cases}
        \pi_Q^*  \prescript{\cfrk'}{\cfrk}{\bm{\vartheta}}^{\abs}_{\Nfrk p^r} & \text{if } \qfrk | \Nfrk \\
        \St_\qfrk^*  \prescript{\cfrk'}{\cfrk}{\bm{\vartheta}}^{\abs}_{\Nfrk p^r} & \text{if $\qfrk \nmid \Nfrk p$},\\
        (\pi_1^r)^* \prescript{\cfrk'}{\cfrk}{\bm{\vartheta}}^{\abs}_{\Nfrk p^{r}} & \text{if } \qfrk = (p).
    \end{cases}  \]
where $\pi_Q : \Sigma\begin{pmatrix} 1 + NQ p^r\hat{\Z} & \hat{\Z} \\ NQp^{2r}\hat{\Z} & \hat{\Z} \end{pmatrix} \to \Sigma\begin{pmatrix} 1 + Np^r\hat{\Z} & \hat{\Z} \\ Np^{2r}\hat{\Z} & \hat{\Z} \end{pmatrix}$ is the natural forgetful map, $\St_{\qfrk}^*$ is as in Proposition \ref{propTameRelationsClasses}, and $\pi_1^r: \Sigma\begin{pmatrix} 1 + N p^{r+1}\hat{\Z} & \hat{\Z} \\ Np^{2r +2}\hat{\Z} & \hat{\Z} \end{pmatrix} \to \Sigma\begin{pmatrix} 1 + Np^r\hat{\Z} & \hat{\Z} \\ Np^{2r}\hat{\Z} & \hat{\Z} \end{pmatrix}$ is the degeneracy map whose pull-back on the upper half plane is $z \mapsto pz$.
\end{prop}
\begin{proof}
When $\qfrk \neq p$, the relation is a consequence of Proposition \ref{propLevelCompatibility}.
So we treat the case $\qfrk=(p)$, and put $k=r+1$ to write the trace from level $k$ to level $k-1$.
We decompose the projection as $\proj_p=\proj^{(2)}\circ\proj^{(1)}$, where $\proj^{(1)}$ is the projection for the extension $\Kcal[\bar \Nfrk p^k]\supset \Kcal[\bar \Nfrk p^{k-1}\pfrkbar]$ and $\proj^{(2)}$ is the projection for the extension $\Kcal[\bar \Nfrk \pfrkbar p^{k-1}]\supset \Kcal[\bar \Nfrk p^{k-1}]$.
By the remark following Equation \eqref{eqnConnComponentsTwistingOperators}, to compute the image of the class under $\proj^{(1)}$, we simply have to compute the trace along the diamond operators $\langle 1, d\rangle_{\mathrm{ad}}$, $d \in (1 + p^{k-1}\Zp)/(1+p^k\Zp)$ of the class $\prescript{\cfrk'}{\cfrk}{\bm{\vartheta}}_{\Nfrk p^k}^\et$.
By combining Equation \eqref{eqnDiamondAndTwistingRelation} and Equation \eqref{eqnEqualityOfOperatorsTwistAndUp}, we obtain
\[ (\proj^{(1)})_* \prescript{\cfrk'}{\cfrk}{\bm{\vartheta}}_{\Nfrk p^k}^\abs = \widetilde\pi_k^* u_{1/p^{k-1}} U_p^{-(k-1)} (\prescript{\cfrk'}{\cfrk}{\bm{\vartheta}}_{\Nfrk \pfrk^k}^\abs ).\]
Here $\widetilde\pi_k$ is the degeneracy map $z\mapsto pz$ from the common level on the left to level $\psmallmatrix 1+Np^k\hat\Z&\hat\Z\\Np^{2k-1}\hat\Z&\hat\Z\endpsmallmatrix$.
It remains to compute $(\proj^{(2)})_*$; Proposition \ref{propLevelCompatibility} does not apply here, since it concerns tame primes.
The Galois group of the extension defining $\proj^{(2)}$ is generated by the Artin symbols $\sigma_{(d)}$ of rational integers $d>0$ with $d\equiv1\pmod{\Delta_{\Kcal}Np^{k-1}}$, where $d$ runs over representatives of $(1+p^{k-1}\Zp)/(1+p^k\Zp)$: the inclusion $1+p^k\Zp\hookrightarrow1+p^k\Ocal_{\Kcal}$ induces an isomorphism after completion at $\pfrkbar$, as in the proof of Corollary \ref{corDiamondCompatibility}.
Such a $\sigma_{(d)}$ restricts to $\sigma_{d^2}$ on $\Q(\zeta_{p^\infty})$, hence is trivial on $\Q(\zeta_{p^{k-1}})$ and commutes with $u_{1/p^{k-1}}$, $U_p$ and $\widetilde\pi_k^*$.
On the first factor, Lemma \ref{lemGaloisActionInWt2Theta} and Lemma \ref{lemActionOfDiamondOperatorsOnBasicTheta} give $\sigma_{(d)}\cdot\prescript{}{\cfrk}{\vartheta}^\et_{\Nfrk\pfrk^k}=\prescript{}{\cfrk d}{\vartheta}^\et_{\Nfrk\pfrk^k}=d\,\varepsilon_{\Kcal/\Q}(d)\langle d\rangle_p\,\prescript{}{\cfrk}{\vartheta}^\et_{\Nfrk\pfrk^k}$.
On the auxiliary factor, \eqref{eqnDefnInverseBranchGalois}, together with $\varepsilon_{\cyc}(\sigma_{(d)})=d^2$ and $\epsilon_\pfrk(\sigma_{(d)})=d\,\omega_\pfrk(d)=d$ (see the formulas following \eqref{eqnCycloForK}), shows that $\sigma_{(d)}$ acts by $d^{-1}$; the classes with $\cfrk'$ are linear combinations of these by Remark \ref{rmqLinearCombinationsOfEtaleClasses}.
Since $\varepsilon_{\Kcal/\Q}(d)=1$, the element $\sigma_{(d)}$ acts on $\prescript{\cfrk'}{\cfrk}{\bm{\vartheta}}^\et_{\Nfrk\pfrk^k}$ through the diamond operator $\langle d\rangle_p$ on the first factor.
Corollary \ref{corDiamondCompatibility}, transported to \'etale classes by Lemma \ref{lemOhtaAndEtaleClassesPbComp}, therefore gives
\[ \sum_{d}\sigma_{(d)}\cdot\prescript{\cfrk'}{\cfrk}{\bm{\vartheta}}^\et_{\Nfrk\pfrk^k}=\sum_{d}\langle d\rangle_p\,\prescript{\cfrk'}{\cfrk}{\bm{\vartheta}}^\et_{\Nfrk\pfrk^k}=\pi^*\prescript{\cfrk'}{\cfrk}{\bm{\vartheta}}^\et_{\Nfrk\pfrk^{k-1}}, \]
where $\pi$ is the natural forgetful map.
After applying $u_{1/p^{k-1}}U_p^{-(k-1)}$, its pullback followed by $\widetilde\pi_k^*$ is $(\pi_1^{k-1})^*$.
The uniqueness of absolute lifts in Theorem \ref{thmAbsoluteTheta} passes this relation to the absolute classes, which concludes the calculation.

\end{proof}

\subsubsection{Comments on de Rham comparison}

In this section we compute the images of the (geometric) \'etale theta classes constructed in the previous sections.
For the $q$-expansions below put $\Q_{p,r}=\Qp(\zeta_{Np^r})$.

We first recall the relevant comparison isomorphism.
For any algebraic variety $X$ defined over $\Qp$, the basic comparison theorem of Faltings--Tsuji affords a canonical map
\begin{equation}\label{eqnEtaleDeRhamComparison} \prescript{}{X}{\comp_\et^{\dR}}: \BdR^+ \otimes_{\Qp}\Hrm^i_{\et}(X_{/\Qpbar}, \Qp) \overset{\sim}{\longrightarrow} \Filt^0\big(\BdR \otimes_{\Qp}\Hrm^i_{\dR}(X/\Qp)\big),\end{equation}
where $\Hrm^i_{\dR}(X/\Qp)$ denotes the de Rham cohomology of $X$ seen as a variety defined over $\Qp$ (\cite{faltingsPAdicHodgeTheory1988}, see also \cite{Scholze_2013}).
We denote by $\prescript{}{X}{\comp_{\dR}^\et}$ the inverse of this comparison map.
We will often omit the prescript $X$ from the notation, as the underlying variety $X$ will be clear from the context.

\paragraph{Changing models and functoriality.}
In this paragraph, we comment on how the de Rham comparison isomorphism of Equation \ref{eqnEtaleDeRhamComparison} interacts with isomorphisms between base changes of varieties.
Let $X$ and $Y$ be varieties defined over $\Qp$.
Let $F$ be a finite extension of $\Qp$ and assume there exists an isomorphism between base changes:
\[ v : X\times_{\Qp}F \xrightarrow{\; \sim \; } Y \times_{\Qp} F.\]
Then of course $v$ induces isomorphisms $ v^*: \Hrm^i_\et(Y_{/\Qpbar}, \Qp) \simeq \Hrm^i_\et(X_{/\Qpbar}, \Qp)$ and $v^* : \Hrm^i_{\dR}(Y/\Qp) \otimes_{\Qp} F \simeq \Hrm^i_{\dR}(X_F/F) $.
Since $\Hrm^i_{\dR}(X_F/F) = \Hrm^i_{\dR}(X/\Qp)\otimes_{\Qp}F$, by functoriality of the Faltings--Tsuji isomorphism, there is a commutative diagram:
\begin{equation}\label{eqnDiagramCommutationWithBCIso}
      \begin{tikzcd}[column sep = huge]
          \BdR^+ \otimes \Hrm^i_\et(Y/\Qpbar, \Qp) \arrow[r, " \prescript{}{Y}{\comp_{\et}^{\dR}}" ]\arrow[d, "v^*"]& \Filt^0(\BdR \otimes_{\Qp} \Hrm^i_{\dR}(Y/\Qp)) \arrow[d, "v^*"]\\
          \BdR^+ \otimes \Hrm^i_\et(X/\Qpbar, \Qp) \arrow[r, " \prescript{}{X}{\comp_{\et}^{\dR}}" ]& \Filt^0(\BdR \otimes_{\Qp} \Hrm^i_{\dR}(X/\Qp)),
      \end{tikzcd}
  \end{equation}
where all arrows are isomorphisms.
We will apply this principle for modular curves and the isomorphisms of Lemma \ref{lemChangingModelsModularCurves}.

\paragraph{de Rham comparison of Theta classes.}

\begin{defn}
\label{defnDeRhamCompForAuxTheta} We define $\prescript{}{\cfrk}{\bar \vartheta} \in \Hrm^1_{\dR}(X^1(\Delta_{\Kcal} p)/\Qp)\otimes_{\Qp} \breve{\Q}_p(\zeta_p)$, as the unique class such that
\[ \comp_{\et}^{\dR}(\prescript{}{\cfrk}{\vartheta}^{\et,-1}_\pfrk) = \prescript{}{\cfrk}{\bar \vartheta}.\]
Indeed, by Lemma \ref{lemGaloisActionTwistedConjugateTheta}, we see immediately that the $G_{\Qp}$ action on $\prescript{}{\cfrk}{\vartheta}^{\et,-1}_\pfrk $ factors via the $p$-adic completion of $\iota_p(\Kcal[ \pfrkbar^\infty \pfrk])$, which is contained in $\breve{\Q}_p(\zeta_p)$.
We define analogously $\bar\vartheta(\tau)$ with coefficients in $\Ocal[1/p]\otimes_{\Qp}\breve\Q_p(\zeta_p)$ as the unique de Rham class such that $\comp_{\et}^{\dR}(\vartheta_{\pfrk}^{\et,-1}(\tau)) = \bar \vartheta(\tau).$
\end{defn}

\begin{lem}
\label{lemDeRhamComparisonForBasicTheta} We have:
\[ \comp_{\et}^{\dR}(\prescript{\cfrk'}{\cfrk}{\bm{\vartheta}}^{\et}_{\Nfrk\pfrk^r}) = (\pr_1^* \Omega_{\Nfrk\pfrk^r}  \prescript{}{\cfrk}{\vartheta}_{\Nfrk\pfrk^r}) \cup \pr_2^*\prescript{}{\cfrk'}{\bar \vartheta}.\]
Here, $\pr_1$ (resp. $\pr_2$) is the projection of $\Sigma^1(Np^r) = X^1(Np^r)\times X^1(\Delta_{\Kcal} p)$ onto the first (resp. second) factor, and we view $\prescript{}{\cfrk}{\vartheta}_{\Nfrk\pfrk^r}$ as an element of $\Hrm^0(X^1(Np^r)_{/\Qp}, \Omega^1_{X^1(Np^r)})$ with $q$-expansion at the infinity cusp given by Equation \eqref{eqnBasicThetaQExp}.
\end{lem}
\begin{proof}
This Lemma is a clear consequence of the fact that $\comp_{\et}^{\dR}$ is compatible with cup-products, and the compatibility of $\Oh_r$ with $\comp_{\et}^{\dR}$.
\end{proof}

\begin{defn}
\label{defnTwistedThetaSeriesQExp} We define the Theta series $\prescript{}{\cfrk}{\Theta}_{x/\Nfrk \pfrk^r} \coloneq w_{Np^r}\circ U_p^{-r}\prescript{}{\cfrk}{\vartheta}_{x/\Nfrk \pfrk^r}$, which has $q$-expansion at the infinity cusp given by

\begin{equation}\label{eqnThetaQExpTwisted}
          -i \Delta_{\Kcal}^{1/2} N(\cfrk) \cdot p^{-r}
        \sum_{\alpha\in(\bar \cfrk \bar \ffrk )^{-1} \pfrkbar^{-r}\pfrk^r}
        \alpha\,\ebf_{\ffrk\pfrk}(x \bar\alpha)
        q^{ N N(\cfrk \alpha)},
        \end{equation}
where $\ffrk = \Nfrk\dfrk_{\Kcal}$, $\ffrk_r \coloneq \ffrk \pfrk^r$ and
\[N =  N_{\Kcal/\Q}(\ffrk) = \Delta_{\Kcal} \cdot N_{\Kcal/\Q}(\Nfrk)\]
Here, for a place $v$ of $\Kcal$ of residue characteristic $\ell$, $\ebf_v: \Kcal_v \to \Cp^\times$ is the unique additive character of $\Kcal_v$ such that $\ebf_v = \ebf_\ell \circ \Tr_{\Kcal_v/\Q_\ell}$ with $\ebf_ \ell$ the unique unramified additive character of $\Q_\ell$ with $\ebf_\ell(1/\ell^n) = \zeta_{\ell^n}$ for $n \geq 1$.
For $\afrk$ an integral ideal of $\Ocal_{\Kcal}$, we write $\ebf_\afrk = \otimes_{v|\afrk}\ebf_v$.
We are viewing elements of $\Qbar$ as elements of $\Cp$ via our fixed embedding $\iota_p : \Qbar \hookrightarrow \Cp$.
When $x = 1$, we write $\prescript{}{\cfrk}{\Theta}_{\Nfrk\pfrk^r}$ instead of $ \prescript{}{\cfrk}{\Theta}_{1/\Nfrk\pfrk^r}$.
We refer the reader to the Appendix \ref{secAppendixThetaSeriesQExo} for the proof of the formula above.
\end{defn}

\begin{lem}
\label{lemDeRhamComparisonTwistedTheta} We have:
\[ \comp_{\et}^{\dR}(\prescript{\cfrk'}{\cfrk}{\bm{\theta}}^{\et}_{\Nfrk\pfrk^r,r}) = (\pr_1^* \Omega_{\Nfrk\pfrk^r} \prescript{}{\cfrk}{\Theta}_{\Nfrk\pfrk^r}) \cup\pr_2^*\prescript{}{\cfrk'}{\bar\vartheta}.\]
We view $\prescript{}{\cfrk}{\Theta}_{\Nfrk\pfrk^r}$ as an element of $\Hrm^0(X^1(Np^r)_{/\Q_{p,r}}, \Omega^1_{X^1(Np^r)})$ with $q$-expansion at the infinity cusp given by Equation \eqref{eqnThetaQExpTwisted}.
\end{lem}
\begin{proof}
The lemma follows by combining Lemma \ref{lemDeRhamComparisonForBasicTheta}, Equation \eqref{eqnDiagramCommutationWithBCIso}, and by invoking functoriality of $\comp_{\et}^{\dR}$ which implies that it commutes with Hecke correspondences.
\end{proof}

\subsubsection{Character specializations formulae}
In this subsection we give several formulae for character specializations of the geometric \'etale classes defined above.
We only give formulas for the classes $\prescript{\cfrk'}{\cfrk}{\bm{\theta}}_{\Nfrk\pfrk^r,r}^\et$ -- the formulae for the variants are easily obtained from these.

\begin{lem}
\label{lemDeRhamCompCharacterSpecializations} Let $\xi: \Gal(\Kcal[ \Nfrk \pfrk^r ]/\Kcal) \to \bar \Z^\times_p$ be a finite order character of $G_\Kcal$, and let $\tau : G_\Kcal \to \C^\times_p$ be a character of $\Gal(\Kcal[\pfrk]/\Kcal)$.
Put $\chi \coloneq \epsilon_{\pfrk} \tau \xi $ and $\chi' = \varepsilon_{\cyc} (\chi^c)^{-1}$.
Assume that $\chi$ has exact conductor $\Nfrk\pfrk^r$.
At the level $m=r$, we have
\[ \comp_{\et}^{\dR} \left( \sum_{\sigma \in \Gal(\Kcal[\Nfrk\pfrk^r]/\Kcal)} \xi(\sigma) \sigma \cdot \prescript{\tau}{\cfrk}{\bm{\theta}}_{\Nfrk\pfrk^r,r}^\et\right)  =
        - \chi(\sigma_{\pfrkbar}^{-r}\sigma_\cfrk) W(\chi)\Omega_{\chi}  \cdot\big( \pr_1^*\vartheta(\chi')\cup \pr_2^* \bar \vartheta(\tau)\big) \]

Here the notation is as follows: $W(\chi)$ is the root number of $\chi$ as defined in \ref{lemActionALWithCharacter}, and $\Omega_{\chi}$ is the universal unramified period for the unramified module $\Frob_p \mapsto \chi(\sigma_{\pfrkbar})$.
\end{lem}
\begin{proof}
Let $\afrk$ be a fractional ideal co-prime to $Np$.
By Equation \eqref{eqnChangeInGaloisAction}, and Lemma \ref{lemGaloisInvariance}, and the compatibility of the de Rham comparison isomorphism with cup products,
\[ \comp_{\et}^{\dR} \left(\sum_{\afrk \in \Cl_\Kcal^{\Nfrk\pfrk^r}} \xi(\sigma_\afrk) \sigma_{\afrk} \cdot \prescript{\tau}{\cfrk}{\bm{\theta}}_{\Nfrk\pfrk^r,r}^{\et}\right) = \chi(\sigma_\cfrk)\,\pr_1^* A_{p^r}\Omega_{\chi}\vartheta(\chi) \cup \pr_2^* \bar \vartheta(\tau),\]
where $A_{p^r}$ is the operator $ w_{Np^r} \circ U_{p}^{-r}$ and we have used the formula $\sum_{\afrk \in \Cl_{\Kcal}^{\Nfrk\pfrk^r}} \chi(\afrk) \prescript{}{\cfrk\afrk^{-1}}{}\vartheta_{\Nfrk\pfrk^r} = \chi(\cfrk) \vartheta(\chi)$.
We now invoke Lemma \ref{lemActionALWithCharacter} of the Appendix to obtain the Equation in the claim of the Lemma.
\end{proof}

\subsection{Notation guide and construction diagrams}
\label{subsecNotationGuide}

The tables below distinguish the modular forms, geometric cohomology classes, and absolute cohomology classes constructed in this section.
The last column also records the results governing their Galois actions and level variation.

\paragraph{Reading the symbols.}
For ideals and characters, a bar or a superscript $c$ denotes conjugation by $c\in\Gal(\Kcal/\Q)$; $\widetilde c\in G_\Q$ is the chosen complex conjugation.
In the theta-class notation, $\et$ denotes a geometric class over $\Qbar$, while $\abs$ denotes an absolute class over a specified number field.
A plain $\vartheta$ is a theta modular form or its degree-one realization, distinguished by the superscript; bold $\bm\vartheta$ and $\bm\theta$ are degree-two classes on a product of curves.
Upper-case $\Theta_{\Nfrk\pfrk^\infty}$ denotes the Hida family, whereas ${}_{\cfrk}\Theta_{x/\Nfrk\pfrk^r}$ denotes a transformed finite-level modular form.
The left lower index $\cfrk$ labels the first factor, and the left upper index $\cfrk'$ or $\tau$ labels the auxiliary second factor.
The right lower indices record conductors and levels: $m\geq r\geq1$ for the twisted system and $r\geq s\geq1$ for the full system.
Conjugating the conductor interchanges $\pfrk$ and $\pfrkbar$, so the subscript of a basic class is not its field of definition.

\begingroup \small \setlength{\LTpre}{0.5em} \setlength{\LTpost}{0.5em} \renewcommand{\arraystretch}{1.18}
\begin{longtable}
{>{\raggedright\arraybackslash}p{0.23\textwidth} >{\raggedright\arraybackslash}p{0.51\textwidth} >{\raggedright\arraybackslash}p{0.18\textwidth}} \caption{Main objects and construction stages.}\label{tabNotationMain}\\ \hline \textbf{Notation} & \textbf{Ambient space / meaning} & \textbf{Defined or constructed at}\\ \hline \endfirsthead \multicolumn{3}{l}{\small\itshape Table~\ref{tabNotationMain} continued.}\\ \hline \textbf{Notation} & \textbf{Ambient space / meaning} & \textbf{Defined or constructed at}\\ \hline \endhead \hline \multicolumn{3}{r}{\small\itshape Continued on the next page.}\\ \endfoot \hline \endlastfoot

$\begin{gathered}p,\ \Kcal,\ \pfrk,\ \pfrkbar,\\ \Nfrk,\ N\end{gathered}$ & $p$ is odd and $p\Ocal_\Kcal=\pfrk\pfrkbar$, with $\pfrk$ selected by $\iota_p$.
The ideal $\Nfrk$ is prime to $p$; the tame level is $N=N_{\Kcal/\Q}(\dfrk_{\Kcal/\Q}\Nfrk) =\Delta_{\Kcal}N_{\Kcal/\Q}(\Nfrk)$.
& Convention~\ref{notRunningNotation}; Definition~\ref{defnOfNebentypusHomomorphism}.\\

$\begin{gathered}\Lambda_{\Nfrk\pfrk^\infty},\\ \Lambda_{\Nfrk\pfrk^r},\ \Psi_{\Nfrk\pfrk^\infty}\end{gathered}$ & The completed group algebra $\Zp\llbracket\Gal(\Kcal[\Nfrk\pfrk^\infty]/\Kcal)\rrbracket$, its finite ray-class quotient, and the tautological $G_\Kcal$-character.
Conjugation of the character is written $\Psi_{\Nfrk\pfrk^\infty}^c$.
& Equations \eqref{eqnIwasawaAlgebraWithTame}--\allowbreak\eqref{eqnUniversalCharWithTame}.\\

$\Theta_{\Nfrk\pfrk^\infty}$ & Universal ordinary CM Hida family in $\Lambda_{\Nfrk\pfrk^\infty}\llbracket q\rrbracket$; its $n$th coefficient is the sum of $[\sigma_\afrk]$ over integral ideals of norm $n$ prime to $\Nfrk\pfrk$.
Its $U_p$-eigenvalue is $[\sigma_{\pfrkbar}]$.
& Definition~\ref{defn, theta}; Lemma~\ref{lemActionOfUp}.\\

$\begin{gathered}\vartheta_{\Nfrk\pfrk^\infty}(\psi),\\ {}_{\cfrk}\vartheta_{\alpha/\mfrk}\end{gathered}$ & Character specializations and partial weight-two theta series.
The latter has $q$-expansion $\sum_{\beta\in\cfrk,\,\beta\equiv\alpha\bmod\mfrk} \beta q^{N(\cfrk^{-1}\beta)}$; $\alpha=1$ is omitted from the subscript.
The ideal index changes by a scalar when its representative changes.
& Remark~\ref{rmqSpecialisationCharTheta}; Equation~\eqref{eqnBasicThetaQExp}; Lemma~\ref{lemChangeOfIndexIdeal}.\\

$\begin{gathered}\Hrm(Np^r),\\ \overset{\rightarrow}{\Hrm}(N)^{\ord},\quad \overset{\leftarrow}{\Hrm}(N)^{\ord}\end{gathered}$ & $\Hrm(Np^r)=\Hrm^1_\et(X_1(Np^r)_{/\Qbar},\Zp(1))$.
The direct tower is completed after taking pullbacks and projected by $e$; the inverse tower uses pushforwards and $e'$.
Thus $\ord$ on the inverse tower means $U'_p$-ordinary.
& Definition~\ref{defnCompletedCoho}; Subsection~\ref{secEtaleCohoTowers}.\\

$\begin{gathered}\overset{\leftarrow}{S}_{\Lambda_D}(N),\quad \overset{\rightarrow}{S}_{\Lambda_D}(N),\\ F^+,\ F^-,\ M[\CM]\end{gathered}$ & Ordinary modules of cusp forms, Ohta's ramified submodule and unramified quotient of ordinary cohomology, and the CM submodule annihilated by $T_\ell$ for all good inert primes $\ell$.
Frobenius acts on $F^-$ by $U'_p$.
& Theorem~\ref{thmOhta}; Definition~\ref{defnCMpiece}.\\

$\begin{gathered}\Oh_r,\ \Oh_\infty,\\ \Oh_{\CM}\end{gathered}$ & Ohta's finite-level and tower comparison maps.
The Hecke- and $G_{\Qp}$-equivariant map $\Oh_{\CM}$ is injective over $\breve\Z_p$, is an isomorphism for $i\ne p-2$, and admits unique lifts of all universal theta families.
& Equations \eqref{eqnOhtaFiniteLevelGeneral}--\allowbreak\eqref{eqnOhtasMapInfiniteLevel}; Theorem~\ref{thmCMThetaLifting}.\\

$\overset{\leftarrow}{\Theta}_{\Nfrk\pfrk^\infty}$ & The trace-compatible family $W\Theta_{\Nfrk\pfrk^\infty}$ in $\overset{\leftarrow}{S}_{\Lambda_{\Nfrk\pfrk^\infty}}(N)$.
& Definition~\ref{defnTraceCompatibleThetaModularForms}.\\

$\begin{gathered}\breve\Lambda_{\Nfrk\pfrk^\infty},\\ \breve\Hrm_{\Nfrk\pfrk^\infty},\quad \breve b_{\Nfrk\pfrk^\infty}\end{gathered}$ & $\breve\Lambda=\Lambda\widehat\otimes_{\Zp}\breve\Z_p$ in this notation.
The CM line is the inverse image of $\breve\Lambda_{\Nfrk\pfrk^\infty} \overset{\leftarrow}{\Theta}_{\Nfrk\pfrk^\infty}$ under the scalar extension of $\Oh_{\CM}$ over the weight ring $\Lambda_D^0$.
The unnormalized generator $\breve b$ maps to the trace-compatible family, and $\sigma*\breve b=\Psi_{\Nfrk\pfrk^\infty}^c(\sigma)\breve b$.
& Definition~\ref{defnSubModuleCMCan}; Lemma~\ref{lemGlobalGaloisAction}.\\

$\begin{gathered}\Omega_{\Nfrk\pfrk^\infty},\\ \overset{\leftarrow}{\Theta}_{\Nfrk\pfrk^\infty}^{\et}\end{gathered}$ & The comparison period for the coefficient module with Frobenius $[\sigma_{\pfrkbar}]$, and the normalized class $\overset{\leftarrow}{\Theta}^{\et}=\Omega\breve b$, satisfying $\Oh_{\CM}(\breve c)=\Omega\overset{\leftarrow}{\Theta}$.
This class descends to $\bigl(\overset{\leftarrow}{\Hrm}(N)^{\ord}[\CM]\bigr)^{I_p} \widehat\otimes_{\Lambda_D^0}\Lambda_{\Nfrk\pfrk^\infty}$.
The choice of period depends on the normal basis $\mathbf c$ below.

& Definition~\ref{defnBigEtaleThetaClass} and the following descent lemma.\\

$\begin{gathered}\vartheta_{\Nfrk\pfrk^r}^{\et}(\psi),\\ {}_{\cfrk}\vartheta_{x/\Nfrk\pfrk^r}^{\et}\end{gathered}$ & Weight-two classes on $X^1(Np^r)_{/\Qbar}$ with coefficients $\Z_{p,\psi}(1)$ and $\Zp(1)$, respectively.
Here $\psi$ has type $(1,0)$; its class transforms by $\psi^c$.
Specialization includes the Atkin--Lehner and $U_p$ normalization, and ${}_{\cfrk}\vartheta_{x/\Nfrk\pfrk^r}^{\et} =x\,{}_{\cfrk x^{-1}}\vartheta_{\Nfrk\pfrk^r}^{\et}$.
& Definition~\ref{defnWeight2Specialisations}; Lemmas~\ref{lemOhtaAndEtaleClassesPbComp} and~\ref{lemGaloisActionInWt2Theta}.\\

$\begin{gathered}{}_{\cfrk}\vartheta_{x/\Nfrk\pfrk^r}^{\et,c},\\ {}_{\cfrk}\vartheta_{x/\Nfrk\pfrk^r}^{\et,-1}\end{gathered}$ & Complex conjugation of the preceding degree-one class, followed by cyclotomic untwisting for the second symbol.
The coefficient sheaves are $\Zp(1)$ and $\Zp$, respectively.
These furnish the auxiliary factors in the cup products.
& Definitions~\ref{defnConjugateThetaClasses} and~\ref{defnInverseWeight2Specialisations}; Equation~\eqref{eqnPassingTheTwistOutside}.\\

$\vartheta_{\pfrk}^{\et,-1}(\tau)$ & Auxiliary branch indexed by a character $\tau$ of $\Cl_\Kcal^\pfrk$, obtained from the specialization at $\epsilon_\pfrk\tau$ on $X^1(\Delta_{\Kcal} p)_{/\Qbar}$.
With coefficients extended to $\Ocal$, its $G_\Kcal$-character is $\varepsilon_\cyc^{-1}\epsilon_\pfrk\tau =\omega_\cyc^{-1}\epsilon_{\pfrkbar}^{-1}\tau$.
& Definition~\ref{defnInverseBranchWithCharacter}; Equation~\eqref{eqnDefnInverseBranchGalois}.\\

$\begin{gathered}\Sigma^1(Np^r),\\ \Sigma(K)\end{gathered}$ & Product surfaces $X^1(Np^r)\times_\Q X^1(\Delta_{\Kcal} p)$ and $X(K)\times_\Q X^1(\Delta_{\Kcal} p)$, with projections $\pr_1,\pr_2$.
The auxiliary second factor has fixed level $\Delta_{\Kcal} p$.
& Definition~\ref{defnBasicPullBackCompatibleTheta}; Equation~\eqref{eqnDefCompactSurface}.\\

$\begin{gathered}{}^{\cfrk'}_{\cfrk}\bm\vartheta_{\Nfrk\pfrk^r}^{\et},\\ {}^{\tau}_{\cfrk}\bm\vartheta_{x/\Nfrk\pfrk^r}^{\et}\end{gathered}$ & Geometric degree-two cup products of the weight-two class on the first factor and an auxiliary inverse class on the second.
They belong to $\Hrm^2_\et(\Sigma^1(Np^r)_{/\Qbar},\Zp(1))$, or with $\Ocal(1)$ for the $\tau$-branch.
The only Tate twist comes from the first factor.
& Definition~\ref{defnBasicPullBackCompatibleTheta}.\\

$\begin{gathered}{}^{\cfrk'}_{\cfrk}\bm\vartheta_{\Nfrk\pfrk^r}^{\abs},\\ {}^{\tau}_{\cfrk}\bm\vartheta_{\Nfrk\pfrk^r}^{\abs}\end{gathered}$ & Absolute lifts of the preceding geometric classes over $\Kcal[\bar\Nfrk\pfrkbar^r\pfrk]$, with the same coefficient rings.
Uniqueness is in the $e_{T_\ell}^{(3)}$-fixed summand, and the lift is independent of the auxiliary inert prime $\ell$.
& Theorem~\ref{thmAbsoluteTheta}; Proposition~\ref{propLevelCompatibility}.\\

$\begin{gathered}{}^{\cfrk'}_{\cfrk}\bm\theta_{\Nfrk\pfrk^r,m}^{\et},\\ {}^{\tau}_{\cfrk}\bm\theta_{\Nfrk\pfrk^r,m}^{\et}\end{gathered}$ & Twisted geometric classes, $m\geq r\geq1$, obtained by $w_{Np^m}U_p^{-m}V_{Np^m}^*$ on the first factor.
Their first-factor level is $\bigl(\begin{smallmatrix}1+Np^r\hat\Z&\hat\Z\\Np^m\hat\Z&\hat\Z\end{smallmatrix}\bigr) \cap\GL_2(\hat\Z)$, and their coefficients remain $\Zp(1)$ or $\Ocal(1)$.
& Definition~\ref{defnTwistedThetaClasses}; Lemma~\ref{lemGaloisInvariance}.\\

$\begin{gathered}{}^{\cfrk'}_{\cfrk}\bm\theta_{\Nfrk\pfrk^r,m}^{\abs},\\ {}^{\tau}_{\cfrk}\bm\theta_{\Nfrk\pfrk^r,m}^{\abs}\end{gathered}$ & Absolute lifts of the twisted geometric classes over $\Kcal[\Nfrk\pfrk^r]$, selected by $e_{T_\ell}^{(3)}$.
Geometric traces, Galois traces and tame-conductor relations are distinct compatibilities.
& Proposition~\ref{propAbsoluteTwistedClasses}; Lemmas~\ref{lemTwistedThetaTraceCompatible}, \ref{lemGaloisTraceTwistedTheta}; Proposition~\ref{propLevelCompatibilityTwistedClasses}.\\

$\begin{gathered}{}^{\cfrk'}_{\cfrk}\bm\vartheta_{\Nfrk\pfrk^r\pfrkbar^s}^{\abs},\\ {}^{\cfrk'}_{\cfrk}\bm\vartheta_{\Nfrk p^r}^{\abs}\end{gathered}$ & Full system, $r\geq s\geq1$, obtained by $u_{1/p^s}U_p^{-s}$ from the basic absolute class.
It lies on $\Sigma(U^1_{r,s}(N))$ over $\Kcal[\bar\Nfrk\pfrkbar^r\pfrk]$; the connected-component description uses the matrix level with lower-left entry $Np^{r+s}$ over $\Kcal[\bar\Nfrk\pfrkbar^r\pfrk^s]$.
The second notation means $r=s$.
& Definition~\ref{defnFullVariationTheta}; Equation~\eqref{eqnConnComponentsTwistingOperators}; Proposition~\ref{propNormRelationForFullThetaSystem}.\\

$\begin{gathered}{}_{\cfrk}\bar\vartheta,\ \bar\vartheta(\tau),\\ {}_{\cfrk}\Theta_{x/\Nfrk\pfrk^r}\end{gathered}$ & Auxiliary de Rham classes corresponding to the inverse theta classes, and the transformed theta differential $w_{Np^r}U_p^{-r}{}_{\cfrk}\vartheta_{x/\Nfrk\pfrk^r}$.
Their cup products give the de Rham realizations of the basic and twisted geometric classes, with the unramified periods.
& Definitions \ref{defnDeRhamCompForAuxTheta}, \ref{defnTwistedThetaSeriesQExp}; Lemmas~\ref{lemDeRhamComparisonForBasicTheta}, \ref{lemDeRhamComparisonTwistedTheta}.\\

\end{longtable}

\begin{longtable}
{>{\raggedright\arraybackslash}p{0.23\textwidth} >{\raggedright\arraybackslash}p{0.51\textwidth} >{\raggedright\arraybackslash}p{0.18\textwidth}} \caption{Auxiliary notation, operators, and comparison data.}\label{tabNotationAuxiliary}\\ \hline \textbf{Notation} & \textbf{Ambient space / meaning} & \textbf{Defined or constructed at}\\ \hline \endfirsthead \multicolumn{3}{l}{\small\itshape Table~\ref{tabNotationAuxiliary} continued.}\\ \hline \textbf{Notation} & \textbf{Ambient space / meaning} & \textbf{Defined or constructed at}\\ \hline \endhead \hline \multicolumn{3}{r}{\small\itshape Continued on the next page.}\\ \endfoot \hline \endlastfoot

$\begin{gathered}\iota_p,\ \iota_\infty,\ i,\\ c,\ \widetilde c,\ \zetau,\ \zetau_p\end{gathered}$ & Fixed embeddings and compatible isomorphism $\Qpbar\simeq\C$, conjugation on $\Kcal$ and its chosen lift, and compatible systems of all roots of unity and of $p$-power roots of unity.
The latter fixes a basis of $\Zp(1)$.
& Beginning of Section~\ref{secThetaClasses}; Subsections~\ref{secModularCurvesProduct}, \ref{subsecConjugateTheta}.\\

$\begin{gathered}\rec_{\Kcal_w},\ \rec_\Kcal,\ x_\afrk,\\ \Kcal[\mfrk],\ \Cl_\Kcal^{\mfrk},\\ [\afrk]_{\mfrk},\ [\sigma]_{\mfrk}\end{gathered}$ & Reciprocity is normalized to send uniformizers to geometric Frobenius.
The remaining symbols denote ideal ideles, ray class fields and groups, and their ideal or Galois classes.
The arithmetic Frobenius symbols $\sigma_\afrk$ used in theta coefficients must be distinguished from $\rec_\Kcal(x_\afrk)$.
& Subsection~\ref{subsecNotationClassFieldTheory}.\\

$\begin{gathered}\psi,\ \psi^c,\ \rho_{\psi,p},\\ \psi_\Q,\ \epsilon_\psi,\ \Z_{p,\psi}\end{gathered}$ & Algebraic Hecke characters, their conjugates and $p$-adic realizations; $\psi_\Q=\psi\circ\Ver_\Kcal^\Q$.
For a $p$-adic character of type $(m,0)$, $\psi_\Q=\varepsilon_\cyc^m\epsilon_\psi$ and its Nebentypus is $\epsilon_\psi\varepsilon_{\Kcal/\Q}$.
& Subsection~\ref{subsectionAlgebraicHeckeChars}; Definitions~\ref{defnNebentypusOfHecheCharacter}, \ref{defnWeight2Specialisations}.\\

$\begin{gathered}\Gcal,\ \Gamma,\ \Delta,\\ \varepsilon_\cyc,\ \omega_\cyc,\ \epsilon_\cyc\end{gathered}$ & $\Gcal=\Gal(\Q(\mu_{p^\infty})/\Q)\simeq\Gamma\times\Delta$; $\Gamma\simeq\Zp$ and $\Delta\simeq(\Z/p\Z)^\times$.
The full cyclotomic character factors as $\varepsilon_\cyc=\omega_\cyc\epsilon_\cyc$, with $\epsilon_\cyc$ valued in $1+p\Zp$.
The discriminant factor appearing in modular levels is denoted by $\Delta_{\Kcal}$.
& Subsection~\ref{subsubIwasawaAlgebras}.\\

$\begin{gathered}\Lambda_{Np^\infty},\ \Lambda,\\ \Psi_{Np^\infty},\ \Psi,\\ \gamma,\ u,\ T\end{gathered}$ & Cyclotomic group algebras and tautological characters over $\Q$; $\Lambda=\Zp\llbracket\Gamma\rrbracket\simeq\Zp\llbracket T\rrbracket$, with $\gamma\mapsto1+T$ and $u=\epsilon_\cyc(\gamma)$.
The tame and $p$-power parts of $\Lambda_{Np^\infty}$ are separated by the Chinese remainder theorem.
& Subsection~\ref{subsubIwasawaAlgebras}; Equation~\eqref{eqnDecompChineseLambda}.\\

$\begin{gathered}\Gamma_\Kcal^\star,\ \Lambda_{\Kcal,R}^\star,\\ \Psi_\Kcal^\star,\ \gamma_\star,\ T_\star\end{gathered}$ & The two-variable extension of $\Kcal$ and its cyclotomic, anticyclotomic, $\pfrk$- and $\pfrkbar$-directions, with their Iwasawa algebras and characters.
Superscripts $+$ and $-$ denote the conjugation eigensummands of $\Gamma_\Kcal$; $\mathrm{cyc}$ and $\mathrm{ac}$ denote quotients, identified with these eigensummands as specified in the text.
& Subsection~\ref{subsubIwasawaAlgebras}.\\

$\begin{gathered}\epsilon_\pfrk,\ \epsilon_{\pfrkbar},\\ \omega_\pfrk,\ \omega_{\pfrkbar},\ \Ocal\end{gathered}$ & One-variable characters of types $(1,0)$ and $(0,1)$ with $\epsilon_\pfrk\epsilon_{\pfrkbar}=\epsilon_\cyc$, their residual factors, and the coefficient ring $\Ocal$, the ring of integers of $\Qp(\zeta_{h_\pfrk},w)$ with $h_\pfrk=\#\Cl_\Kcal^\pfrk$, used for branch characters.
These $\epsilon$'s are distinct from $\varepsilon_\cyc$.
& Equation~\eqref{eqnCycloForK} and the definitions following it.\\

$\begin{gathered}\Ver_\Kcal^\Q,\ V,\\ \Neb_\Nfrk\end{gathered}$ & Class-field transfer, the induced map $V:\Lambda_{Np^\infty}\to\Lambda_{\Nfrk\pfrk^\infty}$, and the coefficient-algebra map $\Neb_\Nfrk=V\circ\operatorname{tw}_{\varepsilon_\cyc^{-1}\varepsilon_{\Kcal/\Q}}$.
The transfer identity is $V(\Psi_{Np^\infty}|_{G_\Kcal})= \Psi_{\Nfrk\pfrk^\infty}\Psi_{\Nfrk\pfrk^\infty}^c$.
& Equation~\eqref{eqnTransfer}; Lemma~\ref{lemRelationBetweenUniversalCharacters}; Definition~\ref{defnOfNebentypusHomomorphism}.\\

$\begin{gathered}Y(N),\ Y_1(N),\ Y^1(N),\\ Y_1^1(N),\ Y_1^1(N_1;N_2),\\ Y(K),\ X(K),\ [g]\end{gathered}$ & Principal, point, multiplicative and mixed-level modular curves, and the adelic description.
$X$ denotes compactification; $[g]$ is the right-translation map $Y(K)\to Y(g^{-1}Kg)$.
In $Y_1^1(N)$, the two indices refer to level conditions, not cohomological degrees.
& Subsections~\ref{secModularCurvesProduct}, \ref{subsecAdelicNotation}.\\

$\begin{gathered}K(N),\ K_0(N),\ K_1(N),\\ K_1^1(N),\ \widetilde K_1^1(N),\\ U^1_{r,s}(N),\ U_{r,s}(N)\end{gathered}$ & Compact-open level subgroups.
Matrix notation specifies the allowed entries, with invertibility imposed.
The two $U$-levels are related by conjugation by $\operatorname{diag}(p^s,1)$, and $\pi_0(Y(U^1_{r,s}(N)))=\mu_{p^s}^{\circ}$ for $r\geq s$.
& Equations~\eqref{eqnNotationalShortCutLevel}, \eqref{eqnLevelSubgroupUr}, \eqref{eqnLevelSubgroupUrs}, \eqref{eqnConnComponentsTwistingOperators}.\\

$\begin{gathered}\langle a\rangle,\ \langle a,d\rangle,\\ \langle a,d\rangle_{\mathrm{ad}},\ (a,d),\\u_{x/p^s},\ U_{x/p^s}\end{gathered}$ & Diamonds and the two twisting operators.
On $Y_1^1(N)$, $(a,d)=\langle a,a^{-1}d\rangle$ corresponds to $\langle a\rangle\times d$ on $Y_1(N)\times\mu_N^\circ$.
The subscript $\mathrm{ad}$ denotes right translation by $\diag(a,d)$.
Lower-case $u$ is unipotent; upper-case $U$ includes the diagonal scaling.
Character averages are written $u_\varepsilon$, $U_\varepsilon$.
& Equation~\eqref{eqnDiamondOperators}; Subsection~\ref{subsectionTwistingOperators}.\\

$\begin{gathered}\Lambda_{D,N},\ \Lambda_D,\ \Lambda_D^0,\\ \delta_D^i,\ \delta_{\mathrm{cyc}}^i,\ \operatorname{tw}_\alpha,\ \Psi_D\end{gathered}$ & Diamond Iwasawa algebras, branch projectors and twisting maps; $\operatorname{tw}_i([x])=x^i[x]$.

The projectors satisfy $\delta^i_{\mathrm{cyc}}=\delta^{-i}_{D}$ under the cyclotomic identification.

& Equations~\eqref{eqnDiamondTame}, \eqref{EqnIdempotent}, \eqref{eqnDiamondCharactersRelation}, \eqref{eqnTwistingHomOfLambda}.\\

$\begin{gathered}U_p,\ U'_p,\ e,\ e',\\ \Tbb_{Np^r}^{\ord},\ (\Tbb_{Np^r}^{\ord})',\\ W\end{gathered}$ & Adjoint Hecke operators, their ordinary projectors and Hecke algebras.
$W$ converts the direct family into a trace-compatible family, intertwining usual and dual Hecke actions.
The inverse-tower integral structure uses the $q$-expansion at the zero cusp.
& Equation~\eqref{eqnCompatibilityUp}; Remark~\ref{rmqRecipeInverseIntoDirect}; Equation~\eqref{eqnIsomorphismOfLambdaMod}.\\

$\begin{gathered}R,\ \varpi,\ \Xcal,\\ \operatorname{Kod},\ K_\omega,\\ \Falt,\ \Falt_{\Ocal_{\Cp}}\end{gathered}$ & In the bottom-level construction of Theorem~\ref{thmStructureCMMain}, $R=\Zp[\zeta_p]$, $\varpi=\zeta_p-1$, and $\Xcal$ is the semistable model of $X_1(Np)$.
$\operatorname{Kod}$ measures the obstruction to lifting a relative differential to the absolute base; $K_\omega$ is its reduction modulo $\varpi$.
The Faltings maps produce cohomology classes from differentials.
& Proposition~\ref{propVanishingKodairaSpencer}; Equation~\eqref{eq:definition-Komega}; Equation~\eqref{eqnFaltIntegralPropertiesDiagram}.\\

$\begin{gathered}\Gamma_\ur,\ \Lambda(\Gamma_\ur),\\ \Lambda_\ur,\ S_{\Q_p^\ur/\Qp}\end{gathered}$ & The unramified Galois group; its group algebra over $\Zp$; the group algebra over $\breve\Z_p$; and the Yager module $\varprojlim_n\Ocal_{\Q_{p,n}^\ur}$ with \emph{trace} transitions.
Group-algebra transitions are group projections, not coefficient traces.
& Subsection~\ref{subsecUnramifiedPeriods}; Lemma~\ref{lem, yag}.\\

$\begin{gathered}\mathbf c,\ \lambda_{\mathbf c},\ \iota,\\ \Dur(H),\ \varphi,\ \Omega_H\end{gathered}$ & A fixed trace-compatible normal basis, its resolvent, and the group-ring involution $\iota([\sigma])=[\sigma]^{-1}$.
$\Dur(H)=(H\widehat\otimes\breve\Z_p)^{\Frob_p\otimes\Frob_p=1}$, with $\varphi=1\otimes\Frob_p$.
The inverse of the resolvent operator is the comparison period $\Omega_H$, carrying $\Dur(H)$ onto $H\otimes1$; coefficient conjugation satisfies $\Omega_H^\sigma=\rho_H(\sigma)\Omega_H$.
& Lemma~\ref{lem, yag}; Proposition~\ref{propUnramifiedPeriods}.\\

$\begin{gathered}{}_{\cfrk}\phi_{\Nfrk\pfrk^r},\\ M_{\Nfrk\pfrk^r},\ \Omega_{\Nfrk\pfrk^r}\end{gathered}$ & The continuous $\Zp$-linear specialization map (not generally an algebra homomorphism), the span of the partial theta series, and its finite-level unramified period operator.
Frobenius sends the ideal index $\cfrk$ to $\cfrk\pfrkbar$.
& Lemmas~\ref{lemAverageSpecialization}, \ref{lemOhtaAndEtaleClassesPbComp}.\\

$\begin{gathered}\mathrm{can},\ e_{T_\ell}^{(1)},\\ e_{T_\ell}^{(2)},\ e_{T_\ell}^{(3)}\end{gathered}$ & $\mathrm{can}$ denotes the geometric Tate-twist identification, with the untwisting convention of Definition~\ref{defnInverseWeight2Specialisations}.
For a good inert prime $\ell\not\equiv-1\pmod p$, $e_{T_\ell}^{(3)}=e_{T_\ell}^{(1)}e_{T_\ell}^{(2)}$ kills the geometric K\"unneth terms except the degree-$(1,1)$ part used for absolute lifting.
& Equation \eqref{eqnPassingTheTwistOutside}; Lemma~\ref{lemAuxiliaryPrimesIfNeeded}; Theorem~\ref{thmAbsoluteTheta}.\\

$\begin{gathered}V_{Np^r},\ w_{Np^r},\\ \St_\ell^*,\ \St_\lfrk^*,\\ \pi_r^m,\ \proj_\qfrk\end{gathered}$ & Change of modular-curve model, Atkin--Lehner, stabilization/depletion, geometric level maps, and projections of base fields.
In the twisted-class construction $V_{Np^r}^*$ carries cohomology from $Y^1$ to $Y_1$.
Geometric pushforward and Galois corestriction are kept distinct in the norm relations.
& Equation~\eqref{eqnChangeInGaloisAction}; Propositions~\ref{propTameRelationsClasses}, \ref{propLevelCompatibility}; Lemma~\ref{lemTwistedThetaTraceCompatible}.\\

$\begin{gathered}\comp_\et^{\dR},\ \comp_\dR^{\et},\\ \xi,\ \chi,\ \chi',\ W(\chi),\ \Omega_\chi\end{gathered}$ & The comparison map directed from \'etale to de Rham cohomology and its inverse.
In the character-specialization formula, $\chi=\epsilon_\pfrk\tau\xi$ and $\chi'=\varepsilon_\cyc(\chi^c)^{-1}$; $W(\chi)$ is a root number, distinct from the tower isomorphism $W$, and $\Omega_\chi$ is an unramified period.
& Equation \eqref{eqnEtaleDeRhamComparison}; Lemma~\ref{lemDeRhamCompCharacterSpecializations}; Lemma~\ref{lemActionALWithCharacter}.\\

$\begin{gathered}\ffrk,\ \ffrk_r,\ \ebf_v,\\ \ebf_\afrk,\ G(\varepsilon)\end{gathered}$ & $\ffrk=\Nfrk\dfrk_\Kcal$, $\ffrk_r=\ffrk\pfrk^r$; local additive characters and their products over primes dividing an ideal.
$G(\varepsilon)$ is the Gauss sum used in character averages of the twisting operators.
These determine the transformed theta $q$-expansion.
& Equations \eqref{eqnTwistByCharacter}, \eqref{eqnThetaQExpTwisted}; Definition~\ref{defnTwistedThetaSeriesQExp}.\\

\end{longtable}
\endgroup

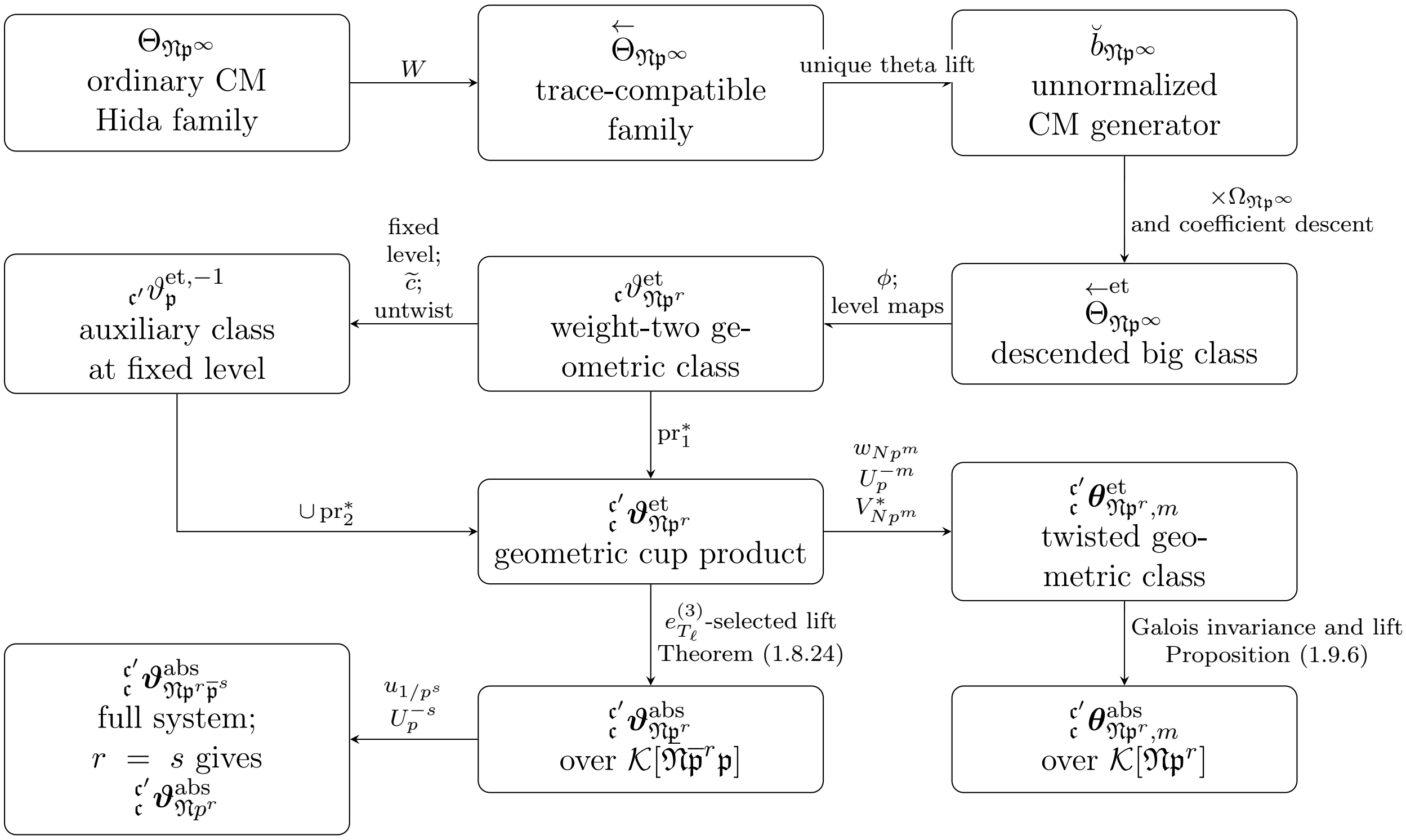
\begin{figure}[htbp]
\centering
\resizebox{\textwidth}{!}{\begin{tikzpicture}[
>=stealth, box/.style={draw,rounded corners,align=center,inner sep=5pt,text width=3.8cm}, lab/.style={draw=none,fill=white,inner sep=2pt,font=\scriptsize,align=center} ] \node[box] (hida) at (0,0) {$\Theta_{\Nfrk\pfrk^\infty}$\\ ordinary CM Hida family}; \node[box] (trace) at (5.7,0) {$\overset{\leftarrow}{\Theta}_{\Nfrk\pfrk^\infty}$\\ trace-compatible family}; \node[box] (lift) at (11.4,0) {$\breve b_{\Nfrk\pfrk^\infty}$\\ unnormalized CM generator}; \node[box] (biget) at (11.4,-2.9) {$\overset{\leftarrow}{\Theta}_{\Nfrk\pfrk^\infty}^{\et}$\\ descended big class}; \node[box] (wt2) at (5.7,-2.9) {${}_{\cfrk}\vartheta_{\Nfrk\pfrk^r}^{\et}$\\ weight-two geometric class}; \node[box] (aux) at (0,-2.9) {${}_{\cfrk'}\vartheta_{\pfrk}^{\et,-1}$\\ auxiliary class at fixed level}; \node[box] (geom) at (5.7,-5.4) {${}^{\cfrk'}_{\cfrk}\bm\vartheta_{\Nfrk\pfrk^r}^{\et}$\\ geometric cup product}; \node[box] (twgeom) at (11.4,-5.4) {${}^{\cfrk'}_{\cfrk}\bm\theta_{\Nfrk\pfrk^r,m}^{\et}$\\ twisted geometric class}; \node[box] (absolute) at (5.7,-7.9) {${}^{\cfrk'}_{\cfrk}\bm\vartheta_{\Nfrk\pfrk^r}^{\abs}$\\ over $\Kcal[\bar\Nfrk\pfrkbar^r\pfrk]$}; \node[box] (twabs) at (11.4,-7.9) {${}^{\cfrk'}_{\cfrk}\bm\theta_{\Nfrk\pfrk^r,m}^{\abs}$\\ over $\Kcal[\Nfrk\pfrk^r]$}; \node[box] (full) at (0,-7.9) {${}^{\cfrk'}_{\cfrk}\bm\vartheta_{\Nfrk\pfrk^r\pfrkbar^s}^{\abs}$\\ full system; $r=s$ gives\\ ${}^{\cfrk'}_{\cfrk}\bm\vartheta_{\Nfrk p^r}^{\abs}$}; \draw[->] (hida) -- node[lab,above] {$W$} (trace); \draw[->] (trace) -- node[lab,above] {unique theta lift} (lift); \draw[->] (lift) -- node[lab,right] {$\times\Omega_{\Nfrk\pfrk^\infty}$\\ and coefficient descent} (biget); \draw[->] (biget) -- node[lab,above] {$\phi$;\\ level maps} (wt2); \draw[->] (wt2) -- node[lab,above] {fixed\\ level;\\ $\widetilde c$;\\ untwist} (aux); \draw[->] (wt2) -- node[lab,right] {$\pr_1^*$} (geom); \draw[->] (aux.south) |- node[lab,near end,above] {$\cup\,\pr_2^*$} (geom.west); \draw[->] (geom) -- node[lab,above] {$w_{Np^m}$\\$U_p^{-m}$\\$V_{Np^m}^*$} (twgeom); \draw[->] (geom) -- node[lab,right] {$e_{T_\ell}^{(3)}$-selected lift\\ Theorem~\ref{thmAbsoluteTheta}} (absolute); \draw[->] (twgeom) -- node[lab,right] {Galois invariance and lift\\ Proposition~\ref{propAbsoluteTwistedClasses}} (twabs); \draw[->] (absolute) -- node[lab,above] {$u_{1/p^s}$\\$U_p^{-s}$} (full); \end{tikzpicture}} \caption{Construction of theta classes. The twisted system is first formed geometrically and then lifted over its new field of definition; the full system is formed from the basic absolute class. Replacing the auxiliary ideal class by $\vartheta_{\pfrk}^{\et,-1}(\tau)$ gives the basic and twisted branch constructions with $\Ocal$-coefficients.} \label{figThetaNotationRoadmap} \end{figure} 

 \clearpage 

 \section{Eisenstein classes}\label{sec, Eis} 

 The aim of this section is to study Eisenstein classes on the modular curve. These are \'etale classes attached to certain Eisenstein series. All the results concerning the construction of absolute Eisenstein \'etale classes associated with these Eisenstein series follow from the motivic cohomology formalism: as is well known, these cohomology classes are \'etale realizations of modular units. However, we propose in Section \ref{secConstructionEisClasses} a different point of view on these classes: we view these classes in a completely analogous fashion to the \'etale Theta classes of Section \ref{secThetaClasses}. The overarching philosophical principle, albeit vague, of both the constructions of Theta and Eisenstein classes is that automorphic functoriality should behave well arithmetically even at an integral level. 

 This section is organized as follows. In Subsection \ref{secEisensteinClasses}, we study Eisenstein series from an analytic point of view. We formulate our analysis in terms of Schwartz functions on $\Ade_{f}^{\oplus 2}$, as this will be very convenient for studying Rankin--Selberg local integrals in Subsection \ref{ss, RSl}. This analysis of Rankin--Selberg local integrals will be crucial for the proof of the tame norm relations of our Euler system classes; in particular, Proposition \ref{propHeckeNormRelations} plays a key role. 

 \subsection{Analytic Eisenstein series}\label{secEisensteinClasses} We start by reviewing the analytic theory of Eisenstein series on $\GL_2$. 

 \subsubsection{Generalities}\label{subsecGeneralNotationEisenstein} 

 In this subsection, we introduce some notation and generalities regarding Eisenstein series. We often follow the exposition of \cite[Section 4]{Scholl_1998}, albeit with slightly different conventions, which may be more familiar from the automorphic point of view. 

 Consider the space of $\C$-valued Schwartz functions $\Scr(\Ade_f^2)$ on $\Ade_f^{2}$, endowed with the right translation action of $\GL_2(\Ade_f)$. If $\phi \in \Scr(\Ade_f^2)$, we denote this action by $\phi \mapsto g^* \phi$ where $g \in \GL_2(\Ade_f)$. There is another natural action of $\GL_2(\Ade_f)$: for $g \in \GL_2(\Ade_f)$ write $\phi \mapsto g_*\phi$ for $g_*\phi(x) = \phi(g^{-1}x)$ -- here $x \in \Ade_f^2$ is seen as a column vector, whereas for the $\phi \mapsto g^* \phi$ action we view elements of $\Ade_f^2$ as a row vector. Define $$\Scr(\Ade_f^2)_0\subset \Scr(\Ade_f^2)$$ to be the subrepresentation\footnote{for either actions} of $\Scr(\Ade_f^2)$ cut out by the kernel of the linear operator $\phi \mapsto \int_{\Ade_f^2} \phi(x)dx$. Here $dx$ is the additive Haar measure of $\Ade_f^2$ normalized so that $ \widehat{\Z}^2$ has volume $1$. We recall here that $\hat{\Z}$ is the profinite completion of $\Z$. 

 Given $\phi \in \Scr(\Ade_f^2)$, we {define} \begin{equation}\label{eqnCompletelyGeneralEisSeriesLeftAction}
        \resizebox{\textwidth}{!}{$E^{(k)}_s(\tau, g; \phi) \defeq (-1)^{k} (k-1)! (2i\pi)^{-k}\displaystyle\sum_{0 \neq (a, c) \in \Q^2} g_*\phi(a,c)^\top(a - c\tau)^{-k}|a - c\tau|^{-2s}, \quad \forall (\tau, g) \in \hfrk^{\pm} \times \GL_2(\Ade_f),\;  s \in \C;$}
    \end{equation} \begin{equation}\label{eqnCompletelyGeneralEisSeriesRightAction}
        \resizebox{\textwidth}{!}{$E^{(k),'}_s(\tau, g; \phi) \defeq (-1)^{k} (k-1)! (2i\pi)^{-k} \displaystyle\sum_{0 \neq (c, d) \in \Q^2} g^*\phi(c, d)(c\tau + d)^{-k}|c\tau + d|^{-2s}, \quad \forall (\tau, g) \in \hfrk^{\pm} \times \GL_2(\Ade_f),\;  s \in \C;$}
    \end{equation} where as usual $\hfrk^{\pm} = \C \setminus \R$ and $|\cdot|$ is the complex absolute value. These series converge absolutely for $k+2\Re(s) > 2$. We will mainly be concerned with the case of $k = 2$. To avoid notational cumbersomeness, we review the theory in the case $k = 2$ and put $E_s(\tau, g; \phi) \defeq E^{(2)}_s(\tau, g; \phi)$, and $ E'_s(\tau,g; \phi) \defeq E^{(2),'}_s(\tau, g; \phi)$. 

 Let $\Bbf$ be the Borel subgroup of $\GL_2$ consisting of upper triangular matrices, $\Tbf$ the maximal torus of diagonal matrices, $\Tbf_1 \subset \Tbf$ the subgroup of elements $\diag(a,1)$ for $a \in \Gm$ and $\Tbf^1 \subset \Tbf$ the subgroup of elements $\diag(1,d)$. Write $\Ubf$ for the group of unipotent upper triangular matrices. We put $\Bbf_1=\Tbf_1\Ubf$ and $\Bbf^1 = \Tbf^1 \Ubf$. For any algebraic subgroup $\Hbf$ of $\GL_2$ and any $\Q$-subalgebra $A$ of $\R$, we write $\Hbf(A)^+$ to be the subgroup of $\Hbf(A)$ consisting of matrices with positive determinant. Note that the action map $g \in \GL_2(\Q)^+ \to \Q^2\setminus\{0\}$, $g \mapsto g
\begin{psmallmatrix}
1\\ 0
\end{psmallmatrix}
$ (resp. $g \mapsto (0,1)g$) is surjective and the stabilizer is $\Bbf^1(\Q)^+$ (resp. $\Bbf_1(\Q)^+$). 

 As usual, define $$j(\begin{psmallmatrix}
        \alpha& \beta\\\gamma&\delta
    \end{psmallmatrix}, \tau) =  (\alpha \delta - \beta \gamma)^{-1} (\gamma\tau + \delta), \quad j'(\begin{psmallmatrix}
        \alpha& \beta\\\gamma&\delta
    \end{psmallmatrix}, \tau) = (\gamma\tau + \delta)$$ for $
\begin{psmallmatrix}
\alpha& \beta\\\gamma&\delta
\end{psmallmatrix}
\in \GL_2(\R)^+$ and $\tau \in \hfrk^{\pm}$. If $\gamma =
\begin{psmallmatrix}
a&b\\c&d
\end{psmallmatrix}
\in \GL_2(\Q)^+$ write \begin{center}\resizebox{\textwidth}{!}{ $g_* \phi(a,c)^\top ( a- c\tau)^{-2}|a - c\tau|^{-2s} = g_* \phi(\gamma (1,0)^\top) j(\gamma^{-1}, \tau)^{-2}|j(\gamma^{-1}, \tau)|^{-2s} = (\gamma^{-1}g)_*\phi((1,0)^\top)j(\gamma^{-1}, \tau)^{-2}|j(\gamma^{-1}, \tau)|^{-2s}.$} \end{center} We can therefore rewrite the sum defining $E_s(\tau, g;\phi)$ as \[ E_s(\tau, g; \phi) =  (2i\pi)^{-2} \sum_{\gamma \in \Bbf^1(\Q)^+\backslash \GL_2(\Q)^+} (\gamma^{-1} g)_*\phi(1,0)^{\top} j(\gamma^{-1}, \tau)^{-2} |j(\gamma^{-1}, \tau)|^{-2s}.\] By a similar reasoning, we have \[ E'_s(\tau, g; \phi) = (2i\pi)^{-2}\sum_{\gamma \in \Bbf_1(\Q)^+ \backslash \GL_2(\Q)^+} (\gamma g)^*\phi(0,1) j'(\gamma, \tau)^{-2} |j'(\gamma, \tau)|^{-2s}.\] From these formulas it is apparent that \[E_s(\gamma\cdot \tau, \gamma g ; \phi) =  j(\gamma, \tau)^{2} |j(\gamma, \tau)|^{2s} E_s(\tau, g; \phi), \quad  \quad  E'_s(\gamma\cdot \tau, \gamma g ; \phi) =  j'(\gamma, \tau)^{2}|j'(\gamma, \tau)|^{2s} E'_s(\tau, g; \phi) \] 

 We now transform the above sums into a more familiar\footnote{from the automorphic point of view} sum over $\Pbf^1_\Q = \Bbf(\Q)\backslash \GL_2(\Q)$. Note that $\Bbf(\Q) = \coprod_{x \in \Q^\times}
\begin{psmallmatrix}
1& 0\\0&x
\end{psmallmatrix}
\Bbf_1(\Q)$. Given $\phi \in \Scr(\Ade_f^2)_0$ define the locally constant function $f'_{\phi,s} : \GL_2(\Ade_f) \to \C$ by \[ f_{\phi,s}' (g) \defeq \sum_{x \in \Q^\times} g^* \phi(0,x)x^{-2}|x|_\infty^{-2s}.\] We can then rewrite the formula defining $E_s'(\tau, g; \phi)$ as \begin{equation}\label{eqnAutomorphicSumEis1} E_s'(\tau, g ; \phi) = (2i\pi)^{-2}\sum_{\gamma \in \Bbf(\Q) \backslash \GL_2(\Q)} f_{\phi,s}'(\gamma g) j'(\gamma, \tau)^{-2}|j'(\gamma ,\tau)|^{-2s}.\end{equation} Similarly, we have \begin{equation}\label{eqnAutomorphicSumEis2} E_s(\tau, g; \phi) = (2i\pi)^{-2}\sum_{\gamma \in \Bbf(\Q) \backslash \GL_2(\Q)} f_{\phi, s}(\gamma g)  j(\gamma, \tau)^{-2}|j(\gamma ,\tau)|^{-2s},\end{equation} where \begin{equation}\label{eqnSiegelGodementLeftDefn} f_{\phi, s}(g) = \sum_{x \in \Q^\times} g_*\phi (x,0)^\top x^{-2}|x|_\infty^{-2s}.\end{equation} Note that the function $f_{\phi,s}$ and $f'_{\phi,s}$ satisfy the relation \[\resizebox{\textwidth}{!}{$f_{\phi, s} \left( \begin{pmatrix}
        a&b\\0&d
    \end{pmatrix} g\right) = a^{-2}|a|_\infty^{-2s}f_{\phi, s}(g), \quad \quad   f'_{\phi, s} \left( \begin{pmatrix}
        a&b\\0&d
    \end{pmatrix} g\right) = d^{2} |d|_\infty^{2s}f'_{\phi,s}(g), \quad \forall g \in \GL_2(\Ade_f), \;  a,d \in \Q^\times, \; b \in \Ade_f$} \] 

 The functions $f'_{\phi,s}$ are usually referred to as Siegel--Godement sections \cite{jacquet1972automorphic}. Note that if $\phi$ is factorizable, that is $\phi = \bigotimes_{\ell} \phi_\ell$ where $\phi_\ell=\mathds{1}_{\Z_\ell^2}$ is the indicator function of $\Z_\ell$ for almost all primes $\ell$, then $f_{\phi, s}$ does not necessarily factor. However, we can decompose $f_{\phi,s}$ according to the action of the center of $\GL_2(\Ade_f)$. Renormalizing $f_{\phi,s}$ via $f^*_{\phi,s} \defeq |\det(g)|_f^{-(1+s)}f_{\phi,s}$ and similarly for $f'_{\phi,s}$, we can write \[ f^*_{\phi, s} = \sum_{\chi} f^*_{\phi, s;\chi}, \quad f^{*'}_{\phi,s} = \sum_{\chi} f^{*'}_{\phi,s;\chi},\] where the sum ranges over all finite order (even) characters $\chi$ of $\Ade_f^\times$, \[ f^*_{\phi, s; \chi} = |\det(g)|_f^{-(1 + s)}\int_{\Ade_f^\times} \chi(x)|x|_f^{2 + 2s} g_*\phi(x, 0)^\top d^\times x\] and similarly for $f^{*'}_{\phi, s; \chi}$. Note that the above sums over characters are finite: since $\phi$ is locally constant it is invariant under the action of $\diag(1 + N \hat{\Z}, 1 + N \hat{\Z})$ for an integer $N$; the same holds for $f^*_{\phi, s}$ and so the sum takes place over all characters of conductor dividing $N$. 

 If $\phi = \otimes_\ell \phi_\ell$ is factorizable as above, then \[ f_{\phi,s;\chi} = \prod_{\ell} f_{\phi_\ell, s;\chi}, \quad \quad  f'_{\phi,s;\chi} = \prod_{\ell} f'_{\phi_\ell, s;\chi}, \] where for all $g_\ell\in \GL_2(\Q_\ell)$ we have \begin{equation}\label{eqnLocalSiegelGodementExpression} f_{\phi_\ell, s;\chi}(g_\ell) = \int_{\Q_\ell^\times} \chi_\ell(x)|x|_\ell^{2 + 2s} (g_\ell)_*\phi_\ell(x, 0)^\top d^\times x, \end{equation} and similarly for $f'_{\phi_\ell, s;\chi}$. The formulas \eqref{eqnAutomorphicSumEis1} and \eqref{eqnAutomorphicSumEis2} admit meromorphic continuation in $s$; for $\phi\in\Scr(\Ade_f^2)_0$ they are holomorphic at $s=0$. For $s = 0$ and $\phi \in \Scr(\Ade^2_f)_0$, the Eisenstein series is holomorphic in $\tau$ and it defines a classical, holomorphic modular form of weight $2$, $E^\bullet(\tau, g; \phi) \defeq E^\bullet_0(\tau, g; \phi)$, where $\bullet = \emptyset, '$. We similarly set $f^\bullet_{\phi} =f^\bullet_{\phi,0}$ and $f_{\phi_\ell} = f_{\phi_\ell,0}$ for $\phi_\ell\in\Scr(\Q_\ell^2)$. Having fixed $\phi \in \Scr(\Ade_f^2)_0$, we will denote the classical modular form $(\tau, g)\mapsto E^\bullet(\tau, g; \phi)$ by $E^\bullet(\phi)$. 

 In view of \eqref{eqnLocalSiegelGodementExpression}, note that $f_{\phi, s; \chi}$ is a vector in the representation $J(s,\chi) = |\det|^{1+s}I(s,\chi)$, where \begin{equation}\label{eqnInducedRepresentation}
        \resizebox{0.85\textwidth}{!}{$\displaystyle I(s, \chi) \defeq \nInd_{\Bbf(\Ade_f)}^{\GL_2(\Ade_f)}(\chi \delta_{\Bbf}^{s +1/2}) = \left\{ f: \GL_2(\Ade_f)\to \C : f \left( \begin{pmatrix} a&b\\0 & d \end{pmatrix}g \right) = \chi(a) |a/d|^{s+1} f(g) \right\} $}. 
    \end{equation} Define $I_\ell(s, \chi) \defeq \nInd_{\Bbf(\Q_\ell)}^{\GL_2(\Q_\ell)}(\chi_\ell \delta_{\Bbf(\Q_\ell)}^{s+1/2})$ so that $I(s, \chi) = \otimes_\ell I_\ell(s, \chi)$. If $s = 0$ and $\chi_\ell$ is non-trivial, note that $I_\ell(0,\chi)$ is irreducible. Otherwise, if $\chi$ is trivial, there is an exact sequence \[ 0 \to \St_\ell \to I_\ell(0,1) \to \mathds{1} \to 0,\] where $\St$ is the Steinberg representation and $\mathds{1}$ is the trivial representation. 

 We now record a Lemma that will be useful for the calculation of local Rankin--Selberg integrals. 

 \begin{lem}\label{lemCalculationSmallCellSection} Let $r \geq 1$ and consider \[\Phi^r_\ell \begin{pmatrix}
            x_1\\ x_2
        \end{pmatrix} = \mathds{1}_{1 + \ell^r \Z_\ell}(x_1) \mathds{1}_{\ell^r\Z_\ell}(x_2).\] Let $\phi = \otimes_{v \neq \ell}\phi_v \otimes \Phi_\ell^r \in \Scr(\Ade_f^2)$. Then, for any Dirichlet character $\chi$ whose conductor at $\ell$ is $\ell^{c_\chi}$ with $c_\chi \leq r$, the local Siegel--Godement section $f_{\phi_\ell, s;\chi}$ is uniquely characterized by the relation \[ \forall k \in \GL_2(\Z_\ell), \; f_{\phi_\ell, s;\chi}(k) =  \frac{1}{\varphi(\ell^r)}\sum_{a \in \Z_\ell^\times/1+ \ell^r\Z_\ell} \chi(a)\mathds{1}_{K^1(\ell^r) \begin{psmallmatrix}
            a&0\\0&1
        \end{psmallmatrix}}(k).\] Here $\varphi(\ell^r) = \ell^{r-1}(\ell-1)$ and we recall that $K^1(\ell^r) =
\begin{psmallmatrix}
1 + \ell^r \Z_\ell & \Z_\ell\\ \ell^r \Z_\ell & \Z_\ell^\times
\end{psmallmatrix}
\subset \GL_2(\Z_\ell)$, and $d^\times x$ is normalized by $\vol(\Z_\ell^\times)=1$. \end{lem} \begin{proof} Let $k \in \GL_2(\Z_\ell)$ and write $k^{-1} =
\begin{psmallmatrix}
a&b \\c &d
\end{psmallmatrix}
$. Let $x \in \Q_\ell^\times$ and set $t = v_\ell(x)$. We have $$k_* \Phi^r_\ell( (x, 0)^\top) = \Phi^r_\ell( x a, x c) \in \{ 0,1\}.$$ 

 If $k_* \Phi^r_\ell( (x, 0)^\top) = 1$, then $x a \in \Z_\ell^\times$. Since $v_\ell(a)\geq 0$, it follows that $t \leq 0$. We also have the condition $x c \in \ell^r\Z_\ell$, which implies that $c \in \ell^{r} \Z_\ell$ (as $t \leq 0$) and since $k \in \GL_2(\Z_\ell)$, we have $a \in \Z_\ell^\times$. The condition $ x a \in 1 + \ell^r \Z_\ell$ then implies that $t = 0$ and $ x \equiv a^{-1} \mod \ell^r$. Therefore, we have \begin{center}\resizebox{\textwidth}{!}{$\displaystyle f_{\Phi^r_\ell,s}(k) = \mathds{1}_{K_0(\ell^r)}(k)\int_{\Q_\ell^\times} \chi_\ell(x)|x|_\ell^{2 + 2s} k_* \Phi^r_\ell(x,0)^\top d^\times x = \mathds{1}_{K_0(\ell^r)}(k) \int_{a^{-1} + \ell^r \Z_\ell}\chi_\ell(x) d^\times x = \frac{1}{\varphi(\ell^r)} \mathds{1}_{K_0(\ell^r)} \chi_\ell(a^{-1}).$} \end{center} Note that $K_0(\ell^r) = \coprod_{a \in (\Z/\ell^r)^\times} K^1(\ell^r)
\begin{psmallmatrix}
a&0\\0&1
\end{psmallmatrix}
$ and so the Lemma follows.
    \end{proof} 

 \subsubsection{Kato's Eisenstein series}\label{subsectionKatoEis} We introduce an Eisenstein series essentially following Kato \cite[Section 3]{katoPadicHodgeThoery2004}. 

 \begin{defn}\label{defnKatoEisSeries} For any $\alpha, \beta \in \Q/\Z$, define $\phi_{\alpha, \beta} \in \Scr(\Ade_f^2)$ to be the indicator function of the subset $(\alpha + \hat{\Z}) \times (\beta + \hat{\Z})$. We then define \[ E_s(\alpha, \beta) \defeq E_s(\phi_{\alpha, \beta})\quad \text{and} \quad F_s(\alpha, \beta) \defeq E_s(\hat{\phi}_{\alpha, \beta}), \] where $\hat{\cdot}$ denotes the Fourier transform so that $\hat{\phi}_{\alpha, \beta}
\begin{psmallmatrix}
x\\y
\end{psmallmatrix}
= \ebf_f(\alpha x + \beta y) \mathds{1}_{\hat{\Z}}(x)\mathds{1}_{\hat{\Z}}(y)$. \end{defn} When $(\alpha, \beta) \neq (0,0)$, we have $\int_{\Ade_f^2} \hat{\phi}_{\alpha, \beta} = 0$, and so $\hat{\phi}_{\alpha, \beta}$ lies in $\Scr(\Ade_f^2)_0$. Put \[F(\alpha, \beta) \defeq F_0(\alpha, \beta).\] On the other hand $\phi_{\alpha, \beta}\notin \Scr(\Ade_f^2)_0$ and, in fact, $E(\alpha, \beta) \defeq E_0(\alpha, \beta)$ is not holomorphic in $\tau$. So we define a variant \[\tilde{E}(\alpha, \beta) \defeq E(\phi_{\alpha, \beta} - \phi_{0,0}),\] which is a holomorphic weight 2 modular form since $\phi_{\alpha, \beta} - \phi_{0,0} \in \Scr(\Ade_f^2)_0$. 

 Note that when $(\alpha, \beta)\neq (0,0)$ and $N(\alpha, \beta) = 0$ for an integer $N \in \Z$, we have the decomposition \begin{equation}\label{eqnFourierPhiInTermsOfPhi}
\hat{\phi}_{\alpha, \beta} = \sum_{x, y \in \Z/N} \ebf_f(\alpha x + \beta y ) \begin{psmallmatrix}
        N& 0\\0&N
    \end{psmallmatrix}_*\phi_{x/N, y/N} = \sum_{x, y \in \Z/N} \ebf_f(\alpha x + \beta y ) \begin{psmallmatrix}
        N& 0\\0&N
    \end{psmallmatrix}_*(\phi_{x/N, y/N} - \phi_{0,0}).      
    \end{equation} Similarly for any $u, v \in \Z$ we have \begin{equation}\label{eqnPhiInTermsOfFourier} \begin{pmatrix} N & 0 \\ 0 & N\end{pmatrix}_* \phi_{u/N,v/N} = N^{-2}\sum_{(\alpha, \beta)\in (N^{-1}\Z/\Z)^2} \ebf_{f}(-\alpha u - \beta v)\hat{\phi}_{\alpha, \beta}.\end{equation} Translating the above decompositions in terms of Eisenstein series, we have \begin{equation}\label{eqnRelationBetweenFandE} F(\alpha, \beta) = N^{-2} \sum_{x, y \in \Z/N} \ebf_f(\alpha x + \beta y) \tilde{E}(x/N, y/N).
    \end{equation} 

 \begin{rmq}[Relation to Kato's Eisenstein series]\label{rmqComparisonWithKatoEis} Compared to the notations of \cite[Section 3]{katoPadicHodgeThoery2004}, we have \[ \tilde{E}(\alpha, \beta)(\tau, 1) = \tilde{E}^{(2)}_{\beta, - \alpha}(\tau) \quad \text{and} \quad F(\alpha, \beta)(\tau, 1) = F_{\alpha, \beta}^{(2)}(\tau).\] The latter simply follows from \eqref{eqnRelationBetweenFandE} and the formula at the beginning of \S 3.6 of \cite{katoPadicHodgeThoery2004}. \end{rmq} 

 We now record an elementary Lemma that will be useful to prove certain relations between the Eisenstein series. The proof is left to the reader. \begin{lem}\label{lemPartialRelationsOfPhi} Let $\alpha, \beta \in \Q/\Z$ and $N \geq 1$ be an integer. \begin{enumerate} \item[(1)] We have \[ \sum_{\substack{\beta' \in \Q/\Z\\ N\beta' = \beta}} \phi_{\alpha, \beta'} = \begin{pmatrix}
          1&0\\0&{N^{-1}}
      \end{pmatrix}_{*} \phi_{\alpha, \beta}.\] Equivalently, \[ \sum_{\substack{\beta' \in \Q/\Z\\ N\beta' = \beta}} \hat{\phi}_{\alpha, \beta'} = N \begin{pmatrix}
          1&0\\0&{N}
      \end{pmatrix}_{*} \hat{\phi}_{\alpha, \beta}. \] \item[(2)] We have \[ \sum_{\substack{(\alpha', \beta') \in (\Q/\Z)^2\\ N(\alpha', \beta') = (\alpha, \beta)}} \hat{\phi}_{\alpha', \beta'} = N^2\begin{pmatrix}
          N&0\\0&N
      \end{pmatrix}_{*} \hat{\phi}_{\alpha, \beta}.\] \item[(3)] For any $g \in \GL_2(\hat{\Z})$, we have \[ g_* \phi_{\alpha, \beta} = \phi_{\alpha', \beta'},\] where $
\begin{pmatrix}
\alpha'\\\beta'
\end{pmatrix}
= g
\begin{pmatrix}
\alpha\\ \beta
\end{pmatrix}
$, and \[ g_* \hat{\phi}_{\alpha, \beta} = \hat{\phi}_{\alpha', \beta'},\] where $
\begin{pmatrix}
\alpha'\\\beta'
\end{pmatrix}
= (g^\top)^{-1}
\begin{pmatrix}
\alpha\\ \beta
\end{pmatrix}
$, i.e. $(\alpha', \beta') = (\alpha, \beta)g^{-1}$. \end{enumerate} 

 \end{lem} 

 \subsubsection{On $q$-expansions of Kato's Eisenstein series} 

 In this subsection, we review the $q$-expansion of the Eisenstein series $\tilde{E}(\alpha, \beta)$ and $F(\alpha, \beta)$. We will also define a variant $G$. 

 For any $\phi \in \Scr(\Ade_f)$, define \[ \zeta(\phi, s) \defeq \sum_{n \in \Q_{>0}} \phi(n) n^{-s}. \] It converges absolutely for $\Re(s)>1$ and admits a {meromorphic continuation} to the whole complex plane, with a pole at $s=1$ when $\int_{\Ade_f}\phi\neq0$. Put \[ \zeta^*(\phi, s) = \zeta(\hat{\phi},s)\] where $\hat{\cdot}$ denotes the Fourier transform, i.e $\hat{\phi}(\xi) = \int_{\Ade_f} \phi(x)\ebf_f(x\xi)dx$. If $\alpha \in \Q/\Z$, denote by $\phi_\alpha$ the indicator function of $\alpha + \hat{\Z}\subset \Ade_f$. Following the notation of \cite{katoPadicHodgeThoery2004}, we have \[ \zeta(\alpha, s) \defeq \zeta(\phi_\alpha,s), \quad \zeta^*(\alpha, s) \defeq \zeta(\hat{\phi}_\alpha, s). \] Note that $\zeta(0,s) = \zeta(s)$ is the Riemann Zeta function. \begin{prop}\label{propQexpansionFEis} Let $(\alpha, \beta) \in (\Q/\Z)^2 \setminus \{(0,0)\}$. Then, the $q$-expansion of $\tau \mapsto F(\alpha, \beta)(\tau, 1)$ is given by \[ F(\alpha, \beta)= \zeta(\alpha, -1) + \sum_{n \in \Q_{>0}} a_n q^n,\] where $a_n$ is uniquely determined by its Dirichlet series \[ \sum_{n \in \Q_{>0}} a_n n^{-s}  = \zeta(\alpha, s -1) \zeta^*(\beta, s) + \zeta(-\alpha, s -1) \zeta^*(-\beta, s). \] Assume that $N(\alpha, \beta) = (0,0)$ for some integer $N >1$. Then, $a_n = 0$ if $n \notin N^{-1}\Z$ and if $n = m/N \neq 0$, then we have, writing $\alpha = a/N$, \[ a_{m/N} = \sum_{\substack{d|m\\ d\equiv a \mod N}} \frac{d}{N} \ebf_f(\beta m/d) + \sum_{\substack{d|m\\ d\equiv -a \mod N}} \frac{d}{N} \ebf_f(-\beta m/d). \] If $\alpha = a/N$ where $0 \leq a < N$, then \[ \zeta(\alpha, -1 ) = - \frac{1}{12} + \frac{a}{2N} - \frac{a^2}{2N^2}. \] \end{prop} \begin{proof} See \cite[Proposition 3.10, (3)]{katoPadicHodgeThoery2004} and combine with standard Dirichlet convolution formulae. \end{proof} 

 \subsubsection{Modified Kato's Eisenstein series} We now introduce a variant. 

 \begin{defn}\label{defnModifiedKatoEisTame} For any $a, b \in \Z$, such that $ p \nmid a$, and any integers $N, r \geq 1$ with $N$ co-prime to $p$ define \[ G_{Np^r}(a,b;c) \defeq  N^{-1} \sum_{\substack{\beta \in (Np^r)^{-1}\Z/\Z\\ N \beta = b/p^r}} F(a'/Np^r, \beta),\] where $c\in\Z$ and $a' \in \Z$ is such that $a' \equiv a \mod p^r$ and $a' \equiv c \mod N$. When $c = 1$, we simply write $G_{Np^r}(a,b) \defeq G_{Np^r}(a,b;1)$. \end{defn} \begin{rmq} Note that $G_{Np^r}(a,b;c)$ only depends on the class of $a,b$ modulo $p^r$ and $c$ modulo $N$. \end{rmq} 

 \begin{lem}\label{lemPartialEisG} For any $ 0\neq \alpha \in \Q/\Z$, $\beta \in \Q/\Z$ and $(\tau, g) \in \hfrk\times \GL_2(\Ade_f)$, we have \[\sum_{\substack{\beta' \in \Q/\Z \\ N \beta' = \beta}} F(\alpha, \beta')(\tau, g) =  N\,F(\alpha, \beta)(\tau, g \begin{psmallmatrix}
         1&0\\0&N
     \end{psmallmatrix}).\] In particular, we have \[\sum_{\substack{\beta' \in \Q/\Z \\ N \beta' = \beta}} F(\alpha, \beta')(\tau, 1) = N\,F(\alpha,\beta )(N\tau, 1). \] \end{lem} \begin{proof} This is an immediate consequence of part $(1)$ of Lemma \ref{lemPartialRelationsOfPhi}. \end{proof} 

 In the following proposition, we give a formula for the $q$-expansion of $G_{Np^r}(a,b;c)$. \begin{prop}\label{propGEisensteinSeriesQExp} Let $G_{Np^r}(a,b;c)$ be as in Definition \ref{defnModifiedKatoEisTame}, and write $\zeta^x=e^{2\pi i x}$ for $x\in\Q/\Z$. The $q$-expansion of $\tau \mapsto G_{Np^r}(a,b;c)(\tau, 1)$ is given by \[ G_{Np^r}(a,b;c) =  \zeta(\alpha, -1) + \sum_{n \in \Q_{>0}} a_n q^{n},\] where $a_n = 0$ for $n > 0$ and $n \notin p^{-r}\Z$ and $\alpha = a'/Np^r$. If $n = m/p^r$, $\beta = b/p^r$, we have
          \[ a_{m/p^r} =  \sum_{\substack{d|m\\ d\equiv (a,c) \mod Np^r}} \frac{d}{Np^r} \zeta^{\beta m/d} + \sum_{\substack{d|m\\ d\equiv -(a,c) \mod Np^r}} \frac{d}{Np^r} \zeta^{-\beta m/d}, \] where $(a,c) \mod Np^r$ denotes the unique element $x$ of $\Z/Np^r\Z$ such that $x \equiv a \mod p^r$ and $x \equiv c\mod N$. \end{prop} \begin{proof} This is a consequence of Lemma \ref{lemPartialEisG} with Proposition \ref{propQexpansionFEis}. \end{proof} 

 We now introduce yet another (the last!) variant of Kato's Eisenstein series. 

 \begin{defn}\label{defnHEiseinsteinSeries} Let $a,b$ and $c$ be integers as in Definition \ref{defnModifiedKatoEisTame}. Define \[ H_{Np^r}(a,b;c) \defeq \frac{1}{N}\sum_{c' \in \Z/N\Z}\ebf_f(- cc'/N) G_{Np^r}(a,b;c').\] \end{defn} 

 \begin{lem}\label{lemHEisensteinLocalSections} Let $a,b$ and $c$ be as in Definition \ref{defnModifiedKatoEisTame} with $c$ coprime to $N$. Let $S$ be the set of primes dividing $N$ and set $\alpha = a/p^r$ and $\beta = b/p^r$. Put $\Phi^c_N = \prod_{\ell^{t_\ell}\| N}
\begin{psmallmatrix}
c &0\\0&1
\end{psmallmatrix}
_*\Phi_\ell^{t_\ell} \in\Scr(\Ade_S^2)$ where $\Phi_\ell^t\in\Scr(\Q_\ell^2)$ is as in Lemma \ref{lemCalculationSmallCellSection}. Then we have \[ H_{Np^r}(a,b;c) = E(\hat{\phi}_{\alpha, \beta} \Phi^c_N).\] \end{lem} \begin{proof} By definition of $G_{Np^r}(a,b;c)$ we have \begin{center} \resizebox{\textwidth}{!}{$\displaystyle H_{Np^r}(a,b;c) = N^{-2} \sum_{c' \mod N}\sum_{\substack{\beta \in (Np^r)^{-1}\Z/\Z\\ N \beta = b/p^r}} \ebf_f(-cc'/N) F(a'/Np^r, \beta) = N^{-2}\sum_{\substack{ \alpha, \beta \in (Np^r)^{-1}\Z/\Z\\ N (\alpha,\beta) =(a/p^r,b/p^r) }} \ebf(-c p^r\alpha ) F(\alpha, \beta).$} \end{center} From the relation above and \eqref{eqnPhiInTermsOfFourier}, the proof concludes. 

 \end{proof} \subsubsection{$p$-adic families of Eisenstein series} \begin{prop}\label{prop, Eisenstein-family} For fixed $N$ and $c$, the series of Definitions \ref{defnModifiedKatoEisTame} and \ref{defnHEiseinsteinSeries} satisfy \[
 \sum_{\substack{a'\bmod p^{r+1},\,b'\bmod p^{r+1}\\
                  a'\equiv a,\ b'\equiv b\!\!\!\pmod{p^r}}}
 G_{Np^{r+1}}(a',b';c)=G_{Np^r}(a,b;c),
\] and the same relation holds for $H$. Thus they define Eisenstein distributions on $\Zp^\times\times\Zp$; their $p$-depleted variants are denoted by $ {\bf G}_N^{[p]}$ and $ {\bf H}_N^{[p]}$. Here $r$ indexes finite levels; the parameters are $(a,b)\in\Zp^\times\times\Zp$. All identities are read after pullback to a common modular-curve level. \end{prop} \begin{proof} Apply the distribution relation for $F$ to the defining tame average for $G$, and then apply the fixed finite Fourier transform defining $H$. \end{proof} \subsection{Rankin--Selberg local integrals}\label{ss, RSl} 

 In this subsection, we briefly review the theory of Rankin--Selberg integrals, following the exposition of \cite{Scholl_1998}. These integrals will be used in the proof of the tame norm relations of the Eisenstein--Theta classes of Section~\ref{secEulerSystem}. The subsection is organized as follows. We first recall the global Rankin--Selberg integral and its factorization into local integrals. We then compute the local integrals for the specific Schwartz functions and test vectors that will appear in the norm relations. Finally, we reformulate these local computations in terms of Hecke operators: the main result is Proposition~\ref{propHeckeNormRelations}, which identifies the Hecke polynomial governing the norm relations. 

 \subsubsection{The global picture} 

 We start by laying out the global setting. 

 Let $l\geq 1$ be an integer, let $F$ be a cusp form of weight $k + l$ and let $G$ be a cusp form of weight $k$. The cusp form $F$ has a Fourier expansion \[ \forall (\tau, g) \in \hfrk^{\pm}\times\GL_2(\Ade_f), \; F(\tau, g) = \sum_{m \in \Q_{>0}} a_m(g) e^{2i\pi m \tau}.\] We define the Whittaker function of $F$ by \[W_F: \GL_2(\Ade_f) \to \C, \quad W_F(g) \defeq a_1(g).\] Then $W_F$ is a locally constant function which satisfies \[ W_F\left(\begin{psmallmatrix}
    1&b\\0&1
\end{psmallmatrix} g\right) = \ebf(-b)W_F(g)\] for all $b \in \Ade_f$ and $g \in \GL_2(\Ade_f)$. Note that all the Fourier coefficients of $F$ are determined by $W_F$, by the formula \[ W_F\left( \begin{psmallmatrix}
    m&0\\0&1
\end{psmallmatrix} g \right) = m^{-(k+l)}a_m(g). \] Similarly, we denote by $W_G$ the Whittaker function of $G$. In what follows, we let $\Zbf$ denote the center of $\GL_2$ and $\Nbf$ the unipotent radical of $\Bbf$. 

 The following Proposition is the global Rankin--Selberg integral representation. 

 \begin{prop}\label{propGlobalRankinSelbergIntegral} Let $E^{(l)}_{s}(\tau, g;\phi)$ be the weight $l$ Eisenstein series defined by the series in Equation~\eqref{eqnCompletelyGeneralEisSeriesLeftAction}, and let $\Omega$ be the $\GL_2(\Q)$-invariant $2$-form on $\hfrk^{\pm}\times \GL_2(\Ade_f)$ defined by \[ \Omega = E^{(l)}_{s}(\tau, g;\phi)G \bar F\,y^{k+l+s-2}|\det(g)|_f^{-k-l-s}\,d\tau d\bar\tau,\qquad y=\operatorname{Im}\tau.\] Then we have \[ \int_{\GL_2(\Q) \backslash \hfrk^{\pm}\times \GL_2(\Ade_f)} \Omega = C_\infty \zfrk_{f}(f_{\phi,s}, W_F, W_G),\] where \begin{center} \resizebox{\textwidth}{!}{$ \displaystyle \zfrk_f(f_{\phi,s}, W_F, W_G) = \int_{\Nbf(\Q)\backslash (\R \times \Zbf(\Q) \backslash \GL_2(\Ade_f))} f_{\phi,s} W_{\bar F}W_G(g) |\det(g)|_f^{-k-l-s}dg = \int_{\Ade_f^\times \times \GL_2(\hat{\Z})/\{\pm1\}} f_{\phi,s} W_{\bar F} W_G(
\begin{psmallmatrix}
a&0\\0&1
\end{psmallmatrix}
k) |a|_f^{-k-l-s-1}d^\times a\, dk $} \end{center} and the notation is as follows: \begin{itemize} \item $C_\infty = \frac{ - i \Gamma(k + l +s -1)}{(4\pi)^{k+l + s- 1}} (-1)^l (l-1)!
(2i\pi)^{-l}$, \item $K = \GL_2(\hat{\Z})$, \item $dk$ is the Haar measure on $\GL_2(\Ade_f)$ giving $K$ volume $1$, \item $d^\times a$ is the Haar measure on $\Ade_f^\times$ giving $\hat{\Z}^\times$ volume $1$. \end{itemize} \end{prop} \begin{proof} This is \cite[Proposition 4.4.1]{Scholl_1998}. We note that our weight $l$ Eisenstein series differs from that of Scholl by the factor $(-1)^l(l-1)!(2i\pi)^{-l}$, which explains the slight discrepancy in the archimedean constant $C_\infty$. \end{proof} 

 \subsubsection{The local picture} 

 In this subsection, we assume that $F$ and $G$ are newforms, \textit{i.e.}\ that $F$ and $G$ are vectors in irreducible automorphic representations $\pi_F$ and $\pi_G$ of $\GL_2(\Ade)$. In the local calculations, $\pi_F$ and $\pi_G$ denote the unitary normalizations of the automorphic representations generated by the classical forms. We write $\epsilon_F,\epsilon_G$ for their central characters. 

 Since $F$ is a newform, the corresponding Whittaker function factors. That is, for any prime $\ell$, there are locally constant functions $W_{F,\ell}: \GL_2(\Q_\ell)\to \C$ such that $W_{F, \ell}(1) =1$ and \[ W_F(g) = \prod_{\ell} W_{F, \ell}(g), \] and similarly for $G$. The functions $W_{F, \ell}$ satisfy \[ W_{F,\ell}\left( \begin{pmatrix}a & 0 \\ 0 & a
\end{pmatrix} \begin{pmatrix}1 & b \\ 0 & 1
\end{pmatrix}g \right) = \epsilon_{F, \ell}(a)|a|_\ell^{k+l}\ebf_\ell(-b)W_{F,\ell}(g),\] and similarly for $W_{G, \ell}$. 

 Similarly to $f^*_{\phi_\ell, s}$, we define \[ W_{F}^* (g) \defeq |\det(g)|_f^{-(k +l) /2}W_F(g), \quad W_G^*(g) \defeq |\det(g)|_f^{-k /2}W_G(g),\] so that $W_G^* = \prod_\ell W_{G,\ell}^*$ with $W_{G,\ell}^* = |\det(g)|_\ell^{-k/2} W_{G,\ell}$, and similarly for $W_{F,\ell}$. 

 For an Eisenstein series of weight $l$, we write \[
f^{(l)}_{\phi_\ell,s;\chi}(g)=\int_{\Q_\ell^\times}\chi_\ell(x)|x|_\ell^{l+2s}(g_*\phi_\ell)(x,0)^\top d^\times x,
\qquad
f^{(l),*}_{\phi_\ell,s;\chi}=|\det g|_\ell^{-l/2-s}f^{(l)}_{\phi_\ell,s;\chi}.
\] Thus $f^{(l),*}_{\phi_\ell,s;\chi}=f^*_{\phi_\ell,u;\chi}$ for $u=s+l/2-1$, where the notation on the right-hand side is that of the weight two sections of Subsection~\ref{subsecGeneralNotationEisenstein}. 

 The following Lemma records the factorization of the global integral into local ones. 

 \begin{lem}\label{lemFactorizationOfGlobalIntegral} Let $F$ and $G$ have weights $k+l$ and $k$, with factorable Whittaker functions, and let $\phi=\bigotimes_\ell\phi_\ell$. The $\chi$-component of the global integral of Proposition~\ref{propGlobalRankinSelbergIntegral} factors as \[
\zfrk_f(f^{(l)}_{\phi,s;\chi},W_F,W_G)
=\prod_\ell\zfrk_\ell(f_{\phi_\ell,u;\chi},W_{\bar F,\ell},W_{G,\ell}),
\qquad u=s+l/2-1,
\] where \begin{equation}\label{eqnRankinSelbergLocal}
\zfrk_\ell(f_{\phi,u;\chi},W_1,W_2)
=\int_{\Q_\ell^\times\times K}f^*_{\phi,u;\chi}(\diag(a,1)k)
 W_1^*(\diag(a,1)k)W_2^*(\diag(a,1)k)|a|_\ell^{-1}d^\times a\,dk.
\end{equation} Here $K=\GL_2(\Z_\ell)$ has volume one. The $\chi$-component is zero unless $\chi_\ell=(\epsilon_{1,\ell}\epsilon_{2,\ell})^{-1}$, where $\epsilon_i$ is the central character of $W_i^*$. \end{lem} \begin{proof} The projection onto the $\chi$-component and the Iwasawa decomposition give the factorization, as in \cite[\S4.4]{Scholl_1998}. The powers of the determinant removed from the section and from the two Whittaker functions add up to $l/2+s+(k+l)/2+k/2=k+l+s$, which cancels the determinant power in the global integral. The remaining factor is the Haar measure factor $|a|_\ell^{-1}$. We note that, in particular, the weight one Eisenstein series at $s=0$ gives $u=-1/2$. \end{proof} 

 In Part~II, the second form $G$ will be a weight one theta series of a conjugation-invariant Hecke character, which is an Eisenstein series rather than a cusp form. The following Lemma shows that the above results still apply in this case. 

 \begin{lem}\label{lemFactorizationEisensteinTheta} Let $F$ be a cuspidal newform of weight $2$, and let $G=\Theta(\chi)$ be the weight one theta series of a finite order Hecke character $\chi$ of $\Kcal$ with $\chi=\chi\circ\mathrm{conj}$, that is, the weight one modular form whose non-constant Fourier coefficients are those of $\sum_{\afrk}\chi(\afrk)q^{N\afrk}$. Then $G$ is an Eisenstein series, and Proposition~\ref{propGlobalRankinSelbergIntegral} and Lemma~\ref{lemFactorizationOfGlobalIntegral} hold for $(F,G)$, with $W_G$ the Whittaker function of the first Fourier coefficient and $\pi_G$ the induced representation $\pi(\chi_0,\chi_0\chi_\Kcal)$, where $\chi=\chi_0\circ N_{\Kcal/\Q}$. Moreover, \[
\begin{aligned}
L(\pi_F\times\pi_G,s)
&=L(F\otimes\chi_0,s+\tfrac12)\,L(F\otimes\chi_0\chi_\Kcal,s+\tfrac12)\\
&=L(F_{/\Kcal},\chi,s+\tfrac12),
\end{aligned}
\] and Proposition~\ref{propRSWithSeriesDirichlet} and Corollary~\ref{corCalculationNewVectoRankinSelberg} apply to the local components $\pi_{G,\ell}=\pi(\chi_{0,\ell},\chi_{0,\ell}\chi_{\Kcal,\ell})$. \end{lem} \begin{proof} A Hecke character of $\Kcal$ invariant under conjugation factors through the norm, so that $\chi=\chi_0\circ N_{\Kcal/\Q}$ for a Dirichlet character $\chi_0$, determined up to $\chi_\Kcal$. For $n$ prime to the conductors, we have $\sum_{N\afrk=n}\chi(\afrk)=\chi_0(n)\sum_{d\mid n}\chi_\Kcal(d)=\sum_{d\mid n}\chi_0(n/d)\chi_0\chi_\Kcal(d)$, and the coefficients at the remaining primes agree likewise, so that the non-constant coefficients of $G$ are those of the Eisenstein series attached to $(\chi_0,\chi_0\chi_\Kcal)$. In particular $a_1(G)=1$, and the normalization $W_{G,\ell}(1)=1$ is the one used for cusp forms. 

 We first discuss convergence and unfolding. The form $F$ is rapidly decreasing at every cusp, while $G$ and the Eisenstein series of Proposition~\ref{propGlobalRankinSelbergIntegral} have moderate growth, so that the integral there converges absolutely away from the poles of the Eisenstein series. For $\Re(s)$ large, unfolding the Eisenstein series reduces it to the integral of the section against $\int_{\Nbf(\Q)\backslash\Nbf(\Ade)}\bar F(ng)G(ng)\,dn$. Expanding both forms along $\Nbf$, this inner integral is the sum over $m\in\Q_{>0}$ of the products of the $m$-th coefficients, together with the product of the constant terms. The constant term of $\bar F$ vanishes, $F$ being cuspidal, so that the constant terms of $G$ contribute nothing, and the formula of Proposition~\ref{propGlobalRankinSelbergIntegral} holds; it extends to all $s$ by analytic continuation. 

 We now turn to the factorization. The ratio $\chi_\Kcal$ of the two inducing characters is unitary, hence different from $|\cdot|^{\pm1}$, so that the induced representation $\pi(\chi_0,\chi_0\chi_\Kcal)$ is irreducible; it is generic and tempered. Its local Whittaker models are unique, and $W_G$, determined by the multiplicative coefficients above, is the product of the normalized local newform Whittaker functions $W_{G,\ell}$ \cite[\S2.4]{schmidt2002Newforms}. The proof of Lemma~\ref{lemFactorizationOfGlobalIntegral} \cite[Prop.~4.2.2]{Scholl_1998} uses only this factorization and the central characters, and the local results cited in the statement use only that $\pi_{G,\ell}$ is irreducible, generic and tempered, together with its newvector theory. Finally, the local Rankin--Selberg factors of $\pi_{F,\ell}\times\pi(\mu_1,\mu_2)$ are $L(\pi_{F,\ell}\otimes\mu_1,s)L(\pi_{F,\ell}\otimes\mu_2,s)$ \cite{jacquet1972automorphic}, and $\operatorname{Ind}_{G_\Kcal}^{G_\Q}(V_F|_{G_\Kcal}\otimes\chi)\simeq(V_F\otimes\chi_0)\oplus(V_F\otimes\chi_0\chi_\Kcal)$, which gives the displayed identity. \end{proof} 

 The ramified newvector calculations and the non-vanishing of the local factors used in the reciprocity laws are treated in Part~II. 

 In what follows, we refer to the integrals $\zfrk_\ell(f_{\phi_\ell,s;\chi}, W_{F,\ell}, W_{G,\ell})$ as local Rankin--Selberg integrals. 

 \subsubsection{Calculation of local Rankin Selberg integrals}\label{subsecLocalRSIntegral} 

 In this subsection, we compute the local Rankin--Selberg integrals for specific choices of Schwartz functions $\phi_\ell$ and of test vectors in $\pi_{G,\ell}$. 

 We first describe our conventions for $L$-functions. Let $G = G^\new$ be a cuspidal newform on $\GL_2(\Ade)$ of weight $k \geq 1$, and let $\pi_G$ be the unitarily normalized automorphic representation of $\GL_2(\Ade)$ generated by $G$. Let $\ell$ be a prime such that $\pi_{G, \ell}$ is unramified, and let $L_\ell(\pi_G, s)$ be the local $L$-factor of $\pi_G$ as defined in \cite[Theorem 2.18 (iii)]{jacquet1972automorphic}. Let $\rho_G$ be the Galois representation attached to $G$, normalized so that for all primes $\ell$ we have \[ L_\ell(\rho_G, s) = L_\ell(\pi_G, s - \frac{k-1}{2}).\] For unramified primes $\ell$, we have \[ L_\ell(\rho_G, s) = \sum_{n \geq 0} W_{G,\ell}\left(\begin{pmatrix}\ell^n & 0 \\ 0&1\end{pmatrix}\right)\ell^{n(k-s)} = \frac{1}{(1 - \alpha_{G, \ell} \ell^{-s})(1 - \beta_{G, \ell} \ell^{-s})},\] where $\{\alpha_{G, \ell}, \beta_{G,\ell}\}$ are uniquely determined by \begin{equation} \label{eqnSatGL2}\alpha_{G, \ell}\beta_{G,\ell} = \epsilon_{G,\ell}(\ell)\ell^{k-1} \quad \quad \alpha_{G, \ell} + \beta_{G, \ell} = \ell^k W_{G,\ell} \left( \begin{pmatrix}
    \ell& 0 \\ 0 &1
\end{pmatrix}\right).\end{equation} We therefore have \[ \sum_{n \geq 0} W^*_{G,\ell}\left(\begin{pmatrix}\ell^n & 0 \\ 0&1\end{pmatrix}\right)\ell^{-ns} = L_\ell(\pi_G, s + 1/2). \] We define \[ L(\pi_G, s) \defeq \prod_{\ell} L_\ell(\pi_G, s), \quad \quad L(\rho_G, s) \defeq \prod_\ell L_\ell(\rho_G, s). \] 

 Now let $F$ be another cuspidal newform, of weight $k +l$, generating the irreducible automorphic representation $\pi_F$ of $\GL_2(\Ade)$. Let $L(\pi_F \otimes \pi_G, s) = \prod_\ell L_\ell(\pi_F\otimes \pi_G, s)$ be the $L$-function defined by Jacquet in \cite[Theorem 14.8]{jacquet1972automorphic}. Then for all primes $\ell$ we have \[ L_\ell(\rho_F \otimes \rho_G, s) = L_\ell(\pi_{F}\otimes \pi_G, s - (k-1) - l/2), \] and for primes $\ell$ such that $\pi_{F,\ell}$ and $\pi_{G,\ell}$ are unramified, we have \[ L_\ell(\rho_F\otimes \rho_G, s) = \frac{1 }{(1 - \alpha_{G, \ell}\alpha_{F,\ell} \ell^{-s})(1 - \beta_{G, \ell} \alpha_{F,\ell} \ell^{-s})(1 - \alpha_{G, \ell}\beta_{F,\ell} \ell^{-s})(1 - \beta_{G, \ell} \beta_{F, \ell}\ell^{-s})}.\] We therefore have \[ \sum_{n \geq 0} \ell^{-ns} W^*_{G,\ell}W^*_{F,\ell} \left( \begin{pmatrix}\ell^n&0\\ 0&1 \end{pmatrix}\right) = \frac{L_\ell(\pi_F \otimes \pi_G, s+1)}{L_\ell(\epsilon_{F,\ell}\epsilon_{G,\ell},2s+2)}.\] 

 Recall that the conductor of $\pi_{F}$ at $\ell$ is the minimal\footnote{See for example \cite[Theorem 1.1.2]{schmidt2002Newforms}.} integer $r_F$ such that $$\pi_{F,\ell}^{K^1(\ell^{r_F})}\neq 0.$$ For this minimal integer $r_F$, the space $\pi_{F,\ell}^{K^1(\ell^{r_F})}$ is one-dimensional, and a local vector $v_\ell \in \pi_{F,\ell}$ that is $K^1(\ell^{r_F})$-fixed will be called a newvector. If $r_F = 0$, then $\pi_F$ is unramified at $\ell$. 

 The following Proposition computes the local Rankin--Selberg integral for the small cell Schwartz functions $\Phi_\ell^r$ of Lemma~\ref{lemCalculationSmallCellSection}. 

 \begin{prop}\label{propRSWithSeriesDirichlet} Let $\pi_1,\pi_2$ be irreducible generic representations of $\GL_2(\Q_\ell)$, and let $W_1^*,W_2^*$ be Whittaker functions for opposite additive characters, fixed by $K^1(\ell^r)$, with $r\geq1$. Put $\chi=(\epsilon_1\epsilon_2)^{-1}$ and assume that its conductor divides $\ell^r$. Then \[
\zfrk_\ell(f_{\Phi_\ell^r,u;\chi},W_1,W_2)
=\vol(K^1(\ell^r))\sum_{n\geq0}\chi(\ell)^n\ell^{-nu}
 W_1^*(\diag(\ell^n,1))W_2^*(\diag(\ell^n,1)).
\] The identity is understood first in its domain of convergence, and then by meromorphic continuation. \end{prop} \begin{proof} Lemma~\ref{lemCalculationSmallCellSection} reduces the integral over $K$ to its small cell. Its unit character factor cancels those of the two Whittaker functions, and we obtain \[
\vol(K^1(\ell^r))\int_{\Q_\ell^\times}\chi(a)|a|_\ell^u
 W_1^*(\diag(a,1))W_2^*(\diag(a,1))d^\times a.
\] Right invariance under $
\begin{psmallmatrix}
1&\Z_\ell\\0&1
\end{psmallmatrix}
$ forces the diagonal Whittaker functions to vanish for $v_\ell(a)<0$. Writing $a=\ell^n v$, with $v\in\Z_\ell^\times$, gives the formula, including the factor $\chi(\ell)^n$. \end{proof} 

 \begin{cor}\label{corCalculationNewVectoRankinSelberg} Let $W_i^*$, with $W_i^*(1)=1$, be the newvectors of $\pi_i$, put $r=\max(a(\pi_1),a(\pi_2))$, and suppose that at least one of the $\pi_i$ is unramified. Then \[
\zfrk_\ell(f_{\Phi_\ell^r,u;\chi},W_1,W_2)
=\vol(K^1(\ell^r))L_\ell(\widetilde\pi_1\otimes\widetilde\pi_2,u+1).
\] For $r=0$, we take $\Phi_\ell^0=\mathds{1}_{\Z_\ell^2}$. \end{cor} \begin{proof} For $r\geq1$, the functions $\epsilon_i(\det g)^{-1}W_i^*(g)$ are the usual lower-right $K_1$-newvectors of $\widetilde\pi_i$. We apply Proposition~\ref{propRSWithSeriesDirichlet} and the diagonal newvector formulas of \cite[\S2.4]{schmidt2002Newforms}. Twisting the product by $\chi=(\epsilon_1\epsilon_2)^{-1}$ changes its Rankin factor to that of $\widetilde\pi_1\otimes\widetilde\pi_2$, since $\widetilde\pi_i=\pi_i\otimes\epsilon_i^{-1}$. This covers a ramified principal series, the Steinberg representation, and the cases with trivial local $L$-factor, and is symmetric in the two representations. For $r=0$, the section contributes $L_\ell(\chi,2u+2)$, which cancels the denominator of the spherical Whittaker series. \end{proof} 

 We conclude this subsection with a discussion of the stabilizations of spherical vectors in irreducible representations of $\GL_2(\Q_\ell)$. 

 Let $F$ and $G$ be as above, and assume that both $\pi_{F}$ and $\pi_G$ are unramified at $\ell$. Let $\alpha$, $\beta$ be the Satake parameters of $G$, which are the non-zero complex numbers such that \[L_\ell(\pi_G,s)=\frac1{(1-\alpha\ell^{-s})(1-\beta\ell^{-s})},
  \qquad
  \{\alpha,\beta\}=\ell^{-(k-1)/2}
                     \{\alpha_{G,\ell},\beta_{G,\ell}\}.\] Thus $\alpha,\beta$ are the unitary Satake parameters, whereas $\alpha_{G,\ell},\beta_{G,\ell}$ are the arithmetic parameters of Equation~\eqref{eqnSatGL2}. Let $v_\ell\in\pi_{G,\ell}^\circ$ be a spherical vector, normalized by $W^*_{v_\ell,\ell}(1)=1$. Then for all $a \in \Q_\ell^\times$ we have \[ W^*_{v_\ell,\ell}\left( \begin{pmatrix}
    a &0\\ 0&1
\end{pmatrix}\right) = |a|^{1/2} \sum_{n=0}^{v(a)} \alpha^{n}\beta^{v(a)-n},\] where $v(a)$ is the $\ell$-adic valuation of $a$. 

 We define the stabilizations of $v_\ell$ by \begin{equation}\label{eqnAlphaStabilizedVector}
v^{[\alpha]}_\ell \defeq v_\ell -  \ell^{-1/2} \alpha^{-1} \Big(  \begin{pmatrix}
    1&0 \\0&\ell
\end{pmatrix} \cdot v_\ell \Big)
\end{equation} and \begin{equation}\label{eqnBetaStabilizedVector}
v^{[\beta]}_\ell \defeq v_\ell - \ell^{-1/2}\beta^{-1} \Big(  \begin{pmatrix}
    1&0 \\0&\ell
\end{pmatrix} \cdot v_\ell \Big).
\end{equation} The vectors $v^{[\alpha]}_\ell$ and $v^{[\beta]}_\ell$ are determined by \[ W^*_{v_\ell^{[\alpha]},\ell}\Big( \begin{pmatrix}
a&0\\0&1
\end{pmatrix} \Big) = \mathds{1}_{\Z_\ell}(a)|a|^{1/2}\alpha^{v(a)}, \quad W^*_{v_\ell^{[\beta]},\ell}\Big( \begin{pmatrix}
a&0\\0&1
\end{pmatrix} \Big) = \mathds{1}_{\Z_\ell}(a)|a|^{1/2}\beta^{v(a)}. \] We also define the $\ell$-depletion \begin{equation}\label{eqnDepletedVector} v_\ell^{[\ell]} \defeq  v_\ell^{[\alpha]} -  \ell^{-1/2} \beta^{-1} \cdot  \Big(   \begin{pmatrix}
1&0 \\0&\ell
\end{pmatrix} \cdot v_\ell^{[\alpha]}\Big) = v_\ell^{[\beta]} -  \ell^{-1/2}\alpha^{-1} \cdot \Big(   \begin{pmatrix}
1&0 \\0&\ell
\end{pmatrix} \cdot v_\ell^{[\beta]}\Big).\end{equation} The vector $v_\ell^{[\ell]}$ is then determined by \[ W^*_{v_\ell^{[\ell]}, \ell}\Big( \begin{pmatrix}
a&0\\0&1
\end{pmatrix} \Big) = \mathds{1}_{\Z_\ell^\times}(a).\] We note that $v^{[\alpha]}_\ell$ and $v^{[\beta]}_\ell$ are fixed by $K_0(\ell)$, and that $v^{[\ell]}_\ell$ is fixed by $K_0(\ell^2)$. 

 The following Proposition computes the local Rankin--Selberg integrals for these stabilizations. It will be used to extract the Hecke polynomial governing the norm relations in Proposition~\ref{propHeckeNormRelations}. 

 \begin{prop}\label{propZetaNormRelations} Let the notation be as above, and in particular let $\chi = \epsilon_{G,\ell}^{-1}\epsilon_{\bar F, \ell}^{-1}$. Let $w_\ell \in \pi_{\bar F, \ell}$ and $v_\ell\in\pi_{G,\ell}$ be spherical vectors, normalized by $W^*_{w_\ell,\ell}(1)=W^*_{v_\ell,\ell}(1)=1$. \begin{itemize} \item[(i)] We have \[ \zfrk_\ell\big(f_{\Phi_\ell^1,s;\chi}, W_{w_\ell ,\ell}, W_{v_\ell^{[\alpha]}, \ell}\big) = \vol(K^1(\ell)) \cdot L_\ell\big(\pi_{\bar F} \otimes (\chi\alpha), s+ 1 \big),\] where $\alpha$ is seen as the character $\Q_\ell^\times \to \C$ mapping $\ell$ to $\alpha$. \item[(ii)] We also have \[ \zfrk_\ell\big( f_{\Phi_\ell^1,s;\chi}, W_{\bar F,\ell}, W_{G^{[\beta]}, \ell} \big)= \vol(K^1(\ell)) \cdot L_\ell\big(\pi_{\bar F} \otimes (\chi\beta), s+ 1\big), \] and \[ \zfrk_\ell\big(f_{\Phi_\ell^2,s;\chi}, W_{\bar F,\ell}, W_{G^{[\ell]}, \ell} \big)(s) = \vol(K^1(\ell^2)). \] \end{itemize} \end{prop} \begin{proof} This is an immediate consequence of the above formulas for $W^*_{v^{[\bullet]}, \ell}(\diag(a,1))$, for $\bullet \in \{\alpha, \beta, \ell\}$, and of Proposition~\ref{propRSWithSeriesDirichlet}. \end{proof} 

 \subsubsection{Hecke norm relations}\label{subsecHeckeNormRelations} 

 In this subsection, we reformulate the results of Proposition~\ref{propZetaNormRelations} from the point of view of Hecke operators. The outcome is Proposition~\ref{propHeckeNormRelations}, which is the local input in the proof of the tame norm relations of Section~\ref{secEulerSystem}. 

 We put \[ H = \GL_2(\Q_\ell), \quad G = H \times H, \quad U = \GL_2(\Z_\ell), \quad K = U \times U,\] and we view $H$ as being embedded diagonally into $G$. Here $U^1(\ell^r)=K^1(\ell^r)$ and $U_0(\ell^r)=K_0(\ell^r)$, with $K^1(\ell^r)$ as displayed in Lemma~\ref{lemCalculationSmallCellSection}: its upper-left entry, rather than its lower-right entry, is congruent to $1$ modulo $\ell^r$. We review certain results in representation theory for the spherical variety $ H \backslash G \times H$ of the group $G\times H$. We start by introducing notation regarding local Hecke algebras. 

 Denote by $\Hcal^\circ_H = \Z[U \backslash H/U]$ the spherical Hecke algebra of $H$ and by $\Hcal^\circ_G = \Z[K\backslash G/K] \simeq \Hcal_H^\circ \otimes_{\Z}\Hcal^\circ_H$ the spherical Hecke algebra of $G$. We view elements of $\Hcal^\circ_H$ as smooth compactly supported functions $f: H \to \Z$ which are bi-invariant under $U$, and similarly for elements of $\Hcal^\circ_G$. The algebra structure is given by convolution: for $f_1, f_2 \in \Hcal_H^\circ$ and $x \in H$, we have \[ f_1 *_H f_2 (x) = \int_H f_1(h) f_2(xh^{-1})dh,\] where $dh$ is the Haar measure on $H$ giving volume $1$ to $U$. This operation endows $\Hcal_H^\circ$ with the structure of a commutative algebra. For any $h \in H$, we have the element $\mathds{1}_{UhU} \in \Hcal_H^\circ$, the indicator function of the double coset $UhU$. The algebra $\Hcal_H^\circ$ is generated by the elements $T = \mathds{1}_{UaU}$ and $ S^{\pm1}$, where $S = \mathds{1}_{zU}$, for $z \defeq
\begin{psmallmatrix}
\ell& 0 \\ 0 & \ell
\end{psmallmatrix}
\in H$ and $a \defeq
\begin{psmallmatrix}
1&0\\0&\ell
\end{psmallmatrix}
$. 

 If $A$ is a commutative ring, we denote by $\Hcal^\circ_{H, A} = A[U\backslash H/U] = \Hcal^\circ_H \otimes_\Z A$ the ring consisting of bi-$U$-invariant functions $f: H \to A$. Note that the convolution product of $f \in \Hcal^{\circ}_{H,A}$ with $\mathds{1}_{UhU}$, for any $h \in H$ with $UhU = \coprod_i Uh_i$, is given by \[ \mathds{1}_{UhU}* f(x) = \sum_{i} f(xh_i^{-1}).\] There is an involution $\Hcal_H^\circ \to \Hcal^\circ_H$, $ f \mapsto f'$, with $f'(x) = f(x^{-1})$, which is compatible with the algebra structure since \[ f'_1*_Hf'_2 = (f_2*_Hf_1)' = (f_1 *_H f_2)'.\] For $f_1, f_2 \in \Hcal^\circ_H$, we put \[ f_1 \; \prescript{H}{}{*} f_2 (x)= \int_{H}f_1(h)f_2(hx)dh.\] Then we have \begin{equation}\label{eqnLeftConvolution}
    f_1 \; \prescript{H}{}{*} f_2 = (f_1 *_H f_2')' = f_1' *_H f_2.
\end{equation} The involution is characterized by the formulas \[ T' = T *_H S^{-1}, \quad \quad S' = S^{-1}. \] 

 We now define \[ \Scal \defeq \Z[ U \backslash G/K]. \] We view an element of $\Scal$ as a function $f: G \to \Z$ which is left $U$-invariant and right $K$-invariant. We endow $\Scal$ with the structure of an $\Hcal^\circ_H \otimes_{\Z} \Hcal^\circ_G$-module: an element $\Phi \otimes \Psi \in \Hcal^\circ_H \otimes_{\Z} \Hcal^\circ_G $ acts on $f \in \Scal$ by \begin{equation}\label{eqnHeckeStructureBiInvariantFunctions} (\Phi \otimes \Psi) * f(x) = \int_H \int_G \Phi(h) f(hxg^{-1}) \Psi(g) \; dh \;dg.\end{equation} 

 The following Proposition is the key structural result on this module. 

 \begin{prop}\label{propCyclicityHeckeAlgebra} As an $\Hcal_{H}^\circ \otimes_{\Z}\Hcal_{G}^\circ$-module, $\Scal$ is cyclic, generated by the indicator function of $K$. \end{prop} \begin{proof} If one replaces\footnote{This would be enough for our purposes.} $\Z$ with $\C$, the Proposition is a consequence of \cite[\S 8]{Sakellaridis2013SphericalFunctions}, applied to the spherical variety $H \backslash G \times H$. 

 The Cartan decomposition implies that any element of $U \backslash G/ K$ is represented by an element of the form $(a^m z^{i}, u a^n z^{j})\in G $, where $u \in U$, $n, m \geq 0$ and $i,j \in \Z$. Moreover $n,m,i,j$ are uniquely determined, whereas only the image of $u$ in $U_0(\ell^m) \backslash U /U_0(\ell^n)$ is. If $r = \min(n,m)$, by reducing modulo $\ell^r$ one sees that $\# U_0(\ell^n) \backslash U /U_0(\ell^m) = r + 1$ and that \[ U = \coprod_{0 \leq t \leq r}U_0(\ell^m)u_tU_0(\ell^n), \quad \quad u_t \defeq \begin{pmatrix} 1&0\\ \ell^t & 1\end{pmatrix}.\] An element $u =
\begin{psmallmatrix}
a&b\\c&d
\end{psmallmatrix}
\in U$ lies in the double coset indexed by $u_t$ if and only if $\min\{v_\ell(c),r\}=t$. It follows that $\Scal$ has a $\Z$-basis consisting of the elements \[ e^{(i,j)}_{m,n,t} \defeq \mathds{1}_{Ug^{(i,j)}_{m,n,t}K} \in \Scal, \quad \quad g^{(i,j)}_{m,n,t} = (a^m z^i, u_t a^n z^j), \quad n,m \geq 0,\quad  0 \leq t \leq \min(n,m),\quad  i,j \in \Z. \] Note that \begin{equation}\label{eqnActionCenter}
    (\mathds{1}_U \otimes \mathds{1}_{(z^{i}, z^{j})K}) * e^{(i',j')}_{m,n,t} = e^{(i + i',j+j')}_{m,n,t}.
\end{equation} 

 Denote by $M^\circ \defeq (\Hcal_{H}^\circ \otimes_{\Z} \Hcal_{G}^\circ)* f^\circ \subset \Scal$, where $f^\circ = \mathds{1}_{K}$. It suffices to show that $M^\circ = \Scal$. 

 For $m,n \geq 0$, put \[ F^{(i,j)}_{m,n} \defeq \mathds{1}_{K(a^mz^i, a^nz^j)K} = (\mathds{1}_U \otimes \mathds{1}_{K(a^mz^i, a^nz^j)K}) f^\circ \in M^\circ.\] Note that we have the decomposition \[ F^{(i,j)}_{m,n} = \sum_{t = 0}^{\min(m,n)} e^{(i,j)}_{m,n,t}.\] In particular, $F^{(i,j)}_{m,n} = e^{(i,j)}_{m,n,0}$ if $mn = 0$. 

 We now compute the leading term of the left $T'$-action. We use the right coset decomposition \[
UaU=\coprod_{v\bmod\ell}\begin{pmatrix}\ell&v\\0&1\end{pmatrix}U\ \coprod\ aU
=\coprod_{k=0}^{\ell}s_kU.
\] Thus $Ua^{-1}U=\coprod_kUs_k^{-1}$, and \[
(T'\otimes1)*f(x)=\sum_k f(s_k^{-1}x).
\] For all $m,n\geq0$ and $0\leq t\leq\min(m,n)$, this gives \begin{equation}\label{eqnActionemn}
(T'\otimes1)*e_{m,n,t}^{(i,j)}
=e_{m+1,n+1,t+1}^{(i,j)}+R_{m,n,t}^{(i,j)},
\end{equation} where $R_{m,n,t}^{(i,j)}$ is an integral combination of basis elements $e_{a,b,v}^{(i',j')}$ with $a+b\leq m+n$. Indeed, multiplication by $s_k^{-1}$ changes each Cartan distance by one. If both distances of a term increase, its indices must be $(m+1,n+1,t+1,i,j)$, and precisely the coset $s_k=a$ contributes. All the other terms have total distance at most $m+n$. Equivalently, the relative index of a pair $(A,B)$ with Cartan indices $(m,i)$ and $(n,j)$ is \[
t=v_{\min}(A^{-1}B)-j+i+m,
\] where $v_{\min}$ is the minimum of the valuations of the matrix entries; applying this formula to the displayed coset representatives gives the same assertion, including in the cases $mn=0$. 

 We now argue by induction on $m+n$. The basis elements with $mn=0$ are the functions $F_{m,n}^{(i,j)}$ above. If $m,n\geq1$ and $t\geq1$, we apply Equation~\eqref{eqnActionemn} to $e_{m-1,n-1,t-1}^{(i,j)}$. Its remainder has smaller total distance, so that $e_{m,n,t}^{(i,j)}\in M^\circ$. Finally, \[
e_{m,n,0}^{(i,j)}=F_{m,n}^{(i,j)}-\sum_{t=1}^{\min(m,n)}e_{m,n,t}^{(i,j)}\in M^\circ.
\] This proves the integral cyclicity. \end{proof} 

 We now introduce the Hecke polynomials which will appear in the norm relations. 

 \begin{defn}[Hecke polynomial]\label{defnHeckePolynomials} For $i \geq 0$, we define $T_{\ell^i} \defeq \mathds{1}_{Ua^i U}\in \Hcal_H^\circ$, with $a =
\begin{psmallmatrix}
1&0\\0&\ell
\end{psmallmatrix}
\in H$, and $S_\ell \defeq \mathds{1}_{z U}$, with $z =
\begin{psmallmatrix}
\ell & 0 \\0&\ell
\end{psmallmatrix}
$. We define \[ P_\ell(X) \defeq 1- T_\ell X + \ell S_\ell X^2 \in \Hcal_H^\circ[X] \] and \[ P_{\ell^2}(X) \defeq P_\ell(X) P_\ell(-X) = 1 -(T_{\ell}^2 - 2\ell S_\ell)X^2 + \ell^2 S_\ell^2 X^4 = 1 -(T_{\ell^2} - (\ell-1) S_\ell)X^2 + \ell^2 S_\ell^2 X^4 \in \Hcal_H^\circ[X], \] where $T_\ell^2$ is the square of $T_\ell$, and where we have used the relation $T_\ell^2=T_{\ell^2}+(\ell+1)S_\ell$. We define $P'_\ell$ and $P'_{\ell^2}$ as the respective images of $P_\ell$ and $P_{\ell^2}$ under the involution $\Hcal_H^\circ \to \Hcal_H^\circ$, $f(x) \mapsto f'(x) = f(x^{-1})$. If $\pi$ is a smooth irreducible unramified representation of $H$, we denote by $$\Xi_\pi : \Hcal^\circ_H \to \C$$ the algebra homomorphism such that $f * v^\circ = \Xi_\pi(f)v^\circ$ for any spherical vector $v^\circ \in \pi$. \end{defn} 

 \begin{rmq}\label{rmqHeckePolynomialsLFunctions} Let $\pi$ be a smooth irreducible unramified representation of $H$ and let $v^\circ \in \pi^U$. Then \[P_\ell(\ell^{-s})v^\circ = L_\ell(\pi, s -1/2)^{-1}v^\circ.\] We also note that if $\tilde\pi$ is the contragredient of $\pi$, then \[P_\ell'(\ell^{-s})v^\circ =  L_{\ell}(\tilde{\pi}, s-1/2)^{-1}v^\circ.\] \end{rmq} 

 The following Lemma describes the action of the spherical Hecke algebra on the spherical Schwartz functions. 

 \begin{lem}\label{lemSchwartzSphericalAction} Let $\Vcal=\Scr(\Q_\ell^2,\Z)$ be the abelian group of compactly supported locally constant $\Z$-valued functions on $\Q_\ell^2$, endowed with the action of $\GL_2(\Q_\ell)$ given by $\phi(x) \mapsto g_*\phi(x) = \phi(g^{-1}x)$. Then we have $\Vcal^U = \Z[\Phi_r^\circ : r \in \Z]$, where $\Phi_r^\circ \defeq \mathds{1}_{\ell^r\Z_\ell^2}$. Moreover, we have \[ T_\ell\Phi_r^\circ = \Phi_r^\circ + \ell \Phi^\circ_{r+1} = (1 + \ell S_\ell) \Phi^\circ_r.\] \end{lem} \begin{proof} The first part of the Lemma follows from the fact that $U$ acts transitively on primitive vectors. The second part follows from the relation $S_\ell \Phi_r^\circ = \Phi_{r+1}^\circ$ and the following simple combinatorial argument: it suffices to compute the action on $\Phi^\circ_0$. The double coset $UaU$ counts the lattices $\ell \Z_\ell^2 \subset L \subset \Z_\ell^2 $ of index $\ell$ in $\Z_\ell^2$; a vector $x \in \Z_\ell^2 \setminus \ell\Z_\ell^2$ lies in exactly one such lattice, and a vector $x \in \ell\Z_\ell^2$ lies in all of them. Therefore $$T_\ell \Phi_0^\circ = \Phi^\circ_0 - \Phi^\circ_{1} + (\ell+1)\Phi^\circ_{1} = \Phi^\circ_0 + \ell \Phi^\circ_1 .$$ \end{proof} 

 \begin{rmq} The Lemma can be interpreted as follows: the $\Hcal^\circ_H$-action on $\Vcal^U$ factors through the quotient by the Eisenstein ideal at $\ell$, \textit{i.e.}\ the ideal generated by $T_\ell - (1+\ell S_\ell)$. \end{rmq} 

 \begin{defn}\label{defnLocalNorm} Let $\pi$ be a representation of $H$, let $V \subset U$ be a compact open subgroup, and let $v \in \pi^V$. We define \[ \Norm_{U}^{V} (v)= \vol(V)^{-1} \int_{U} u \cdot v \; du = \sum_{h \in U/V} h \cdot v \in \pi^U. \] \end{defn} 

 We are now ready to prove the following Proposition, which is crucial for the horizontal norm relations. 

 \begin{prop}\label{propHeckeNormRelations} Let $\pi$ be a smooth irreducible representation of $H$ with coefficients in $\bar \Q_p$, and let $v^\circ \in \pi$ be a spherical vector. Let $\{\alpha, \beta\}$ be the Satake parameters\footnote{In particular, $L_\ell(\pi, s)^{-1} = (1 - \alpha \ell^{-s})(1 - \beta \ell^{-s})$.} of $\pi$. Consider the $H$-representation $\Vcal \otimes \pi$, where $\Vcal$ is as in Lemma~\ref{lemSchwartzSphericalAction}, and let $x^\circ = \Phi^\circ \otimes v^\circ \in (\Vcal \otimes \pi)^U$, where $\Phi^\circ = \mathds{1}_{\Z_\ell^2}\in \Vcal^U$. Put \[ x^{[\gamma]} \defeq \Phi_\ell^{r_\gamma} \otimes v_\ell^{[\gamma]} \in \Vcal \otimes \pi, \] where \begin{itemize} \item $\gamma \in \{\alpha, \beta, \ell\}$, \item $v^{[\gamma]}$ is the stabilization of $v^\circ$ defined at the end of Subsection~\ref{subsecLocalRSIntegral}, \item $r_\gamma = 1$ for $\gamma = \alpha, \beta$ and $r_\gamma = 2$ for $\gamma = \ell$, and \item $\Phi_\ell^r = \mathds{1}_{1 + \ell^r\Z_\ell}\otimes \mathds{1}_{\ell^r\Z_\ell} \in \Vcal$. \end{itemize} Then we have \[ \Norm^{U^1(\ell^{r_\gamma})}_{U}(x^{[\gamma]}) = P_{[\gamma]}(\ell^{-1/2}) x^\circ,\] where $P_{[\gamma]}(X) = P_\ell(\gamma^{-1} X)$ for $\gamma = \alpha, \beta$ and\footnote{When $\alpha=-\beta$, one has $P_{[\ell]}(X)=P_{\ell^2}(\alpha^{-1}X)$.} $P_{[\ell]}(X) = P_\ell(\alpha^{-1} X) P_\ell(\beta^{-1} X)$. \end{prop} \begin{proof} Put $\Phi^{0,r}_\ell=\mathds{1}_{\Z_\ell^\times}\boxtimes\mathds{1}_{\ell^r\Z_\ell}$. Tracing first to $U_0(\ell^{r_\gamma})$, we obtain \[
\Norm_U^{U^1(\ell^{r_\gamma})}(x^{[\gamma]})
=\Norm_U^{U_0(\ell^{r_\gamma})}(\Phi^{0,r_\gamma}_\ell\otimes v^{[\gamma]}).
\] We first show that this vector lies in the image of the map \[
\mathcal S_{\bar\Q_p}\longrightarrow(\Vcal\otimes\pi)^U,
\qquad f\longmapsto\sum_{g\in G/K}f(g)\,g\cdot x^\circ.
\] Indeed, $v^{[\gamma]}$ lies in the $H$-span of $v^\circ$, and $\Phi^{0,r}_\ell=(\diag(1,\ell^r)-\diag(\ell,\ell^r))\Phi^\circ$; the normalized trace then gives a compactly supported left $U$-invariant coefficient function. Note that the displayed sum is over $G/K$, and includes every member of each finite $U$-orbit. 

 Under this map, the left Hecke action is carried to its involution $\omega\mapsto\omega'$, and the right spherical actions are the actions on the two factors of $x^\circ$. By Proposition~\ref{propCyclicityHeckeAlgebra}, Lemma~\ref{lemSchwartzSphericalAction}, and the spherical eigenvector property of $v^\circ$, the image is contained in $\Hcal_H^\circ x^\circ$: the central operator on the Schwartz factor is transferred to the diagonal central operator using $\epsilon_\pi(\ell)$ on the second factor. Consequently, \[
\Norm_U^{U^1(\ell^{r_\gamma})}(x^{[\gamma]})=\Omega x^\circ
\quad\text{for some }\Omega\in\Hcal^\circ_{H,\bar\Q_p}.
\] It remains to identify $\Omega$. After choosing an embedding of the coefficient field into $\C$, let $\sigma$ be an unramified irreducible generic representation, with an opposite-sign Whittaker model, and put $\chi=(\epsilon_\sigma\epsilon_\pi)^{-1}$. We use the local parameter $u=-1$: \[
f_{\phi,-1;\chi}(g)=\int_{\Q_\ell^\times}\chi(x)(g_*\phi)(x,0)^\top d^\times x.
\] At this parameter, $f^*=f$ and $f_{h_*\phi,-1;\chi}(g)=f_{\phi,-1;\chi}(gh)$, so that the integral of $f_{\phi,-1;\chi}W_vW_w$ over $ZN\backslash H$ gives an $H$-invariant pairing $\mathfrak Z:(\Vcal\otimes\pi)\otimes\sigma\to\C$. We work first in the range where these integrals converge. Corollary~\ref{corCalculationNewVectoRankinSelberg} gives \[
\mathfrak Z(x^\circ,w^\circ)=L_\ell(\widetilde\sigma\otimes\widetilde\pi,0).
\] Adjunction for the normalized trace therefore gives \[
\Xi_\sigma(\Omega')=
\frac{\mathfrak Z(x^{[\gamma]},w^\circ)}
 {\vol(U^1(\ell^{r_\gamma}))L_\ell(\widetilde\sigma\otimes\widetilde\pi,0)}.
\] For $\gamma=\alpha$, Proposition~\ref{propZetaNormRelations}, with its character factor, identifies this ratio with \[
\frac{L_\ell(\sigma\otimes\chi\alpha,0)}
 {L_\ell(\sigma\otimes\pi\otimes\chi,0)}
=L_\ell(\sigma\otimes\chi\beta,0)^{-1}
=L_\ell(\widetilde\sigma\otimes\alpha^{-1},0)^{-1}
=\Xi_\sigma(P'_{[\alpha]}(\ell^{-1/2})),
\] since $\alpha\beta=\epsilon_\pi(\ell)$. The case $\gamma=\beta$ is symmetric. For the depletion, the numerator of the ratio is $1$, and we obtain \[
\Xi_\sigma(\Omega')=L_\ell(\widetilde\sigma\otimes\widetilde\pi,0)^{-1}
=\Xi_\sigma\bigl(P'_{[\alpha]}(\ell^{-1/2})P'_{[\beta]}(\ell^{-1/2})\bigr).
\] Finally, the convergent generic choices of $\sigma$ form a Zariski-dense set of spherical Hecke characters. These identities therefore identify $\Omega$, and prove the assertion in all three cases. \end{proof} 

 \begin{rmq} The Proposition can also be proven by a direct calculation. We have presented the above argument as an illustration of the representation-theoretic methods\footnote{These were introduced in \cite{loefflerEulerSystemsGSp2021}, \cite{LoefflerSkinnerZerbes2022GU21}.} for the norm relations of Euler systems. For the convenience of the reader, we also present the explicit computation when $r_\gamma = 1$. 

 Keep the notation of Proposition~\ref{propHeckeNormRelations}, take $\gamma=\alpha$ (the case $\gamma=\beta$ is symmetric), and denote by $\epsilon_\pi$ the central character of $\pi$. Putting $a = \diag(1,\ell)$ and $z = \diag(\ell, \ell)$, we have \begin{align*} \Norm^{U^1(\ell)}_{U_0(\ell)}(x^{[\gamma]}) &= \left( a \cdot \Phi^\circ - z \cdot \Phi^\circ \right) \otimes \left( v^\circ - \ell^{-1/2}\alpha^{-1} a \cdot v^{\circ}\right)\\
& = (a\cdot\Phi^\circ) \otimes v^\circ - \epsilon_\pi^{-1}(\ell)S_\ell \cdot (\Phi^\circ \otimes v^\circ) + \epsilon^{-1}_\pi(\ell) \ell^{-1/2}\alpha^{-1}S_\ell \cdot (\Phi^\circ \otimes a \cdot v^\circ) \\ & \quad \quad - \ell^{-1/2}\alpha^{-1} a \cdot(\Phi^\circ \otimes v^\circ).\end{align*} Therefore, \begin{align*}
    \Norm^{U^1(\ell)}_{U}(x^{[\gamma]}) & = x^\circ + \ell\epsilon_\pi(\ell)^{-1}S_\ell\cdot x^\circ - (\ell +1) \epsilon_\pi^{-1}(\ell)S_\ell \cdot (\Phi^\circ \otimes v^\circ) \\ & \quad +\; \epsilon_{\pi}^{-1}(\ell) S_\ell \alpha^{-1}(\alpha + \beta)(\Phi^\circ \otimes v^\circ)  - \ell^{-1/2}\alpha^{-1}T_\ell\cdot(\Phi^\circ \otimes v^\circ)\\
 &= \Big( 1 + S_\ell \epsilon_\pi^{-1}(\ell)\alpha^{-1}\beta - \ell^{-1/2}\alpha^{-1}T_\ell \Big) \cdot x^\circ \\
 & = \Big( 1 - \ell^{-1/2}\alpha^{-1}T_\ell + S_\ell \alpha^{-2} \Big)\cdot x^\circ \\
 & = P_{[\gamma]}(\ell^{-1/2}) \cdot x^{\circ}.
\end{align*} \end{rmq} 

 \subsection{Construction of Eisenstein classes}\label{secConstructionEisClasses} 

 In this subsection, we construct the Eisenstein classes associated to Kato's Eisenstein series $F(\alpha, \beta)$ of Subsection~\ref{subsectionKatoEis}. The construction parallels that of the theta classes of Section~\ref{secThetaClasses}, and proceeds as follows. We first attach to $F(\alpha,\beta)$ a de Rham class and a Betti class, and we show by the Manin--Drinfeld principle that the latter is rational. Its \'etale realization is then a rational class with an explicit Galois action, which however is not integral in general: following Kato, we remove the denominators by a smoothing by an auxiliary integer $c_\circ$. The integral \'etale classes are constructed first for an ordinary family of Eisenstein series, \textit{via} Ohta's comparison, exactly as for the theta classes; the general classes are then obtained from the ordinary ones by the action of $\GL_2(\hat{\Z})$. We finally construct the absolute lifts of these classes, and the absolute classes attached to the variants $G$ and $H$ of Kato's Eisenstein series, which will be the Eisenstein factors of the hybrid classes of Section~\ref{secEulerSystem}. 

 \subsubsection{The de Rham and singular Eisenstein classes} 

 We start with the de Rham classes attached to Eisenstein series. 

 \begin{defn}\label{defnDeRhamClassesEis} Let $\alpha, \beta \in \Q/\Z$ be such that $(\alpha, \beta)\neq 0$. We define a holomorphic $1$-form on $\hfrk^{\pm} \times \GL_2(\Ade_f)$ by \[ F^{\dR}(\alpha, \beta) = F(\alpha,\beta)(\tau,g)\,\dfrac{dq}{q}, \] where $q=e^{2\pi i\tau}$. \end{defn} 

 We note that, in terms of the Siegel units $g_{\alpha,\beta}$ of \cite{katoPadicHodgeThoery2004}, we have \[d\log g_{\alpha,\beta}
    =-F_{\alpha,\beta}^{(2)}\,\frac{dq}{q},\qquad
  F^{\dR}(\alpha,\beta)=-d\log g_{\alpha,\beta}.\] The classes constructed in this subsection can therefore be identified with the negatives of the Kummer classes attached to Siegel units. As in the introduction, the factor $t^{-1}$ is suppressed in the comparison with $\Hrm^1_\et(-,\Qp(1))$. 

 Note that $F^{\dR}(\alpha, \beta)$ is left-invariant under $\GL_2(\Q)$, and right-invariant under $K(N)$ if $N(\alpha, \beta) = 0$. Hence, it descends to a holomorphic differential on $Y(N)$. 

 We also define the de Rham classes attached to the variants $G$ and $H$ of Definitions~\ref{defnModifiedKatoEisTame} and~\ref{defnHEiseinsteinSeries}. 

 \begin{defn}\label{defnEisGandHDeRham} Let $a,b, c, p, N$ be as in Definition~\ref{defnModifiedKatoEisTame}. We define \[ G_{Np^r}^{\dR}(a,b;c) \defeq \frac{1}{N} \sum_{\substack{\beta \in (Np^r)^{-1}\Z/\Z\\ N \beta = b/p^r}} F^{\dR}(a'/Np^r, \beta), \] and \[ H_{Np^r}^{\dR}(a,b;c) \defeq \frac{1}{N}\sum_{c' \in \Z/N\Z}\ebf_f(- cc'/N) G^{\dR}_{Np^r}(a,b;c').\] \end{defn} 

 We now turn to the singular classes. For any complex analytic manifold $Y$, we denote by \begin{equation}\label{eqnSingDeRhamComp}\comp_{\dR}^{B}: \Hrm^i_{\dR}(Y/\C) \overset{\sim}{\longrightarrow} \Hrm^i_{B}(Y, \C)\end{equation} the singular--de Rham comparison isomorphism. It is defined as follows: one first identifies $\Hrm^i_B(Y, \C) \simeq \Hom(\Hrm_{i}(Y, \Z), \C)$, and the latter is then identified with $\Hrm^i_{\dR}(Y/\C)$ by mapping a closed differential $i$-form $\omega$ to the linear functional that integrates $\omega$ on a given $i$-cycle. We denote by $\comp^{\dR}_{B}$ the inverse of $\comp_{\dR}^B$. 

 \begin{defn}\label{defnSingularEisClasses} Let the notation be as in Definition~\ref{defnDeRhamClassesEis}. We define $F^{B}(\alpha, \beta)$, $G_{Np^r}^B(a,b;c)$ and $H_{Np^r}^{B}(a,b;c)$ as $(2\pi i)^{-1}$ times the respective images under $\comp_{\dR}^B$ of $F^{\dR}(\alpha, \beta)$, $G_{Np^r}^\dR(a,b;c)$ and $H_{Np^r}^{\dR}(a,b;c)$. \end{defn} 

 The following Proposition is the rationality statement for the Betti Eisenstein classes. 

 \begin{prop}\label{propEisensteinClassRational} Let $\alpha, \beta \in \Q/\Z$ be such that $(\alpha, \beta)\neq 0$, and let $N \geq 1$ be an integer with $N(\alpha, \beta) = 0$. Then we have \[ F^B(\alpha, \beta) \in \Hrm^1_B(Y(N)(\C), \Q)\subset \Hrm^1_B(Y(N)(\C), \C). \] \end{prop} \begin{proof} This is an application of the Manin--Drinfeld principle \cite[Corollary~3.6]{Manin1972}, \cite{Drinfeld1973}. Consider the exact sequence \[ 0 \to \Hrm^1_B(X(N)(\C),\C) \to \Hrm^1_B(Y(N)(\C), \C) \to \Hrm^0_B(C(N), \C), \] where $C(N) = X(N) - Y(N)$ is the set of cusps of $X(N)$, and the map $\Hrm^1_B(Y(N), \C) \to \Hrm^0_B(C(N), \C)$ is the residue map. The residue of $F^B(\alpha, \beta)$ at the cusp $ \gamma(\infty) \in \Pbf^1_{\Q}$, for $\gamma \in \GL_2(\Z)$, is by definition $$N \lim_{\Im(\tau)\to + \infty} F(\alpha, \beta)(\tau, \gamma).$$ Since $F(\alpha, \beta)(\tau, \gamma) = F(\alpha', \beta')(\tau, 1)$ for $
\begin{pmatrix}
\alpha'\\ \beta'
\end{pmatrix}
= (\gamma^\top)^{-1}
\begin{pmatrix}
\alpha\\ \beta
\end{pmatrix}
$, by Lemma~\ref{lemPartialRelationsOfPhi}, it follows that the residue at the cusp $\gamma(\infty)$ equals $N \zeta(\alpha', -1) \in \Q$. We conclude that the image of $F^B(\alpha, \beta) $ in $\Hrm^0(C(N), \C)$ actually lies in $\Hrm^0(C(N), \Q)$. By the Manin--Drinfeld splitting, the Eisenstein subspace of $\Hrm^1(Y(N), \C)$ injects into the cohomology of the cusps, and so $F^B(\alpha, \beta) \in \Hrm^1(Y(N)(\C), \Q)$. \end{proof} 

 \subsubsection{The \'etale Eisenstein classes}\label{subsectionEtaleEisClasses} 

 In this subsection, we construct integral \'etale classes associated to the de Rham and singular classes $F^\dR(\alpha, \beta)$ and $F^B(\alpha, \beta)$. We construct these classes using the ordinary comparison and the Eisenstein families, in the spirit of Section~\ref{secThetaClasses}. The relation $d\log g_{\alpha,\beta}=-F(\alpha,\beta)\,dq/q$ gives an alternative description in terms of Siegel units, as in \cite[Section 2]{katoPadicHodgeThoery2004}. 

 For any algebraic variety $Y/\Qbar$, we consider the canonical Artin comparison isomorphism \[\comp_B^{\et}:\;\Hrm^i_B(Y(\C),\Qp)
\overset{\sim}{\longrightarrow}\Hrm^i_{\et}(Y/\Qbar,\Qp),\] which is obtained from the compatible identifications $\Hrm^i_B(Y(\C),\Z/p^n\Z)\simeq \Hrm^i_{\et}(Y/\Qbar,\Z/p^n\Z)$, for $n\geq1$. Its inverse is denoted by $\comp_{\et}^{B}$.\footnote{To avoid confusion: the subscript of a comparison map specifies its source and the superscript its target.} 

 \begin{defn}\label{defnEtaleEisClass} Let the notation be as in Definition~\ref{defnDeRhamClassesEis}. We define $F^{\et}(\alpha, \beta)$ as the image of $F^{B}(\alpha, \beta)$ under $\comp_{B}^\et$. \end{defn} 

 The following Proposition records the Galois action on these rational \'etale classes. 

 \begin{prop}\label{propGaloisActionEisenstein} Let $\alpha, \beta \in \Q/\Z$ and let $N\geq 1$ be an integer such that $N(\alpha, \beta) = 0$ and $(\alpha, \beta)\neq (0,0)$. For all $\sigma \in G_\Q$, we have \[ \sigma^* F^\et(\alpha, \beta) = \varepsilon_{\cyc}^{-1}(\sigma)F^{\et}(\alpha, \beta).\] \end{prop} \begin{proof} Since the argument is similar to the previous one, we only give a sketch. As in the proof of Proposition~\ref{propEisensteinClassRational}, we consider the exact sequence \[ 0 \to\Hrm^1_\et(X(N)/\Qbar, \Qp) \to \Hrm^1_\et(Y(N)/\Qbar, \Qp ) \to \Hrm^0_{\et}(C(N)/\Qbar, \Qp(-1)).\] By the Manin--Drinfeld principle, we can read off the Galois action on $F^\et(\alpha, \beta)$ from the Galois action on the image of $F^\et(\alpha, \beta)$ in $\Hrm^0_{\et}(C(N)/\Qbar, \Qp(-1)) = \Hrm^0_{\et}(C(N)/\Qbar, \Qp)(-1)$. In view of the explicit description of the image of $F^\et(\alpha, \beta)$ in $\Hrm^0_{\et}(C(N)/\Qbar, \Qp)$ and of the Galois action\footnote{In the chosen model, $\sigma$ permutes the cusps through $\operatorname{diag}(1,\varepsilon_{\cyc}(\sigma))$. The residue at $\gamma(\infty)$ is $N\zeta(\alpha',-1)$, where $\alpha'$ is the first coordinate of $(\gamma^\top)^{-1}(\alpha,\beta)^\top$; this coordinate is unchanged by the cusp permutation. Hence the residue function is $G_\Q$-invariant.} on the cusps $C(N)$, the assertion follows. \end{proof} 

 We now explain why the classes $F^\et(\alpha,\beta)$ need to be modified in order to obtain integral classes. Identify $\Hrm^0(C(N)/\Qbar, \Qp)$ with the $\Qp$-valued functions on the cusps. By the proof of Proposition~\ref{propEisensteinClassRational}, the image of $F^\et(\alpha, \beta)$ in $\Hrm^0_\et(C(N)/\Qbar, \Qp(-1))$ is a $\Qp$-valued function whose values are $N \zeta(\alpha', -1)$, where $\alpha' \in N^{-1}\Z/\Z$. Notice that $N\zeta(\alpha',-1)$ need not lie in $\Zp$ if $p\mid N$. Therefore, in general, $F^\et(\alpha, \beta)$ cannot define a class in $\Hrm^1_\et(Y(N)/\Qbar, \Zp)$. To ensure integrality, we introduce the following modification of the Eisenstein series, following Kato \cite{katoPadicHodgeThoery2004}. 

 \begin{defn}\label{defnSmoothedEisensteinClasses} Let $\alpha, \beta \in \Q/\Z$ be as in Definition~\ref{defnDeRhamClassesEis}. Fix $c_\circ \in \Z$ co-prime to $6N$. We define \[ \cF^{\dR}(\alpha, \beta) \defeq c_\circ^2 F^{\dR}(\alpha, \beta) - \begin{pmatrix}c_\circ^{-1}& 0\\ 0& c_\circ^{-1} \end{pmatrix} F^\dR(\alpha, \beta).\] We similarly define \[\prescript{}{c_\circ}{A}^{\bullet} \defeq c_\circ^2 A^\bullet - \begin{pmatrix}c_\circ^{-1}& 0\\ 0& c_\circ^{-1} \end{pmatrix} A^\bullet,\] where $A \in \{F(\alpha, \beta),\allowbreak G_{Np^r}(a,b;c),\allowbreak H_{Np^r}(a,b;c)\}$ and $\bullet \in \{\emptyset, \dR, \et, B \}$. Here $
\begin{psmallmatrix}
c_\circ^{-1}& 0\\ 0& c_\circ^{-1}
\end{psmallmatrix}
$ denotes an element of $\GL_2(\hat{\Z})$ congruent to $c_\circ^{-1}$ times the identity modulo the level, acting through the finite quotient of $\GL_2(\hat\Z)$ by the level subgroup (and not the central element of $\GL_2(\Ade_f)$); thus ${}_{c_\circ}F(\alpha,\beta)=c_\circ^2F(\alpha,\beta)-F(c_\circ\alpha,c_\circ\beta)$, as in \cite[\S 3]{katoPadicHodgeThoery2004}. \end{defn} 

 The following Lemma shows that the smoothing by $c_\circ$ removes the denominators of the residues. 

 \begin{lem}\label{lemConstantTermIntegrality} Write $\alpha = a/N \in \Q/\Z$ with $0\leq a<N$, and let $a'\in\Z$ be such that $0\leq a'<N$ and $a' \equiv c_\circ a \mod N$. Put $\prescript{}{c_\circ}{\zeta}(\alpha, s) \coloneq c_\circ ^2 \zeta(\alpha, s) - \zeta(c_\circ\alpha, s)$. Then \[ N \prescript{}{c_\circ}{\zeta}(\alpha, -1) \in \Z.\] \end{lem} \begin{proof} If $a=0$, the assertion follows from $12\mid(c_\circ^2-1)$. For $a\neq0$, we have $\zeta(\alpha, -1) = - \frac{1}{12} + \frac{a}{2N} - \frac{a^2}{2N^2}$, and so \[ \prescript{}{c_\circ}{\zeta}(\alpha, -1) = -\frac{c_\circ^2 -1 }{12} + \frac{c_\circ^2 a - a'}{2N} - \frac{c_\circ^2 a^2 - a'^2}{2N^2}.\] Since $c_\circ$ is coprime to $6$, we have $12| c_\circ^2 - 1$. It therefore suffices to show that $A\defeq N(c_\circ^2 a - a') - (c_\circ^2 a^2 - a'^2)$ is divisible by $2N$. We consider the following two cases. \begin{itemize} \item First assume that $N$ is odd. Then $A$ is clearly divisible by $N$, as $a' \equiv c_\circ a \mod N$. In addition, $$c_\circ^2 a^2 - a'^2 \equiv a - a' \equiv c_\circ^2 a - a' \mod 2,$$ as $c_\circ$ is odd. So $A$ is also divisible by $2$, and in turn $2N |A$. \item Now assume that $N$ is even. Then $a$ and $a'$ have the same parity, and we have $(c_\circ^2 a - a') \equiv 0 \mod 2$ since $c_\circ $ is odd, so that $2N | N (c_\circ^2 a - a')$. Now write $c_\circ^2 a^2 - a'^2 = (c_\circ a - a')(c_\circ a + a')$. Notice that $c_\circ a + a'$ is divisible by $2$, and that $(c_\circ a - a')$ is divisible by $N$. It follows that $2N | c_\circ^2 a^2 - a'^2$, and so $2N|A$. \end{itemize} \end{proof} 

 Our construction of integral Eisenstein classes is based on an ordinary family of Eisenstein series, which plays the role of the CM Hida family of Subsection~\ref{subsectionFamilyTheta}. The following Definition introduces this family. 

 \begin{defn}\label{defnOrdinaryEisSeries} Let $ a$ be an integer co-prime to $p$ and let $r \geq 1$. Let $\alpha = a/Np^r \in \Q/\Z$. We define, for $\bullet\in\{\emptyset,\dR,B\}$, \[F_{\ord}^{\bullet}(\alpha)\defeq
 \begin{pmatrix}1&0\\0&(Np^r)^{-1}\end{pmatrix}
 \cdot F^{\bullet}(\alpha,0).\] In these formulas, the action is normalized on differentials: writing $L=Np^r$, the displayed matrix sends $F(\tau)\,d\tau$ to $L F(L\tau)\,d\tau$. Thus it denotes the pull-back by the dilation $\tau\mapsto L\tau$. For $\bullet=\emptyset$, this is a weight two modular form on $Y^1(Np^r)$; its de Rham realization lies in \[\Hrm^0(X^1(Np^r)_{/\Q},\Omega^1_{X^1(Np^r)}(\log)),\] and its Betti realization lies in \[\Hrm^1_B(Y^1(Np^r)(\C),\Q).\] We also define its modified variant \[  \cF_\ord^\bullet (\alpha)\defeq \begin{pmatrix}
   1&0\\0&(Np^r)^{-1}
\end{pmatrix}\cdot \cF^\bullet(\alpha,0).\] The $q$-expansion of the Eisenstein series $F_\ord(\alpha) = \psmallmatrix 1 & 0 \\ 0 & (Np^r)^{-1}\endpsmallmatrix \cdot F(\alpha, 0)$ is given by \begin{equation}\label{eqnOrdinaryEisSeriesQExp}
    F_\ord(\alpha) = Np^r \zeta(\alpha, -1) + \sum_{n \geq 1} \sum_{\substack{d|n\\ d \equiv \pm a \mod Np^r}} d q^n.
\end{equation} From this $q$-expansion, one reads off \[ U_p F_\ord(\alpha) = F_\ord(\alpha).\] \end{defn} 

 \begin{rmq}[Relation with the $G$-variant Eisenstein series] We comment here on the relation of the ordinary family of Eisenstein series with the Eisenstein series $G_{Np^r}$ of Definition~\ref{defnModifiedKatoEisTame}. By Lemma~\ref{lemPartialEisG}, we have \[ \frac{1}{N} \cdot \, \cF_\ord(a/Np^r) = \begin{pmatrix} 1 & 0 \\ 0 & p^{-r} \end{pmatrix} \cdot \cG_{Np^r}(a,0;a). \] Moreover, again by Lemma~\ref{lemPartialEisG}, we can write the same relation as \begin{equation}\label{eqnComparisonOrdinaryEisWithG}
   \frac{1}{N} \cdot \, \cF_\ord(a/Np^r) = \sum_{x \in \Z/p^r\Z} \begin{pmatrix}
       1& x\\ 0 &1
   \end{pmatrix} \cdot \cG_{Np^r}(a,0;a).
\end{equation} \end{rmq} 

 The following Proposition is the Eisenstein counterpart of Theorem~\ref{thmCMThetaLifting}: it is obtained from the ordinary comparison, and we sketch the argument. 

 \begin{prop}\label{propOrdinaryEtaleClassEis} Let $\alpha$ be as in Definition~\ref{defnOrdinaryEisSeries}. There is a unique class \[\cF^\et_\ord(\alpha) \in \Hrm^1_\et(Y^1(Np^r)_{/\Qbar}, \Zp(1))\] such that \[ \comp_{\et}^{\dR}(\cF^\et_\ord(\alpha)) = \cF^{\dR}_\ord(\alpha),\] and such that \[\sigma \cF^\et_\ord(\alpha) = \cF^\et_\ord(\alpha),\] for all $\sigma \in G_{\Q}$. \end{prop} \begin{proof} Uniqueness follows from the injectivity of $\comp_{\et}^{\dR}$. Put \[
 H_\infty=e'\varprojlim_r
 \Hrm^1_\et(Y_1(Np^r)_{/\Qpbar},\Zp(1)),
 \qquad M_\infty=M_2^{\ord'}(Np^\infty),
\] where $M_\infty$ denotes the inverse limit, under the trace maps, of the integral ordinary weight two modular forms. The non-compact version of Ohta's theorem \cite{ohtaOrdinaryAdicEtale2000} gives an exact sequence \[
 0\longrightarrow F^+H_\infty\otimes_{\Zp}\Ocal_{\Cp}
 \longrightarrow H_\infty\otimes_{\Zp}\Ocal_{\Cp}
 \xrightarrow{\Oh_\infty}M_\infty\otimes_{\Zp}\Ocal_{\Cp}
 \longrightarrow0.
\] Write $[\mathrm{Eis}]$ for the common kernel of the operators $T_\ell-1-\ell\langle\ell\rangle$, for $\ell\nmid Np$. The residue map identifies the rational ordinary Eisenstein cohomology with a subspace supported on the rational $0$-cusps; thus $H_\infty[\mathrm{Eis}]$ is fixed by $G_\Q$ \cite[Proposition~4.3.14]{ohtaOrdinaryPadicEtale1999}. As in the theta case, $F^+H_\infty$ has no inertia invariants, so that $\Oh_\infty$ is injective on the Eisenstein part. 

 We first work on the component $\delta_D^{-i}$, with $i\ne p-2$. Let $\chi_{\mathrm{sub}}^{(i)}$ be the inertia character on $\delta_D^{-i}F^+H_\infty$, and choose $\sigma_i\in I_p$ such that $\chi_{\mathrm{sub}}^{(i)}(\sigma_i)-1$ is a unit. The projector \[
 1-\frac{\sigma_i-1}{\chi_{\mathrm{sub}}^{(i)}(\sigma_i)-1}
\] gives a Hecke-equivariant section on the Eisenstein part, exactly as in the proof of Theorem~\ref{thmCMThetaLifting} on the non-exceptional components. Here $\sigma_i$ acts on $H_\infty$ alone, and the projector is extended $\Ocal_{\Cp}$-linearly. Equivariance and uniqueness make the lift fixed under the diagonal $G_{\Qp}$-action. Since $H_\infty[\mathrm{Eis}]$ is fixed and $\Ocal_{\Cp}^{G_{\Qp}}=\Zp$, the lift descends to integral coefficients. 

 For $i=p-2$, the bottom class at level $Np$ is constructed as in the proof of Theorem~\ref{thmStructureCMMain}, using the Coleman--Voloch companion form argument. Here one uses logarithmic differentials and companion Eisenstein series in place of cuspidal differentials and companion theta series; the existence of these companion Eisenstein series is already noted in \cite{Gross1990}. A purely $p$-adic Hodge-theoretic proof is given in work of the second-named author (\emph{Eisenstein and theta classes: an $A_{\inf}$ perspective}, manuscript). 

 For the integral classes at every level needed here, one may use the negative Kummer classes of the modular units \[
 \prescript{}{c_\circ}{g}_{a/Np^r,0}(q^{Np^r})
\] of \cite[\S1]{katoPadicHodgeThoery2004}. Their logarithmic differentials are $-\cF^{\dR}_\ord(a/Np^r)$, and their norm relations give compatible classes in the ordinary tower. Their exceptional components agree at level $Np$ with the Coleman--Voloch construction, by uniqueness. 

 Combining the components gives a unique integral lift $\prescript{}{c_\circ}{\Fbb}^{\et}_\ord$ of the family $(w_{Np^r}\cF_\ord(1/Np^r))_r$. We define $\cF^\et_\ord(a/Np^r)$ by projecting $\langle a\rangle^{-1}\prescript{}{c_\circ}{\Fbb}^{\et}_\ord$ to level $Np^r$ and applying $w_{Np^r}^{-1}$. These classes agree with the negative Kummer classes above. Indeed, the rational Eisenstein residue maps are injective, and Ohta's map and the \'etale--de Rham comparison induce the usual comparison on residues. The Kummer comparison sends a unit to its logarithmic differential. This proves both the asserted de Rham identity and the $G_\Q$-invariance. \end{proof} 

 We now construct the integral \'etale classes attached to all the Eisenstein series $\cF(\alpha,\beta)$. 

 \begin{thm}\label{thmConstructionEisensteinClasses} Let $\alpha, \beta \in \Q/\Z$ with $(\alpha, \beta) \neq 0$, and let $M\geq 1$ be the minimal integer such that $M(\alpha, \beta) = 0$. Fix an integer $c_\circ$ co-prime to $6M$. Then there exists a unique \'etale class \[ \cF^{\et}(\alpha, \beta) \in \Hrm^1_{\et}(Y(M)/\Qbar, \Zp(1))\] satisfying the following properties. \begin{itemize} \item[(1)] The class $\cF^\et(\alpha, \beta)$ is invariant under the action of $G_\Q$. \item[(2)] For all $g \in \GL_2(\hat{\Z})$, we have $[g]^* \cF^\et(\alpha, \beta) = \cF^\et(\alpha', \beta')$, where $(\alpha', \beta') = (\alpha, \beta) g^{-1}$. \item[(3)] We have \[ \comp_\et^{B}(\cF^\et(\alpha, \beta)) = \cF^B(\alpha, \beta).\] \item[(4)] We have \[ \comp_\et^{\dR}(\cF^\et(\alpha, \beta)) = \cF^{\dR}(\alpha, \beta).\] \end{itemize} \end{thm} \begin{proof} Fix such $\alpha$ and $\beta$. If $p\nmid M$, we define $\cF^\et(\alpha,\beta)$ as the negative Kummer class of the smoothed Siegel unit $\prescript{}{c_\circ}{g}_{\alpha,\beta}$ of \cite[\S1]{katoPadicHodgeThoery2004}. The Kummer comparison gives its de Rham image $-d\log\prescript{}{c_\circ}{g}_{\alpha,\beta} =\cF^\dR(\alpha,\beta)$, and functoriality gives $(1)$ and $(2)$. If $p\mid M$, write $M=Np^r$ with $p\nmid N$. We then define \[ \cF^\et(1/Np^r, 0) = \begin{pmatrix} 1 & 0 \\ 0 & Np^r \end{pmatrix} \cdot \cF^\et_{\ord}(1/Np^r),\] where $\cF^\et_{\ord}(1/Np^r)$ is as in Proposition~\ref{propOrdinaryEtaleClassEis}. Conjugating the level of $Y^1(M)$ by $\diag(1,M)$ shows that this class is defined on $Y(K_M)$, where \[
K_M=\{k\in\GL_2(\hat\Z):(1/M,0)k^{-1}=(1/M,0)\}
=\begin{pmatrix}1+M\hat\Z&M\hat\Z\\ \hat\Z&\hat\Z\end{pmatrix}\cap\GL_2(\hat\Z).
\] Its pull-back to $Y(M)$ is therefore fixed by $K_M/K(M)$. Let $g \in \GL_2(\hat{\Z})$ satisfy $ (1/Np^r, 0)g^{-1} = (\alpha, \beta)$. We define \[ \cF^\et(\alpha, \beta) \defeq [g]^* \cF^\et(1/Np^r, 0).\] The invariance under the stabilizer makes this definition independent of $g$, and gives property $(2)$. Since the action of $\GL_2(\hat{\Z})$ commutes with the Galois action, we have property $(1)$. Property $(4)$ follows from the comparison for the ordinary class and functoriality. It remains to prove property $(3)$. The ordinary class is the negative Kummer class by Proposition~\ref{propOrdinaryEtaleClassEis}, so that the construction and functoriality give the same description for $\cF^\et(\alpha,\beta)$. Under the Artin comparison, its image is $-(2\pi i)^{-1}\comp_\dR^B(d\log\prescript{}{c_\circ}{g}_{\alpha,\beta}) =\cF^B(\alpha,\beta)$, using the fixed trivialization of the Tate twist. \end{proof} 

 \subsubsection{Absolute lifts of Eisenstein \'etale classes}\label{subsecAbsoluteEisClasses} 

 In this subsection, we lift the geometric Eisenstein classes uniquely to absolute \'etale classes. As for the theta classes (Theorem~\ref{thmAbsoluteTheta}), the uniqueness comes from a suitable idempotent, here Hida's ordinary projector. 

 \begin{prop}\label{propAbsoluteEisensteinOrdinary} Let $\alpha$ be as in Definition~\ref{defnOrdinaryEisSeries}. The \'etale class $\cF^\et_\ord (\alpha) \defeq
\begin{pmatrix}
1&0\\0&(Np^r)^{-1}
\end{pmatrix}
\cdot \cF^\et(\alpha,0) \in \Hrm^1_\et(Y^1(Np^r)/\Qbar, \Zp(1))$ lifts uniquely to an absolute \'etale class, denoted by the same symbol, \[ \cF^\et_\ord(\alpha) \in \Hrm^1_\et(Y^1(Np^r)/\Q, \Zp(1)),\] such that $U_p\cF^\et_\ord(\alpha) = \cF^\et_\ord(\alpha) $. \end{prop} \begin{proof} Since $H^2(Y^1(Np^r)/\Qbar, \Zp(1)) = 0$, as $Y^1(Np^r)$ is affine, the Hochschild--Serre spectral sequence \[ E_2^{i,j}=\Hrm^i(\Q, \Hrm^j(Y^1(Np^r)/\Qbar, \Zp(1)))\Rightarrow \Hrm^{i+j}_\et(Y^1(Np^r)/\Q, \Zp(1))\] has $E_2^{i,j}=0$ for $j\geq2$. The idempotent $e_\ord = \lim_{n \to +\infty}U_p^{n!}$ kills $E_2^{i,0}$ for all $i$, as $U_p$ acts by multiplication by $p$ on the $H^0$ of the connected curve $Y^1(Np^r)$. Applying $e_\ord$ to the spectral sequence therefore gives an isomorphism \[ e_\ord\Hrm^1_\et(Y^1(Np^r)/\Q, \Zp(1)) \simeq e_\ord\Hrm^1(Y^1(Np^r)/\Qbar, \Zp(1))^{G_\Q}.\] Since $e_\ord$ fixes $ \cF^\et_\ord(\alpha)$, the existence and the uniqueness of the lift follow. \end{proof} 

 \begin{rmq} The unique lift constructed in Proposition~\ref{propAbsoluteEisensteinOrdinary} is the negative Kummer class of the modular unit $\prescript{}{c_\circ}{g}_{a/Np^r,0}(q^{Np^r})$, in the notation of \cite[Section 2]{katoPadicHodgeThoery2004}. \end{rmq} 

 We now define the absolute classes for general $(\alpha,\beta)$, by transporting the ordinary absolute class under the action of $\GL_2$. 

 \begin{defn}\label{defnAbsoluteEtaleEis} Let $\alpha = a/N, \beta = b/N \in \Q/\Z$ be as in Theorem~\ref{thmConstructionEisensteinClasses}. Assume that $p | M = N/\mathrm{gcd}(a,b, N)$. Let $G = \GL_2(\Z/N\Z)$, and let $g \in G$ be such that\footnote{Notice that $(\alpha, \beta)$ is in the $G$-orbit of $(1/M,0)$.} $(\alpha, \beta)g^{-1} = (1/M,0)$. We define \[ \cF^\et(\alpha, \beta) \in \Hrm^1_\et(Y(N)/\Q, \Zp(1))\] by \[ \cF^\et(\alpha, \beta) = [g^{-1}]^*  \pi^* \begin{pmatrix} 1& 0 \\ 0 &M\end{pmatrix} \cF_\ord^\et(1/M),\] where $\pi$ is the natural forgetful map $Y(N) \to Y \left(
\begin{psmallmatrix}
1+M\hat{\Z}& M \hat{\Z}\\ * & *
\end{psmallmatrix}
\right)$. \end{defn} 

 We note that the class $\cF^\et(\alpha, \beta)$ is independent of the choice of $g$: the class $\cF^\et(1/M,0)$ is defined on $Y(K_M)$, with $K_M$ as in the proof of Theorem~\ref{thmConstructionEisensteinClasses}, so that its pull-back by $\pi$ is fixed by $K_M/K(N)$. Thus two choices of $g$ give the same class already over $\Q$. By part $(2)$ of that Theorem, the geometric restriction of this class is the class $\cF^\et(\alpha, \beta) \in \Hrm^1_\et(Y(N)/\Qbar, \Zp(1))$. The key properties of the absolute classes are recorded in the following Proposition, whose proof we leave to the interested reader\footnote{It follows by arguments similar to the previous ones, or alternatively by invoking modular units.}. 

 \begin{prop}\label{propDistributionRelationF} Let $\alpha, \beta$ be as in Definition~\ref{defnAbsoluteEtaleEis}. The absolute \'etale classes constructed in Definition~\ref{defnAbsoluteEtaleEis} satisfy the following properties. \begin{itemize} \item[(1)] For any $g \in \GL_2(\Z/N\Z)$, we have \[ [g]^* \cF^\et(\alpha, \beta) = \cF^\et(\alpha', \beta'),\] where $(\alpha', \beta') = (\alpha, \beta)g^{-1}$. \item[(2)] For any integer $M\geq1$ prime to $c_\circ$, we have \[\sum_{\substack{\alpha', \beta' \in \Q/\Z \\ M(\alpha', \beta') = (\alpha, \beta)}} \cF^\et(\alpha', \beta')= \pi^*\cF^\et(\alpha, \beta).\] Here $\pi:Y(NM)\to Y(N)$ is the forgetful map, and every summand on the left-hand side is pulled back to $Y(NM)$. \end{itemize} \end{prop} 

 We conclude this subsection by defining the absolute \'etale classes corresponding to the variants $\cG$ and $\cH$ of the Eisenstein series $\cF$. These are the Eisenstein classes that will be cupped with the theta classes in Section~\ref{secEulerSystem}. 

 \begin{defn}\label{defnAbsoluteEtaleGH} For any $a, b \in \Z$ such that $ p \nmid a$, any integers $N, r \geq 1$ with $N$ co-prime to $p$, and $c_\circ$ co-prime to $6Np$, we define \[ \cG^\et_{Np^r}(a,b;c) = \frac{1}{N} \sum_{\substack{\beta \in (Np^r)^{-1}\Z/\Z\\ N \beta = b/p^r}} \cF^{\et}(a'/Np^r, \beta) \in \Hrm^1_\et(Y(p^r, N)/\Q, \Zp(1)), \] where $a' \in \Z$ is such that $a' \equiv a \mod p^r$ and $a' \equiv c \mod N$. We also define \[ \cH_{Np^r}^{\et}(a,b;c) \defeq \frac{1}{N}\sum_{c' \in \Z/N\Z}\ebf_f(- cc'/N) \cG^{\et}_{Np^r}(a,b;c') \in \Hrm^1_\et(Y(p^r, N)/\Q, \Ocal_N(1)),\] where $\Ocal_N = \Ocal[\zeta_N]$ and $Y(p^r, N) = Y(U_{r,r}(N))$, for $U_{r,r}(N)$ as in Equation~\eqref{eqnLevelSubgroupUrs}. \end{defn} 

 \begin{rmq}\label{rmqModularUnitsPrimitives} In the notation of \cite[\S 2]{katoPadicHodgeThoery2004}, our convention is \[d\log(\prescript{}{c_\circ}{g}_{\alpha,\beta})
     =-\prescript{}{c_\circ}{F}(\alpha,\beta)\,\frac{dq}{q}.\] Write $\partial=q\,d/dq$, $\alpha=a'/Np^r$, and $\beta=b/p^r$. With compatible local branches of the logarithms, the logarithmic primitive is \[
\prescript{}{c_\circ}{G}_{Np^r}^{(0)}(a,b;c)
  =-\frac1N\sum_{\substack{\beta'\in(Np^r)^{-1}\Z/\Z\\
                           N\beta'=\beta}}
     \log(\prescript{}{c_\circ}{g}_{\alpha,\beta'})
  =-\frac1{N}\log(\prescript{}{c_\circ}{g}_{\alpha,\beta})(q^N)
     +\text{constant}.
\] The last equality follows by differentiation and Lemma~\ref{lemPartialEisG}; additive constants do not affect the primitive relation, which reads, with the averaging convention already fixed above, \[
\partial\bigl(\prescript{}{c_\circ}{G}_{Np^r}^{(0)}(a,b;c)\bigr)
    =\prescript{}{c_\circ}{G}_{Np^r}(a,b;c),\qquad
d\bigl(\prescript{}{c_\circ}{G}_{Np^r}^{(0)}(a,b;c)\bigr)
    =\cG_{Np^r}^{\dR}(a,b;c).
\] \end{rmq} 

 \subsection{Notation guide and construction diagrams}\label{subsecEisensteinNotationGuide} 

 The tables follow the analytic construction, the local Rankin--Selberg calculation, and the passage to integral and absolute cohomology. A superscript $\bullet\in\{\emptyset,\dR,B,\et\}$ specifies the realization; $c_\circ$ is the auxiliary integer used for the integral modification, whereas $c$ is the tame residue-class parameter of $G_{Np^r}$ and $H_{Np^r}$. 

 \paragraph{Conventions and reused letters} The torsion parameters $(\alpha,\beta)\in(\Q/\Z)^2$ are distinct from the Satake parameters denoted by the same letters in Subsection~\ref{subsecLocalRSIntegral}. The latter are in automorphic normalization, unlike $\alpha_{G,\ell},\beta_{G,\ell}$ in \eqref{eqnSatGL2}. Likewise, $F(\alpha,\beta)$ is an Eisenstein series, while $F,G$ in Section~\ref{ss, RSl} denote the forms in the Rankin--Selberg pairing; $G$ can also be the Eisenstein theta series of Lemma~\ref{lemFactorizationEisensteinTheta}. In Subsection~\ref{subsecHeckeNormRelations}, $H,G,U,K$ are local groups. A prime on $E_s'$ or $f_{\phi,s}'$ denotes the row-vector convention; a prime on a Hecke-algebra element denotes $f'(x)=f(x^{-1})$. A hat denotes Fourier transform on Schwartz data; the superscript $*$ on sections or Whittaker functions denotes determinant normalization. 

 \begingroup \footnotesize \setlength{\LTpre}{0.5em} \setlength{\LTpost}{0.5em} \renewcommand{\arraystretch}{1.18} \begin{longtable}{>{\raggedright\arraybackslash}p{0.255\textwidth} >{\raggedright\arraybackslash}p{0.475\textwidth} >{\raggedright\arraybackslash}p{0.18\textwidth}} \caption{Main objects and construction stages in the Eisenstein section.}\label{tabEisensteinNotationMain}\\ \hline \textbf{Notation} & \textbf{Ambient space / meaning} & \textbf{Defined or constructed at}\\ \hline \endfirsthead \multicolumn{3}{l}{\small\itshape Table~\ref{tabEisensteinNotationMain} continued.}\\ \hline \textbf{Notation} & \textbf{Ambient space / meaning} & \textbf{Defined or constructed at}\\ \hline \endhead \hline \multicolumn{3}{r}{\small\itshape Continued on the next page.}\\ \endfoot \hline \endlastfoot 

 $\displaystyle \Scr(\Ade_f^2),\quad \Scr(\Ade_f^2)_0$ & The space of complex-valued Schwartz functions on the finite adelic plane and its zero-integral subrepresentation $\ker(\phi\mapsto\int_{\Ade_f^2}\phi(x)\,dx)$. & Beginning of Subsection~\ref{subsecGeneralNotationEisenstein}.\\ 

 $\displaystyle
\begin{gathered}
E_s^{(k)}(\tau,g;\phi),\\ E_s^{(k),'}(\tau,g;\phi)
\end{gathered}
$ & Weight-$k$ analytic Eisenstein series, complex-valued functions on $\hfrk^{\pm}\times\GL_2(\Ade_f)$. In weight $2$ they are abbreviated by $E_s(\tau,g;\phi)$ and $E_s'(\tau,g;\phi)$. & Equations~\eqref{eqnCompletelyGeneralEisSeriesLeftAction} and~\eqref{eqnCompletelyGeneralEisSeriesRightAction}.\\ 

 $\displaystyle
\begin{gathered}
f_{\phi,s},\ f'_{\phi,s},\\ f_{\phi,s;\chi},\ f'_{\phi,s;\chi}
\end{gathered}
$ & Siegel--Godement sections and their central-character components. It is the $\chi$-component, rather than the unprojected section, that factors into local sections for factorizable Schwartz data. & Equations~\eqref{eqnAutomorphicSumEis1}, \eqref{eqnSiegelGodementLeftDefn}, and~\eqref{eqnLocalSiegelGodementExpression}.\\ 

 $\displaystyle
\begin{gathered}
I(s,\chi),\ I_\ell(s,\chi),\\ J(s,\chi),\ I_\ell(0,1)
\end{gathered}
$ & Global and local normalized induced representations and the determinant twist $J(s,\chi)=|\det|^{1+s}I(s,\chi)$. The last term is the specialization at $s=0$ and the trivial character. 

 & Equation~\eqref{eqnInducedRepresentation} and the surrounding paragraphs.\\ 

 $\displaystyle \phi_{\alpha,\beta},\quad \widehat\phi_{\alpha,\beta}$ & The characteristic function of $(\alpha+\widehat\Z)\times(\beta+\widehat\Z)$ in $\Scr(\Ade_f^2)$ and its Fourier transform. For $(\alpha,\beta)\ne(0,0)$, the latter lies in $\Scr(\Ade_f^2)_0$. & Definition~\ref{defnKatoEisSeries}.\\ 

 $\displaystyle
\begin{gathered}
E_s(\alpha,\beta),\ F_s(\alpha,\beta),\\ F(\alpha,\beta),\ \widetilde E(\alpha,\beta)
\end{gathered}
$ & $E_s(\phi_{\alpha,\beta})$ and $E_s(\widehat\phi_{\alpha,\beta})$; $F=F_0$ is holomorphic when $(\alpha,\beta)\ne(0,0)$. The holomorphic variant $\widetilde E$ uses $\phi_{\alpha,\beta}-\phi_{0,0}$, whereas $E_0(\alpha,\beta)$ itself is not the holomorphic weight-$2$ object. & Definition~\ref{defnKatoEisSeries}; Equation~\eqref{eqnRelationBetweenFandE}; Remark~\ref{rmqComparisonWithKatoEis}.\\ 

 $\displaystyle
\begin{gathered}
G_{Np^r}(a,b;c),\\ H_{Np^r}(a,b;c)
\end{gathered}
$ & Tame averages of Kato's series and their finite Fourier transform in $c$. Here $p\nmid N$, $p\nmid a$, and $a'$ is the CRT lift of $a\bmod p^r$ and $c\bmod N$. The abbreviation $G_{Np^r}(a,b)$ means $c=1$. & Definitions~\ref{defnModifiedKatoEisTame}, \ref{defnHEiseinsteinSeries}; Proposition~\ref{propGEisensteinSeriesQExp}.\\ 

 $\displaystyle
\begin{gathered}
{\bf G}_{N}^{[p]}(a,b;c),\\ {\bf H}_{N}^{[p]}(a,b;c)
\end{gathered}
$ & The $p$-depleted Eisenstein distributions whose finite-level values are indexed by residue classes modulo $p^r$. & Proposition~\ref{prop, Eisenstein-family}.\\ 

 $\displaystyle
\begin{gathered}
\pi_F,\ \pi_G,\ \pi_{\bar F},\\ W_F,\ W_G,\ W_{F,\ell},\ W_{G,\ell}
\end{gathered}
$ & Automorphic representations and finite/global-local Whittaker functions of the forms in the pairing; normalized local newvectors satisfy $W(1)=1$. The integral pairs $W_{\bar F}$ with $W_G$. Lemma~\ref{lemFactorizationEisensteinTheta} also allows $G=\Theta(\chi)$ with $\chi=\chi\circ\mathrm{conj}$. & Section~\ref{ss, RSl}, global and local picture; Lemma~\ref{lemFactorizationEisensteinTheta}.\\ 

 $\displaystyle \zfrk_f,\quad \zfrk_\ell$ & Finite global Rankin--Selberg integral and its local factors, evaluated on a Siegel--Godement section and two Whittaker functions. Factorization applies to factorizable data after fixing $\chi$; the local integral vanishes unless $\chi_\ell=\epsilon_{\bar F,\ell}^{-1}\epsilon_{G,\ell}^{-1}$. & Proposition~\ref{propGlobalRankinSelbergIntegral}; Lemma~\ref{lemFactorizationOfGlobalIntegral}; Equation~\eqref{eqnRankinSelbergLocal}.\\ 

 $\displaystyle
\begin{gathered}
v_\ell^{[\alpha]},\ v_\ell^{[\beta]},\\ v_\ell^{[\ell]}
\end{gathered}
$ & The two $K_0(\ell)$-fixed stabilizations of a spherical vector in the unitary representation $\pi_{G,\ell}$ and its $K_0(\ell^2)$-fixed depletion. Their normalized diagonal Whittaker functions $W^*$ isolate the $\alpha$-, $\beta$-, and unit-supported terms. 

 & Equations~\eqref{eqnAlphaStabilizedVector}, \eqref{eqnBetaStabilizedVector}, and~\eqref{eqnDepletedVector}.\\ 

 $\displaystyle
\begin{gathered}
P_\ell(X),\ P_{\ell^2}(X),\\ P'_\ell(X),\ P'_{\ell^2}(X),\\ P_{[\gamma]}(X)
\end{gathered}
$ & $P_\ell=1-T_\ell X+\ell S_\ell X^2$ and $P_{\ell^2}=P_\ell(X)P_\ell(-X)$; primes apply the Hecke involution to the coefficients. The norm polynomial is $P_{[\gamma]}(X)=P_\ell(\gamma^{-1}X)$ for $\gamma=\alpha,\beta$, and $P_{[\ell]}(X)=P_\ell(\alpha^{-1}X)P_\ell(\beta^{-1}X)$. & Definition~\ref{defnHeckePolynomials}; Proposition~\ref{propHeckeNormRelations}.\\ 

 $\displaystyle
\begin{gathered}
x^\circ=\Phi^\circ\otimes v^\circ,\\ x^{[\gamma]}=\Phi_\ell^{r_\gamma}\otimes v_\ell^{[\gamma]}
\end{gathered}
$ & Local test tensors in $\Vcal\otimes\pi$. Here $r_\alpha=r_\beta=1$ and $r_\ell=2$; their traces to $U$ are $P_{[\gamma]}(\ell^{-1/2})x^\circ$. & Proposition~\ref{propHeckeNormRelations}.\\ 

 $\displaystyle
\begin{gathered}
F^{\dR}(\alpha,\beta),\\ G_{Np^r}^{\dR}(a,b;c),\\ H_{Np^r}^{\dR}(a,b;c)
\end{gathered}
$ & Holomorphic differentials obtained from the analytic Eisenstein series. In particular, $F^{\dR}(\alpha,\beta)=F(\alpha,\beta)(\tau,g)\,dq/q$ descends to $Y(N)$ when $N(\alpha,\beta)=0$; $G^{\dR}$ and $H^{\dR}$ are its corresponding finite averages. & Definitions~\ref{defnDeRhamClassesEis} and~\ref{defnEisGandHDeRham}.\\ 

 $\displaystyle
\begin{gathered}
F^B(\alpha,\beta),\\ G_{Np^r}^{B}(a,b;c),\\ H_{Np^r}^{B}(a,b;c)
\end{gathered}
$ & Betti cohomology classes obtained from the preceding differentials by $(2\pi i)^{-1}$ times singular--de Rham comparison. For example $F^B(\alpha,\beta)\in H_B^1(Y(N)(\C),\Q)$. & Definition~\ref{defnSingularEisClasses}; Proposition~\ref{propEisensteinClassRational}.\\ 

 $\displaystyle F^{\et}(\alpha,\beta)$ & Initially, the rational geometric etale realization of $F^B(\alpha,\beta)$ in $H^1_{\et}(Y(N)_{/\Qbar},\Qp)$; its $G_\Q$-action is by $\varepsilon_{\cyc}^{-1}$. & Definition~\ref{defnEtaleEisClass}; Proposition~\ref{propGaloisActionEisenstein}.\\ 

 $\displaystyle
\begin{gathered}
\cF^\bullet(\alpha,\beta),\\ {}_{c_\circ}G_{Np^r}^\bullet(a,b;c),\\ {}_{c_\circ}H_{Np^r}^\bullet(a,b;c)
\end{gathered}
$ & The $c_\circ$-modified analytic or cohomological objects $c_\circ^2A^\bullet-\operatorname{diag}(c_\circ^{-1},c_\circ^{-1})A^\bullet$. The modification removes the denominators in the cusp residues and is the integral object used subsequently. & Definition immediately preceding Lemma~\ref{lemConstantTermIntegrality}; Lemma~\ref{lemConstantTermIntegrality}.\\ 

 $\displaystyle
\begin{gathered}
F_{\ord}^\bullet(\alpha),\\ \cF_{\ord}^\bullet(\alpha),\\ \cF_{\ord}^{\et}(\alpha)
\end{gathered}
$ & Transforms by $\operatorname{diag}(1,(Np^r)^{-1})$ of $F^\bullet(\alpha,0)$ and $\cF^\bullet(\alpha,0)$, with $\alpha=a/(Np^r)$. The geometric integral class is in $H^1_{\et}(Y^1(Np^r)_{/\Qbar},\Zp(1))$. Its absolute lift is characterized by $U_p=1$. & Definition~\ref{defnOrdinaryEisSeries}; Propositions~\ref{propOrdinaryEtaleClassEis}, \ref{propAbsoluteEisensteinOrdinary}; Equation~\eqref{eqnComparisonOrdinaryEisWithG}.\\ 

 $\displaystyle \cF^{\et}(\alpha,\beta)$ & Modified integral geometric class in $H^1_{\et}(Y(M)_{/\Qbar},\Zp(1))$, where $M$ is the exact order of $(\alpha,\beta)$. For $p\mid M$ and $M\mid N$, the absolute class is constructed on $Y(N)_{/\Q}$; the same symbol denotes it and its geometric restriction. It is equivariant and satisfies distribution relations. & Theorem~\ref{thmConstructionEisensteinClasses}; Definition~\ref{defnAbsoluteEtaleEis}; Proposition~\ref{propDistributionRelationF}.\\ 

 $\displaystyle
\begin{gathered}
\cG_{Np^r}^{\et}(a,b;c),\\ \cH_{Np^r}^{\et}(a,b;c)
\end{gathered}
$ & Absolute averaged classes on $Y(p^r,N)=Y(U_{r,r}(N))$, with coefficients $\Zp(1)$ for $G$ and $\Ocal_N(1)$ for $H$. The $H$-class is the finite Fourier average of the modified $G$-classes. 

 & Final definition before Remark~\ref{rmqModularUnitsPrimitives}; Equation~\eqref{eqnLevelSubgroupUrs}.\\ 

 $\displaystyle
\begin{gathered}
{}_{c_\circ}g_{\alpha,\beta},\\ {}_{c_\circ}G_{Np^r}^{(0)}(a,b;c)
\end{gathered}
$ & The modified Siegel unit and its negative-logarithm average. With $\partial=q\,d/dq$, the derivative is $\cG$ under the fixed averaging convention, and the exterior derivative is $\cG^{\dR}$. The collapsed logarithm has coefficient $-N^{-1}$. The superscript $(0)$ denotes a primitive. 

 & Remark~\ref{rmqModularUnitsPrimitives}.\\ 

 \end{longtable} 

 \begin{longtable}{>{\raggedright\arraybackslash}p{0.255\textwidth} >{\raggedright\arraybackslash}p{0.475\textwidth} >{\raggedright\arraybackslash}p{0.18\textwidth}} \caption{Auxiliary notation, normalizations, and local objects.}\label{tabEisensteinNotationAuxiliary}\\ \hline \textbf{Notation} & \textbf{Ambient space / meaning} & \textbf{Defined or constructed at}\\ \hline \endfirsthead \multicolumn{3}{l}{\small\itshape Table~\ref{tabEisensteinNotationAuxiliary} continued.}\\ \hline \textbf{Notation} & \textbf{Ambient space / meaning} & \textbf{Defined or constructed at}\\ \hline \endhead \hline \multicolumn{3}{r}{\small\itshape Continued on the next page.}\\ \endfoot \hline \endlastfoot 

 $\displaystyle g_*\phi,\quad g^*\phi$ & The two $\GL_2(\Ade_f)$-actions on Schwartz functions: $g_*\phi(x)=\phi(g^{-1}x)$ for column vectors, while $g^*$ is the right-translation action for row vectors. & Beginning of Subsection~\ref{subsecGeneralNotationEisenstein}.\\ 

 $\displaystyle
\begin{gathered}
\Bbf,\ \Tbf,\ \Tbf_1,\ \Tbf^1,\\ \Ubf,\ \Bbf_1,\ \Bbf^1
\end{gathered}
$ & The standard upper-triangular Borel, diagonal torus, its two one-dimensional factors, the upper unipotent subgroup, and the two stabilizer subgroups used to rewrite the Eisenstein sums. & Subsection~\ref{subsecGeneralNotationEisenstein}, immediately after the definitions of $E_s$ and $E_s'$.\\ 

 $\displaystyle j(g,\tau),\quad j'(g,\tau)$ & The two automorphy factors for $g\in\GL_2(\R)^+$ and $\tau\in\hfrk^{\pm}$, adapted respectively to the column- and row-vector Eisenstein series. & Subsection~\ref{subsecGeneralNotationEisenstein}, before Equations~\eqref{eqnAutomorphicSumEis1}--\eqref{eqnAutomorphicSumEis2}.\\ 

 $\displaystyle
\begin{gathered}
f_{\phi,s}^*,\\ W_F^*,\ W_G^*
\end{gathered}
$ & Normalizations by powers of $|\det|$ that remove the algebraic weights from the Siegel--Godement sections and Whittaker functions before forming local zeta integrals. & Subsection~\ref{subsecGeneralNotationEisenstein}; local-picture discussion before Lemma~\ref{lemFactorizationOfGlobalIntegral}.\\ 

 $\displaystyle
\begin{gathered}
\Phi_\ell^r,\ K^1(\ell^r),\\ K_0(\ell^r)
\end{gathered}
$ & $\Phi_\ell^r=\mathds{1}_{1+\ell^r\Z_\ell}\boxtimes \mathds{1}_{\ell^r\Z_\ell}$ for $r\geq1$; at $r=0$ the local integral uses $\mathds{1}_{\Z_\ell^2}$. On $\GL_2(\Z_\ell)$, its section is supported on $K_0(\ell^r)$ and transforms on the cosets of $K^1(\ell^r)$ as stated in the lemma. & Lemma~\ref{lemCalculationSmallCellSection}; Proposition~\ref{propRSWithSeriesDirichlet}.\\ 

 $\displaystyle
\begin{gathered}
\zeta(\phi,s),\ \zeta^*(\phi,s),\\ \zeta(\alpha,s),\ \zeta^*(\alpha,s)
\end{gathered}
$ & Tate-type Dirichlet series attached to a one-variable Schwartz function and to its Fourier transform; $\phi_\alpha=\mathds{1}_{\alpha+\widehat\Z}$ gives the abbreviated notation indexed by $\alpha\in\Q/\Z$. & Subsection ``On $q$-expansions of Kato's Eisenstein series''.\\ 

 $\displaystyle \Phi_N^c$ & Product, over $\ell\mid N$, of the local small-cell functions $\Phi_\ell^{v_\ell(N)}$ translated by $\operatorname{diag}(c,1)$. For $(c,N)=1$, the lemma writes $H_{Np^r}(a,b;c)=E(\widehat\phi_{a/p^r,b/p^r}\Phi_N^c)$. & Lemma~\ref{lemHEisensteinLocalSections}.\\ 

 $\displaystyle \Omega,\quad C_\infty$ & The $\GL_2(\Q)$-invariant differential form integrated in the global Rankin--Selberg formula and its explicit archimedean scalar. & Proposition~\ref{propGlobalRankinSelbergIntegral}.\\ 

 $\displaystyle
\begin{gathered}
\epsilon_F,\ \epsilon_G,\\ \epsilon_{F,\ell},\ \epsilon_{G,\ell}
\end{gathered}
$ & The normalized global and local central characters of $\pi_F$ and $\pi_G$; they determine the central character $\chi$ for which a local Rankin--Selberg integral is nonzero. & The local-picture subsection; Lemma~\ref{lemFactorizationOfGlobalIntegral}.\\ 

 $\displaystyle
\begin{gathered}
\rho_F,\ \rho_G,\\ L_\ell(\pi_G,s),\\ L_\ell(\pi_F\otimes\pi_G,s)
\end{gathered}
$ & The Galois representations attached to the cusp forms and the automorphic local $L$-factors, with the shifts relating automorphic and Galois normalizations. & Beginning of Subsection~\ref{subsecLocalRSIntegral}.\\ 

 $\displaystyle
\begin{gathered}
\alpha_{G,\ell},\ \beta_{G,\ell},\\ \alpha,\ \beta\quad\text{(local roots)}
\end{gathered}
$ & The first pair is in Galois (weight-$k$) normalization: $L_\ell(\rho_G,s)^{-1}=\prod_{\eta=\alpha_{G,\ell},\beta_{G,\ell}} (1-\eta\ell^{-s})$. The later pair is in automorphic normalization: $\{\alpha,\beta\}=\ell^{-(k-1)/2} \{\alpha_{G,\ell},\beta_{G,\ell}\}$. & Equation~\eqref{eqnSatGL2}; stabilization discussion in Subsection~\ref{subsecLocalRSIntegral}.\\ 

 $\displaystyle
\begin{gathered}
r_F,\ r_G,\\ r=\max(r_{\bar F},r_G)
\end{gathered}
$ & Conductor exponents, characterized by the first nonzero $K^1(\ell^r)$-fixed line. Normalized newvectors and the local Schwartz function at this level give the $L$-factor calculation when at least one of the two representations is unramified. & Proposition~\ref{propRSWithSeriesDirichlet}; Corollary~\ref{corCalculationNewVectoRankinSelberg}.\\ 

 $\displaystyle
\begin{gathered}
H=\GL_2(\Q_\ell),\; G=H\times H,\\ U=\GL_2(\Z_\ell),\; K=U\times U
\end{gathered}
$ & The local group, doubled group, maximal compact subgroup, and doubled compact subgroup used in the Hecke norm-relation subsection; there $U^1(\ell^r)=K^1(\ell^r)$ and $U_0(\ell^r)=K_0(\ell^r)$. & Beginning of Subsection~\ref{subsecHeckeNormRelations}.\\ 

 $\displaystyle
\begin{gathered}
\Hcal_H^\circ,\ \Hcal_G^\circ,\\ \Scal
\end{gathered}
$ & The spherical Hecke algebras $\Z[U\backslash H/U]$, $\Z[K\backslash G/K]$, and the bimodule $\Z[U\backslash G/K]$. The module $\Scal$ is cyclic, generated by $\mathds{1}_K$. & Subsection~\ref{subsecHeckeNormRelations}; Proposition~\ref{propCyclicityHeckeAlgebra}.\\ 

 $\displaystyle
\begin{gathered}
T,\ S,\ T_{\ell^i},\ S_\ell,\\ f'
\end{gathered}
$ & The standard double-coset generators and the involution $f'(x)=f(x^{-1})$ of the spherical Hecke algebra. The indexed versions are used in the Hecke polynomials. & Subsection~\ref{subsecHeckeNormRelations}; Definition~\ref{defnHeckePolynomials}.\\ 

 $\displaystyle \Xi_\pi$ & The spherical Hecke eigencharacter $\Hcal_H^\circ\to\C$ determined by $f*v^\circ=\Xi_\pi(f)v^\circ$ on the one-dimensional space $\pi^U$. & Definition~\ref{defnHeckePolynomials}.\\ 

 $\displaystyle e_{m,n,t}^{(i,j)},\quad F_{m,n}^{(i,j)}$ & Explicit characteristic-function bases and partial sums in $\Scal=\Z[U\backslash G/K]$, used only in the direct proof that $\Scal$ is cyclic. & Proof of Proposition~\ref{propCyclicityHeckeAlgebra}.\\ 

 $\displaystyle
\begin{gathered}
\Vcal,\ \Phi_r^\circ,\\ \Phi^\circ
\end{gathered}
$ & The compactly supported locally constant function representation $\Scr(\Q_\ell^2,\Z)$, with column-vector action $g_*$. The lattice indicators are $\Phi_r^\circ=\mathds{1}_{\ell^r\Z_\ell^2}$ and $\Phi^\circ=\Phi_0^\circ$; they satisfy $T_\ell\Phi_r^\circ=(1+\ell S_\ell)\Phi_r^\circ$. 

 & Lemma~\ref{lemSchwartzSphericalAction}; Proposition~\ref{propHeckeNormRelations}.\\ 

 $\displaystyle \Norm_U^V$ & The averaging map $\pi^V\to\pi^U$ for a compact open subgroup $V\subseteq U$, normalized as the sum over $U/V$. & Definition~\ref{defnLocalNorm}.\\ 

 $\displaystyle
\begin{gathered}
\comp_{\dR}^{B},\ \comp_B^{\dR},\\ \comp_B^{\et},\ \comp_{\et}^{B},\\ \comp_{\et}^{\dR}
\end{gathered}
$ & Singular--de Rham, Artin, and etale--de Rham comparisons, the convention is $\comp_{\mathrm{source}}^{\mathrm{target}}$. 

 & Equation~\eqref{eqnSingDeRhamComp}; Definition~\ref{defnEtaleEisClass}; Theorem~\ref{thmConstructionEisensteinClasses}.\\ 

 $\displaystyle
\begin{gathered}
c_\circ,\ {}_{c_\circ}\zeta(\alpha,s),\\ \Ocal_N=\Ocal[\zeta_N]
\end{gathered}
$ & Auxiliary smoothing integer and ${}_{c_\circ}\zeta(\alpha,s)=c_\circ^2\zeta(\alpha,s) -\zeta(c_\circ\alpha,s)$, with $N\,{}_{c_\circ}\zeta(\alpha,-1)\in\Z$ under the lemma's hypotheses. $\Ocal_N$ is the coefficient ring for the final finite Fourier average. & Lemma~\ref{lemConstantTermIntegrality}; final definition before Remark~\ref{rmqModularUnitsPrimitives}.\\ 

 $\displaystyle
\begin{gathered}
H_\infty,\ e',\ \Oh_\infty,\\ M_2^{\ord'}(Np^\infty),\\ [\mathrm{Eis}],\ \Fbb^{\et}_{\ord}
\end{gathered}
$ & Ordinary inverse-limit etale cohomology, the $U'_p$-ordinary projector, Ohta's map, the ordinary modular-form module, and their Eisenstein parts. The proof uses the inverse image of the ordinary Eisenstein family (with its $c_\circ$-modification) to construct finite-level integral etale classes. & Proof of Proposition~\ref{propOrdinaryEtaleClassEis}.\\ 

 \end{longtable} \endgroup 

 \begin{figure}[!htbp] \centering \resizebox{0.98\textwidth}{!}{\begin{tikzpicture}[ >=stealth, box/.style={draw,rounded corners,align=center,inner sep=5pt, text width=3.45cm,minimum height=1.20cm,font=\scriptsize}, lab/.style={fill=white,inner sep=1pt,font=\scriptsize,align=center} ] \node[box] (analytic) at (0,0) {Schwartz data and Fourier transform\\$E_s^{(k)},E_s^{(k),'}\ \longrightarrow\ F,\widetilde E$}; \node[box] (variants) at (5,0) {finite averages\\$G_{Np^r},H_{Np^r}$\\Definitions~\ref{defnModifiedKatoEisTame}, \ref{defnHEiseinsteinSeries}}; \node[box] (families) at (10,0) {$p$-depleted distributions\\${\bf G}_N^{[p]},{\bf H}_N^{[p]}$\\Proposition~\ref{prop, Eisenstein-family}}; \node[box] (dr) at (0,-2.8) {de Rham and Betti realizations\\$F^{\dR},F^B$ (and $G,H$)\\Proposition~\ref{propEisensteinClassRational}}; \node[box] (ratet) at (0,-5.6) {rational geometric realization\\$F^{\et}$; cyclotomic action\\Proposition~\ref{propGaloisActionEisenstein}}; \node[box] (ordinary) at (5,-2.8) {$c_\circ$-modification and ordinary transform\\integral residues, $U_p=1$\\Lemma~\ref{lemConstantTermIntegrality}}; \node[box] (ordet) at (5,-5.6) {ordinary integral geometric class\\$\cF_{\ord}^{\et}$\\Proposition~\ref{propOrdinaryEtaleClassEis}}; \node[box] (geomet) at (10,-5.6) {general integral geometric class\\$\cF^{\et}(\alpha,\beta)$\\Theorem~\ref{thmConstructionEisensteinClasses}}; \node[box] (absolute) at (5,-8.4) {ordinary absolute lift\\$U_p=1$ characterizes the lift\\Proposition~\ref{propAbsoluteEisensteinOrdinary}}; \node[box] (final) at (10,-8.4) {absolute classes for $p\mid M$\\equivariance and distribution\\$\cF^{\et},\cG^{\et},\cH^{\et}$}; \draw[->] (analytic) -- (variants); \draw[->] (variants) -- (families); \draw[->] (analytic) -- (dr); \draw[->] (variants) -- (ordinary); \draw[->] (dr) -- (ratet); \draw[->] (dr) -- (ordinary); \draw[->] (ordinary) -- node[lab,right]{Ohta's map\\and integrality} (ordet); \draw[->] (ordet) -- node[lab,above=24pt]{translation} (geomet); \draw[->,dashed] (ratet) -- node[lab,above=24pt]{comparison} (ordet); \draw[->] (ordet) -- (absolute); \draw[->] (absolute) -- node[lab,above=24pt]{translate\\and average} (final); \draw[->,dashed] (final) -- node[lab,right]{geometric\\restriction} (geomet);
\end{tikzpicture}}

\vspace{1.2em}
\resizebox{0.98\textwidth}{!}{\begin{tikzpicture}[
>=stealth, box/.style={draw,rounded corners,align=center,inner sep=5pt, text width=3.65cm,minimum height=1.25cm,font=\scriptsize}, lab/.style={fill=white,inner sep=1pt,font=\scriptsize,align=center} ] \node[box] (sections) at (0,0) {factorizable Schwartz data\\central-character sections\\$f_{\phi,s;\chi}=\prod_\ell f_{\phi_\ell,s;\chi}$}; \node[box] (rs) at (5.4,0) {unfolding and factorization\\$\zfrk_f=\prod_\ell\zfrk_\ell$\\Lemma~\ref{lemFactorizationOfGlobalIntegral}}; \node[box] (local) at (10.8,0) {newvector and stabilized integrals\\local $L$-factors and volume factors\\Corollary~\ref{corCalculationNewVectoRankinSelberg};\\Proposition~\ref{propZetaNormRelations}}; \node[box] (tests) at (10.8,-3) {small-cell functions and\\stabilizations / depletion\\$\Phi_\ell^{r_\gamma},v_\ell^{[\gamma]}$}; \node[box] (hecke) at (0,-3) {cyclic Hecke module $\Scal$\\and spherical Schwartz action\\Proposition~\ref{propCyclicityHeckeAlgebra};\\Lemma~\ref{lemSchwartzSphericalAction}}; \node[box] (norm) at (5.4,-3) {Hecke-polynomial norm relation\\$\Norm_U^{U^1(\ell^{r_\gamma})}(x^{[\gamma]})$\\$=P_{[\gamma]}(\ell^{-1/2})x^\circ$\\Proposition~\ref{propHeckeNormRelations}}; \draw[->] (sections) -- (rs); \draw[->] (rs) -- (local); \draw[->] (tests) -- (local); \draw[->] (hecke) -- (norm); \draw[->] (tests) -- (norm); \draw[->] (local) -- node[lab,pos=.5]{identify the polynomial} (norm); \end{tikzpicture}} \caption{Construction and logical dependencies in the Eisenstein section. The upper diagram separates rational comparison from the ordinary construction of integral classes and its absolute lift; dashed arrows record compatibility. For exact order prime to $p$, Theorem~\ref{thmConstructionEisensteinClasses} constructs the geometric integral class directly via the Faltings map. The lower diagram shows the two inputs to the Hecke norm relation: local Rankin--Selberg calculations and cyclicity of the spherical Hecke module. Lemma~\ref{lemFactorizationEisensteinTheta} extends the Rankin--Selberg branch to the conjugation-invariant Eisenstein theta case.} \label{figEisensteinNotationRoadmap} \end{figure}
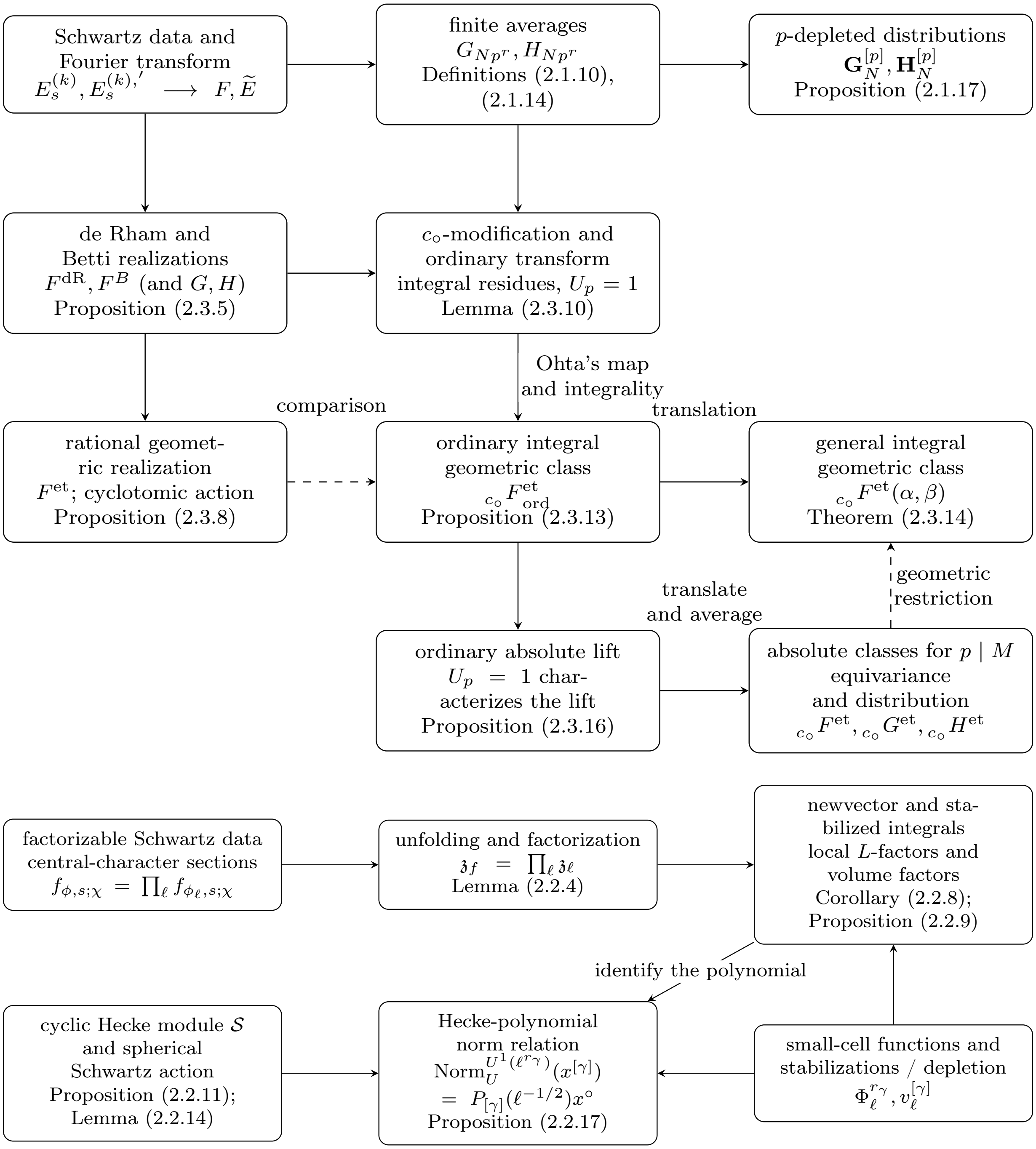 

 \clearpage 

 \clearpage 

 \section{The Euler system} \label{secEulerSystem} In this section we construct an Euler system for the Galois representation associated to an elliptic newform over an imaginary quadratic field. The construction uses the absolute \'etale theta classes and Eisenstein classes of the preceding sections. 

 \subsection{Universal Eisenstein--theta classes} In this subsection we introduce a hybrid of the \'etale theta class and the \'etale Eisenstein class. Kato \cite{katoPadicHodgeThoery2004} constructed his Euler system from the cup product of two \'etale Eisenstein classes; our construction replaces one of the Eisenstein classes with a theta class. 

 \subsubsection{Definitions and properties} 

 Throughout this section, $M$ is prime to $p$, and $\Delta_{\Kcal}$ denotes the absolute discriminant used in the preceding sections. For a compact open subgroup $U\subseteq\GL_2(\hat{\Z})$, we use the affine surface \[
S(U)\defeq Y(U)\times_{\Q}Y^1(\Delta_{\Kcal} p).
\] Thus both factors of $S(U)$ are affine curves. The natural open immersion $\iota:S(U)\hookrightarrow\Sigma(U)=X(U)\times_{\Q}X^1(\Delta_{\Kcal} p)$ is induced by $Y(U)\hookrightarrow X(U)$ and $Y^1(\Delta_{\Kcal} p)\hookrightarrow X^1(\Delta_{\Kcal} p)$. For $s\geq1$, put \[
Y^1(M)_s\defeq Y\begin{pmatrix}1+Mp^s\hat{\Z}&p^s\hat{\Z}\\Mp^s\hat{\Z}&\hat{\Z}\end{pmatrix},
\qquad S^1(M)_s\defeq Y^1(M)_s\times_{\Q}Y^1(\Delta_{\Kcal} p).
\] We also write $S^1(L)=Y^1(L)\times_{\Q}Y^1(\Delta_{\Kcal} p)$. 

 \begin{defn}[Hybrid Eisenstein--Theta classes]\label{defnTwistedHybridClasses} Let $M,s\geq1$ with $p\nmid M$. Fix an integer $c_\circ$ coprime to $6M\Delta_{\Kcal} p$, and let $\Nfrk$ be an integral ideal of $\Ocal_\Kcal$ coprime to $Mp c_\circ$. Put $N_{\Nfrk}=\Delta_{\Kcal}N_{\Kcal/\Q}(\Nfrk)$ and $N=\mathrm{lcm}(M,N_{\Nfrk})$, so that $p\nmid N$ and $(c_\circ,6Np)=1$. For fractional ideals $\cfrk,\cfrk'$ coprime to $\Nfrk\pfrk$, an integer $r\geq1$, and $m=\max(r,s)$, define \[
\prescript{\cfrk'}{\cfrk,c_\circ}{G\Theta}_{\Nfrk\pfrk^r,Mp^s}
\defeq (\pi_{Np^m/Mp^s})_*
\left(\pi_m^*\prescript{\cfrk'}{\cfrk}{\bm{\theta}}^{\abs}_{\Nfrk\pfrk^r,m}
\cup p_1^*(\pi'_m)^*\prescript{}{c_\circ}{G}^{\et}_{Np^m}(1,0;1)\right).
\] Here the common source is $S^1(N)_m$, $p_1$ is its first projection, and the maps are \[
\pi_m:S^1(N)_m=S\begin{pmatrix}1+Np^m\hat{\Z}&p^m\hat{\Z}\\Np^m\hat{\Z}&\hat{\Z}\end{pmatrix}
\longrightarrow\Sigma\begin{pmatrix}1+N_{\Nfrk}p^r\hat{\Z}&\hat{\Z}\\N_{\Nfrk}p^m\hat{\Z}&\hat{\Z}\end{pmatrix},
\] \[
\pi'_m:Y^1(N)_m=Y\begin{pmatrix}1+Np^m\hat{\Z}&p^m\hat{\Z}\\Np^m\hat{\Z}&\hat{\Z}\end{pmatrix}
\longrightarrow Y\begin{pmatrix}1+Np^m\hat{\Z}&p^m\hat{\Z}\\N\hat{\Z}&\hat{\Z}\end{pmatrix},
\] \[
\pi_{Np^m/Mp^s}:S^1(N)_m\longrightarrow S^1(M)_s.
\] The first map includes the open immersion into the compact surface and the tame forgetful map from level $N$ to $N_{\Nfrk}$, and the remaining maps are the natural forgetful maps. Since the theta and Eisenstein factors have degrees $2$ and $1$ and both have Tate twist $1$, we have \[
\prescript{\cfrk'}{\cfrk,c_\circ}{G\Theta}_{\Nfrk\pfrk^r,Mp^s}
\in\Hrm^3_{\et}(S^1(M)_s/\Kcal[\Nfrk\pfrk^r],\Zp(2)).
\] For a character $\tau:\Gal(\Kcal[\pfrk]/\Kcal)\to\Ocal^\times$, replacing $\prescript{\cfrk'}{\cfrk}{\bm{\theta}}^{\abs}$ with $\prescript{\tau}{\cfrk}{\bm{\theta}}^{\abs}$ in the defining formula for $G\Theta$ gives \[
\prescript{\tau}{\cfrk,c_\circ}{G\Theta}_{\Nfrk\pfrk^r,Mp^s}
\in\Hrm^3_{\et}(S^1(M)_s/\Kcal[\Nfrk\pfrk^r],\Ocal(2)).
\] \end{defn} 

 \begin{rmq} The $\tau$-classes are obtained using the fixed linear combination of auxiliary theta classes defining $\vartheta^{\et,-1}_{\pfrk}(\tau)$ in Definition~\ref{defnInverseBranchWithCharacter}. All constructions below are linear in that auxiliary theta factor. Consequently, statements for the individual $\cfrk'$-classes also hold for their specified $\tau$-linear combinations. \end{rmq} 

 \begin{rmq}[Changing the level structure]\label{rmqChangeOfLevelStructureForHybridClasses} The level structure \[
S^1(M)_s=S\begin{pmatrix}1+Mp^s\hat{\Z}&p^s\hat{\Z}\\Mp^s\hat{\Z}&\hat{\Z}\end{pmatrix}
\] is chosen for its similarity with Kato's Euler system (see Section~\ref{subsecComparisonwithKato}). One can also work at $\Gamma^1(Mp^s)$-level, on $S^1(Mp^s)$. Let $\pi^\circ_{Mp^s}:S^1(M)_s\to S^1(Mp^s)$ and $\pi^\circ_{Np^m/Mp^s}:S^1(Np^m)\to S^1(Mp^s)$ be the natural forgetful maps. Then \begin{equation}\label{eqnDescendedEisThetaClass}
(\pi^\circ_{Mp^s})_*\prescript{\cfrk'}{\cfrk,c_\circ}{G\Theta}_{\Nfrk\pfrk^r,Mp^s}
=\prescript{\cfrk'}{\cfrk,c_\circ}{F\Theta}_{\Nfrk\pfrk^r,Mp^s},
\end{equation} where \[
\prescript{\cfrk'}{\cfrk,c_\circ}{F\Theta}_{\Nfrk\pfrk^r,Mp^s}
\defeq\frac1N(\pi^\circ_{Np^m/Mp^s})_*
\left(\prescript{\cfrk'}{\cfrk}{\bm{\theta}}^{\abs}_{\Nfrk\pfrk^r,m}
\cup p_1^*\prescript{}{c_\circ}{F}^{\et}_{\ord}(1/Np^m)\right).
\] In this formula the theta class is first pulled back to $S^1(Np^m)$, and $\prescript{}{c_\circ}{F}^{\et}_{\ord}$ is the absolute class associated with Definition~\ref{defnOrdinaryEisSeries}. Equation~\eqref{eqnDescendedEisThetaClass} follows from the projection formula and Equation~\eqref{eqnComparisonOrdinaryEisWithG}. \end{rmq} 

 We make explicit the absolute \'etale Fourier transform used for the auxiliary hybrid classes. Let $\Ocal_N=\Ocal[\zeta_N]$, with the roots of unity viewed as coefficient scalars through the fixed $p$-adic embedding. For $p\nmid a$, put \begin{equation}\label{eqnAbsoluteEtaleHSectionFive}
\prescript{}{c_\circ}{H}^{\et}_{Np^m}(a,b;c)
\defeq\frac1N\sum_{c'\in\Z/N\Z}\ebf_f(-cc'/N)\,
\prescript{}{c_\circ}{G}^{\et}_{Np^m}(a,b;c')
\in\Hrm^1_{\et}(Y(U_{m,m}(N))/\Q,\Ocal_N(1)),
\end{equation} where $U_{m,m}(N)$ is as in Equation~\eqref{eqnLevelSubgroupUrs} and the $G^{\et}$-classes are the absolute \'etale classes. For $b=0$, the invariance of the defining sum gives its descent to \[
B_m\defeq Y\begin{pmatrix}1+Np^m\hat{\Z}&p^m\hat{\Z}\\N\hat{\Z}&\hat{\Z}\end{pmatrix},
\] the target of $\pi'_m$. The same symbols denote these descended classes. Since $p\nmid N$, this Fourier transform is integral over $\Ocal_N$. 

 \begin{defn}\label{defnTwistedHybridClassesHVariant} With the notation of Definition~\ref{defnTwistedHybridClasses} and Equation~\eqref{eqnAbsoluteEtaleHSectionFive}, define \[
\prescript{\cfrk'}{\cfrk,c_\circ}{H\Theta}_{\Nfrk\pfrk^r,Mp^s}
\defeq(\pi_{Np^m/Mp^s})_*
\left(\pi_m^*\prescript{\cfrk'}{\cfrk}{\bm{\theta}}^{\abs}_{\Nfrk\pfrk^r,m}
\cup p_1^*(\pi'_m)^*\prescript{}{c_\circ}{H}^{\et}_{Np^m}(1,0;1)\right)
\] \[
\prescript{\cfrk'}{\cfrk,c_\circ}{H\Theta}_{\Nfrk\pfrk^r,Mp^s}\in\Hrm^3_{\et}(S^1(M)_s/\Kcal[\Nfrk\pfrk^r],\Ocal_N(2)).
\] Replacing the theta factor by its $\tau$-linear combination defines $\prescript{\tau}{\cfrk,c_\circ}{H\Theta}_{\Nfrk\pfrk^r,Mp^s}$ over the same coefficient ring. \end{defn} 

 We analyze the $G\Theta$-classes below. The corresponding properties for $H\Theta$ follow by applying the fixed Fourier formula~\eqref{eqnAbsoluteEtaleHSectionFive} to the same construction with Eisenstein factor $\prescript{}{c_\circ}{G}^{\et}_{Np^m}(1,0;c')$. These auxiliary variants will simplify the tame norm relations. 

 \begin{prop}\label{propTraceCompatibleHybrid} With the notation of Definition~\ref{defnTwistedHybridClasses}, for $s>1$ we have \[
(\pi_{Mp^s/Mp^{s-1}})_*
\prescript{\cfrk'}{\cfrk,c_\circ}{G\Theta}_{\Nfrk\pfrk^r,Mp^s}
=
\prescript{\cfrk'}{\cfrk,c_\circ}{G\Theta}_{\Nfrk\pfrk^r,Mp^{s-1}}.
\] \end{prop} 

 \begin{proof} If $r\geq s$, the common level for both factors of the classes is $S^1(N)_r$. The result then follows from \[
\pi_{Mp^s/Mp^{s-1}}\circ\pi_{Np^r/Mp^s}
=\pi_{Np^r/Mp^{s-1}}.
\] 

 Suppose now that $s>r$. For $t=s-1,s$, put \[
\begin{aligned}
K_t&=
\begin{pmatrix}
1+Np^t\hat{\Z}&p^t\hat{\Z}\\
Np^t\hat{\Z}&\hat{\Z}
\end{pmatrix},\\
A_{r,t}&=
\begin{pmatrix}
1+Np^r\hat{\Z}&\hat{\Z}\\
Np^t\hat{\Z}&\hat{\Z}
\end{pmatrix},\\
L_s&=
\begin{pmatrix}
1+Np^s\hat{\Z}&p^s\hat{\Z}\\
Np^{s-1}\hat{\Z}&\hat{\Z}
\end{pmatrix},
\qquad
B_t=
Y\begin{pmatrix}
1+Np^t\hat{\Z}&p^t\hat{\Z}\\
N\hat{\Z}&\hat{\Z}
\end{pmatrix}.
\end{aligned}
\] The matrix descriptions of the compact open subgroups are understood to be intersected with $\GL_2(\hat{\Z})$. For every compact open subgroup $U$, write $p_1:S(U)\to Y(U)$ for the first projection. 

 The inclusions $K_s\subseteq L_s\subseteq K_{s-1}$ define the forgetful maps \[
S(K_s)\xrightarrow{\pi^0}S(L_s)
\xrightarrow{\pi^1}S(K_{s-1}).
\] We use the same symbols for the corresponding maps on the first modular-curve factors. Define the following forgetful maps by the indicated inclusions of compact open subgroups: \[
\begin{aligned}
a_t&:S(K_t)\longrightarrow S(A_{r,t})
                         &&(t=s-1,s),\\
a_L&:S(L_s)\longrightarrow S(A_{r,s-1}),\\
q&:S(A_{r,s})\longrightarrow S(A_{r,s-1}),\\
b_t&:Y(K_t)\longrightarrow B_t
                         &&(t=s-1,s),\\
b_L&:Y(L_s)\longrightarrow B_s,\\
\beta&:B_s\longrightarrow B_{s-1}.
\end{aligned}
\] All these maps are induced by the identity on the upper half-plane, and the maps between surfaces act as the identity on the auxiliary factor $Y^1(\Delta_{\Kcal} p)$. They satisfy \[
q\circ a_s=a_L\circ\pi^0,\qquad
a_L=a_{s-1}\circ\pi^1,\qquad
b_s=b_L\circ\pi^0,\qquad
\beta\circ b_L=b_{s-1}\circ\pi^1.
\] 

 The two squares used below are \[
\begin{tikzcd}
S(K_s)\arrow[r,"\pi^0"]\arrow[d,"a_s"']
&S(L_s)\arrow[d,"a_L"]\\
S(A_{r,s})\arrow[r,"q"']
&S(A_{r,s-1})
\end{tikzcd}
\qquad
\begin{tikzcd}
Y(L_s)\arrow[r,"\pi^1"]\arrow[d,"b_L"']
&Y(K_{s-1})\arrow[d,"b_{s-1}"]\\
B_s\arrow[r,"\beta"']
&B_{s-1}.
\end{tikzcd}
\] Both are Cartesian: the defining subgroups intersect as indicated, and the induced maps on coset spaces are bijections. The second square remains Cartesian after taking its product with $Y^1(\Delta_{\Kcal} p)$. We base change these diagrams to $\Kcal[\Nfrk\pfrk^r]$ when taking the cohomology of the hybrid classes. 

 For $t=s-1,s$, let $\theta_t$ be the restriction of $\prescript{\cfrk'}{\cfrk}{\bm{\theta}}^{\abs}_{\Nfrk\pfrk^r,t}$ to $S(A_{r,t})$, and put \[
E_t=\prescript{}{c_\circ}{G}^{\et}_{Np^t}(1,0;1)
\in\Hrm^1_{\et}(B_t/\Q,\Zp(1)).
\] The trace relation for theta classes states that \[
q_*\theta_s=\theta_{s-1}.
\] It holds for geometric classes by Lemma~\ref{lemTwistedThetaTraceCompatible}, and for their absolute lifts by uniqueness in Proposition~\ref{propAbsoluteTwistedClasses}. 

 The identity $b_s=b_L\circ\pi^0$ writes the class on $S(K_s)$ defining the hybrid class as \[
a_s^*\theta_s\cup p_1^*b_s^*E_s
=
a_s^*\theta_s\cup(\pi^0)^*p_1^*b_L^*E_s.
\] Base change in the first Cartesian square gives $(\pi^0)_*a_s^*\theta_s=a_L^*q_*\theta_s$. The projection formula therefore yields \[
(\pi^0)_*
\left(a_s^*\theta_s\cup(\pi^0)^*p_1^*b_L^*E_s\right)
=
a_L^*\theta_{s-1}\cup p_1^*b_L^*E_s.
\] 

 The distribution relation of Proposition~\ref{propDistributionRelationF}, applied to the defining sums for $G^{\et}$, gives \[
\beta_*E_s=E_{s-1}.
\] Base change in the second Cartesian square, with the auxiliary factor included, consequently gives \[
(\pi^1)_*p_1^*b_L^*E_s
=p_1^*b_{s-1}^*\beta_*E_s
=p_1^*b_{s-1}^*E_{s-1}.
\] Since $a_L=a_{s-1}\circ\pi^1$, another application of the projection formula gives \[
(\pi^1)_*
\left(a_L^*\theta_{s-1}\cup p_1^*b_L^*E_s\right)
=
a_{s-1}^*\theta_{s-1}\cup p_1^*b_{s-1}^*E_{s-1}.
\] 

 Finally, push forward to $S^1(M)_{s-1}$ and use \[
\pi_{Mp^s/Mp^{s-1}}\circ\pi_{Np^s/Mp^s}
=
\pi_{Np^{s-1}/Mp^{s-1}}\circ\pi^1\circ\pi^0.
\] \end{proof} 

 The hybrid classes are CM in the second factor in the following sense. 

 \begin{lem}\label{lemEisensteinThetaAreCM} For every prime $\ell$ inert in $\Kcal$ with $\ell\nmid\Delta_{\Kcal} p$, we have \[
(1\boxtimes T_\ell)\prescript{\cfrk'}{\cfrk,c_\circ}{G\Theta}_{\Nfrk\pfrk^r,Mp^s}=0.
\] \end{lem} \begin{proof} The second theta factor belongs to the CM part of $\Hrm^1_{\et}(X^1(\Delta_{\Kcal} p)/\Qbar,\Zp)$, and is annihilated by $T_\ell$ for every such $\ell$. The absolute lifting construction of Proposition~\ref{propAbsoluteTwistedClasses} is equivariant for these second-factor correspondences, so the absolute theta class is likewise annihilated by $1\boxtimes T_\ell$. All level changes act on the first factor and therefore commute with this correspondence, even when $\ell$ divides $M$ or $N$. For a class $C$ on the product and an Eisenstein class $E$ on its first factor, the projection formula gives \[
(1\boxtimes T_\ell)(C\cup p_1^*E)=((1\boxtimes T_\ell)C)\cup p_1^*E = 0
\] \end{proof} 

 \subsection{The universal Euler system along the \texorpdfstring{$\pfrk$}{p}-tower}\label{subsecESAlongptower} 

 In this subsection, we construct the first of the two Euler systems announced in the introduction. Its $p$-adic variation is along the $\pfrk$-tower of ray class fields $\Kcal[\Nfrk\pfrk^r]$, $r\geq1$: we do not add yet the cyclotomic variable to the theta series, and we work with the twisted theta classes $\prescript{\cfrk'}{\cfrk}{\bm{\theta}}^{\abs}_{\Nfrk\pfrk^r,m}$ of Definition~\ref{defnTwistedThetaClasses}, \textit{via} the hybrid Eisenstein--Theta classes $\prescript{\cfrk'}{\cfrk,c_\circ}{G\Theta}_{\Nfrk\pfrk^r,Mp^s}$ of Definition~\ref{defnTwistedHybridClasses}. 

 The construction is organized as follows. We first review the formalism of the $p$-adic \'etale Abel--Jacobi map, which converts the degree $3$ hybrid classes into Galois cohomology classes; we call the latter \textit{zeta elements}. We then analyze the K\"unneth decomposition: the zeta elements take values in the CM part of the cohomology of the auxiliary curve $Y^1(\Delta_{\Kcal}p)$, and by projecting onto a suitable line we view them as classes with values in the cohomology of the single modular curve $Y^1(M)_s$, twisted by a Hecke character. The norm relations are then established in two steps: along the $\pfrk$-tower, where they are inherited from the trace relations of the theta classes, and at the tame primes, where they are reduced to the local Rankin--Selberg calculations of Subsection~\ref{subsecHeckeNormRelations}. We finally pass to infinite level and compare the resulting construction with Kato's. 

 Throughout this subsection, the subscript $\Nfrk\pfrk^r$ of a class always denotes the ray class modulus: a class indexed by $\Nfrk\pfrk^r$ is defined over $\Kcal[\Nfrk\pfrk^r]$. 

 \subsubsection{The $p$-adic Abel--Jacobi map}\label{subsectionAbelJacobi} 

 In order to define the Eisenstein--Theta zeta elements, we recall the formalism of \'etale Abel--Jacobi maps, following \cite{nekovar1998padic}. 

 Let $Y$ be a smooth variety over a number field $F$, let $Y_{\Qbar}=Y\times_F\Spec(\Qbar)$, and let $\Fcal$ be a lisse $p$-adic sheaf on $Y$. All the \'etale and Galois cohomology groups appearing below are continuous cohomology groups. Recall the Hochschild--Serre spectral sequence \[
E_2^{i,j}=\Hrm^i\bigl(G_F,\Hrm^j_{\et}(Y_{\Qbar},\Fcal)\bigr)
\Longrightarrow\Hrm^{i+j}_{\et}(Y,\Fcal).
\] We denote by $F^\bullet$ the induced filtration on the absolute cohomology groups $\Hrm^n_{\et}(Y,\Fcal)$, and we put \[
\Hrm^n_{\et}(Y,\Fcal)_0
\defeq\ker\bigl(\Hrm^n_{\et}(Y,\Fcal)\longrightarrow\Hrm^n_{\et}(Y_{\Qbar},\Fcal)\bigr)
=F^1\Hrm^n_{\et}(Y,\Fcal).
\] We refer to the elements of $\Hrm^n_{\et}(Y,\Fcal)_0$ as the \textit{null-homologous} classes. 

 Since the prime $p$ under consideration is odd, we have $\operatorname{cd}_p(G_F)=2$. The same vanishing above degree $2$ holds for continuous cohomology with the finite-type $p$-adic coefficient modules considered here. It can be deduced from the result with finite coefficient modules: the transition maps on $\Hrm^2$ are surjective, so that the possible derived inverse limit term vanishes. Consequently, no differential enters $E_2^{1,n-1}$, and all the outgoing differentials land in a column of index at least $3$; we deduce that $E_\infty^{1,n-1}=E_2^{1,n-1}$. Passing to the quotient by $F^2$ therefore defines the \'etale Abel--Jacobi map \begin{equation}\label{eqnAbelJacobi}
\AJ_{\et}:\Hrm^n_{\et}(Y,\Fcal)_0
\longrightarrow F^1/F^2
=\Hrm^1\bigl(G_F,\Hrm^{n-1}_{\et}(Y_{\Qbar},\Fcal)\bigr).
\end{equation} 

 We now record the functoriality properties of $\AJ_{\et}$ that will be used in what follows. Let $f:Y\to X$ be a morphism of smooth varieties over $F$, and let $c\in\Hrm^n_{\et}(X,\Fcal)_0$. Then the pull-back $f^*c$ belongs to $\Hrm^n_{\et}(Y,f^*\Fcal)_0$, and functoriality of the Hochschild--Serre spectral sequence gives \[
\AJ_{\et}(f^*c)=f^*\AJ_{\et}(c).
\] The same construction shows that $\AJ_{\et}$ commutes with the trace maps used below. 

 We also analyze the behavior of $\AJ_{\et}$ under change of the base field. Let $K/F$ be a finite extension, and let $B_K^F:Y_K\to Y$ be the base change map. Functoriality of the Hochschild--Serre spectral sequence gives a commutative diagram \[
\begin{tikzcd}
\Hrm^i(G_F,\Hrm^j_{\et}(Y_{\Qbar},\Fcal))\arrow[r,Rightarrow]\arrow[d,"\Res_K^F"]&\Hrm^{i+j}_{\et}(Y,\Fcal)\arrow[d,"(B_K^F)^*"]\\
\Hrm^i(G_K,\Hrm^j_{\et}(Y_{\Qbar},\Fcal))\arrow[r,Rightarrow]&\Hrm^{i+j}_{\et}(Y_K,\Fcal).
\end{tikzcd}
\] We deduce that \begin{equation}\label{eqnAJBaseChange}
\Res_K^F\circ\AJ_{\et}=\AJ_{\et}\circ(B_K^F)^*.
\end{equation} Similarly, if $\Cores_F^K:\Hrm^1(G_K,-)\to\Hrm^1(G_F,-)$ denotes the corestriction map, we have the trace version \begin{equation}\label{eqnAJCores}
\Cores_F^K\circ\AJ_{\et}=\AJ_{\et}\circ(B_K^F)_*.
\end{equation} We note that $\Cores_F^K\circ\Res_K^F=[K:F]$, whereas, when $K/F$ is Galois, the composition in the other order is \[\sum_{\sigma\in\Gal(K/F)}\sigma_*.\] 

 We conclude this subsection by recording the compatibility of the Abel--Jacobi map with the Galois action. 

 \begin{lem}\label{lemCommutationOfAbelJacobiWithGalois} Let $F/F'$ be a finite Galois extension of number fields, let $Y'$ be a smooth variety over $F'$, and put $Y=Y'\times_{F'}F$. Suppose that $\Fcal$ descends to $Y'$, and set $T=\Hrm^{n-1}_{\et}(Y_{\Qbar},\Fcal)$. For $\sigma\in G_{F'}$, write $\sigma^*$ for its induced action on the absolute cohomology of $Y$. Then the diagram \[
\begin{tikzcd}
\Hrm^n_{\et}(Y,\Fcal)_0\arrow[r,"\AJ_{\et}"]\arrow[d,"\sigma^*"]&\Hrm^1(F,T)\arrow[d,"\sigma_*"]\\
\Hrm^n_{\et}(Y,\Fcal)_0\arrow[r,"\AJ_{\et}"]&\Hrm^1(F,T)
\end{tikzcd}
\] commutes, where $\sigma_*$ acts on cocycles by $c(g)\mapsto\sigma c(\sigma^{-1}g\sigma)$. \end{lem} \begin{proof} This is simply the functoriality of the Hochschild--Serre spectral sequence with respect to the indicated automorphism and the corresponding action on the coefficients. \end{proof} 

 \subsubsection{Eisenstein--Theta universal zeta elements} 

 In this subsection, we apply the Abel--Jacobi map to the hybrid Eisenstein--Theta classes of Definition~\ref{defnTwistedHybridClasses}. We first observe that these classes are automatically null-homologous. Indeed, both factors of the surface $S^1(M)_s$ are affine curves, whose geometric $p$-adic cohomology is torsion-free and concentrated in degrees $0$ and $1$. The K\"unneth formula therefore implies \( \Hrm^3_{\et}(S^1(M)_s/\Qbar,\Zp(2))=0, \) so that every degree $3$ hybrid class lies in the kernel of the restriction map to geometric cohomology. We will use this fact tacitly in the following definition. 

 \begin{defn}\label{defnTraceCompatibleZeta} With the notation of Definition~\ref{defnTwistedHybridClasses}, we define the \textit{zeta elements} \[
\prescript{\cfrk'}{\cfrk,c_\circ}{Z}_{\Nfrk\pfrk^r,Mp^s}
\defeq\AJ_{\et}\left(\prescript{\cfrk'}{\cfrk,c_\circ}{G\Theta}_{\Nfrk\pfrk^r,Mp^s}\right)
\in\Hrm^1\bigl(\Kcal[\Nfrk\pfrk^r],\Hrm^2_{\et}(S^1(M)_s/\Qbar,\Zp(2))\bigr).
\] Similarly, for a character $\tau:\Gal(\Kcal[\pfrk]/\Kcal)\to\Ocal^\times$, we define \[
\prescript{\tau}{\cfrk,c_\circ}{Z}_{\Nfrk\pfrk^r,Mp^s}
\defeq\AJ_{\et}\left(\prescript{\tau}{\cfrk,c_\circ}{G\Theta}_{\Nfrk\pfrk^r,Mp^s}\right)
\in\Hrm^1\bigl(\Kcal[\Nfrk\pfrk^r],\Hrm^2_{\et}(S^1(M)_s/\Qbar,\Ocal(2))\bigr).
\] When $\tau$ is the trivial character, we omit it from the notation, as usual. We also define the \textit{auxiliary} zeta elements \[
\prescript{\cfrk'}{\cfrk,c_\circ}{Z}^{\aux}_{\Nfrk\pfrk^r,Mp^s}
\defeq\AJ_{\et}\left(\prescript{\cfrk'}{\cfrk,c_\circ}{H\Theta}_{\Nfrk\pfrk^r,Mp^s}\right)
\in\Hrm^1\bigl(\Kcal[\Nfrk\pfrk^r],\Hrm^2_{\et}(S^1(M)_s/\Qbar,\Ocal_N(2))\bigr),
\] and, replacing the theta factor by the $\tau$-linear combination, the classes $\prescript{\tau}{\cfrk,c_\circ}{Z}^{\aux}_{\Nfrk\pfrk^r,Mp^s}$. \end{defn} 

 \begin{rmq} We note that, by Equation~\eqref{eqnAbsoluteEtaleHSectionFive}, the auxiliary zeta elements are the fixed $\Ocal_N$-linear combinations of the zeta elements formed with the Eisenstein factors $\prescript{}{c_\circ}{G}^{\et}_{Np^m}(1,0;c')$, for $c'\in\Z/N\Z$. \end{rmq} 

 The following Lemma records the compatibility of the zeta elements along the tower of modular curves $Y^1(M)_s$. 

 \begin{lem}\label{lemZetaTraceCompatibleZeta} For $s>1$, we have \[
(\pi_{Mp^s/Mp^{s-1}})_*\prescript{\cfrk'}{\cfrk,c_\circ}{Z}_{\Nfrk\pfrk^r,Mp^s}
=\prescript{\cfrk'}{\cfrk,c_\circ}{Z}_{\Nfrk\pfrk^r,Mp^{s-1}}.
\] \end{lem} \begin{proof} This is a consequence of Proposition~\ref{propTraceCompatibleHybrid} and of the compatibility of $\AJ_{\et}$ with finite \'etale traces recalled in Subsection~\ref{subsectionAbelJacobi}. \end{proof} 

 We now analyze the second K\"unneth factor of the zeta elements. In view of Lemma~\ref{lemEisensteinThetaAreCM}, one expects the zeta elements to take values in the CM part of the cohomology of the auxiliary curve $Y^1(\Delta_{\Kcal}p)$. The following Lemma makes this precise, by constructing the CM-valued \textit{lift} of the zeta elements. 

 \begin{lem}\label{lemZetaElementIsCMSecondFactor} Put \[
\CM_0\defeq\bigcap_{\substack{\ell\nmid\Delta_{\Kcal} p\\\ell\text{ inert in }\Kcal}}\ker\left(T_\ell\mid\Hrm^1_{\et}(Y^1(\Delta_{\Kcal} p)/\Qbar,\Zp)\right).
\] The integral K\"unneth isomorphism identifies \[
\Hrm^2_{\et}(S^1(M)_s/\Qbar,\Zp(2))
\simeq\Hrm^1_{\et}(Y^1(M)_s/\Qbar,\Zp(2))\otimes_{\Zp}\Hrm^1_{\et}(Y^1(\Delta_{\Kcal} p)/\Qbar,\Zp).
\] Under this identification, we have \[
\prescript{\cfrk'}{\cfrk,c_\circ}{Z}_{\Nfrk\pfrk^r,Mp^s}
\in\Hrm^1\bigl(\Kcal[\Nfrk\pfrk^r],\Hrm^1_{\et}(Y^1(M)_s/\Qbar,\Zp(2))\otimes_{\Zp}\CM_0\bigr).
\] For a $\tau$-class, the lift can be constructed with second factor replaced by the rank one module \[
\CM_\tau=\Ocal b_\tau,\qquad b_\tau=\vartheta^{\et,-1}_\pfrk(\tau),
\] and analogously for the auxiliary classes after extension of scalars. \end{lem} \begin{proof} For a smooth affine geometric curve, the cohomology in degree $2$ vanishes and the groups in degrees $0$ and $1$ are free over $\Zp$. Hence the integral K\"unneth formula has no Tor terms, and only the summand $\Hrm^1\otimes\Hrm^1$ contributes in degree $2$. It remains to construct the lift. 

 Let $X_{\aux}=X^1(\Delta_{\Kcal} p)$ and define \[
C_{\aux}=\bigcap_{\substack{\ell\nmid\Delta_{\Kcal} p\\\ell\text{ inert in }\Kcal}}
\ker\left(T_\ell\mid\Hrm^1_{\et}(X_{\aux}/\Qbar,\Zp)\right).
\] Restriction to the open curve gives a map $C_{\aux}\to\CM_0$. Choose an auxiliary inert prime $\ell$ as in Lemma~\ref{lemAuxiliaryPrimesIfNeeded}, away from all the levels involved, and let $e=e_{T_\ell}$ be the integral idempotent of Theorem~\ref{thmAbsoluteTheta}. Hecke correspondences act on the geometric \'etale cohomology complex, so that this idempotent may be applied to geometric \'etale cohomology. Since $e$ kills the degree $0$ and degree $2$ cohomology of the compact curve, canonical truncation gives \[
eR\Gamma_{\et}(X_{\aux}/\Qbar,\Zp)
\simeq e\Hrm^1_{\et}(X_{\aux}/\Qbar,\Zp)[-1].
\] Because $e$ is the identity on $C_{\aux}$, we obtain an integral $G_\Q$-equivariant map in the derived category \[
C_{\aux}[-1]\longrightarrow R\Gamma_{\et}(X_{\aux}/\Qbar,\Zp).
\] 

 Restricting to the first factor (which is affine), taking the cup product with the absolute Eisenstein class, and applying the trace on the first factor, we obtain a class in \[
\Hrm^2\!\left(R\Gamma\!\left(G_{\Kcal[\Nfrk\pfrk^r]},
R\Gamma_{\et}(Y^1(M)_s/\Qbar,\Zp(2))\otimes_{\Zp}C_{\aux}\right)\right).
\] Its restriction to geometric cohomology in degree $2$ vanishes, because the first curve is affine. Its Hochschild--Serre edge map consequently lies in \[
\Hrm^1\bigl(\Kcal[\Nfrk\pfrk^r],\Hrm^1_{\et}(Y^1(M)_s/\Qbar,\Zp(2))\otimes_{\Zp}C_{\aux}\bigr).
\] Mapping $C_{\aux}$ to $\CM_0$ implies the existence of the claimed lift, and functoriality of the edge map identifies its image with $\AJ_{\et}(G\Theta)$. 

 For the $\tau$-variants, we start instead with $\Ocal b_\tau\subset C_{\aux}\otimes\Ocal$. This is a Galois-stable line by Equation~\eqref{eqnDefnInverseBranchGalois}. The same argument as above shows that there is a map $\Ocal b_\tau[-1]\to R\Gamma_{\et}(X_{\aux},\Ocal)$. Note that the class of Definition~\ref{defnBasicPullBackCompatibleTheta} already has second factor $b_\tau$, and that every subsequent correspondence acts on the first factor. We can then repeat the construction above, and we obtain the refined lift for the $\tau$-variant. We stress that we are not requiring the line $\Ocal b_\tau$ to be a direct summand of $C_{\aux}$. \end{proof} 

 Having the CM-valued lift at our disposal, we can now define the zeta elements with values in the cohomology of a single modular curve, twisted by a Hecke character. 

 \begin{defn}\label{defnCMProjectionOfZetaElements} Let $\CM_0$ be as in Lemma~\ref{lemZetaElementIsCMSecondFactor}, and let $I'_p$ be the inertia subgroup at the place of $\Kcal[p]$ selected by $\iota_p$. Let $\CM'_0$ be the maximal torsion-free $G_\Kcal$-quotient of $\CM_0$ on which $I'_p$ acts trivially. We define \[
\prescript{\cfrk'}{\cfrk,c_\circ}{\Zcal}_{\Nfrk\pfrk^r,Mp^s}
\in\Hrm^1\bigl(\Kcal[\Nfrk\pfrk^r],\Hrm^1_{\et}(Y^1(M)_s/\Qbar,\Zp(2))\otimes_{\Zp}\CM'_0\bigr)
\] as the image of the CM-valued lift of $\prescript{\cfrk'}{\cfrk,c_\circ}{Z}_{\Nfrk\pfrk^r,Mp^s}$ constructed in Lemma~\ref{lemZetaElementIsCMSecondFactor} under the projection $\CM_0\twoheadrightarrow\CM'_0$. 

 For a character $\tau:\Gal(\Kcal[\pfrk]/\Kcal)\to\Ocal^\times$, we use the refined lift of Lemma~\ref{lemZetaElementIsCMSecondFactor}, with \[
\chi_\tau=\omega_{\cyc}^{-1}\epsilon_{\pfrkbar}^{-1}\tau,
\qquad \CM_\tau=\Ocal b_\tau\simeq\Ocal(\chi_\tau),\qquad b_\tau\longmapsto1.
\] Thus $\CM_\tau$ is free of rank one, with the specified generator $b_\tau$. After extending scalars to $\Ocal$, the chosen basis therefore allows us to make the identification \[
\Hrm^1_{\et}(Y^1(M)_s/\Qbar,\Zp(2))\otimes_{\Zp}\CM_\tau
\simeq\Hrm^1_{\et}(Y^1(M)_s/\Qbar,\Ocal(1))(\epsilon_{\pfrk}\tau).\footnote{Indeed, we have $\varepsilon_{\cyc}\chi_\tau=\epsilon_{\pfrk}\tau$, because $\varepsilon_{\cyc}=\omega_{\cyc}\epsilon_{\cyc}
=\omega_{\cyc}\epsilon_{\pfrk}\epsilon_{\pfrkbar}$.}
\] We define \[
\prescript{\tau}{\cfrk,c_\circ}{\Zcal}_{\Nfrk\pfrk^r,Mp^s}
\in\Hrm^1\bigl(\Kcal[\Nfrk\pfrk^r],\Hrm^1_{\et}(Y^1(M)_s/\Qbar,\Ocal(1))(\epsilon_{\pfrk}\tau)\bigr)
\] as the image of its refined $\CM_\tau$-valued lift under this identification $\CM_\tau\simeq\Ocal(\chi_\tau)$. We define $\prescript{\cfrk'}{\cfrk,c_\circ}{\Zcal}^{\aux}_{\Nfrk\pfrk^r,Mp^s}$ and $\prescript{\tau}{\cfrk,c_\circ}{\Zcal}^{\aux}_{\Nfrk\pfrk^r,Mp^s}$ in a completely analogous fashion. \end{defn} 

 \subsubsection{The norm relations at $\pfrk$} 

 We now analyze the compatibility of the zeta elements along the $\pfrk$-tower. As for the theta classes themselves (see Lemma~\ref{lemGaloisTraceTwistedTheta}), the zeta elements are compatible under corestriction. 

 \begin{lem}\label{lemNormRelationsAtP} For $r>1$ and $s\geq1$, we have \[
\Cores_{\Kcal[\Nfrk\pfrk^{r-1}]}^{\Kcal[\Nfrk\pfrk^r]}
\prescript{\cfrk'}{\cfrk,c_\circ}{Z}_{\Nfrk\pfrk^r,Mp^s}
=\prescript{\cfrk'}{\cfrk,c_\circ}{Z}_{\Nfrk\pfrk^{r-1},Mp^s}.
\] \end{lem} \begin{proof} By Lemma~\ref{lemZetaTraceCompatibleZeta}, it suffices to prove the assertion for $s\geq r$. For such $s$, Lemma~\ref{lemGaloisTraceTwistedTheta}, combined with the uniqueness of the absolute lifts and the projection formula, gives the corresponding relation for the hybrid classes at the fixed level $m=s$; note that this level is the same on both factors, since $s\geq r$. Equation~\eqref{eqnAJCores} then gives the displayed equality. The same argument applies to the CM-valued lifts of Lemma~\ref{lemZetaElementIsCMSecondFactor}, because the factorization constructed there commutes with these traces. \end{proof} 

 \subsubsection{The tame norm relations} 

 In this subsection, we prove the norm relations as the tame level $\Nfrk$ varies. This is where the local Rankin--Selberg calculations of Subsection~\ref{subsecHeckeNormRelations} enter. 

 We fix $\tau$ throughout, and we use the identification of Definition~\ref{defnCMProjectionOfZetaElements} to write \[
T_{s,\tau}=\Hrm^1_\et(Y^1(M)_s/\Qbar,\Zp(2))\otimes_{\Zp}\CM_\tau
\simeq\Hrm^1_\et(Y^1(M)_s/\Qbar,\Ocal(1))(\epsilon_\pfrk\tau).
\] We put $\mu_\tau=\epsilon_\pfrk\tau$ and $\Ocal_N=\Ocal[\zeta_N]$, where the Galois action on the coefficient ring is trivial. Throughout the calculation, $\Frob_\qfrk$ denotes the arithmetic Frobenius, and values of characters at ideals are evaluated using arithmetic Frobenius elements. 

 We start by introducing the Hecke polynomials that govern the norm relations. 

 \begin{defn}\label{defnHeckePolynomialsForK} Let $\lfrk\nmid\Delta_{\Kcal}$ be a prime of $\Kcal$ and let $\ell$ be the rational prime below it. With the operators of Definition~\ref{defnHeckePolynomials}, we define \[
P_\lfrk(X)=
\begin{cases}
1-T_\ell X+\ell S_\ell X^2,&N_{\Kcal/\Q}(\lfrk)=\ell,\\
1-(T_\ell^2-2\ell S_\ell)X+\ell^2S_\ell^2X^2,&N_{\Kcal/\Q}(\lfrk)=\ell^2.
\end{cases}
\] Thus, in the inert case, the relation with the polynomial of Definition~\ref{defnHeckePolynomials} is \begin{equation}\label{eqnInertHeckeVariable}
P_\lfrk(X^2)=P_\ell(X)P_\ell(-X)=P_{\ell^2}(X).
\end{equation} For $\lfrk\nmid Mp\Delta_{\Kcal}$, we put $P_\lfrk^\tau(X)=P_\lfrk(\mu_\tau(\Frob_\lfrk)X)$. \end{defn} 

 \begin{rmq}[Hecke polynomials on modular curves] We comment on the relation between these polynomials and the Frobenius polynomials of the Galois representations of modular curves. Write \[
H=\Hrm^1_\et(X^1(Mp^s)/\Qbar,\Qp(1)),
\qquad H'=\Hrm^1_\et(X_1(Mp^s)/\Qbar,\Qp(1)).
\] The convention of \cite[\S 1.2.9]{FukayaKatoConjSharifi} gives, for $\ell\nmid Mp$, \[
\det(1-X\Frob_\ell^{-1}\mid H')=1-T_\ell\ell^{-1}X+\ell^{-1}\langle\ell\rangle X^2.
\] The Atkin--Lehner map interchanges $T_\ell$ with $T'_\ell$ and $\langle\ell\rangle$ with its inverse, while Poincar\'e duality identifies $H^\vee(1)$ with $H'$. Consequently $P_\lfrk(Q^{-1}X)$, where $Q=N_{\Kcal/\Q}(\lfrk)$, is the Frobenius polynomial on $H^\vee(1)$ after restriction to $G_\Kcal$, with $S_\ell$ acting as $\langle\ell\rangle$. For any character $\mu$ unramified at $\lfrk$, this gives \[
\det(1-X\Frob_\lfrk^{-1}\mid H(\mu)^\vee(1))
=P_\lfrk\bigl(Q^{-1}\mu(\Frob_\lfrk)X\bigr).
\] \end{rmq} 

 The following Proposition establishes the norm relations for the auxiliary zeta elements. 

 \begin{prop}\label{propAuxiliaryEulerSystemOneVariable} Let the notation be as in Definitions~\ref{defnTwistedHybridClasses} and~\ref{defnTraceCompatibleZeta}. The classes \[
\prescript{\tau}{\cfrk,c_\circ}{\Zcal}^{\aux}_{\Nfrk\pfrk^r,Mp^s}
\in\Hrm^1(\Kcal[\Nfrk\pfrk^r],T_{s,\tau})\otimes_{\Ocal}\Ocal_N
\] verify the following properties. \begin{enumerate}[i)] \item Write $\prescript{\tau}{\cfrk,c_\circ}{\Zcal}_{\Nfrk\pfrk^r,Mp^s}(b)$ for the class defined using the Eisenstein class $\prescript{}{c_\circ}{G}^{\et}_{Np^{\max(r,s)}}(1,0;b)$, where $b\in\Z/N\Z$. Then \begin{equation}\label{eqnTameAuxiliaryFourierCombination}
\prescript{\tau}{\cfrk,c_\circ}{\Zcal}^{\aux}_{\Nfrk\pfrk^r,Mp^s}
=\frac1N\sum_{b\in\Z/N\Z}\ebf_f(-b/N)
\prescript{\tau}{\cfrk,c_\circ}{\Zcal}_{\Nfrk\pfrk^r,Mp^s}(b).
\end{equation} The coefficients lie in $\Ocal_N$ and are independent of $r$ and $s$. \item For $\qfrk=\pfrk$, for $\qfrk\mid\Nfrk$, or for $\qfrk$ above a rational prime $q\nmid Npc_\circ$, put $Q=N_{\Kcal/\Q}(\qfrk)$. After extension of scalars to $\Ocal_{NQ}$, we have \[
\Cores_{\Kcal[\Nfrk\pfrk^r]}^{\Kcal[\Nfrk\qfrk\pfrk^r]}
\prescript{\tau}{\cfrk,c_\circ}{\Zcal}^{\aux}_{\Nfrk\qfrk\pfrk^r,Mp^s}
=\begin{cases}
\prescript{\tau}{\cfrk,c_\circ}{\Zcal}^{\aux}_{\Nfrk\pfrk^r,Mp^s},&\qfrk\mid\Nfrk\pfrk,\\
P_\qfrk^\tau(Q^{-1}\Frob_\qfrk^{-1})
\prescript{\tau}{\cfrk,c_\circ}{\Zcal}^{\aux}_{\Nfrk\pfrk^r,Mp^s},&\qfrk\nmid\Nfrk\pfrk.
\end{cases}
\] \item For $s>1$, we have \[
(\pi_{Mp^s/Mp^{s-1}})_*
\prescript{\tau}{\cfrk,c_\circ}{\Zcal}^{\aux}_{\Nfrk\pfrk^r,Mp^s}
=\prescript{\tau}{\cfrk,c_\circ}{\Zcal}^{\aux}_{\Nfrk\pfrk^r,Mp^{s-1}}.
\] \end{enumerate} \end{prop} \begin{proof} The first assertion follows from the Fourier sum defining $\prescript{}{c_\circ}{H}^{\et}_{Np^m}(1,0;1)$, and the third follows from Lemma~\ref{lemZetaTraceCompatibleZeta}, applied for each fixed tame parameter $b$. We now turn to the second assertion. For $\qfrk=\pfrk$, it follows from Lemma~\ref{lemNormRelationsAtP}. If $\qfrk\mid\Nfrk$, Proposition~\ref{propLevelCompatibilityTwistedClasses} identifies the corestriction of the theta class with the pull-back of the lower-level theta class, and the assertion follows from the Eisenstein distribution relation and the projection formula. 

 It remains to treat the case $\qfrk\nmid\Nfrk p$, which is the key statement of the Proposition. It suffices to treat the case $r=s$, since the general case follows by applying the trace in $s$ or the corestriction in $r$. Put $F=\Kcal[\Nfrk\pfrk^r]$, $Q=N_{\Kcal/\Q}(\qfrk)$, and let $q$ be the rational prime below $\qfrk$. By hypothesis $q\nmid Npc_\circ$, so that both the local theta classes used below are spherical before stabilization. 

 We first set up the local data on the theta side. Let $\Theta_q$ be the $\Ocal_{NQ}$-span of the paired geometric theta classes $\prescript{\tau}{\cfrk}{\bm\theta}^{\et}_{\Nfrk\pfrk^r,r}$ (possibly pulled back to the required level), considered in geometric cohomology. The absolute lifts of Theorem~\ref{thmAbsoluteTheta} define a linear Hecke-equivariant map $\operatorname{lift}_\tau$ on this span. Indeed, with the inert-prime projector $e$ used in that theorem, restriction is an isomorphism \begin{equation}\label{eqnTameThetaEdgeIsomorphism}
e\Hrm^2_\et(\Sigma/F,\Ocal_{NQ}(1))
\xrightarrow{\ \sim\ }
\bigl(e\Hrm^2_\et(\Sigma/\Qbar,\Ocal_{NQ}(1))\bigr)^{G_F}.
\end{equation} Its inverse on $\Theta_q$ preserves every linear relation and commutes with the correspondences away from the chosen inert prime. We then restrict these lifts to the open surface. 

 We now set up the local data on the Eisenstein side. Let $E_q$ be the module of $\Ocal_{NQ}$-valued Schwartz functions on $\Q_q^2$, all the components away from $q$ being fixed as in the defining Eisenstein class. Definition~\ref{defnAbsoluteEtaleEis} gives a linear map $\operatorname{lift}$ from $E_q$ to absolute Eisenstein cohomology, and Proposition~\ref{propDistributionRelationF} gives its equivariance under $\GL_2(\Q_q)$. In particular, the function $\Phi_q^a$ of Proposition~\ref{propHeckeNormRelations} gives the local component of $\prescript{}{c_\circ}{H}^{\et}_{Nq^ap^r}(1,0;1)$. 

 Applying $\operatorname{lift}_\tau\otimes\operatorname{lift}$, taking the cup product and its Abel--Jacobi image, and tracing from tame level $NQ$ to $MQ$, we obtain a canonical map \begin{equation}\label{eqnTameCMap}
\Cscr:\Theta_q\otimes_{\Ocal_{NQ}}E_q
\longrightarrow
\Hrm^1\!\left(F,\Hrm^2_\et(S^1(MQ)_r/\Qbar,\Zp(2))\right)
\otimes_{\Zp}\Ocal_{NQ}.
\end{equation} In this formula, both modules on the left-hand side are taken at a common level. The point is that both Galois cohomology classes appearing in the statement of the Proposition are, by construction, images under $\Cscr$ of specific test vectors; we thus have to compare the images under $\Cscr$ of two distinct test vectors. Put $U_0=\GL_2(\Z_q)$, the spherical lower level at $q$. Note first that functoriality gives \begin{equation}\label{eqnTameTraceIntertwining}
(\pi_{MQp^r/Mp^r})_*\Cscr(d)
=\Cscr\bigl(\Norm_{U_0}^{U^1(Q)}d\bigr),
\qquad
\Norm_{U_0}^{U^1(Q)} (\bullet) =\sum_{h\in U_0/U^1(Q)}h\cdot \bullet.
\end{equation} The construction of the auxiliary theta class commutes with these operations, which act on the first factor only. Since the Eisenstein class is defined over $\Q$, the corestriction acts on the theta factor alone, by the projection formula. Proposition~\ref{propLevelCompatibilityTwistedClasses} and Equation~\eqref{eqnTameTraceIntertwining} therefore reduce the assertion to the computation of the local norm of $\St_\qfrk^*$ of the theta class, paired with the Eisenstein test function at level $Q$. 

 We now decompose the theta classes into character components. We may extend scalars to a field containing the values of the characters and the Satake parameters. For a character $\xi$ of $\Gal(F/\Kcal)$, put \begin{equation}\label{eqnTameCharacterConvention}
\chi=\mu_\tau\xi,
\qquad \chi'=\varepsilon_{\cyc}(\chi^c)^{-1},
\qquad \varepsilon_{\cyc}(\Frob_\qfrk)=Q.
\end{equation} Here $\varepsilon_{\cyc}$ is the full cyclotomic character, as required by the formula $\chi'=\mathbf N_{\Kcal/\Q}(\chi^c)^{-1}$ of Lemma~\ref{lemActionALWithCharacter}. We also note that the appearance of $\chi'$ is due to the presence of the Atkin--Lehner involution in the theta class, which is not Hecke-equivariant for the usual action but intertwines $T_\ell$ with $T_\ell'$. We use this convention also in Lemma~\ref{lemDeRhamCompCharacterSpecializations}. That Lemma identifies the $\xi^{-1}$-component with the theta series of character $\chi'$, paired with the auxiliary theta class. For imprimitive $\xi$, we apply the Lemma at the exact conductor of $\xi$ and then pull back. 

 Suppose first that $\qfrk$ has degree one, so that $Q=q$. In the notation of Proposition~\ref{propHeckeNormRelations}, the theta class is $q$-stabilized, the $U_q$-eigenvalue being the classical root $\chi'(\Frob_{\bar\qfrk})$. Its normalized Satake parameter is $\gamma_{\qfrk,\xi}=q^{-1/2}\chi'(\Frob_{\bar\qfrk})$, so that \begin{equation}\label{eqnTameLocalNormalization}
q^{-1/2}\gamma_{\qfrk,\xi}^{-1}
=\chi'(\Frob_{\bar\qfrk})^{-1}
=Q^{-1}\mu_\tau(\Frob_\qfrk)\xi(\Frob_\qfrk).
\end{equation} Writing $v_\xi^\circ$ for the spherical vector in the first theta factor, keeping the auxiliary theta factor fixed, and putting $\Phi^\circ=\mathbf1_{\Z_q^2}$, Proposition~\ref{propHeckeNormRelations} gives \begin{equation}\label{eqnTameSplitLocalCalculation}
\Norm_{U_0}^{U^1(q)}
\bigl(\Phi_q^1\otimes v_\xi^{[\gamma_{\qfrk,\xi}]}\bigr)
=P_\qfrk^\tau\bigl(Q^{-1}\xi(\Frob_\qfrk)\bigr)
\bigl(\Phi^\circ\otimes v_\xi^\circ\bigr).
\end{equation} 

 Suppose now that $\qfrk$ is inert, so that $Q=q^2$. Its Satake parameters are $\alpha_\xi,-\alpha_\xi$, with $q\alpha_\xi^2=\chi'(\Frob_\qfrk)$. Proposition~\ref{propHeckeNormRelations} and Equation~\eqref{eqnInertHeckeVariable} give the same factor as the degree one case, since \begin{equation}\label{eqnTameInertLocalCalculation}
\begin{aligned}
P_q(q^{-1/2}\alpha_\xi^{-1})P_q(-q^{-1/2}\alpha_\xi^{-1})
&=P_\qfrk(q^{-1}\alpha_\xi^{-2})\\
&=P_\qfrk\bigl(\chi'(\Frob_\qfrk)^{-1}\bigr)\\
&=P_\qfrk^\tau\bigl(Q^{-1}\xi(\Frob_\qfrk)\bigr).
\end{aligned}
\end{equation} 

 On the $\xi^{-1}$-component, $\Frob_\qfrk^{-1}$ acts by $\xi(\Frob_\qfrk)$. In both cases, the local factor is therefore the action of $P_\qfrk^\tau(Q^{-1}\Frob_\qfrk^{-1})$. Summing over the character components proves the norm relation after extension of scalars. Finally, the geometric theta span is torsion-free and the integral Schwartz module is flat, so that their tensor product injects into this scalar-extended module. The identity therefore holds integrally, before applying $\Cscr$. \end{proof} 

 Before stating the main theorem of this subsection, we fix the index set of the Euler system. For an integer $L$ divisible by $Mp\Delta_{\Kcal}c_\circ$, let $\mathcal S^\natural(L)$ be the set of squarefree ideals of $\Kcal$ whose prime factors lie above pairwise distinct rational primes prime to $L$. We abbreviate it to $\mathcal S^\natural$ when the bad primes are fixed. The tame relations below are stated in the cases where the rational prime below $\qfrk$ is prime to the base modular level. 

 We are now ready to state and prove the main theorem of this subsection. It is obtained from Proposition~\ref{propAuxiliaryEulerSystemOneVariable} by descending the coefficients from $\Ocal_N$ to $\Ocal$. 

 \begin{thm}[The Euler system along the $\pfrk$-tower]\label{thmEulerSystemAtPfrk} Enlarge $\Ocal$ so that it contains the $N_0$-th roots of unity, where $N_0=\operatorname{lcm}(M,\Delta_{\Kcal})$; as $p\nmid N_0$, this is an unramified extension. With the fixed identification of $\CM_\tau$ of Definition~\ref{defnCMProjectionOfZetaElements}, there exist classes \[
\prescript{\tau}{\cfrk,c_\circ}{\Zscr}_{\Nfrk\pfrk^r,Mp^s}
\in\Hrm^1\!\left(\Kcal[\Nfrk\pfrk^r],
\Hrm^1_\et(Y^1(M)_s/\Qbar,\Ocal(1))(\epsilon_\pfrk\tau)\right)
\] with the following properties. \begin{enumerate}[i)] \item We have \[
\prescript{\tau}{\cfrk,c_\circ}{\Zscr}_{\pfrk^r,Mp^s}
=\prescript{\tau}{\cfrk,c_\circ}{\Zcal}^{\aux}_{\pfrk^r,Mp^s},
\] the auxiliary class of Definitions~\ref{defnTraceCompatibleZeta} and~\ref{defnCMProjectionOfZetaElements}, formed with the Eisenstein datum $\prescript{}{c_\circ}{H}^{\et}_{N_0p^m}(1,0;1)$. More generally, let $\Nfrk_0$ be an ideal coprime to $pc_\circ$, put $N_{\Nfrk_0}=\operatorname{lcm}(M,\Delta_{\Kcal} N_{\Kcal/\Q}(\Nfrk_0))$, and enlarge $\Ocal$ so that it contains the $N_{\Nfrk_0}$-th roots of unity. Then the classes at the tame levels $\Nfrk_0\mfrk$, for $\mfrk\in\mathcal S^\natural(N_{\Nfrk_0}pc_\circ)$, can be chosen so that (ii)--(iv) hold for these levels and for the primes specified in (iii), and so that \[
\prescript{\tau}{\cfrk,c_\circ}{\Zscr}_{\Nfrk_0\pfrk^r,Mp^s}
=\prescript{\tau}{\cfrk,c_\circ}{\Zcal}^{\aux}_{\Nfrk_0\pfrk^r,Mp^s}.
\] We call $\Nfrk_0$ its base level. \item The classes with tame level $\Nfrk$ are constructed from the classes $\prescript{\tau}{\cfrk,c_\circ}{\Zcal}_{\Nfrk'\pfrk^r,Mp^s}(b)$, with $\Nfrk'\mid\Nfrk$ and $b$ varying, by taking $\Ocal$-linear combinations and restriction. \item For $\qfrk=\pfrk$, fo $\qfrk\mid\Nfrk$, and for every prime $\qfrk$ above a rational prime $q\nmid Npc_\circ$, where $N=\operatorname{lcm}(M,\Delta_{\Kcal}N_{\Kcal/\Q}(\Nfrk))$ and $Q=N_{\Kcal/\Q}(\qfrk)$, we have \[
\Cores_{\Kcal[\Nfrk\pfrk^r]}^{\Kcal[\Nfrk\qfrk\pfrk^r]}
\prescript{\tau}{\cfrk,c_\circ}{\Zscr}_{\Nfrk\qfrk\pfrk^r,Mp^s}
=\begin{cases}
\prescript{\tau}{\cfrk,c_\circ}{\Zscr}_{\Nfrk\pfrk^r,Mp^s},
&\qfrk\mid\Nfrk\pfrk,\\
P_\qfrk^\tau(Q^{-1}\Frob_\qfrk^{-1})
\prescript{\tau}{\cfrk,c_\circ}{\Zscr}_{\Nfrk\pfrk^r,Mp^s},
&\qfrk\nmid\Nfrk\pfrk.
\end{cases}
\] \item For $s>1$, we have \[
(\pi_{Mp^s/Mp^{s-1}})_*
\prescript{\tau}{\cfrk,c_\circ}{\Zscr}_{\Nfrk\pfrk^r,Mp^s}
=\prescript{\tau}{\cfrk,c_\circ}{\Zscr}_{\Nfrk\pfrk^r,Mp^{s-1}}.
\] \end{enumerate} \end{thm} \begin{proof} The auxiliary classes of Proposition~\ref{propAuxiliaryEulerSystemOneVariable} already satisfy the required norm relations, with the factor $P_\qfrk^\tau(Q^{-1}\Frob_\qfrk^{-1})$. It remains to descend the coefficients. At tame level $\Nfrk$, the auxiliary classes have coefficients in $\Ocal_N=\Ocal[\mu_N]$, where $N=\operatorname{lcm}(M,\Delta_{\Kcal} N_{\Kcal/\Q}(\Nfrk))$. As $p\nmid N$, each $\Ocal_N$ is the ring of integers of an unramified extension of the fraction field of $\Ocal$, and for $N\mid N'$ the quotient $\Ocal_{N'}/\Ocal_N$ is torsion-free, hence free. Choosing retractions successively along a cofinal chain of such $N$, we obtain an $\Ocal$-linear map $\rho$ from the union of the $\Ocal_N$ to $\Ocal$, which is the identity on $\Ocal\supseteq\Ocal_{N_0}$. Applying $\rho$ to the coefficients preserves every norm relation, all of them being $\Ocal$-linear. It does not change the classes with $\Nfrk=\Ocal_\Kcal$, whose coefficients already lie in $\Ocal_{N_0}\subseteq\Ocal$. This proves (i), and (ii)--(iv) follow from the corresponding properties of the auxiliary system. We note that the retraction $\rho$ is not canonical, and that the classes at tame levels $\Nfrk\neq\Ocal_\Kcal$ depend on its choice; the classes with $\Nfrk=\Ocal_\Kcal$ do not. For the assertion with base level $\Nfrk_0$, we first note that when $\Nfrk_0$ is not coprime to $M$, the classes at the levels $\Nfrk_0\mfrk$ are defined by the formulas of Definitions~\ref{defnTwistedHybridClasses} and~\ref{defnTwistedHybridClassesHVariant}, and that the proofs of the norm relations at primes above rational primes prime to $N_{\Nfrk_0}pc_\circ$ do not use the coprimality of $\Nfrk_0$ with $M$. We then use the same auxiliary classes over $\Kcal[\Nfrk_0\mfrk\pfrk^r]$, and choose $\rho$ to be the identity on $\Ocal\supseteq\Ocal_{N_{\Nfrk_0}}$. \end{proof} 

 \begin{rmq} The image of the system of Theorem~\ref{thmEulerSystemAtPfrk} in any cuspidal quotient is an Euler system indexed by $\mathcal S^\natural$, with $d=1$ and the Cartier-dual normalization of \cite[Chapter II, Definition~1.1]{rubinEulerSystems2000}. This index set suffices for the applications of Chapters~IV and~VII of \loccit, as explained in Part~II. Indeed, no finite prime splits completely in the maximal $\Zp$-extension of $\Kcal$ unramified away from $\pfrk$. \end{rmq} 

 We conclude this subsection by combining the corestriction in $r$ and the trace in $s$, so as to view the Euler system as a system of classes at infinite level. We put \begin{equation}\label{eqnCompletedBMCohomology}
\Hsmile_\et^1(Y^1(M)_\infty/\Qbar,\Zp(1))
\defeq\varprojlim_s\Hrm^1_\et(Y^1(M)_s/\Qbar,\Zp(1)),
\end{equation} where the transition maps are the trace maps $(\pi_{Mp^s/Mp^{s-1}})_*$. 

 \begin{defn}[Infinite-level and $\Lambda_{\pfrk^\infty}$-adic Euler systems]\label{defnInfiniteLevelEulerSystems} For the system of Theorem~\ref{thmEulerSystemAtPfrk}, we set \[
\prescript{\tau}{\cfrk,c_\circ}{\Zscr}_{\Nfrk,Mp^s}
\defeq\Cores_{\Kcal[\Nfrk]}^{\Kcal[\Nfrk\pfrk]}
\prescript{\tau}{\cfrk,c_\circ}{\Zscr}_{\Nfrk\pfrk,Mp^s},
\] and we define \[
\prescript{\tau}{\cfrk,c_\circ}{\Zscr}_{\Nfrk\pfrk^\infty,Mp^s}
\defeq\varprojlim_r
\prescript{\tau}{\cfrk,c_\circ}{\Zscr}_{\Nfrk\pfrk^r,Mp^s}.
\] For this fixed $\Nfrk$, write $\Lambda_{\pfrk^\infty}$ for the completed $\Ocal$-group algebra of $\Gal(\Kcal[\Nfrk\pfrk^\infty]/\Kcal[\Nfrk])$, on which $G_{\Kcal[\Nfrk]}$ acts by the inverse of the tautological character. The Iwasawa-cohomology form of Shapiro's lemma then gives \begin{equation}\label{eqnLambdaAdicEulerSystem}
\prescript{\tau}{\cfrk,c_\circ}{\Zscr}_{\Nfrk\pfrk^\infty,Mp^s}
\in\Hrm^1\!\left(\Kcal[\Nfrk],
\Hrm^1_\et(Y^1(M)_s/\Qbar,\Ocal(1))
\hat\otimes_{\Ocal}\Lambda_{\pfrk^\infty}(\epsilon_\pfrk\tau)\right).
\end{equation} Taking the inverse limit under the trace in $s$, we also define \[
\prescript{\tau}{\cfrk,c_\circ}{\Zscr}_{\Nfrk\pfrk^r,Mp^\infty}
\defeq\varprojlim_s
\prescript{\tau}{\cfrk,c_\circ}{\Zscr}_{\Nfrk\pfrk^r,Mp^s}
\] in $\Hrm^1(\Kcal[\Nfrk\pfrk^r],(\Hsmile^1_\et(Y^1(M)_\infty/\Qbar,\Zp(1))\otimes_{\Zp}\Ocal)(\epsilon_\pfrk\tau))$, and \[
\prescript{\tau}{\cfrk,c_\circ}{\Zscr}_{\Nfrk\pfrk^\infty,Mp^\infty}
\defeq\varprojlim_s
\prescript{\tau}{\cfrk,c_\circ}{\Zscr}_{\Nfrk\pfrk^\infty,Mp^s}
\] in $\Hrm^1(\Kcal[\Nfrk],\Hsmile^1_\et(Y^1(M)_\infty/\Qbar,\Zp(1))\hat\otimes_{\Zp}\Lambda_{\pfrk^\infty}(\epsilon_\pfrk\tau))$. All the cohomology groups and completed tensor products appearing here are taken with respect to the inverse-limit topology of the finite coefficient quotients. We note that the degree zero groups at these finite quotients are finite, so that their inverse systems satisfy the Mittag--Leffler condition and contribute no $\varprojlim{}^1$ term in degree one. \end{defn} 

 \begin{rmq}[Changing the level structure] Applying $(\pi^\circ_{Mp^s})_*$ as in Remark~\ref{rmqChangeOfLevelStructureForHybridClasses}, we obtain the corresponding systems at level $\Gamma^1(Mp^s)$. \end{rmq} 

 \subsubsection{Comparison with Kato's Euler system}\label{subsecComparisonwithKato} 

 We conclude this subsection by comparing our construction with that of \cite{katoPadicHodgeThoery2004}; this comparison also explains the choice of the level structure $S^1(M)_s$ made in Definition~\ref{defnTwistedHybridClasses}. 

 Recall that, by the convention of Section~\ref{secEisensteinClasses}, the Kummer class of $\cg_{\alpha,\beta}$ is $-\cF^\et(\alpha,\beta)$. The two signs cancel in the cup product, so that its Abel--Jacobi image agrees with Kato's: \[
\begin{gathered}
FF(Np^r)=\cF^\et(0,1/Np^r)\cup\cF^\et(1/Np^r,0)
\in\Hrm^2_\et(Y(Np^r)_{/\Q},\Zp(2)),\\
C(Np^r)=\AJ_\et(FF(Np^r))
\in\Hrm^1\bigl(\Q,\Hrm^1_\et(Y(Np^r)_{/\Qbar},\Zp(2))\bigr).
\end{gathered}
\] The distribution relations for the units and the projection formula give \[
C_\infty(N)=\varprojlim_r C(Np^r)
\in\Hrm^1\left(\Q,\varprojlim_r\Hrm^1_\et(Y(Np^r)_{/\Qbar},\Zp(2))\right).
\] In Kato's construction, the cyclotomic variation is encoded by the connected components of the full-level modular curve. Fixing the Weil pairing of the level structure identifies a component over $\Q(\zeta_{Np^r})$ with the base change of \[
Y(N)_r=Y\begin{pmatrix}
1+Np^r\hat\Z&Np^r\hat\Z\\Np^r\hat\Z&\hat\Z
\end{pmatrix}.
\] Consequently, as $G_\Q$-modules, \begin{equation}\label{eqnConnectedComponentsPrincipalLevel}
\Hrm^1_\et(Y(Np^r)_{/\Qbar},\Zp(2))
\simeq\operatorname{Ind}_{G_{\Q(\zeta_{Np^r})}}^{G_\Q}
\Hrm^1_\et(Y(N)_r{}_{/\Qbar},\Zp(2)).
\end{equation} We use the same notation $C(Np^r)$ for its Shapiro image in $\Hrm^1(\Q(\zeta_{Np^r}),\Hrm^1_\et(Y(N)_r{}_{/\Qbar},\Zp(2)))$. Write $\Lambda_\Q=\Zp\llbracket\Gal(\Q(\zeta_{Np^\infty})/\Q(\zeta_N))\rrbracket$, with the inverse tautological Galois action. The Iwasawa-cohomology identification therefore places the inverse-limit class in \[
C_\infty(N)\in\Hrm^1\left(\Q(\zeta_N),
\left(\varprojlim_r\Hrm^1_\et(Y(N)_r{}_{/\Qbar},\Zp(2))\right)
\hat\otimes_{\Zp}\Lambda_\Q\right).
\] The change of model $V_{Np^r}$ of Lemma~\ref{lemChangingModelsModularCurves} gives the corresponding description using the pull-back of $\cF^\et(0,1/Np^r)$, cupped with $\cF^\et(1/Np^r,0)$. Our construction replaces the first of these Eisenstein inputs by the trace-compatible theta classes $\bm\theta^\et_{\Nfrk\pfrk^r}$. For a slightly different interpretation of Kato's construction, we refer the reader to \cite[\S\S 2.2--2.3]{Wang2013} and \cite{colmez2004conjecture}. 

 \subsection{The two-variable Euler system: the ordinary case} 

 In this subsection, we construct the second of the two Euler systems announced in the introduction. It varies along the full $\Zp^2$-extension of $\Kcal$, and takes values in the ordinary part of the cohomology of modular curves. We mimic the construction of Subsection~\ref{subsecESAlongptower}: the twisted theta classes are now replaced by the full system of theta classes $\prescript{\cfrk'}{\cfrk}{\bm{\vartheta}}^{\abs}_{\Nfrk p^r}$ of Definition~\ref{defnFullVariationTheta}, which carry both Galois variables. As explained in the introduction, these classes have weaker $p$-adic deformation properties than the twisted ones: the construction takes place in the ordinary part of the cohomology. 

 Throughout this subsection, in the ray class modulus, $p^r$ denotes $(p)^r=\pfrk^r\pfrkbar^r$: a class indexed by $\Nfrk p^r$ is defined over $\Kcal[\bar\Nfrk p^r]$. 

 \subsubsection{Ordinary hybrid Eisenstein--theta classes} 

 We start by recalling the results of Hida theory that we will need. Recall that we have denoted by $e=\lim_n U_p^{n!}$ Hida's ordinary projector. The following well-known Lemma is crucial for our arguments. 

 \begin{lem}\label{lemStandardHidaLemma} Let $m\geq s\geq1$ be two integers, and let $F$ be an algebraic extension of $\Q$. The pull-back by the natural forgetful map \[ \Hrm^i_\et(Y^1(Np^s)_{/F}, \Zp(1)) \to \Hrm^i_\et\left(Y\begin{pmatrix} 1+ N p^s \hat{\Z} & \hat{\Z} \\ Np^m \hat{\Z} & \hat{\Z}\end{pmatrix}_{/F} , \Zp(1)\right)\] induces an isomorphism \[e\Hrm^i_\et(Y^1(Np^s)_{/F}, \Zp(1)) \simeq e\Hrm^i_\et\left(Y\begin{pmatrix} 1+ N p^s \hat{\Z} & \hat{\Z} \\ Np^m \hat{\Z} & \hat{\Z}\end{pmatrix}_{/F} , \Zp(1)\right). \] \end{lem} \begin{proof} This is a standard argument in Hida theory: one combines, for example, \cite[Proposition 4.1]{Hida1995} with the Hochschild--Serre spectral sequence. \end{proof} 

 Lemma~\ref{lemStandardHidaLemma} allows us to define trace maps between the ordinary parts of the cohomology of modular curves of different levels at $p$. 

 \begin{defn}[Ordinary trace]\label{defnOrdinaryTrace} Let the notation be as in Lemma~\ref{lemStandardHidaLemma}. We define \[ \Tr_{m,s}^\ord : e\Hrm^i_\et\big( Y^1(Np^m)_{/F}, \Zp(1)\big) \longrightarrow e\Hrm^i_\et\big( Y^1(Np^s)_{/F}, \Zp(1)\big)\] as the composition of the natural trace map \[ (\pi_{m,s}^{1})_* : \Hrm^i_\et\big( Y^1(Np^m)_{/F}, \Zp(1)\big)  \longrightarrow  \Hrm^i_\et\big( Y\psmallmatrix 1+ Np^s \hat{\Z} & \hat{\Z}\\ Np^m\hat{\Z} & \hat{\Z} \endpsmallmatrix_{/F}, \Zp(1)\big)\] with the inverse of the isomorphism afforded by Lemma~\ref{lemStandardHidaLemma}. \end{defn} 

 We use the same definition of $\Tr^\ord_{m,s}$ at tame level $M$. On the surface $S^1(Np^m)$, the ordinary projector and the ordinary trace act on the first factor, and as the identity on the auxiliary factor $Y^1(\Delta_{\Kcal} p)$. When the source has tame level $N$ and the target has tame level $M\mid N$, we take the convention that the notation $\Tr^\ord_{m,s}$ also includes implicitly the finite trace along $S^1(Np^s)\to S^1(Mp^s)$. We note that all these maps commute with the Abel--Jacobi map and with (co)restriction in Galois cohomology. 

 The following Lemma records the behavior of the ordinary Eisenstein classes of Proposition~\ref{propAbsoluteEisensteinOrdinary} under the ordinary trace. It is key to our arguments. 

 \begin{lem}\label{lemTraceCompatibleOrdEisSeries} Recall that the ordinary Eisenstein class is \[
\prescript{}{c_\circ}{F}^\et_\ord(1/Np^m)
=\begin{pmatrix}1&0\\0&(Np^m)^{-1}\end{pmatrix}
{}_{c_\circ}F^\et(1/Np^m,0)
\in\Hrm^1_\et(Y^1(Np^m)_{/\Q},\Zp(1)).
\] We have $U_p \prescript{}{c_\circ}{F}^\et_\ord(1/Np^m) = \prescript{}{c_\circ}{F}^\et_\ord(1/Np^m)$, so that \[ \prescript{}{c_\circ}{F}^\et_\ord(1/Np^m) \in e \Hrm^1_\et(Y^1(Np^m)_{/\Q}, \Zp(1)),\] and \[ \Tr_{m,s}^\ord {}_{c_\circ}F^{\et}_\ord(1/Np^m) = {}_{c_\circ}F^\et_{\ord}(1/Np^{s}).\] \end{lem} \begin{proof} The first property holds by the very construction of $\prescript{}{c_\circ}{F}^\et_\ord(1/Np^m)$. The second property follows from the explicit $q$-expansion of the underlying de Rham class given in Equation~\eqref{eqnOrdinaryEisSeriesQExp}, from the relation $\langle d \rangle \prescript{}{c_\circ}{F}_\ord(1/Np^m) = \prescript{}{c_\circ}{F}_\ord(d/Np^m)$, and from the uniqueness of the ordinary lift in absolute \'etale cohomology. \end{proof} 

 We are now ready to define the ordinary hybrid classes. The definition is the ordinary counterpart of Definition~\ref{defnTwistedHybridClasses}. 

 \begin{defn}\label{defnOrdinaryHybridClasses} Let $M,s\geq1$ with $p\nmid M$. Fix an integer $c_\circ$ coprime to $6M\Delta_{\Kcal} p$. Let $\Nfrk$ be an integral ideal of $\Ocal_\Kcal$ coprime to $Mp c_\circ$, and put $N = \operatorname{lcm}(M,\Delta_{\Kcal} N_{\Kcal/\Q}(\Nfrk))$. For any fractional ideals $\cfrk, \cfrk'$ coprime to $\Nfrk p^r$, $r \geq 1$, and $m=\max(r,s)$, put $t=\max(2r,s)$, and define \[ \prescript{\cfrk'}{\cfrk, c_\circ}{F\Theta}_{\Nfrk p^r, Mp^s} \defeq   \Tr_{m,s}^{\ord}\iota_{t,m}^{-1} \Big( e\left(  \prescript{\cfrk'}{\cfrk}{\bm{\vartheta}}^{\abs}_{\Nfrk p^r} \cup p_1^* \; \prescript{}{c_\circ}{F}_\ord^\et(1/Np^m) \right) \Big).\] Here the cup product is taken on $S(A_{m,t})$, where \[
A_{m,t}=\begin{pmatrix}1+Np^m\hat\Z&\hat\Z\\Np^t\hat\Z&\hat\Z\end{pmatrix}\cap\GL_2(\hat\Z),
\] both factors being pulled back by the forgetful maps, and $\iota_{t,m}$ is the ordinary pull-back isomorphism from $S^1(Np^m)$ supplied by Lemma~\ref{lemStandardHidaLemma}, acting on the first factor. We use the connected-curve description of the full theta class given in Definition~\ref{defnFullVariationTheta}: in the model with $d\equiv1\pmod{p^r}$, this means restricting to the chosen Weil-pairing component over $\Kcal[\bar\Nfrk p^r]$. We have \[ \prescript{\cfrk'}{\cfrk, c_\circ}{F\Theta}_{\Nfrk p^r, Mp^s} \in e \Hrm^3_{\et} \left( S^1(Mp^s)_{/\Kcal[\bar \Nfrk p^r]}, \Zp(2) \right). \] Replacing $ \prescript{\cfrk'}{\cfrk}{\bm{\vartheta}}^{\abs}_{\Nfrk p^r}$ with $ \prescript{\tau}{\cfrk}{\bm{\vartheta}}^{\abs}_{\Nfrk p^r}$, for a character $\tau$ of $\Gal(\Kcal[\pfrk]/\Kcal)$, in the defining formula for $F\Theta$, we obtain \[\prescript{\tau}{\cfrk, c_\circ}{F\Theta}_{\Nfrk p^r,Mp^s} \in e\Hrm^3_{\et} \left( S^1(Mp^s)_{/\Kcal[\bar \Nfrk p^r]}, \Ocal(2) \right).\] \end{defn} 

 We now introduce a variant of these classes, which is closer in spirit to the Beilinson--Flach classes of \cite{leiEulerSystemsModular2015}. We nevertheless prefer Definition~\ref{defnOrdinaryHybridClasses} for conceptual reasons: there, the theta class carries both Galois variables. We provide the variant in order to make the relationship with the literature more explicit. 

 \begin{defn}[Variant]\label{defnVariantOfOrdinaryHybridClass} Let the notation be as in Definition~\ref{defnOrdinaryHybridClasses}. By a construction completely analogous to Definition~\ref{defnFullVariationTheta}, we define \[\prescript{}{c_\circ}{\widetilde{F}}^\et_{\ord,r}(1/Np^m) \defeq u_{1/p^r}^*\; {}_{c_\circ}F^\et_\ord(1/Np^m) \in \Hrm^1_\et\left( Y\psmallmatrix 1 + Np^m\hat{\Z} & \hat{\Z}\\ Np^{m+r}\hat{\Z} & \hat{\Z} \endpsmallmatrix _{/\Q(\zeta_{p^r})}, \Zp(1)\right). \] We then define \[
\begin{aligned}
\prescript{\cfrk'}{\cfrk,c_\circ}{\widetilde F\Theta}_{\Nfrk p^r,Mp^s}
&\defeq\Tr_{m,s}^{\ord}\iota_{m+r,m}^{-1}
 e\left(U_p^{-r}\prescript{\cfrk'}{\cfrk}{\bm\vartheta}^{\abs}_{\Nfrk\pfrk^r}
 \cup p_1^*\prescript{}{c_\circ}{\widetilde F}^{\et}_{\ord,r}(1/Np^m)\right)\\
&\in e\Hrm^3_{\et}\left(S^1(Mp^s)_{/\Kcal[\bar\Nfrk p^r]},\Zp(2)\right).
\end{aligned}
\] Here the cup product is taken on $S(A_{m,m+r})$, after the indicated pull-backs, and $\iota_{m+r,m}^{-1}$ is the inverse of the ordinary pull-back isomorphism. The chosen connected component is the same as in Definition~\ref{defnOrdinaryHybridClasses}. \end{defn} 

 The following Lemma shows that the auxiliary level appearing in these definitions is immaterial. 

 \begin{lem}\label{lemOrdinaryHybridCommonLevel} The classes of Definitions~\ref{defnOrdinaryHybridClasses} and~\ref{defnVariantOfOrdinaryHybridClass} are integral; they do not change if the auxiliary common level is increased, and they agree with the classes obtained by ordinary trace from any sufficiently high level $Np^u$. \end{lem} \begin{proof} The ordinary pull-back and its inverse are integral by Lemma~\ref{lemStandardHidaLemma}. Increasing the lower-left exponent only pulls back both factors, so that the transitivity of these isomorphisms proves the independence of the auxiliary level. For $u\geq\max(2r,s)$, the full theta class is pulled back from $S(A_{m,u})$. The projection formula for the map relaxing the upper-left congruence, together with Lemma~\ref{lemTraceCompatibleOrdEisSeries}, identifies the ordinary trace of its cup product with $\iota_{u,m}^{-1}e(\bm\vartheta\cup p_1^*F_m)$. Tracing to level $s$ retrieves the definition. For the variant, we apply the same base change square after applying $u_{1/p^r}^*$. The lower-left exponent is then $m+r$. Note that this argument also proves the compatibility of the classes under the ordinary trace in the modular level. \end{proof} 

 \subsubsection{Ordinary zeta elements} 

 In this subsection, we construct two-variable zeta elements with values in the ordinary cohomology of modular curves. 

 As in Subsection~\ref{subsecESAlongptower}, the hybrid classes are automatically null-homologous: the two factors of the surface are affine curves, so that its geometric cohomology in degree $3$ vanishes. Moreover, the construction of the CM-valued lift of Lemma~\ref{lemZetaElementIsCMSecondFactor} commutes with the unipotent translation, with the ordinary projector and with the trace on the first factor. It therefore applies to both ordinary hybrid classes, and supplies the CM-valued lifts of the Abel--Jacobi images used below. 

 \begin{defn}\label{defnOrdinaryZetaElements} With the notation of Definition~\ref{defnOrdinaryHybridClasses}, we define \[ \prescript{\cfrk'}{\cfrk, c_\circ}{Z}^\ord_{\Nfrk p^r, Mp^s} \defeq \AJ_\et  \left( \prescript{\cfrk'}{\cfrk, c_\circ}{F\Theta}_{\Nfrk p^r,Mp^s}\right). \] Thus \[ \prescript{\cfrk'}{\cfrk, c_\circ}{Z}^\ord_{\Nfrk p^r, Mp^s} \in \Hrm^1\big(\Kcal[\bar \Nfrk p^r], e\Hrm^1_{\et}(Y^1(Mp^s)/\Qbar, \Zp(2))\otimes_{\Zp} \CM_0 \big).\] Similarly, for any character $\tau : \Gal(\Kcal[\pfrk]/\Kcal)\to \Ocal^\times$, we define \[ \prescript{\tau}{\cfrk, c_\circ}{Z}^\ord_{\Nfrk p^r, Mp^s} \defeq \AJ_\et  \left( \prescript{\tau}{\cfrk, c_\circ}{F\Theta}_{\Nfrk p^r,Mp^s}\right).\] When $\tau$ is the trivial character, we omit it from the notation, as usual. 

 For the $\cfrk'$-classes, we define $\prescript{\cfrk'}{\cfrk, c_\circ}{\Zcal}^\ord_{\Nfrk p^r, Mp^s}$ \textit{via} the projection $\CM_0\to\CM'_0$, as in Definition~\ref{defnCMProjectionOfZetaElements}. For a $\tau$-class, we use its refined $\CM_\tau$-valued lift and the identification $b_\tau\mapsto1$ of \loccit. 

 We employ completely analogous notation for the variant: \[ \prescript{\cfrk'}{\cfrk, c_\circ}{\widetilde{Z}}^\ord_{\Nfrk p^r, Mp^s} \defeq \AJ_\et  \left( \prescript{\cfrk'}{\cfrk, c_\circ}{\widetilde{F}\Theta}_{\Nfrk p^r,Mp^s}\right).\] \end{defn} 

 \subsubsection{The norm relations at $p$} 

 We now analyze the compatibility of the zeta elements $\prescript{\cfrk'}{\cfrk, c_\circ}{Z}^\ord_{\Nfrk p^r, Mp^s}$ along the tower of ray class fields $\Kcal[\bar\Nfrk p^r]$, $r\geq 1$, and along the tower of modular curves $Y^1(Mp^s)$, $s\geq 1$. We start with the latter. 

 \begin{prop}\label{propHeckeTraceCompatibilityOrdinary} Let $t \geq s \geq 1$ and $r \geq 1$ be integers. Then \[ \Tr_{t,s}^\ord( \prescript{\cfrk'}{\cfrk, c_\circ}{Z}^\ord_{\Nfrk p^r, Mp^{t}}) = \prescript{\cfrk'}{\cfrk, c_\circ}{Z}^\ord_{\Nfrk p^{r}, Mp^s}.\] The same relation holds for the variant $\prescript{\cfrk'}{\cfrk, c_\circ}{\widetilde{Z}}^\ord_{\Nfrk p^r, Mp^{t}}$. \end{prop} \begin{proof} By Lemma~\ref{lemOrdinaryHybridCommonLevel}, we may compute all the classes involved at a common level above $2r$ and above the two target levels. The transitivity of the ordinary trace then gives the assertion. The same argument applies after applying the Abel--Jacobi map, and to the translated Eisenstein class of the variant. \end{proof} 

 We now turn to the compatibility along the tower of ray class fields. Contrary to the situation of Lemma~\ref{lemNormRelationsAtP}, a factor $U_p$ appears, which is absorbed by a suitable normalization of the classes. 

 \begin{prop}\label{propNormRelationAtPOrdinary} For $r\geq2$ and $s\geq1$, we have \begin{equation}\label{eqnOrdinaryRawNormVerified}
U_p\,\Cores_{\Kcal[\bar\Nfrk p^{r-1}]}^{\Kcal[\bar\Nfrk p^r]}
\prescript{\cfrk'}{\cfrk,c_\circ}{Z}^\ord_{\Nfrk p^r,Mp^s}
=\prescript{\cfrk'}{\cfrk,c_\circ}{Z}^\ord_{\Nfrk p^{r-1},Mp^s}.
\end{equation} The same relation holds for the variant $\widetilde Z^\ord$, for the $\tau$-classes, and after the identification of coefficients of Definition~\ref{defnOrdinaryZetaElements}. In particular, the normalized classes $U_p^r\,\prescript{\tau}{\cfrk,c_\circ}{\Zcal}^\ord_{\Nfrk p^r,Mp^s}$ are compatible under corestriction: \begin{equation}\label{eqnOrdinaryNormalizedNorm}
\Cores_{\Kcal[\bar\Nfrk p^{r-1}]}^{\Kcal[\bar\Nfrk p^r]}
\left(U_p^r\,\prescript{\tau}{\cfrk,c_\circ}{\Zcal}^\ord_{\Nfrk p^r,Mp^s}\right)
=U_p^{r-1}\,\prescript{\tau}{\cfrk,c_\circ}{\Zcal}^\ord_{\Nfrk p^{r-1},Mp^s}.
\end{equation} \end{prop} \begin{proof} Choose $t\geq\max\{s,2r\}$, and work first at tame level $N$ and at first-factor level $Np^t$. Consider the two degeneracy maps \[
\pi_i:Y^1(Np^t)\longrightarrow
Y\begin{pmatrix}
1+Np^{r-1}\hat\Z&\hat\Z\\Np^{2r-2}\hat\Z&\hat\Z
\end{pmatrix},\qquad z\longmapsto p^iz\quad(i=0,1).
\] The $U_p$ correspondence at level $Np^t$ is given by the maps \[
\pi'_i:
Y\begin{pmatrix}
1+Np^t\hat\Z&\hat\Z\\Np^{t+1}\hat\Z&\hat\Z
\end{pmatrix}\longrightarrow Y^1(Np^t),
\qquad z\longmapsto p^iz\quad(i=0,1).
\] We let all these maps act as the identity on the auxiliary CM curve. Their defining matrices give the relations \[
\pi_1\circ\pi'_0=\pi_0\circ\pi'_1,
\qquad (\pi'_0)^*\pi_1^*=(\pi'_1)^*\pi_0^*,
\qquad U_p=(\pi'_1)_*(\pi'_0)^*.
\] 

 For this calculation, put \[
\Theta_{r-1}=\prescript{\cfrk'}{\cfrk}{\bm\vartheta}^{\abs}_{\Nfrk p^{r-1}},
\qquad F_t={}_{c_\circ}F^\et_\ord(1/Np^t).
\] Proposition~\ref{propNormRelationForFullThetaSystem} identifies the corestriction of the full theta class with $\pi_1^*\Theta_{r-1}$. Since $F_t$ is defined over $\Q$, the projection formula for corestriction shows that the corestriction of the cup product is $\pi_1^*\Theta_{r-1}\cup p_1^*F_t$, before applying the ordinary projector, the tame trace and the Abel--Jacobi map. We then compute \[
\begin{aligned}
U_p\bigl(\pi_1^*\Theta_{r-1}\cup p_1^*F_t\bigr)
&= (\pi'_1)_*\bigl((\pi'_0)^*\pi_1^*\Theta_{r-1}
\cup p_1^*(\pi'_0)^*F_t\bigr)\\
&= (\pi'_1)_*\bigl((\pi'_1)^*\pi_0^*\Theta_{r-1}
\cup p_1^*(\pi'_0)^*F_t\bigr)\\
&= \pi_0^*\Theta_{r-1}\cup p_1^*(U_pF_t)\\
&= \pi_0^*\Theta_{r-1}\cup p_1^*F_t.
\end{aligned}
\] Here the third equality is the projection formula, and the last one follows from Lemma~\ref{lemTraceCompatibleOrdEisSeries}. Since the ordinary projector, the trace from tame level $N$ to tame level $M$, and the Abel--Jacobi map all commute with these correspondences, applying $\Tr^\ord_{t,s}$ and Proposition~\ref{propHeckeTraceCompatibilityOrdinary} proves Equation~\eqref{eqnOrdinaryRawNormVerified} for every $s$. 

 We now treat the variant. The cyclotomic trace is computed by the same unipotent identity as in the proof of Proposition~\ref{propNormRelationForFullThetaSystem}: \[
\sum_{j=0}^{p-1}u_{(1+jp^{r-1})/p^r}^*F_t
=\delta_1^*u_{1/p^{r-1}}^*(U_pF_t)
=\delta_1^*u_{1/p^{r-1}}^*F_t,
\qquad \delta_1(z)=pz.
\] These identities are read on a common curve with upper-left level $Np^t$ and lower-left level $Np^L$, where $L\geq t+r$. For this curve, the two maps defining the $U_p$ correspondence have source with upper-left level $Np^t$ and lower-left level $Np^{L+1}$, and are again $z\mapsto z$ and $z\mapsto pz$. Combining this identity with the norm relation for the theta class of conductor $\pfrk^r$, namely the $\pfrk$-direction trace computed at the end of the proof of Proposition~\ref{propNormRelationForFullThetaSystem}, we obtain that the corestriction of the cup product is \[
U_p^{-r}\,\prescript{\cfrk'}{\cfrk}{\bm\vartheta}^{\abs}_{\Nfrk\pfrk^{r-1}}
\cup p_1^*\delta_1^*\bigl(u_{1/p^{r-1}}^*F_t\bigr).
\] Applying $U_p$ and the projection formula moves the translated Eisenstein factor outside the push-forward, and we obtain \[
U_p^{-(r-1)}\,\prescript{\cfrk'}{\cfrk}{\bm\vartheta}^{\abs}_{\Nfrk\pfrk^{r-1}}
\cup p_1^*u_{1/p^{r-1}}^*F_t.
\] Lemma~\ref{lemStandardHidaLemma}, followed by the same trace and Abel--Jacobi maps as above, proves the asserted relation for $\widetilde Z^\ord$. 

 Finally, $U_p$ is an automorphism of the ordinary lattice and commutes with corestriction, so that multiplying Equation~\eqref{eqnOrdinaryRawNormVerified} by $U_p^{r-1}$ proves Equation~\eqref{eqnOrdinaryNormalizedNorm}. \end{proof} 

 \subsubsection{The two-variable Euler system} 

 In this subsection, we assemble the ordinary zeta elements into an Euler system. As in the proof of Theorem~\ref{thmEulerSystemAtPfrk}, the tame norm relations are first obtained for auxiliary classes, built from Eisenstein classes with tame parameters, and the coefficients are then descended. We start by making these Eisenstein classes explicit. 

 Put $N_0=\operatorname{lcm}(M,\Delta_\Kcal)$ and $L=N/N_0$. At the tame levels indexed by $\mathcal S^\natural$, we have $(L,N_0)=1$. For $b=(b_q)\in\prod_{q^a\parallel L}\Z/q^a\Z$, let $\mathcal E^\et_{N,m}(b)$ be the absolute Eisenstein class obtained from the class $F_\ord(1/N_0p^m)$ by replacing, at each $q^a\parallel L$, the spherical Schwartz function by \[
 \Psi^a_{q,b_q}(x_1,x_2)=
 \ebf_q(b_qx_1/q^a)\mathds1_{\Z_q}(x_1)
                     \mathds1_{q^a\Z_q}(x_2),
\] and by applying the same smoothing by $c_\circ$. These classes are finite averages of the classes $F^\et(\alpha,\beta)$ of Section~\ref{secConstructionEisClasses}, and have coefficients in $\Zp$; the Fourier coefficients appearing below lie in $\Ocal_N=\Ocal[\mu_N]$. Replacing the Eisenstein class in Definitions~\ref{defnOrdinaryHybridClasses} and~\ref{defnVariantOfOrdinaryHybridClass} by $\mathcal E^\et_{N,m}(b)$, translated by $u_{1/p^r}^*$ in the case of the variant, we define the classes $\Zcal^\ord(b)$ and $\widetilde\Zcal^\ord(b)$. The auxiliary Eisenstein class is the fixed combination \begin{equation}\label{eqnOrdinaryTameParameterInput}
 \mathcal E^{\et,\aux}_{N,m}
 =\frac1L\sum_b
   \left(\prod_{q^a\parallel L}\ebf_q(-b_q/q^a)\right)
   \mathcal E^\et_{N,m}(b).
\end{equation} Its local component at $q$ is the function $\Phi_q^a$ of Proposition~\ref{propHeckeNormRelations}: indeed, the same Fourier sum of the functions $\Psi^a_{q,b_q}$ equals $\Phi_q^a$. We note that the coefficients in Equation~\eqref{eqnOrdinaryTameParameterInput} are independent of $r$ and $s$, and that for $L=1$ the auxiliary class is the original class $\prescript{}{c_\circ}F^\et_\ord(1/N_0p^m)$. 

 We are now ready to state and prove the main theorem of this subsection. 

 \begin{thm}\label{thmOrdinaryEulerSystem} Index the tame levels by $\mathcal S^\natural(Mp\Delta_{\Kcal}c_\circ)$. There exist classes \[ \prescript{\tau}{\cfrk, c_\circ}{\Zscr}^\ord_{ \Nfrk p^r ,Mp^{s}} \in \Hrm^1(\Kcal[ \bar \Nfrk p^r  ], e\Hrm^1_\et(Y^1(Mp^s)/\Qbar, \Ocal(1))(\epsilon_\pfrk \tau))\] verifying the following properties. \begin{enumerate}[i)] \item We have $\prescript{\tau}{\cfrk, c_\circ}{\Zscr}^{\ord}_{ p^r, Mp^s} = U_p^{r}\prescript{\tau}{\cfrk, c_\circ}{\Zcal}^{\ord}_{ p^r, Mp^s}$. \item The class $\prescript{\tau}{\cfrk, c_\circ}{\Zscr}^{\ord}_{ \Nfrk p^r, Mp^s}$ is a linear combination, with coefficients independent of $r$ and $s$, of the classes $U_p^r\prescript{\tau}{\cfrk,c_\circ}{\Zcal}^{\ord}_{\Nfrk p^r,Mp^s}(b)$, as $b$ varies. \item For any prime $\qfrk$ above a rational prime $q\nmid Npc_\circ$, with $Q=N_{\Kcal/\Q}(\qfrk)$, and any $r \geq 1$, we have \[ \Cores^{\Kcal[ \bar \Nfrk \bar\qfrk p^r ]}_{\Kcal[\bar \Nfrk p^r]} \prescript{\tau}{\cfrk, c_\circ}{\Zscr}^{\ord}_{ \Nfrk \qfrk p^r, Mp^s}= P_{\bar\qfrk}^\tau(Q^{-1}\Frob_{
\bar\qfrk}^{-1}) \cdot \prescript{\tau}{\cfrk, c_\circ}{\Zscr}^{\ord}_{\Nfrk p^r, Mp^s}. \] \item For $r\geq2$, we have \[
\Cores_{\Kcal[\bar\Nfrk p^{r-1}]}^{\Kcal[\bar\Nfrk p^r]}
\prescript{\tau}{\cfrk,c_\circ}{\Zscr}^{\ord}_{\Nfrk p^r,Mp^s}
=\prescript{\tau}{\cfrk,c_\circ}{\Zscr}^{\ord}_{\Nfrk p^{r-1},Mp^s},
\] and, for all $s\geq1$, \[ \Tr_{s+1,s}^\ord\;\prescript{\tau}{\cfrk,c_\circ}{\Zscr}^{\ord}_{\Nfrk p^r,Mp^{s+1}}=\prescript{\tau}{\cfrk,c_\circ}{\Zscr}^{\ord}_{\Nfrk p^r,Mp^s}.\] \end{enumerate} Moreover, there exist classes \[ \prescript{\tau}{\cfrk, c_\circ}{\widetilde{\Zscr}}^\ord_{ \Nfrk p^r ,Mp^{s}} \in \Hrm^1(\Kcal[ \bar \Nfrk p^r  ], e\Hrm^1_\et(Y^1(Mp^s)/\Qbar, \Ocal(1))(\epsilon_\pfrk \tau)),\] with $\prescript{\tau}{\cfrk, c_\circ}{\widetilde{\Zscr}}^{\ord}_{ p^r, Mp^s} = U_p^{r}\prescript{\tau}{\cfrk, c_\circ}{\widetilde{\Zcal}}^{\ord}_{ p^r, Mp^s}$, which verify the analogous properties (ii)--(iv). \end{thm} \begin{proof} We apply the coefficient descent of the proof of Theorem~\ref{thmEulerSystemAtPfrk} to the normalized classes $U_p^r\Zcal^\ord$ formed with the auxiliary Eisenstein class \eqref{eqnOrdinaryTameParameterInput}. At the base level $L=1$, these agree with the classes defined using $F$. The auxiliary class has the same local component at $p$ as $F_\ord$, so that its $U_p$-eigenvalue is $1$ and the classes are still compatibile under the ordinary trace. Equation~\eqref{eqnOrdinaryTameParameterInput} gives property~(ii), with coefficients in $\Ocal_N$ before applying the fixed $\Ocal$-linear retraction. The two relations of property~(iv) have been proven in Proposition~\ref{propHeckeTraceCompatibilityOrdinary} and Proposition~\ref{propNormRelationAtPOrdinary} respectively. Finally, the tame relations of property~(iii) are governed by the same local representation-theoretic calculation as in the proof of Proposition~\ref{propAuxiliaryEulerSystemOneVariable}, since the local component of the auxiliary class at each new tame prime is exactly $\Phi_q^a$. \end{proof} 

 \subsubsection{Infinite level and $\Lambda$-adic ordinary Euler system} 

 In this subsection, we interpret the Euler system of Theorem~\ref{thmOrdinaryEulerSystem} as an Euler system with values in a large $\Lambda_{\Gcal_\Kcal}$-module, in the spirit of Definition~\ref{defnInfiniteLevelEulerSystems}. 

 We begin with a Lemma that allows us to pass from systems of cohomology classes compatible under the ordinary trace to systems of cohomology classes compatible under the usual trace maps. Put $e'=\lim_n(U'_p)^{n!}$ on $Y_1(Mp^s)$. 

 \begin{lem}\label{lemOrdinaryTraceVsUsualTrace} For all $s \geq 1$, the map \[ e\Hrm^1_\et(Y^1(Mp^s)_{/\Qbar}, \Zp(1)) \xrightarrow{w_{Mp^s}\circ U_p^{-s}} e'\Hrm^1_\et(Y_1(Mp^s)_{/\Qbar}, \Zp(1))\] induces a Galois equivariant isomorphism \[ \varprojlim_{\Tr^\ord_{s+1,s}} e \Hrm^1_\et(Y^1(Mp^s)_{/\Qbar}, \Zp(1)) \simeq  \Hrm^1_\Oh(Y_1(M))\defeq \varprojlim_{(\pi_{Mp^{s+1}/Mp^{s}})_* } e'\Hrm^1_\et(Y_1(Mp^s)_{/\Qbar}, \Zp(1)), \] which intertwines the action of $T_\ell$ with that of $T'_\ell$, and the action of $\langle \ell \rangle$ with that of $\langle \ell \rangle' \defeq \langle \ell \rangle ^{-1}$. \end{lem} \begin{proof} The operator $U_p$ is an integral automorphism of the ordinary summand, so that $U_p^{-s}$ is defined on this lattice. The Atkin--Lehner map $w_{Mp^s}:Y^1(Mp^s)\to Y_1(Mp^s)$ is defined over $\Q$, so that the map of the statement is Galois equivariant. Equation~(2.3.3) of \cite{ohtaPadicEichlerShimuraIsomorphism1995} gives the compatibility \[
(\pi_{Mp^{s+1}/Mp^s})_*w_{Mp^{s+1}}U_p^{-(s+1)}
=w_{Mp^s}U_p^{-s}\Tr^\ord_{s+1,s}.
\] Since the Atkin--Lehner map interchanges $U_p$ and $U'_p$, the target is the $e'$-ordinary summand. Taking inverse limits proves the assertion. \end{proof} 

 In light of Lemma~\ref{lemOrdinaryTraceVsUsualTrace}, and of the same procedure involving Shapiro's Lemma as in Definition~\ref{defnInfiniteLevelEulerSystems}, we can reformulate Theorem~\ref{thmOrdinaryEulerSystem} as follows. 

 \begin{thm}[Reformulation of Theorem \ref{thmOrdinaryEulerSystem}]\label{thmInfiniteLevelLambdaAdicOrdinaryEulerSystem} Let $\Lambda_{\Gcal_\Kcal} \defeq \Zp \llbracket \Gal(\Kcal[p^\infty]/\Kcal)\rrbracket$, and put $\Lambda_{\Nfrk,p}=\Zp\llbracket\Gal(\Kcal[\bar\Nfrk p^\infty]/\Kcal[\bar\Nfrk])\rrbracket$, on which $G_{\Kcal[\bar\Nfrk]}$ acts by the inverse of the tautological character. Under the hypotheses of Theorem~\ref{thmOrdinaryEulerSystem}, there exist classes \[ \prescript{\tau}{\cfrk, c_\circ}{\underline{\Zscr}}^\ord_{ \Nfrk p^\infty ,Mp^{\infty}} \in \Hrm^1(\Kcal[ \bar \Nfrk ], \bigl(\Hrm^1_{\Oh}(Y_1(M))\otimes_{\Zp}\Ocal\bigr)(\epsilon_\pfrk\tau)\hat\otimes_{\Zp}\Lambda_{\Nfrk,p})\] verifying the following properties. \begin{enumerate}[i)] \item We have $\prescript{\tau}{\cfrk, c_\circ}{\underline{\Zscr}}^{\ord}_{ p^\infty, Mp^\infty} = \varprojlim_{r,s} w_{Mp^s} U_p^{r-s}\prescript{\tau}{\cfrk, c_\circ}{\Zcal}^{\ord}_{ p^r, Mp^s}$, where the inverse limit is taken with respect to the corestriction maps along $r$ and with respect to the natural trace maps along $s$. \item For any prime $\qfrk$ above a rational prime $q\nmid Npc_\circ$, with $Q=N_{\Kcal/\Q}(\qfrk)$, we have \[ \Cores^{\Kcal[\bar\Nfrk\bar\qfrk]}_{\Kcal[\bar\Nfrk]} \prescript{\tau}{\cfrk, c_\circ}{\underline{\Zscr}}^{\ord}_{ \Nfrk \qfrk p^\infty, Mp^\infty}= (P_{\bar\qfrk}^\tau)'(Q^{-1}\Frob_{
\bar\qfrk}^{-1}) \cdot \prescript{\tau}{\cfrk, c_\circ}{\underline{\Zscr}}^{\ord}_{\Nfrk p^\infty, Mp^\infty}. \] Here the corestriction includes the coefficient map $\Lambda_{\Nfrk\qfrk,p}\to\Lambda_{\Nfrk,p}$ induced by the restriction of Galois groups, and $(P_{\bar\qfrk}^\tau)' = w_{Mp^\infty} (P_{\bar\qfrk}^\tau) w_{Mp^\infty}^{-1}$. \end{enumerate} A completely analogous statement holds for the variants \[ \prescript{\tau}{\cfrk, c_\circ}{\underline{\widetilde{\Zscr}}}^{\ord}_{ p^\infty, Mp^\infty} \defeq  \varprojlim_{r,s} w_{Mp^s} U_p^{r-s}\prescript{\tau}{\cfrk, c_\circ}{\widetilde{\Zcal}}^{\ord}_{ p^r, Mp^s}.\] \end{thm} 

 \clearpage \subsection{Notation guide and construction diagrams}\label{subsecEulerSystemNotationGuide} 

 \paragraph{Notational guiding principles} The notation records three successive stages: an absolute degree-$3$ hybrid class ($G\Theta$, $H\Theta$, or $F\Theta$), its Abel--Jacobi image $Z$ and auxiliary coefficient class $\Zcal$, and the Euler-system class $\Zscr$. The superscript $\aux$ selects the Fourier-transformed Eisenstein input; $\ord$ selects the ordinary construction; a tilde selects the translated Eisenstein variant. An underline records passage to the $Y_1$-tower by $w_{Mp^s}U_p^{-s}$ and then to the simultaneous inverse limit. The left superscript $\cfrk'$ specifies an auxiliary theta factor, whereas $\tau$ specifies its fixed character combination. The lower-left indices $\cfrk,c_\circ$ record the main theta index and the Eisenstein smoothing integer. We suppress these indices in the diagrams. 

 The two tower conventions must be kept separate. In the one-variable construction the subscript $\Nfrk\pfrk^r$ has field $\Kcal[\Nfrk\pfrk^r]$ and modular curve $Y^1(M)_s$. In the ordinary construction $p^r=(p)^r=\pfrk^r\pfrkbar^r$, the subscript is $\Nfrk p^r$, the field is $\Kcal[\bar\Nfrk p^r]$, and the modular curve is $Y^1(Mp^s)$. Thus the ordinary tame norm relation uses $P_{\bar\qfrk}^{\tau}(Q^{-1}\Frob_{\bar\qfrk}^{-1})$ when $\qfrk$ is added to the class subscript. All Frobenius elements in this section are arithmetic. The ordinary Euler-system statements, including their infinite-level and tilded versions, use the admissible tame index set of Theorem~\ref{thmOrdinaryEulerSystem}. 

 \begingroup \footnotesize \setlength{\LTpre}{0.5em} \setlength{\LTpost}{0.5em} \setlength{\tabcolsep}{4pt} \renewcommand{\arraystretch}{1.18} 

 \begin{longtable}{>{\raggedright\arraybackslash}p{0.245\textwidth} >{\raggedright\arraybackslash}p{0.515\textwidth} >{\raggedright\arraybackslash}p{0.16\textwidth}} \caption{Main objects in the Euler-system section.}\label{tabEulerSystemNotationMain}\\ \hline \textbf{Notation} & \textbf{Ambient space / meaning} & \textbf{Defined or constructed at}\\ \hline \endfirsthead \multicolumn{3}{l}{\small\itshape Table~\ref{tabEulerSystemNotationMain} continued.}\\ \hline \textbf{Notation} & \textbf{Ambient space / meaning} & \textbf{Defined or constructed at}\\ \hline \endhead \hline \multicolumn{3}{r}{\small\itshape Continued on the next page.}\\ \endfoot \hline \endlastfoot 

 $\displaystyle
\begin{gathered}
S(U),\quad\Sigma(U),\\ \iota:S(U)\hookrightarrow\Sigma(U),\\ Y^1(M)_s,\quad S^1(M)_s,\\ S^1(L)
\end{gathered}
$ & $S(U)=Y(U)\times_{\Q}Y^1(\Delta_{\Kcal} p)$ is the product of two affine curves; $\Sigma(U)=X(U)\times_{\Q}X^1(\Delta_{\Kcal} p)$ is its compactification. The first factor of $S^1(M)_s$ has compact open subgroup $\bigl(
\begin{smallmatrix}
1+Mp^s\hat\Z&p^s\hat\Z\\Mp^s\hat\Z&\hat\Z
\end{smallmatrix}
\bigr) \cap\GL_2(\hat\Z)$. By contrast, $S^1(L)=Y^1(L)\times_{\Q}Y^1(\Delta_{\Kcal} p)$; the subscript $s$ in $S^1(M)_s$ imposes an additional upper-right congruence. & Opening of Section~\ref{secEulerSystem}; Definition~\ref{defnTwistedHybridClasses}.\\ 

 $\displaystyle
\begin{gathered}
{}^{\cfrk'}_{\cfrk}\bm\theta^{\abs}_{\Nfrk\pfrk^r,m},\\ {}^{\tau}_{\cfrk}\bm\theta^{\abs}_{\Nfrk\pfrk^r,m},\\ {}^{\cfrk'}_{\cfrk}\bm\vartheta^{\abs}_{\Nfrk p^r},\\ {}^{\tau}_{\cfrk}\bm\vartheta^{\abs}_{\Nfrk p^r}
\end{gathered}
$ & Absolute degree-$2$ theta inputs with Tate twist $(1)$. The twisted $\bm\theta$-classes are defined over $\Kcal[\Nfrk\pfrk^r]$ at first-factor levels $(r,m)$; the full-variation $\bm\vartheta$-classes are defined over $\Kcal[\bar\Nfrk p^r]$. They are restricted from compact surfaces and pulled to the common level before forming the hybrids. & Definition~\ref{defnTwistedThetaClasses}; Proposition~\ref{propAbsoluteTwistedClasses}; Definition~\ref{defnFullVariationTheta}.\\ 

 $\displaystyle
\begin{gathered}
{}_{c_\circ}G^{\et}_{Np^m}(1,0;b),\\ {}_{c_\circ}H^{\et}_{Np^m}(1,0;1),\\ {}_{c_\circ}F^{\et}_{\ord}(1/Np^m)
\end{gathered}
$ & Absolute degree-$1$ Eisenstein classes with Tate twist $(1)$. The primary $G$-input has $b=1$; the $H$-input is $N^{-1}\sum_{b\bmod N}\ebf_f(-b/N)G^{\et}_{Np^m}(1,0;b)$ over $\Ocal_N=\Ocal[\zeta_N]$. The first two descend to $B_m$; the ordinary input lies on $Y^1(Np^m)$, is fixed by $U_p$, and is compatible under ordinary trace. & Definition~\ref{defnTwistedHybridClasses}; Equation~\eqref{eqnAbsoluteEtaleHSectionFive}; Lemma~\ref{lemTraceCompatibleOrdEisSeries}.\\ 

 $\displaystyle
\begin{gathered}
{}^{\cfrk'}_{\cfrk,c_\circ}G\Theta_{\Nfrk\pfrk^r,Mp^s},\\ {}^{\tau}_{\cfrk,c_\circ}G\Theta_{\Nfrk\pfrk^r,Mp^s},\\ {}^{\cfrk'}_{\cfrk,c_\circ}H\Theta_{\Nfrk\pfrk^r,Mp^s}
\end{gathered}
$ & Pull the absolute theta and Eisenstein factors to $S^1(N)_m$, cup them, and trace to $S^1(M)_s$. The $G\Theta$-classes lie in $\Hrm^3_{\et}(S^1(M)_s/\Kcal[\Nfrk\pfrk^r],\Zp(2))$, or with $\Ocal(2)$ in the $\tau$-branch. The $H\Theta$-classes, including their $\tau$-branches, use $\Ocal_N(2)$ and the fixed Fourier combination of all tame parameters $b$. & Definitions~\ref{defnTwistedHybridClasses} and~\ref{defnTwistedHybridClassesHVariant}.\\ 

 $\displaystyle
\begin{gathered}
{}^{\cfrk'}_{\cfrk,c_\circ}F\Theta_{\Nfrk\pfrk^r,Mp^s},\\ \pi^\circ_{Mp^s}
\end{gathered}
$ & The one-variable change-of-level hybrid: $F\Theta_{\Nfrk\pfrk^r,Mp^s}=(\pi^\circ_{Mp^s})_*G\Theta_{\Nfrk\pfrk^r,Mp^s}$ on $S^1(Mp^s)$, over $\Kcal[\Nfrk\pfrk^r]$. Its defining cup product with $F^{\et}_{\ord}$ has the factor $1/N$. This is distinct from the ordinary full-variation hybrid with subscript $\Nfrk p^r$ below. & Remark~\ref{rmqChangeOfLevelStructureForHybridClasses}; Equation~\eqref{eqnDescendedEisThetaClass}.\\ 

 $\displaystyle
\begin{gathered}
F^\bullet,\quad\Hrm^n_{\et}(Y,\Fcal)_0,\\ \AJ_{\et}
\end{gathered}
$ & The Hochschild--Serre filtration and its null-homologous part $F^1=\ker(\Hrm^n_{\et}(Y,\Fcal)\to\Hrm^n_{\et}(Y_{\Qbar},\Fcal))$. The Abel--Jacobi map is the quotient to $F^1/F^2=\Hrm^1(G_F,\Hrm^{n-1}_{\et}(Y_{\Qbar},\Fcal))$. Here $n=3$, and geometric degree-$3$ cohomology vanishes because both surface factors are affine curves. & Subsection~\ref{subsectionAbelJacobi}; Equation~\eqref{eqnAbelJacobi}.\\ 

 $\displaystyle
\begin{gathered}
{}^{\cfrk'}_{\cfrk,c_\circ}Z_{\Nfrk\pfrk^r,Mp^s},\\ {}^{\tau}_{\cfrk,c_\circ}Z_{\Nfrk\pfrk^r,Mp^s},\\ {}^{\tau}_{\cfrk,c_\circ}Z^{\aux}_{\Nfrk\pfrk^r,Mp^s}
\end{gathered}
$ & Raw Abel--Jacobi images of $G\Theta$ and $H\Theta$ in degree-$1$ Galois cohomology over $\Kcal[\Nfrk\pfrk^r]$, with geometric coefficient module $\Hrm^2_{\et}(S^1(M)_s/\Qbar,\Zp(2))$ and the indicated scalar extensions. Their specified CM-valued lifts have coefficients $\Hrm^1_{\et}(Y^1(M)_s/\Qbar,\Zp(2))\otimes_{\Zp}\CM_0$. The auxiliary branch uses $\Ocal_N$, and also has individual $\cfrk'$-variants. & Definition~\ref{defnTraceCompatibleZeta}; Lemma~\ref{lemZetaElementIsCMSecondFactor}.\\ 

 $\displaystyle
\begin{gathered}
\CM_0,\quad I'_p,\\ \CM'_0,\quad\CM_\tau,\quad\chi_\tau
\end{gathered}
$ & $\CM_0$ is the simultaneous kernel of $T_\ell$ on $\Hrm^1_{\et}(Y^1(\Delta_{\Kcal} p)/\Qbar,\Zp)$ for inert $\ell\nmid\Delta_{\Kcal} p$. The inertia group $I'_p$ is at the place of $\Kcal[p]$ selected by $\iota_p$; $\CM'_0$ is the maximal torsion-free $G_\Kcal$-quotient on which it acts trivially. For a $\tau$-class we use the auxiliary line $\CM_\tau=\Ocal b_\tau$, with the coefficient identification $\CM_\tau\simeq\Ocal(\chi_\tau)$, where $\chi_\tau=\omega_{\cyc}^{-1}\epsilon_{\pfrkbar}^{-1}\tau$. & Lemma~\ref{lemZetaElementIsCMSecondFactor}; Definition~\ref{defnCMProjectionOfZetaElements}.\\ 

 $\displaystyle
\begin{gathered}
{}^{\cfrk'}_{\cfrk,c_\circ}\Zcal,\\ {}^{\tau}_{\cfrk,c_\circ}\Zcal,\\ \Zcal^{\aux},\quad T_{s,\tau},\\ \mu_\tau=\epsilon_\pfrk\tau
\end{gathered}
$ & The untwisted quotient classes and the refined $\CM_\tau$-valued classes. The $\tau$-coefficient module is $T_{s,\tau}=\Hrm^1_{\et}(Y^1(M)_s/\Qbar,\Ocal(1))(\mu_\tau)$, using $\varepsilon_{\cyc}\chi_\tau=\mu_\tau$. The auxiliary classes have coefficients $T_{s,\tau}\otimes_{\Ocal}\Ocal_N$ and are the fixed Fourier combination of the family $\Zcal(b)$, not merely of the single class with $b=1$. & Definition~\ref{defnCMProjectionOfZetaElements}; Equation~\eqref{eqnTameAuxiliaryFourierCombination}.\\ 

 $\displaystyle
\begin{gathered}
P_\lfrk(X),\quad P_\qfrk^\tau(X),\\ Q=N_{\Kcal/\Q}(\qfrk)
\end{gathered}
$ & For $\ell$ below $\lfrk$, the polynomial is $1-T_\ell X+\ell S_\ell X^2$ in residue degree $1$, and $1-(T_\ell^2-2\ell S_\ell)X+\ell^2S_\ell^2X^2$ in degree $2$. In the inert case, $P_\lfrk(X^2)=P_{\ell^2}(X)$. The twist is $P_\qfrk^\tau(X)=P_\qfrk(\mu_\tau(\Frob_\qfrk)X)$. Both the auxiliary classes and the coefficient-descended system use $Q^{-1}\Frob_\qfrk^{-1}$. & Definition~\ref{defnHeckePolynomialsForK}; Proposition~\ref{propAuxiliaryEulerSystemOneVariable}; Theorem~\ref{thmEulerSystemAtPfrk}.\\ 

 $\displaystyle {}^{\tau}_{\cfrk,c_\circ}\Zscr_{\Nfrk\pfrk^r,Mp^s}$ & The coefficient-descended class in $\Hrm^1(\Kcal[\Nfrk\pfrk^r],T_{s,\tau})$. It is compatible under corestriction in $r$ and trace in $s$. At tame conductor $1$, it equals $\Zcal^{\aux}_{\pfrk^r,Mp^s}$; the theorem also permits a prescribed base level $\Nfrk_0$. & Theorem~\ref{thmEulerSystemAtPfrk}.\\ 

 $\displaystyle
\begin{gathered}
\Hsmile^1_{\et},\\ \Lambda_{\pfrk^\infty},\\ \Zscr_{\Nfrk,Mp^s},\\ \Zscr_{\Nfrk\pfrk^\infty,Mp^s},\\ \Zscr_{\Nfrk\pfrk^r,Mp^\infty},\\ \Zscr_{\Nfrk\pfrk^\infty,Mp^\infty}
\end{gathered}
$ & $\Hsmile^1_{\et}(Y^1(M)_\infty/\Qbar,\Zp(1))$ is the inverse limit under the usual modular-curve traces. For fixed $\Nfrk$, $\Lambda_{\pfrk^\infty}=\Ocal\llbracket\Gal(\Kcal[\Nfrk\pfrk^\infty]/\Kcal[\Nfrk])\rrbracket$ has inverse tautological Galois action. The level-$r=0$ class is the corestriction from $\Kcal[\Nfrk\pfrk]$. The three infinite-level classes take limits in $r$, in $s$, and in both. The $r$-limit lies in $\Hrm^1(\Kcal[\Nfrk],T_{s,\tau}\hat\otimes_{\Ocal}\Lambda_{\pfrk^\infty})$; the double limit replaces finite-level cohomology by $\Hsmile^1_{\et}$. & Equation \eqref{eqnCompletedBMCohomology}; Definition \ref{defnInfiniteLevelEulerSystems}; Equation \eqref{eqnLambdaAdicEulerSystem}.\\ 

 $\displaystyle
\begin{gathered}
e=\lim_n U_p^{n!},\\ \Tr_{m,s}^{\ord},\quad\pi_{m,s}^1
\end{gathered}
$ & The ordinary projector and ordinary trace on the $Y^1$-tower. The latter is the finite trace $(\pi_{m,s}^1)_*$ to an intermediate level, followed by the inverse of Hida's ordinary pullback isomorphism. On surfaces both operators act on the first factor; if $M\mid N$, $\Tr_{m,s}^{\ord}$ also includes the indicated tame trace from $N$ to $M$. & Lemma~\ref{lemStandardHidaLemma}; Definition~\ref{defnOrdinaryTrace}.\\ 

 $\displaystyle
\begin{gathered}
{}^{\cfrk'}_{\cfrk,c_\circ}F\Theta_{\Nfrk p^r,Mp^s},\\ {}^{\tau}_{\cfrk,c_\circ}F\Theta_{\Nfrk p^r,Mp^s},\\ {}^{\cfrk'}_{\cfrk,c_\circ}\widetilde F\Theta_{\Nfrk p^r,Mp^s}
\end{gathered}
$ & Ordinary full-variation hybrid classes obtained by cupping on $S(A_{m,t})$, $t=\max(2r,s)$, applying $e$, descending by the inverse ordinary pullback, and applying $\Tr_{m,s}^{\ord}$. Their ambient group is $e\Hrm^3_{\et}(S^1(Mp^s)/\Kcal[\bar\Nfrk p^r],\Zp(2))$, or with $\Ocal(2)$ in the $\tau$-branch. The tilded variant pairs $U_p^{-r}\bm\vartheta^{\abs}_{\Nfrk\pfrk^r}$ with the translated Eisenstein input $\widetilde F^{\et}_{\ord,r}$. & Definitions~\ref{defnOrdinaryHybridClasses} and~\ref{defnVariantOfOrdinaryHybridClass}.\\ 

 $\displaystyle
\begin{gathered}
Z^{\ord}_{\Nfrk p^r,Mp^s},\\ \Zcal^{\ord}_{\Nfrk p^r,Mp^s},\\ \widetilde Z^{\ord}_{\Nfrk p^r,Mp^s},\\ \widetilde\Zcal^{\ord}_{\Nfrk p^r,Mp^s}
\end{gathered}
$ & Ordinary Abel--Jacobi images and their auxiliary coefficient classes, with individual $\cfrk'$- and character $\tau$-versions. The raw CM coefficient module is $e\Hrm^1_{\et}(Y^1(Mp^s)/\Qbar,\Zp(2))\otimes_{\Zp}\CM_0$; the line $\CM_\tau$ gives $e\Hrm^1_{\et}(Y^1(Mp^s)/\Qbar,\Ocal(1))(\mu_\tau)$. They are ordinary-trace compatible and satisfy $U_p\Cores(Z^{\ord}_r)=Z^{\ord}_{r-1}$, also for the projected and tilded classes. & ``Ordinary zeta elements''; Propositions~\ref{propHeckeTraceCompatibilityOrdinary} and~\ref{propNormRelationAtPOrdinary}.\\ 

 $\displaystyle
\begin{gathered}
{}^{\tau}_{\cfrk,c_\circ}\Zscr^{\ord}_{\Nfrk p^r,Mp^s},\\ {}^{\tau}_{\cfrk,c_\circ}\widetilde\Zscr^{\ord}_{\Nfrk p^r,Mp^s}
\end{gathered}
$ & Under the theorem's hypotheses, the corrected ordinary systems over $\Kcal[\bar\Nfrk p^r]$ with coefficient module $e\Hrm^1_{\et}(Y^1(Mp^s)/\Qbar,\Ocal(1))(\mu_\tau)$. The raw normalization is $U_p^r\Zcal^{\ord}$, so corestriction in $r$ has no remaining $U_p$ factor. At tame conductor $1$, $\Zscr^{\ord}=U_p^r\Zcal^{\ord}$, and likewise for the tilded variant. & Equation \eqref{eqnOrdinaryNormalizedNorm}; Theorem \ref{thmOrdinaryEulerSystem}.\\ 

 $\displaystyle
\begin{gathered}
e'=\lim_n(U'_p)^{n!},\\ \Hrm^1_{\Oh}(Y_1(M)),\\ w_{Mp^s}U_p^{-s}
\end{gathered}
$ & The $e'$-ordinary $Y_1$ inverse limit, formed with the usual traces and coefficients $\Zp(1)$. The displayed map identifies it with the $e$-ordinary $Y^1$ inverse limit formed with ordinary traces; it intertwines $T_\ell$ with $T'_\ell$ and diamonds with their inverses. & Lemma~\ref{lemOrdinaryTraceVsUsualTrace}.\\ 

 $\displaystyle
\begin{gathered}
\Lambda_{\Nfrk,p},\\ {}^{\tau}_{\cfrk,c_\circ}\underline{\Zscr}^{\ord}_{\Nfrk p^\infty,Mp^\infty},\\ \underline{\widetilde\Zscr}^{\ord},\quad(P_{\bar\qfrk}^\tau)'
\end{gathered}
$ & Here $\Lambda_{\Nfrk,p}=\Zp\llbracket\Gal(\Kcal[\bar\Nfrk p^\infty]/\Kcal[\bar\Nfrk])\rrbracket$. The underlined class lies in $\Hrm^1(\Kcal[\bar\Nfrk], (\Hrm^1_{\Oh}(Y_1(M))\otimes_{\Zp}\Ocal)(\mu_\tau) \hat\otimes_{\Zp}\Lambda_{\Nfrk,p})$. At tame conductor $1$ it is $\varprojlim_{r,s}w_{Mp^s}U_p^{r-s}\Zcal^{\ord}_{p^r,Mp^s}$. The tame polynomial is conjugated by $w_{Mp^\infty}$; the same construction applies to the tilded system under the same hypotheses. & Theorem~\ref{thmInfiniteLevelLambdaAdicOrdinaryEulerSystem}.\\ 

 \end{longtable} 

 \begin{longtable}{>{\raggedright\arraybackslash}p{0.245\textwidth} >{\raggedright\arraybackslash}p{0.515\textwidth} >{\raggedright\arraybackslash}p{0.16\textwidth}} \caption{Auxiliary notation, maps, and proof-specific objects.}\label{tabEulerSystemNotationAuxiliary}\\ \hline \textbf{Notation} & \textbf{Ambient space / meaning} & \textbf{Defined or used at}\\ \hline \endfirsthead \multicolumn{3}{l}{\small\itshape Table~\ref{tabEulerSystemNotationAuxiliary} continued.}\\ \hline \textbf{Notation} & \textbf{Ambient space / meaning} & \textbf{Defined or used at}\\ \hline \endhead \hline \multicolumn{3}{r}{\small\itshape Continued on the next page.}\\ \endfoot \hline \endlastfoot 

 $\displaystyle
\begin{gathered}
M,\ s,\ r,\ m=\max(r,s),\\ \Nfrk,\ N,\ c_\circ,\\ \cfrk,\ \cfrk',\ \tau,\ \Ocal_N
\end{gathered}
$ & $M$ is prime to $p$ and $N=\operatorname{lcm}(M,\Delta_{\Kcal} N_{\Kcal/\Q}(\Nfrk))$. The smoothing integer satisfies $(c_\circ,6M\Delta_{\Kcal} p)=1$ and the initial construction assumes $(\Nfrk,Mpc_\circ)=1$. The theta ideals satisfy the coprimality conditions in the relevant definition. The branch character is $\tau:\Gal(\Kcal[\pfrk]/\Kcal)\to\Ocal^\times$; $\Ocal_N=\Ocal[\zeta_N]$ consists of coefficient scalars with trivial Galois action. & Definitions~\ref{defnTwistedHybridClasses} and~\ref{defnOrdinaryHybridClasses}; Equation~\eqref{eqnAbsoluteEtaleHSectionFive}.\\ 

 $\displaystyle
\begin{gathered}
p_1,\ \pi_m,\ \pi'_m,\\ B_m,\ \pi_{Np^m/Mp^s},\\ \pi^\circ_{Np^m/Mp^s}
\end{gathered}
$ & The first projection; the maps pulling theta and Eisenstein classes to $S^1(N)_m$; and the finite maps to the target level. The Eisenstein target is $B_m=Y\bigl(
\begin{smallmatrix}
1+Np^m\hat\Z&p^m\hat\Z\\N\hat\Z&\hat\Z
\end{smallmatrix}
\bigr)$. The map $\pi_m$ includes restriction to the open surface; $\pi^\circ$ denotes the corresponding forgetful maps to $S^1(Mp^s)$. & Definition~\ref{defnTwistedHybridClasses}; Remark~\ref{rmqChangeOfLevelStructureForHybridClasses}.\\ 

 $\displaystyle
\begin{gathered}
K_t,\ A_{r,t},\ L_s,\ B_t,\\ \pi^0,\ \pi^1,\ a_t,\ a_L,\\ q,\ b_t,\ b_L,\ \beta,\\ \theta_t,\ E_t
\end{gathered}
$ & Temporary levels, maps, and restricted inputs in the proof of modular trace compatibility. The factorization is $S(K_s)\xrightarrow{\pi^0}S(L_s)\xrightarrow{\pi^1}S(K_{s-1})$. Two Cartesian squares separate the theta trace $q_*\theta_s=\theta_{s-1}$ from the Eisenstein distribution relation $\beta_*E_s=E_{s-1}$. Here $q$ is a map; in the tame calculation below it is a rational prime. & Proof of Proposition~\ref{propTraceCompatibleHybrid}.\\ 

 $\displaystyle
\begin{gathered}
B_K^F,\ \Res_K^F,\ \Cores_F^K,\\ \sigma^*,\ \sigma_*
\end{gathered}
$ & $B_K^F:Y_K\to Y$ is the base-change map. Pullback and trace correspond to restriction and corestriction under $\AJ_{\et}$. The absolute action $\sigma^*$ corresponds to the cocycle action $\sigma_*c:g\mapsto\sigma c(\sigma^{-1}g\sigma)$. & Equations \eqref{eqnAJBaseChange}--\allowbreak\eqref{eqnAJCores}; Lemma \ref{lemCommutationOfAbelJacobiWithGalois}.\\ 

 $\displaystyle
\begin{gathered}
\Theta_q,\ E_q,\\ \operatorname{lift}_\tau,\ \operatorname{lift},\\ \Cscr
\end{gathered}
$ & In the tame calculation, $\Theta_q$ is the $\Ocal_{NQ}$-span of the paired geometric theta inputs and their level translates; $E_q$ is the local Schwartz module for the Eisenstein input. Their absolute lifts, cup product, Abel--Jacobi image, and tame trace define $\Cscr$ with target $\Hrm^1(F,\Hrm^2_{\et}(S^1(MQ)_r/\Qbar,\Zp(2)))\otimes_{\Zp}\Ocal_{NQ}$, where $F=\Kcal[\Nfrk\pfrk^r]$ and the calculation first sets $r=s$. & Equations \eqref{eqnTameThetaEdgeIsomorphism} and \eqref{eqnTameCMap}.\\ 

 $\displaystyle
\begin{gathered}
U_0,\ U^1(Q),\\ \Norm_{U_0}^{U^1(Q)},\ \St_\qfrk^*,\\ \Phi_q^a,\ \Phi^\circ
\end{gathered}
$ & The local compact levels, unnormalized coset sum, and theta stabilization/depletion operator in the tame norm calculation. The Eisenstein test vectors are $\Phi_q^a$ and $\Phi^\circ=\mathbf1_{\Z_q^2}$. Tracing $\Cscr$ intertwines the global trace with the local coset sum; operators are transported through $w_{Np^r}$ and the change of level structure. & Proposition \ref{propHeckeNormRelations}; Equation \eqref{eqnTameTraceIntertwining}; proof of Proposition \ref{propAuxiliaryEulerSystemOneVariable}.\\ 

 $\displaystyle
\begin{gathered}
\xi,\ \chi=\mu_\tau\xi,\\ \chi'=\varepsilon_{\cyc}(\chi^c)^{-1},\\ \gamma_{\qfrk,\xi},\ \alpha_\xi,\\ v_\xi^\circ,\ v_\xi^{[\gamma_{\qfrk,\xi}]}
\end{gathered}
$ & Character components and local theta vectors in the tame calculation. The $\xi^{-1}$-component corresponds to theta character $\chi'$. The split normalized parameter is $\gamma_{\qfrk,\xi}=q^{-1/2}\chi'(\Frob_{\bar\qfrk})$; in the inert case the parameters are $\alpha_\xi,-\alpha_\xi$, with $q\alpha_\xi^2=\chi'(\Frob_\qfrk)$. Here $\varepsilon_{\cyc}(\Frob_\qfrk)=Q$ uses the full cyclotomic character. & Equations \eqref{eqnTameCharacterConvention}--\allowbreak\eqref{eqnTameInertLocalCalculation}.\\ 

 $\displaystyle
\begin{gathered}
N_0=\operatorname{lcm}(M,\Delta_{\Kcal}),\\ \Nfrk_0,\ N_{\Nfrk_0},\ \rho
\end{gathered}
$ & $\Nfrk_0$ is an optional prescribed tame base ideal, with $N_{\Nfrk_0}=\operatorname{lcm}(M,\Delta_{\Kcal} N_{\Kcal/\Q}(\Nfrk_0))$. After enlarging $\Ocal$ to contain the base roots of unity, the chosen $\Ocal$-linear retraction $\rho:\bigcup_N\Ocal_N\to\Ocal$ descends coefficients without changing base classes. The auxiliary classes already satisfy the Cartier-dual norm relation with $P_\qfrk^\tau(Q^{-1}X)$. & Theorem~\ref{thmEulerSystemAtPfrk} and its proof.\\ 

 $\displaystyle
\begin{gathered}
FF(Np^r),\ C(Np^r),\\ C_\infty(N),\ Y(N)_r,\ \Lambda_\Q
\end{gathered}
$ & Kato-comparison notation: the cup product of two absolute Eisenstein classes, its Abel--Jacobi image, and its inverse limit. The connected-component description of the full-level curve gives a Shapiro image over $\Q(\zeta_{Np^r})$ with first-factor curve $Y(N)_r$; $\Lambda_\Q$ records the cyclotomic inverse limit. These objects explain the comparison and are not inputs to the new system. & Subsection \ref{subsecComparisonwithKato}; Equation \eqref{eqnConnectedComponentsPrincipalLevel}.\\ 

 $\displaystyle
\begin{gathered}
u_{1/p^r}^*,\\ {}_{c_\circ}\widetilde F^{\et}_{\ord,r}(1/Np^m),\\ \pi_i,\ \pi'_i\ (i=0,1),\ \delta_1
\end{gathered}
$ & The translated ordinary Eisenstein class is $u_{1/p^r}^*{}_{c_\circ}F^{\et}_{\ord}(1/Np^m)$, over $\Q(\zeta_{p^r})$ on the indicated higher lower-left level. The degeneracy maps in the ordinary norm proof have analytic expressions $z\mapsto p^iz$, with $U_p=(\pi'_1)_*(\pi'_0)^*$ and $\delta_1(z)=pz$. They prove the raw relation before the $U_p^r$ normalization. & Definition~\ref{defnVariantOfOrdinaryHybridClass}; proof of Proposition~\ref{propNormRelationAtPOrdinary}.\\ 

 \end{longtable} \endgroup 

 \begin{figure}[!htbp] \centering \resizebox{0.98\textwidth}{!}{\begin{tikzpicture}[ >=stealth, box/.style={draw,rounded corners,align=center,inner sep=5pt, text width=3.15cm,minimum height=1.15cm,font=\footnotesize}, lab/.style={fill=white,inner sep=1.1pt,font=\scriptsize,align=center} ] \node[box] (inputs) at (0,0) {$\bm\theta^{\abs}$ and $G^{\et}(b)$\\all $b\bmod N$}; \node[box] (hybrids) at (4.25,0) {$G\Theta(b)$\\absolute degree $3$, twist $(2)$}; \node[box] (raw) at (8.50,0) {$Z(b)$\\Galois degree $1$}; \node[box] (cm) at (12.75,0) {$\Zcal(b)$\\auxiliary coefficient line}; \node[box] (hinputs) at (0,-2.35) {$\bm\theta^{\abs}$ and $H^{\et}$\\coefficients $\Ocal_N$}; \node[box] (hhybrid) at (4.25,-2.35) {$H\Theta$}; \node[box] (hraw) at (8.50,-2.35) {$Z^{\aux}$}; \node[box] (hcm) at (12.75,-2.35) {$\Zcal^{\aux}$}; \node[box] (norms) at (12.75,-4.70) {Local norm calculation\\$P_\qfrk^\tau(Q^{-1}\Frob_\qfrk^{-1})$}; \node[box] (system) at (8.50,-4.70) {$\Zscr_{\Nfrk\pfrk^r,Mp^s}$\\$P_\qfrk^\tau(Q^{-1}\Frob_\qfrk^{-1})$}; \node[box] (limits) at (4.25,-4.70) {$\Zscr_{\Nfrk\pfrk^\infty,Mp^\infty}$\\inverse limits and Shapiro}; \node[box] (compat) at (0,-4.70) {Modular trace and\\$\pfrk$-corestriction compatibility}; \draw[->] (inputs) -- node[lab,above=20pt] {pull, cup, trace} (hybrids); \draw[->] (hybrids) -- node[lab,above=20pt] {$\AJ_{\et}$} (raw); \draw[->] (raw) -- node[lab,above=20pt] {auxiliary coefficients} (cm); \draw[->] (hinputs) -- node[lab,above=20pt] {pull, cup, trace} (hhybrid); \draw[->] (hhybrid) -- node[lab,above=20pt] {$\AJ_{\et}$} (hraw); \draw[->] (hraw) -- node[lab,above=20pt] {auxiliary coefficients} (hcm); \draw[->,dashed] (inputs) -- node[lab,right] {Fourier sum} (hinputs); \draw[->,dashed] (cm) -- node[lab,right] {same Fourier sum} (hcm); \draw[->] (hcm) -- (norms); \draw[->] (norms) -- node[lab,above=20pt] {coefficient descent\\by $\rho$} (system); \draw[->] (system) -- node[lab,above=20pt] {$\varprojlim_r,\varprojlim_s$} (limits); \draw[->,dashed] (compat) -- (limits);
\end{tikzpicture}}

\vspace{1.4em}
\resizebox{0.98\textwidth}{!}{\begin{tikzpicture}[
>=stealth, box/.style={draw,rounded corners,align=center,inner sep=5pt, text width=3.15cm,minimum height=1.15cm,font=\footnotesize}, lab/.style={fill=white,inner sep=1.1pt,font=\scriptsize,align=center} ] \node[box] (oin) at (0,0) {$\bm\vartheta^{\abs}_{\Nfrk p^r}$ and $F^{\et}_{\ord}$}; \node[box] (of) at (4.25,0) {$F\Theta_{\Nfrk p^r,Mp^s}$}; \node[box] (oz) at (8.50,0) {$Z^{\ord}\longrightarrow\Zcal^{\ord}$}; \node[box] (on) at (12.75,0) {$U_p^r\Zcal^{\ord}$\\corestriction compatible}; \node[box] (vin) at (0,-2.35) {$U_p^{-r}\bm\vartheta^{\abs}_{\Nfrk\pfrk^r}$\\and $\widetilde F^{\et}_{\ord,r}$}; \node[box] (vf) at (4.25,-2.35) {$\widetilde F\Theta_{\Nfrk p^r,Mp^s}$}; \node[box] (vz) at (8.50,-2.35) {$\widetilde Z^{\ord}\longrightarrow\widetilde\Zcal^{\ord}$}; \node[box] (vn) at (12.75,-2.35) {$U_p^r\widetilde\Zcal^{\ord}$\\corestriction compatible}; \node[box] (hyp) at (0,-5.20) {Admissible tame conductors\\$\mathcal S^\natural$}; \node[box] (out) at (6.375,-5.20) {$\Zscr^{\ord},\quad\widetilde\Zscr^{\ord}$\\corrected finite-level systems}; \node[box] (under) at (12.75,-5.20) {$\underline{\Zscr}^{\ord},\quad \underline{\widetilde\Zscr}^{\ord}$\\$Y_1$-tower, both Galois variables}; \draw[->] (oin) -- node[lab,above=20pt] {cup, $e$, $\Tr^{\ord}$} (of); \draw[->] (of) -- node[lab,above=20pt] {$\AJ_{\et}$, CM} (oz); \draw[->] (oz) -- node[lab,above=20pt] {$U_p^r$} (on); \draw[->] (vin) -- node[lab,above=20pt] {cup, $e$, $\Tr^{\ord}$} (vf); \draw[->] (vf) -- node[lab,above=20pt] {$\AJ_{\et}$, CM} (vz); \draw[->] (vz) -- node[lab,above=20pt] {$U_p^r$} (vn); \draw[-] (on.east) -- ++(0.45,0) |- (12.75,-3.85); \draw[->] (vn.south) -- (12.75,-3.85) -| (out.north); \draw[->,dashed] (hyp) -- node[lab,above=20pt] {tame correction} (out); \draw[->] (out) -- node[lab,above=20pt] {$w_{Mp^s}U_p^{-s}$,\\limits and Shapiro} (under);
\end{tikzpicture}}
\caption{Dependency roadmap for the Euler-system construction.
The upper diagram keeps the full family of tame Eisenstein parameters: the auxiliary branch is its Fourier sum.
Trace compatibility and the local norm calculation precede coefficient descent.
The lower diagram treats the ordinary construction and its translated Eisenstein variant in parallel, under the stated theorem hypotheses.
The ordinary hybrid and zeta classes have field $\Kcal[\bar\Nfrk p^r]$.
Dashed arrows record a linear combination, compatibility input, or hypothesis.}
\label{figEulerSystemNotationRoadmap}
\end{figure}
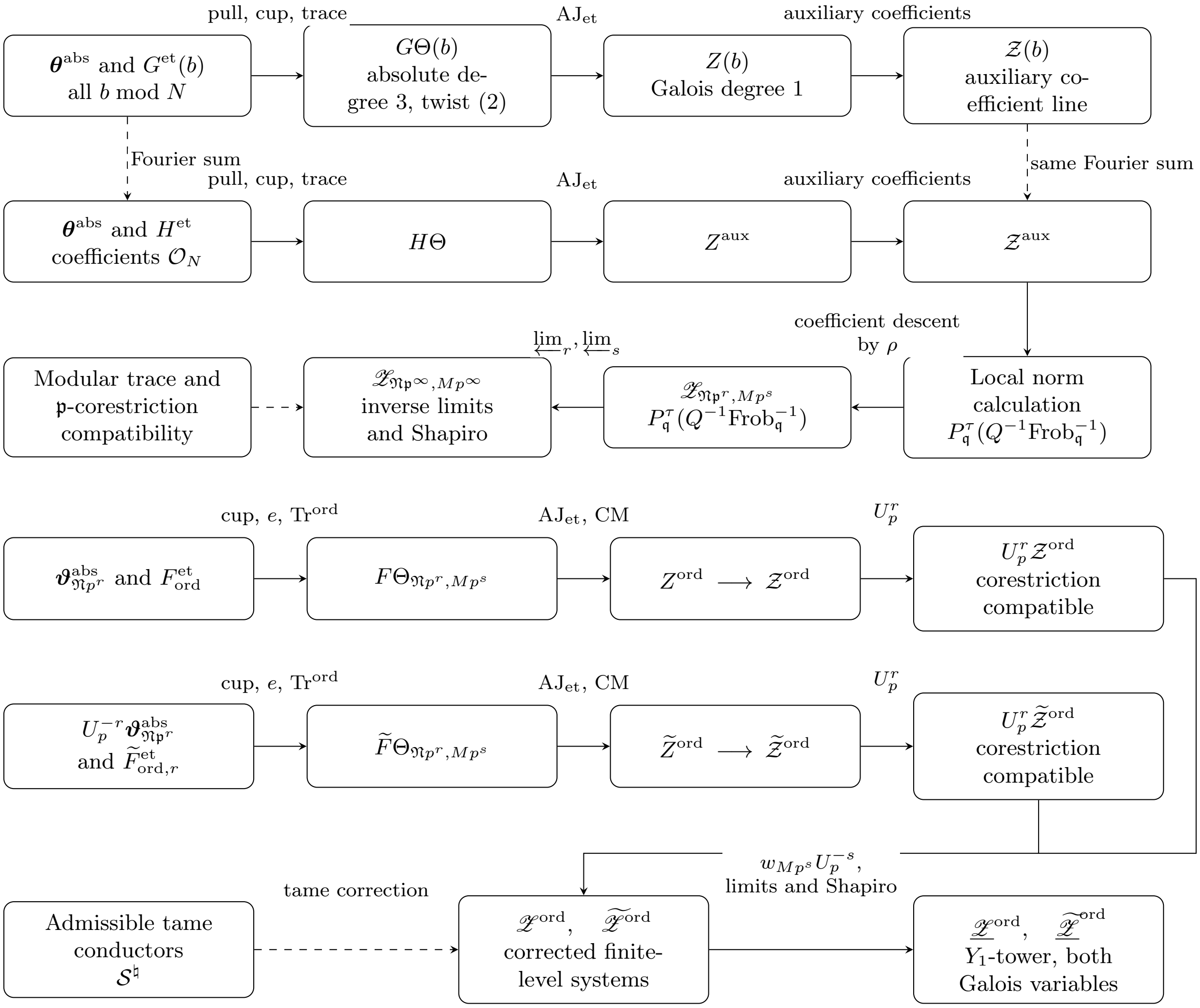

\clearpage

\clearpage
\appendix

\section{On \texorpdfstring{$q$}{q}-expansions of theta and Eisenstein series}
\label{appQExpansions}

\subsection{Primitive of Eisenstein series}

In this section, we review the $q$-expansion of primitives of Eisenstein series.

We will use the following simplifying notation.
If $x \in \Q$, we write $\zeta^x \coloneq e^{2i\pi x}$.

We start with the weight $2$ Eisenstein series $F(\alpha, \beta)$ defined in Section \ref{subsectionKatoEis}.
By Remark \ref{rmqComparisonWithKatoEis}, this corresponds to Kato's Eisenstein series $F_{\alpha, \beta}^{(2)}$ (see \cite[\S 3]{katoPadicHodgeThoery2004}).
By Proposition 3.11 of \loccit, we have:
\[  - F(\alpha, \beta) \frac{dq}{q} = d \log (g_{\alpha, \beta}),\]
where $g_{\alpha,\beta}$ is the Siegel function, viewed as a modular unit with rational exponents, with $q$-expansion
\[g_{\alpha, \beta} = q^{-\zeta(\alpha, -1)}(1 - q^{\alpha}\zeta^\beta ) \prod_{n\geq1}(1-q^{n+\alpha}\zeta^\beta)(1-q^{n-\alpha}\zeta^{-\beta}), \]
where $0\leq\alpha<1$ is a representative of $\alpha$.
A suitable positive power is a modular unit at level $N$ when $N(\alpha,\beta)=0$; the smoothing $\prescript{}{c_\circ}{g}_{\alpha,\beta}$ used for integral Kummer classes is an actual modular unit for $(c_\circ,6N)=1$.

By Lemma \ref{lemPartialEisG}, and the Definition of $G_{Np^r}(a,b;c)$, if $a' \in \Z$ is such that $a' \equiv (a,c)\mod Np^r$, and we put $(\alpha, \beta) = (a'/Np^r, b/p^r)$ then
\begin{equation}\label{eqnPrimitiveOfGEis}
        - G_{Np^r}(a,b;c) \frac{dq}{q} = \frac{1}{N} d\log h_{\alpha,\beta}, \quad \text{with} \quad h_{\alpha, \beta}(q) = g_{\alpha, \beta}(q^N)
    \end{equation}

\subsection{Theta series}
\label{secAppendixThetaSeriesQExo} In this section we give some complementary material for theta series on $\GL_2$.

\subsubsection{Notation}
Let $\ffrk\subseteq\Ocal_\Kcal$ be an ideal.
We assume that $\Ocal_\Kcal^\times$ injects into $(\Ocal_\Kcal/\ffrk)^\times$; by \eqref{eqnInjectiveUnitsModp}, this holds automatically when $\pfrk\mid\ffrk$, for instance for $\ffrk=\Nfrk\pfrk^r$ with $r\geq1$.
Let $\chi$ be a Hecke character of $\Kcal$ of infinity type $(k,0)$, $k\geq0$, and conductor dividing $\ffrk$.
We put
\[
        \vartheta(\chi)=
        \sum_{\substack{\afrk\subset\Ocal_\Kcal\\(\afrk,\ffrk)=1}}
        \chi(\afrk)q^{N(\afrk)}.
\]
Choose representatives $\afrk_1,\ldots,\afrk_h$ of $\Cl_\Kcal^\ffrk$, prime to $\ffrk$.
Then
\[
        \vartheta(\chi)=
        \sum_{i=1}^h
        \chi(\afrk_i)^{-1}
        \prescript{}{\afrk_i}{\vartheta}^{(k)}_\ffrk,\qquad
        \prescript{}{\cfrk}{\vartheta}^{(k)}_\ffrk
        =
        \sum_{\substack{\alpha\in\cfrk\\
        \alpha\equiv1\!\!\!\pmod{\ffrk}}}
        \alpha^kq^{N(\cfrk^{-1}\alpha)}.
\]
When $k=1$ we omit it from the notation.
This agrees with the notation of Equation~\eqref{eqnRearrangedQExp}.

\begin{defn}
\label{defnGeneralThetaPartial} Let $\Phi:\Ade_\Kcal^{\smallinfty}\to\C$ be locally constant and compactly supported.
We define
\[
        \theta_k(\Phi;z)=
        \sum_{\alpha\in\Kcal}\Phi(\alpha)\alpha^kq^{N(\alpha)},\qquad
        \theta_k^c(\Phi;z)=
        \sum_{\alpha\in\Kcal}\Phi(\alpha)\bar\alpha^kq^{N(\alpha)}.
\]
\end{defn}

\begin{example}
Let $\cfrk$ be prime to $\ffrk$ and set
\[
        \Phi_\cfrk=
        \mathds{1}_{\cfrk\widehat{\Ocal}^{(\ffrk)}_\Kcal}
        \mathds{1}_{1+\ffrk\Ocal_{\Kcal,\ffrk}},
\]
where the second condition is imposed at primes dividing $\ffrk$.
Then
\[
        \theta_1(\Phi_\cfrk)(z)
        =
        \prescript{}{\cfrk}{\vartheta}_\ffrk(N(\cfrk)z).
\]
\end{example}

\subsubsection{The action of the global Atkin--Lehner involution}
We use Tate's self-dual Haar measure and additive character $\ebf=\bigotimes_v\ebf_v$ on $\Ade_\Kcal$.
We recall that for a finite place $v$ of $\Kcal$ with residue field of characteristic $\ell$, one has $\ebf_v=\ebf_\ell\circ\Tr_{\Kcal_v/\Q_\ell}$, where $\ebf_\ell:\Q_\ell\to\C\simeq\Cp$ is the unique unramified additive character such that $\ebf_\ell(1/\ell^n)=\zeta_{\ell^n}$.
For $\Phi_\infty^k(\alpha)=\alpha^ke^{-2\pi|\alpha|^2}$ one has
\[
        \widehat{\Phi_\infty^k}(\alpha)
        =
        i^k\bar\alpha^ke^{-2\pi|\alpha|^2}.
\]
Poisson summation gives, for every finite Schwartz function $\Phi$,
\[
        \theta_k(\Phi)\Big|_{k+1}
        \begin{pmatrix}0&-1\\1&0\end{pmatrix}
        =
        -i\,\theta_k^c(\widehat{\Phi}).
\]

Applying this to $\Phi_\cfrk$, the Fourier transform away from $\ffrk$ is
\[
        N(\cfrk)^{-1}\prod_{v\nmid\ffrk}N(\dfrk_{\Kcal,v})^{-1/2}\,
        \mathds{1}_{\dfrk_\Kcal^{-1}\cfrk^{-1}
        \widehat{\Ocal}^{(\ffrk)}_\Kcal}.
\]
Here we recall that $\dfrk_{\Kcal}$ is the absolute different of $\Kcal$; note that $\dfrk_{\Kcal} = (\sqrt{- \Delta_{\Kcal}})$.
Indeed, with Tate's self-dual measure for the character $\ebf_v=\ebf_\ell\circ\Tr_{\Kcal_v/\Q_\ell}$, one has
\[
        \vol(\Ocal_{\Kcal,v})
        =
        N(\dfrk_{\Kcal,v})^{-1/2}.
\]
Thus
\[
        \vol(\cfrk\widehat{\Ocal}^{(\ffrk)}_\Kcal)
        =
        N(\cfrk)^{-1}\prod_{v\nmid\ffrk}N(\dfrk_{\Kcal,v})^{-1/2}.
\]
At the primes dividing $\ffrk$ the Fourier transform of $\mathbf{1}_{1+\ffrk\Ocal_{\Kcal,\ffrk}}$ is
\[
        N(\ffrk)^{-1}\prod_{v\mid\ffrk}N(\dfrk_{\Kcal,v})^{-1/2}\,
        {\ebf}_{\ffrk}(\cdot)
       \mathbf{1}_{(\ffrk\dfrk_\Kcal)^{-1}\Ocal_{\Kcal,\ffrk}},
\]
where $\ebf_\ffrk$ denotes the product of the local additive characters at the primes dividing $\ffrk$.
The two volume factors multiply to $N(\cfrk\ffrk)^{-1}\Delta_{\Kcal}^{-1/2}$, whether or not $\ffrk$ is prime to $\Delta_{\Kcal}$; when it is, they are $N(\cfrk)^{-1}\Delta_{\Kcal}^{-1/2}$ and $N(\ffrk)^{-1}$.
This description implies immediately the following.

\begin{lem}
\label{lemActionOfwOnPartialThetaSeries} Let $M=\Delta_{\Kcal}N(\ffrk)$ and $w_M=\begin{psmallmatrix}0&-1\\M&0\end{psmallmatrix}$.
Then $\prescript{}{\cfrk}{\vartheta}_\ffrk$ has weight $2$ and level $\Gamma_1(M)$, and
\[
        \prescript{}{\cfrk}{\vartheta}_\ffrk\Big|_2
        \begin{pmatrix}0&-1\\1&0\end{pmatrix}
        =
        -i \Delta_{\Kcal}^{1/2}
        N(\cfrk^{-1}\dfrk_\Kcal\ffrk)^{-1}
        \sum_{\alpha\in(\bar\cfrk\bar\dfrk_\Kcal\bar\ffrk)^{-1}}
        \alpha\,\ebf_\ffrk(\bar\alpha)q^{N(\cfrk\alpha)}.
\]
Consequently
\[
        \prescript{}{\cfrk}{\vartheta}_\ffrk\big|_2w_M
        =
        -i \Delta_{\Kcal}^{1/2} N(\cfrk)
        \sum_{\alpha\in(\bar\cfrk\bar\dfrk_\Kcal\bar\ffrk)^{-1}}
        \alpha\,\ebf_\ffrk(\bar\alpha)
        q^{N(\cfrk\ffrk\dfrk_\Kcal\alpha)}.
\]
\end{lem}

\begin{proof}
This is the preceding Poisson formula with $k=1$, together with
\[
        \theta_1(\Phi_\cfrk)(z)
        =
        \prescript{}{\cfrk}{\vartheta}_\ffrk(N(\cfrk)z).
\]
The only point to note is the normalization of the measure.
With Tate's self-dual Haar measure, the annihilator of $\Ocal_{\Kcal,v}$ is $\dfrk_{\Kcal,v}^{-1}$, and hence
\[
        \widehat{\mathds{1}}_{\cfrk\Ocal_{\Kcal,v}}
        =
        \vol(\cfrk\Ocal_{\Kcal,v})
        \mathds{1}_{\dfrk_{\Kcal,v}^{-1}
        \cfrk^{-1}\Ocal_{\Kcal,v}},
        \qquad
        \vol(\cfrk\Ocal_{\Kcal,v})
        =
        N(\cfrk)_v^{-1}N(\dfrk_{\Kcal,v})^{-1/2}.
\]
Multiplying over the finite places away from $\ffrk$, and combining with the factor at the primes dividing $\ffrk$ recorded before the lemma, gives the constant in the statement.
\end{proof}

\subsubsection{The action of the local Atkin--Lehner involution at $p$}
Assume from now on that $p=\pfrk\bar\pfrk$ splits in $\Kcal$, that $(p,\Nfrk\Delta_{\Kcal})=1$, and that $r\geq1$.
Put
\[
        N=N_{\Kcal/\Q}(\Nfrk\dfrk_\Kcal),
\]
so that $\prescript{}{\cfrk}{\vartheta}_{\Nfrk\pfrk^r}$ has level $\Gamma_1(Np^r)$.

For $x\in\Ocal_\Kcal$ prime to $\Nfrk\pfrk$, define
\[
        \prescript{}{\cfrk}{\vartheta}_{x/\Nfrk\pfrk^r}
        =
        \sum_{\substack{\alpha\in\cfrk\\
        \alpha\equiv x\!\!\!\pmod{\Nfrk\pfrk^r}}}
        \alpha q^{N(\cfrk^{-1}\alpha)}.
\]
Thus
\[
        \prescript{}{\cfrk}{\vartheta}_{1/\Nfrk\pfrk^r}
        =
        \prescript{}{\cfrk}{\vartheta}_{\Nfrk\pfrk^r}.
\]

\begin{lem}
\label{lemActionOfDiamondOperatorsLocal} Let $d$ be an integer coprime to $Np$.
Then
\[
        \begin{psmallmatrix}1&0\\0&d\end{psmallmatrix}\cdot
        \prescript{}{\cfrk}{\vartheta}_{x/\Nfrk\pfrk^r}
        =
        \langle d^{-1}\rangle
        \prescript{}{\cfrk}{\vartheta}_{x/\Nfrk\pfrk^r}
        =
        \varepsilon_{\Kcal/\Q}(d)
        \prescript{}{\cfrk}{\vartheta}_{xd/\Nfrk\pfrk^r}.
\]
Here $\cdot$ denotes the local $\GL_2(\Ade_f)$ action and $\langle d\rangle$ is the usual global diamond operator.
\end{lem}

\begin{proof}
This follows from the diagonal formula in the finite Weil representation, \cite[Equation~(14)]{schmidt2002Newforms}.
\end{proof}

In the rest of this subsection put
\[
        \ffrk=\Nfrk\pfrk^r,\qquad
        Q=Np^r
        =
        \Delta_{\Kcal}N_{\Kcal/\Q}(\ffrk).
\]
Write the finite part of a Hecke character $\chi$ of exact conductor $\ffrk$ as
\[
        \epsilon_{\chi}:
        (\Ocal_\Kcal/\ffrk)^\times\longrightarrow\C^\times,
\]
so that for $\alpha$ prime to $\ffrk$,
\[
        \chi((\alpha))
        =
        \alpha\,\epsilon_{\chi}(\alpha).
\]

\begin{lem}
\label{lemActionALWithCharacter} Let $\chi$ be a Hecke character of infinity type $(1,0)$ and exact conductor $\ffrk=\Nfrk\pfrk^r$.
Extend $\epsilon_{\chi}$ by $0$ on non-units.
Choose $\delta\in\Kcal^\times$ such that $u\mapsto\ebf_\ffrk(u/\delta)$ has conductor $\ffrk$, equivalently such that $v_\lfrk(\delta)=v_\lfrk(\ffrk)+v_\lfrk(\dfrk_\Kcal)$ for every $\lfrk\mid\ffrk$.
Put
\[
        G(\epsilon_{\chi};\delta)
        =
        \sum_{u\in \Ocal_\Kcal/\ffrk}
        \epsilon_{\chi}(u)\ebf_\ffrk(u/\delta),
\]
and
\[
        \afrk_\delta=(\delta)(\dfrk_\Kcal\ffrk)^{-1}.
\]
Then, $\afrk_\delta$ is prime to $\ffrk$.
Define
\[
        \chi'=\mathbf N_{\Kcal/\Q}\cdot(\chi^c)^{-1}.
\]
The character $\chi'$ has infinity type $(1,0)$, exact conductor $\bar\ffrk$, and finite part
\[
        \epsilon_{\chi'}=(\epsilon_\chi^c)^{-1}.
\]
Define
\[
        W(\chi)
        \coloneq
        i\,\Delta_{\Kcal}^{1/2}
        \frac{\delta}
             {Q\,\chi(\afrk_\delta)}
        G(\epsilon_{\chi};\delta).
\]
Then
\[
        \vartheta(\chi)\big|_2 w_Q
        =
        -W(\chi)\vartheta(\chi'),
\]
and hence
\[
        w_{Np^r}\circ U_p^{-r}\vartheta(\chi)
        =
        -\chi(\bar\pfrk)^{-r}W(\chi)\vartheta(\chi').
\]
\end{lem}

\begin{proof}
We first remark that
\[
        U_p\vartheta(\chi)=\chi(\bar\pfrk)\vartheta(\chi),
\]
and hence
\[
        w_{Np^r}\circ U_p^{-r}\vartheta(\chi)
        =
        \chi(\bar\pfrk)^{-r}\,
        w_{Np^r}\vartheta(\chi).
\]
It remains to compute $w_{Np^r}\vartheta(\chi)$.

Choose representatives $\cfrk_1,\ldots,\cfrk_h$ of the ideal class group of $\Kcal$, prime to $\ffrk$.
We write
\[
        \vartheta(\chi)
        =
        \sum_{i=1}^h
        \chi(\cfrk_i)^{-1}
        \sum_{\beta\in(\Ocal_\Kcal/\ffrk)^\times}
        \beta^{-1}\epsilon_\chi(\beta)^{-1}
        \prescript{}{\beta\cfrk_i}{\vartheta}_{\ffrk}.
\]
Let
\[
        \Mfrk=\dfrk_\Kcal\ffrk.
\]
Applying Lemma~\ref{lemActionOfwOnPartialThetaSeries} to $\cfrk=\beta\cfrk_i$, and then making the change of variable which removes $\beta$ from the lattice, gives
\[
\begin{aligned}
        w_{Np^r}
        \prescript{}{\beta\cfrk_i}{\vartheta}_{\ffrk}
        &=
        -i\,\Delta_{\Kcal}^{1/2}N(\cfrk_i)\beta
        \sum_{\alpha\in(\bar\cfrk_i\bar\Mfrk)^{-1}}
        \alpha\,\ebf_{\ffrk}(\beta^{-1}\bar\alpha)
        q^{N(\cfrk_i\Mfrk\alpha)}.
\end{aligned}
\]
Therefore the factor $\beta$ cancels the factor $\beta^{-1}$ in the above decomposition of $\vartheta(\chi)$, and we obtain
\[
\begin{aligned}
        w_{Np^r}\vartheta(\chi)
        &=
        -i\,\Delta_{\Kcal}^{1/2}
        \sum_{i=1}^h
        \chi(\cfrk_i)^{-1}N(\cfrk_i)
        \sum_{\alpha\in(\bar\cfrk_i\bar\Mfrk)^{-1}}
        \left(
        \sum_{\beta\in(\Ocal_\Kcal/\ffrk)^\times}
        \epsilon_\chi(\beta)^{-1}
        \ebf_{\ffrk}(\beta^{-1}\bar\alpha)
        \right)
        \alpha q^{N(\cfrk_i\Mfrk\alpha)}.
\end{aligned}
\]
Put $u=\beta^{-1}$.
The inner sum becomes
\[
        \sum_{u\in(\Ocal_\Kcal/\ffrk)^\times}
        \epsilon_\chi(u)\ebf_{\ffrk}(u\bar\alpha).
\]
Now set \( \gamma=\bar\delta\alpha. \) By the defining property of the Gauss sum, and by primitivity of $\epsilon_\chi$, the inner sum is zero unless $\bar\gamma$ is a unit modulo $\ffrk$, equivalently unless $\gamma$ is a unit modulo $\bar\ffrk$.
If this condition holds, then
\[
\begin{aligned}
        \sum_{u\in(\Ocal_\Kcal/\ffrk)^\times}
        \epsilon_\chi(u)\ebf_{\ffrk}(u\bar\alpha)
        &=
        \sum_{u\in(\Ocal_\Kcal/\ffrk)^\times}
        \epsilon_\chi(u)\ebf_{\ffrk}(u\bar\gamma/\delta)        \\
        &=
        \epsilon_\chi(\bar\gamma)^{-1}
        G(\epsilon_\chi;\delta)                                \\
        &=
        \epsilon_\chi^c(\gamma)^{-1}
        G(\epsilon_\chi;\delta).
\end{aligned}
\]
Since $\afrk_\delta=(\delta)(\dfrk_\Kcal\ffrk)^{-1}$, we have \( \gamma\in\bar\afrk_\delta\bar\cfrk_i^{-1}. \) Thus
\[
\begin{aligned}
        w_{Np^r}\vartheta(\chi)
        &=
        -i\,\Delta_{\Kcal}^{1/2}
        \bar\delta^{-1}G(\epsilon_\chi;\delta)
        \sum_{i=1}^h
        \chi(\cfrk_i)^{-1}N(\cfrk_i)                         \\
        &\qquad\qquad\qquad\times
        \sum_{\substack{
        \gamma\in
        \bar\afrk_\delta\bar\cfrk_i^{-1}\\
        \gamma\bmod\bar\ffrk\in(\Ocal_\Kcal/\bar\ffrk)^\times
        }}
        \gamma\,\epsilon_\chi^c(\gamma)^{-1}
        q^{
        N\left(
        \left(\bar\afrk_\delta\bar\cfrk_i^{-1}\right)^{-1}
        \gamma
        \right)
        }.
\end{aligned}
\]
Now put
\[
        \bfrk_i=
        \bar\afrk_\delta\bar\cfrk_i^{-1}.
\]
The ideals $\bfrk_i$ again form a set of representatives of the ideal class group, prime to $\bar\ffrk$.
Since
\[
        \chi'((\gamma))
        =
        \gamma\,\epsilon_\chi^c(\gamma)^{-1},
\]
the inner sum is precisely the $\bfrk_i$-part of the theta series $\vartheta(\chi')$.
Indeed, expanding $\vartheta(\chi')$ with the ordinary class representatives $\bfrk_i$ gives
\[
        \vartheta(\chi')
        =
        \sum_{i=1}^h
        \chi'(\bfrk_i)^{-1}
        \sum_{\substack{
        \gamma\in\bfrk_i\\
        \gamma\bmod\bar\ffrk\in(\Ocal_\Kcal/\bar\ffrk)^\times
        }}
        \gamma\,\epsilon_\chi^c(\gamma)^{-1}
        q^{N(\bfrk_i^{-1}\gamma)}.
\]

It remains to compare the class-group coefficients.
We have
\[
\begin{aligned}
 \chi'(\bfrk_i)
 &=\frac{N(\bfrk_i)}{\chi(\bar\bfrk_i)}
 =\frac{N(\afrk_\delta)}{N(\cfrk_i)}
   \frac{\chi(\cfrk_i)}{\chi(\afrk_\delta)}.
\end{aligned}
\]
Hence
\[
 \chi(\cfrk_i)^{-1}N(\cfrk_i)
 =\frac{N(\afrk_\delta)}{\chi(\afrk_\delta)}
  \chi'(\bfrk_i)^{-1}.
\]
Substituting gives
\[
 w_{Np^r}\vartheta(\chi)
 =-i\,\Delta_\Kcal^{1/2}\bar\delta^{-1}
   \frac{N(\afrk_\delta)}{\chi(\afrk_\delta)}
   G(\epsilon_\chi;\delta)\vartheta(\chi').
\]
Finally, $Q=N(\dfrk_\Kcal\ffrk)=Np^r$ and
\[
 \bar\delta^{-1}N(\afrk_\delta)
 =\bar\delta^{-1}\frac{\delta\bar\delta}{N(\dfrk_\Kcal\ffrk)}
 =\frac{\delta}{Q}.
\]
Thus
\[
 w_{Np^r}\vartheta(\chi)
 =-i\,\Delta_\Kcal^{1/2}
   \frac{\delta}{Q\chi(\afrk_\delta)}
   G(\epsilon_\chi;\delta)\vartheta(\chi').
\]
By the definition of $W(\chi)$, this is
\[
        w_{Np^r}\vartheta(\chi)
        =
        -W(\chi)\vartheta(\chi').
\]
Multiplying by the factor $\chi(\bar\pfrk)^{-r}$ coming from $U_p^{-r}$ proves the claimed formula
\[
        w_{Np^r}\circ U_p^{-r}\vartheta(\chi)
        =
        -\chi(\bar\pfrk)^{-r}W(\chi)\vartheta(\chi').
\]
\end{proof}

\begin{rmq}

The constant $W(\chi)$ is the root number of $\chi$ with respect to the above choice of additive character and Tate self-dual measure.
Equivalently, if
\[
        \Lambda(\chi,s)
        =
        Q^{s/2}(2\pi)^{-s}\Gamma(s)L(\chi,s),
        \qquad
        Q=Np^r,
\]
then the functional equation is
\[
        \Lambda(\chi,s)
        =
        W(\chi)\Lambda(\chi',2-s),
        \qquad
        \chi'=\mathbf N_{\Kcal/\Q}\cdot(\chi^c)^{-1}.
\]
With our conventions, the local factor at infinity contributes $i$, and the different is included in $\afrk_\delta=(\delta)(\dfrk_\Kcal\ffrk)^{-1}$.
Thus the formula, including when $\ffrk$ meets the different, is
\[
 W(\chi)=i\,\Delta_\Kcal^{1/2}
 \frac{\delta}{Q\chi(\afrk_\delta)}G(\epsilon_\chi;\delta).
\]
This expression is independent of the auxiliary choice of $\delta$.
Indeed, if $\delta'=t\delta$ with $t$ prime to $\ffrk$, then
\[
        G(\epsilon_\chi;\delta')
        =
        \epsilon_\chi(t)G(\epsilon_\chi;\delta),
        \qquad
        \afrk_{\delta'}=(t)\afrk_\delta,
\]
and the factor $t$ in $\delta'$ is cancelled by $\chi((t))=t\epsilon_\chi(t)$.

The same formula can also be proved directly from the functional equation of Hecke, or equivalently modular, $L$-series.
Let
\[
        f=\vartheta(\chi),\qquad
        g=\vartheta(\chi'),\qquad
        h=f|_2w_Q.
\]
Then
\[
        L(f,s)=L(\chi,s),
        \qquad
        L(g,s)=L(\chi',s).
\]
The Mellin transform of a weight $2$ form gives
\[
        \Lambda(f,s)
        =
        Q^{s/2}\int_0^\infty f(iy)y^s\frac{dy}{y}.
\]
Since $h=f|_2w_Q$ and $w_Q=\begin{psmallmatrix}0&-1\\Q&0\end{psmallmatrix}$, one has
\[
        f\!\left(\frac{i}{Qy}\right)
        =
        -Qy^2h(iy).
\]
Changing variables $y\mapsto1/(Qy)$ in the Mellin integral gives
\[
        \Lambda(f,s)
        =
        -\Lambda(h,2-s).
\]
On the other hand, the Hecke functional equation gives
\[
        \Lambda(f,s)
        =
        \Lambda(\chi,s)
        =
        W(\chi)\Lambda(\chi',2-s)
        =
        W(\chi)\Lambda(g,2-s).
\]
Therefore
\[
        \Lambda(h,2-s)
        =
        -W(\chi)\Lambda(g,2-s).
\]
Equivalently,
\[
        \Lambda(h,s)
        =
        -W(\chi)\Lambda(g,s).
\]
Since a cusp form is determined by its Mellin $L$-series, this implies
\[
        h
        =
        f|_2w_Q
        =
        -W(\chi)g
        =
        -W(\chi)\vartheta(\chi').
\]
This recovers the formula of Lemma~\ref{lemActionALWithCharacter}.
Thus the Atkin--Lehner pseudo-eigenvalue is $-W(\chi)$, while $W(\chi)$ itself is the root number appearing in the functional equation.
\end{rmq}

\clearpage

\phantomsection\addcontentsline{toc}{section}{References} \begingroup \emergencystretch=1em \printbibliography[title={References}] \endgroup

\end{document}